\documentclass[11pt,reqno]{amsart}
\usepackage[a4paper, margin=1.1in]{geometry}
\usepackage[T1]{fontenc}
\usepackage{lmodern}
\usepackage{amsmath,amssymb,amsthm,mathtools,mathrsfs}
\usepackage{booktabs,array,microtype,needspace,longtable}
\usepackage{xcolor}
\usepackage[hidelinks]{hyperref}
\hypersetup{colorlinks,	linkcolor={red!50!black},	citecolor={blue!50!black},	urlcolor={blue!75!black},
pdftitle={Cluster Structures on Cox Rings of Finite Mukai Blow-ups},pdfauthor={Jiarui Fei and Zheng
Hua},pdflang={en-US}}

\newtheorem{theorem}{Theorem}[section]
\newtheorem{maintheorem}{Theorem}

\newtheorem{proposition}[theorem]{Proposition}
\newtheorem{lemma}[theorem]{Lemma}
\newtheorem*{walllemma}{Lemma}
\newtheorem{corollary}[theorem]{Corollary}
\theoremstyle{definition}

\newtheorem{example}[theorem]{Example}
\theoremstyle{remark}
\newtheorem{remark}[theorem]{Remark}
\numberwithin{equation}{section}

\DeclareMathOperator{\Cox}{Cox}
\DeclareMathOperator{\Pic}{Pic}
\DeclareMathOperator{\Eff}{Eff}
\DeclareMathOperator{\Frac}{Frac}
\DeclareMathOperator{\Spec}{Spec}

\DeclareMathOperator{\Gr}{Gr}
\DeclareMathOperator{\Bl}{Bl}
\DeclareMathOperator{\rank}{rank}

\DeclareMathOperator{\ord}{ord}
\DeclareMathOperator{\divisor}{div}
\DeclareMathOperator{\Hom}{Hom}
\DeclareMathOperator{\End}{End}
\DeclareMathOperator{\PGL}{PGL}
\DeclareMathOperator{\diag}{diag}
\DeclareMathOperator{\Res}{Res}

\DeclareMathOperator{\adj}{adj}

\newcommand{\op}[1]{\operatorname{#1}}
\newcommand{\CC}{\mathbb C}
\newcommand{\QQ}{\mathbb Q}
\newcommand{\RR}{\mathbb R}
\newcommand{\ZZ}{\mathbb Z}
\newcommand{\NN}{\mathbb N}
\newcommand{\PP}{\mathbb P}
\newcommand{\GGm}{\mathbb G_m}
\newcommand{\cA}{\mathcal A}
\newcommand{\cU}{\mathcal U}
\newcommand{\Ub}{\mathcal U^{(0)}}
\newcommand{\cO}{\mathcal O}
\newcommand{\cL}{\mathcal L}
\newcommand{\cK}{\mathcal K}
\newcommand{\cP}{\mathcal P}
\newcommand{\cQ}{\mathcal Q}
\newcommand{\cE}{\mathcal E}
\newcommand{\cG}{\mathcal G}
\newcommand{\kk}{\Bbbk}
\newcommand{\plica}{\mathsf P}
\newcommand{\pos}[1]{[#1]_+}

\allowdisplaybreaks[2]
\title{Cluster Structures on Cox Rings of Finite Mukai Blow-ups}
\author{Jiarui Fei}
\address{School of Mathematical Sciences, Shanghai Jiao Tong University, China}
\email{jiarui@sjtu.edu.cn}
\author{Zheng Hua}
\address{Department of Mathematics, The University of Hong Kong, Hong Kong}
\email{zheng.hua.zju@gmail.com}
\date{}
\thanks{Both authors were supported in part by the NNSF of China (grant no.~12571038).
The second author was also supported by the University Grants Committee of Hong Kong
under GRF grant no.~17305123.}
\begin{document}
\begin{abstract}
Let $X$ be the blow-up of $(\PP^{c-1})^{a-1}$ at $b+c$ general points, with
$\dim X\ge2$ and \mbox{$1/a+1/b+1/c>1$}. We construct a cluster structure for which
the upper bound at every seed equals $\Cox(X)$, with frozen variables
uninverted. The Cox ring is the normalization of the ordinary cluster algebra.
Up to interchanging $a$ and $c$, the inclusion is strict in six cases, each
of finite codimension. Regular theta functions form a Picard-homogeneous
basis of the Cox ring. Those of anticanonical level one generate it, and
their ideal of relations is generated by quadrics.
For $b\ge2$ the coefficients modulo rescaling recover the marked
configuration and the chosen section lines. In eight cases they also give
periods on nodal genus-one curves. Mutations and changes of marking realize
the Mukai Weyl transformations. A maximal green sequence followed by a seed
identification realizes the longest element for a suitable simple system.
\end{abstract}
\maketitle
\setcounter{tocdepth}{1}
{\small\tableofcontents}
\section*{Introduction}
Dolgachev realized Weyl group actions on point configurations by Cremona transformations
\cite{Dol83}. Mukai extended the construction to products of projective spaces and
identified the graded rings of sections of the resulting blow-ups with invariant rings
of additive group actions of Nagata type \cite[Theorems~1 and~2]{Mu}.

Let $X=X_{a,b,c}$ be the blow-up of $(\PP^{c-1})^{a-1}$ over $\CC$ at $b+c$ general
ordered points, with $a,c\geq2$, $b\geq1$ and $d=\dim X=(a-1)(c-1)\geq2$.
The \emph{Cox ring} of $X$ is the $\Pic(X)$-graded algebra
\[
 \Cox(X)=\bigoplus_{D\in\Pic(X)}H^0(X,\cO_X(D))
\]
with multiplication given by products of sections \cite{Cox,HK}.
Castravet and Tevelev \cite[Theorem~1.3]{CT} proved that finite generation
of $\Cox(X)$ and finiteness of the Mukai Weyl group are each equivalent to
\[
 \frac1a+\frac1b+\frac1c>1.
\]
We assume this inequality throughout and call the resulting varieties
\emph{finite Mukai blow-ups}. They are of Fano type \cite[Theorem~1.1]{LeP}.

When $b=1$, the Cox ring is the Pl\"ucker ring of $\Gr(a,a+c)$
\cite[Remark~3.9]{CT}, with Scott's cluster structure \cite{Scott}.
What remains of this description when we blow up more points?
We show that the Cox ring is an upper cluster algebra throughout the
finite range. In six families the ordinary cluster algebra misses sections
already in anticanonical level one.

A \emph{seed} $\Sigma$ consists of algebraically independent mutable and frozen
variables with exchange rules. A \emph{mutation} replaces a mutable variable
$x$ by $x'$ with $xx'$ a sum of two monomials with nonzero scalar coefficients.
The variables reached by mutation and the frozen variables generate the
\emph{cluster algebra} $\cA(\Sigma)$. We leave frozen variables uninverted
unless we explicitly localize.

The \emph{upper cluster algebra} $\cU(\Sigma)$ is the intersection of the
Laurent rings of all seeds reached by mutation, with Laurent powers allowed
only for mutable variables. The \emph{initial upper bound} $\Ub(\Sigma)$
uses just the initial seed and its immediate neighbors. Thus
$\cA(\Sigma)\subseteq\cU(\Sigma)\subseteq\Ub(\Sigma)$.

We consider ordered configurations up to projectivities in each factor. The \emph{seed parameter
cover} records the lines spanned by the initial sections and their first exchange partners. It is
finite over a suitable open set of configurations (Section~\ref{SS:seed-parameter-covers}).
Its degree is $1$, $2$ or $24$ (Corollary~\ref{C:seed-degrees}).
For each family, the following theorems hold for every lift above a common nonempty
Weyl-stable Zariski-open subset of the configuration space. We write $\Sigma_X$ for
the seed at the chosen lift and abbreviate
\[ S_r=\Bl_r\PP^2,\qquad X_n^r=\Bl_r\PP^n,\qquad X_n^\times=\Bl_{n+3}(\PP^n\times\PP^n). \]

\begin{maintheorem}[Cox rings and normalization]\label{T:intro-algebras}
For every finite Mukai blow-up $X$, the seed $\Sigma_X$ has $bd$ mutable variables
and $ac-b(d-1)$ frozen variables. For every seed $\tau$ in its mutation class,
\[
  \cA(\Sigma_X)\subseteq\cU(\Sigma_X)=\Ub(\tau)=\Cox(X).
\]
Both algebras are finitely generated.
The Cox ring is the normalization of $\cA(\Sigma_X)$ in their common
fraction field, and $\Cox(X)/\cA(\Sigma_X)$ is finite-dimensional.
Up to interchanging $a$ and $c$,
the inclusion is strict precisely for
\[
 S_8,\qquad X_3^7,\qquad X_4^8,\qquad X_n^\times\quad(2\leq n\leq4).
\]
\end{maintheorem}

On $S_8$ the pencil of cubics through the eight points has twelve nodal
members. The $24$ lifts correspond to choosing such a member as the
frozen section and ordering its two branches. Section~\ref{S:III-strictness} exhibits a regular
theta function of the same degree $-K_X$ outside the ordinary algebra.

The frozen sections cut out distinct prime divisors on $X$ whose sum is anticanonical
(Section~\ref{S:Grassmannian-Cox-seeds} and Theorem~\ref{T:II-finite-construction}).
Gross, Hacking, and Keel identified upper cluster algebras of certain fibers with Cox
rings via toric blow-ups \cite[Section~3 and Corollary~4.6]{GHK}. Mandel extended the
construction to partial compactifications with selected frozen variables left
uninverted \cite[Corollary~3.7 and Remark~3.8]{Man}.

For $b\geq2$, first blow up $c$ marked points to obtain $V$. Blowing
up any one of the remaining points $q_i$ gives a variety $Y_i$ with
Pl\"ucker ring $\CC[\widehat{\Gr}(a,a+c)]$ as its Cox ring. We choose
a \emph{pointed seed} on $Y_i$ with the new exceptional section $e_i$
as a mutable variable. The other variables are strict transforms of
common sections on $V$, each of equal order at all the $q_i$.
These pointed seeds have fewer frozen variables than Scott's seed.

The exchange matrices and the coefficients of the common exchanges
agree. The exchanges at the $e_i$ come from distinct members of a
pencil. We construct the seed on $X$ by repeating the distinguished
row and column for each $e_i$ and taking simultaneous strict transforms
of the common sections. We call this operation \emph{exceptional
plication}.

Example~\ref{E:plication-five-points} illustrates the construction
on the blow-up of the plane at five points. Inverting all but one
of the $e_i$ recovers the corresponding one-point seed up to
Laurent extension. Intersecting these
localizations gives the initial upper bound on $X$
(Theorem~\ref{T:exceptional-plication}).

Francone lifts cluster structures from an open subset with trivial Picard group
\cite[Theorem~3.6]{Fra}. Here the complement of the frozen divisors has positive
Picard rank for $b\geq2$. Indeed, deleting the frozen divisors lowers the Picard
rank by at most their number, so the remaining rank is at least
\[
 (a+b+c-1)-\bigl(ac-b(d-1)\bigr)=(b-1)d .
\]

To pass from the initial upper bound to all seeds, let $S_X$ be the
subalgebra generated by the canonical exceptional sections. Each of these
sections occurs up to scalar in the fixed mutation class
(Propositions~\ref{P:III-exceptional-reachability} and~\ref{P:III-classical-generation}).
The Laurent phenomenon puts $S_X$ in every seed Laurent ring.
By the localization argument of Castravet and Tevelev \cite[Claim~3.7]{CT},
$\Cox(X)$ is integral over $S_X$. Every seed Laurent ring is
integrally closed in the common fraction field, so it contains $\Cox(X)$. Moreover, $S_X$ and $\Cox(X)$ agree
after inverting any exceptional section. Theorems~\ref{T:III-Cox-upper}
and~\ref{T:III-normalization} use these facts to prove Theorem~\ref{T:intro-algebras}
apart from the classification of strict cases.

Rescaling the seed sections changes the scalar exchange coefficients. Their ratios modulo this
rescaling form the \emph{coefficient quotient}. For $b\geq2$, the map from the seed parameter
cover to this quotient is birational (Theorem~\ref{T:III-coefficient-chart}). Thus a general
coefficient class determines the marked configuration and the chosen section lines.

For $S_6,S_7$ and the six strict cases of Theorem~\ref{T:intro-algebras}, the constructions use
nodal curves $\Gamma$ of arithmetic genus one with rational components. An orientation identifies
the generalized Jacobian $\Pic^0(\Gamma)$ with $\GGm$. A line bundle of degree zero on each component
is trivial on the normalization. Its \emph{Jacobian parameter} is the product of the gluing scalars
around the cycle. Theorem~\ref{T:III-periods} recovers this coordinate for line bundles restricted
from $X$ by evaluating a character of the coefficient quotient at the seed's coefficient class.

The coefficient parametrization lets us recognize Mukai transformations
among mutation sequences that restore the exchange matrix up to relabeling
and sign. An element $w$ of the Mukai Weyl group $W_{a,b,c}$ sends $p$
to $p\cdot w$. The corresponding \emph{relative Mukai transformation}
$\Psi_{w,p}\colon X(p)\dashrightarrow X(p\cdot w)$ is an isomorphism
in codimension one. Its pullback identifies the two Cox rings after
transport of the divisor lattices. Changing the identification rescales
each homogeneous component by a Picard character, leaving degree-zero
fractions unchanged (Section~\ref{SS:strong-Cox-functoriality}).

A \emph{seed identification} matches the variables and exchange rules up to rescaling of sections,
with a simultaneous interchange of the exchange terms when the matrices differ by an overall sign.
For the longest Weyl element we use a \emph{maximal green sequence}. Append an identity
matrix to the mutable exchange matrix. Under mutation the added columns give a coefficient
vector at each mutable vertex. The sequence mutates only at vertices with nonnegative vectors
and ends with all vectors nonpositive (Section~\ref{SS:III-reddening}).

\begin{maintheorem}[Weyl transformations and maximal green sequences]\label{T:intro-Weyl}
Every Mukai pullback $\Psi_{w,p}^*$ is realized by mutations, seed identifications, and
relabelings of points and factors, both on function fields and on Cox rings with the
transported divisor lattices. In each family, for the seed and simple roots specified in
Theorem~\ref{T:III-longest-green}, a maximal green sequence followed by a seed identification
realizes $\Psi_{w_0,p}^*$ for the longest element of the full Mukai Weyl group.
\end{maintheorem}

Theorems~\ref{T:III-geometric-return} and~\ref{T:III-Weyl-atlas} construct the simple reflections.
On $X_4^8$, the realization of the longest element induces the fourfold Bertini involution
(Corollary~\ref{C:III-Bertini}). Zhou relates Donaldson--Thomas transformations to Weyl
involutions for cluster $\mathcal X$-varieties associated with log Calabi--Yau surfaces of
types $D$ and $E$ \cite[Sections~4.2--4.3]{ZhouWeyl}.

For each construction seed, the existence of a maximal green sequence
(Proposition~\ref{P:III-reddening}) ensures that the principal \emph{theta functions} of
Gross, Hacking, Keel, and Kontsevich are Laurent polynomials
\cite[Proposition~8.28 and Corollary~8.30]{GHKK}.
At a point of the seed parameter cover, choose nonzero sections on the section lines.
Write $q_i=p_i^+/p_i^-$
for the ratio of the two scalar coefficients in the $i$-th exchange. We specialize the
principal coefficients at $u_i=q_i^{-1}$ (Section~\ref{S:III-theta}). Write $\theta_g$
for the resulting function, with one integer coordinate of $g$ for each seed variable.
It is \emph{regular} if it extends across every $V(f_j)$ on $\Spec\Cox(X)$.
For a Picard class $D$, its \emph{anticanonical level} is
\[ \ell(D)=\frac{(D,-K_X)}{d-1}, \]
where $K_X$ is the canonical class and $(\, ,\,)$ is the Dolgachev--Mukai form of
Section~\ref{S:Mukai-lattice}. This is the anticanonical degree of \cite{CT,LeP}.
The factor $d-1$ gives level one to every exceptional class. The level is a positive integer on
every nonzero effective Picard class.

Lesieutre and Park proved level-one generation for $X_3^7$ and $X_2^\times$ and expected it
for the three remaining cases $X_4^8,X_3^\times,X_4^\times$ \cite[Theorem~1.2 and Introduction]{LeP}.
Write $h^0(X,D)=\dim_\CC H^0(X,\cO_X(D))$.

\begin{maintheorem}[Theta bases and quadratic presentations]\label{T:intro-theta}
The regular theta functions form a Picard-homogeneous basis of $\Cox(X)$. For every Picard class $D$,
\[ h^0(X,D)=\#\{g:\theta_g\text{ is regular and }\deg\theta_g=D\}. \]
With $V$ the space of sections of anticanonical level one, the natural
map $\operatorname{Sym}_{\CC}(V)\to\Cox(X)$ is surjective and its
kernel is generated by quadrics.
\end{maintheorem}

By finite codimension, multiplying any homogeneous section by a sufficiently
high power of the frozen product $f=f_1\cdots f_\mu$ puts it in
$\cA(\Sigma_X)$. Thus $\Cox(X)[f^{-1}]=\cA(\Sigma_X)[f^{-1}]$.
Theta functions span this localization by closure under multiplication
(Theorem~\ref{T:III-open-spanning}). By \emph{valuative independence}
\cite{CMMM}, the order of a nonzero linear combination of distinct
theta functions along each frozen prime is the least order of its
nonzero summands. Hence the regular members form a basis of the Cox
ring (Theorem~\ref{T:III-Cox-theta}).

In the six strict cases, theta reciprocity expresses regularity by finitely many
linear inequalities on the label $g$. The primitive rays of the resulting cone correspond to exceptional sections.
Further generators are needed for its lattice points. The \emph{Hilbert basis}, the minimal set
of additive generators, consists of all level-one labels
(Theorem~\ref{T:III-level-one} and Corollary~\ref{C:theta-interior}).
In each of these cases we exhibit a level-one label that cannot be
a variable. After a short mutation word, two parallel arrows give
an obstruction to rigidity (Section~\ref{S:III-strictness}).

In the three remaining cases of Lesieutre and Park, a bound on generator
levels reduces generation to finitely many Picard degrees. Decompose
each regular label $g$ in these degrees into Hilbert-basis elements.
At $u=0$ the corresponding product of principal theta functions is
$z^g$. The resulting coefficient matrix specializes to the identity,
so the products form a basis for general coefficients and hence for
general configurations (Lemma~\ref{L:III-Hilbert-generation} and
Theorem~\ref{T:III-level-one}).
The same minors give a flat family whose fiber at zero is the semigroup
ring of the regular labels and whose general fibers are Cox rings of
varying marked configurations (Corollary~\ref{C:flat-theta-family}).
Counting the labels in the dominant Picard degrees gives the level
Hilbert series in all six cases (Theorem~\ref{T:level-series}).

Lesieutre and Park also expected that the defining ideals in level-one
generators are generated by quadrics \cite[Remark~4.4]{LeP}. We prove
this for $X_4^8$ and the three products $X_n^\times$, $2\le n\le4$,
completing the list (Theorem~\ref{T:quadrics}). For $X_4^\times$
there are $76\,856$ generators. Lemma~\ref{L:lift-quadrics}
bounds each Picard-graded Betti number of the general Cox ring by
the least corresponding toric Betti number on its Weyl orbit.
For minimal relations this reduces the proof to connectivity of
graphs of factorizations. We only need to test labels whose
Picard degrees lie in one Weyl chamber.

Part~I proves the localization and plication results. Part~II constructs the
pointed seeds family by family. Readers interested in the consequences of these
constructions can pass from Theorem~\ref{T:exceptional-plication} to the summary
in Theorem~\ref{T:II-finite-construction}. Part~III treats the coefficient
quotient, the Weyl action, and the proofs of Theorems~\ref{T:intro-algebras}--\ref{T:intro-theta}.
Appendix~\ref{A:terminal-proofs} gives the longer geometric verifications.
Appendices~\ref{A:computation-coordinates}--\ref{A:cone-calculations}
describe the computations. We refer to the six sections of
\path{Verification_tables.pdf} in the verification package as V1--V6.

\part{Cox rings and exceptional plication}

\section{Mukai blow-ups}
\label{S:Cox-preliminaries}

We work over $\CC$. We label both the projective factors and the centers of the blow-up. These labels
remain part of the geometric marking when we change the blow-down presentation, so that divisor classes
and sections can be compared between marked models.

\subsection{Geometric markings and configuration spaces}
\label{SS:marked-Mukai-configurations}

For integers $a,c\geq2$ and $b\geq1$, let
\[ Z_{a,c}=(\PP^{c-1})^{a-1},\qquad N=b+c,\qquad d=(a-1)(c-1), \]
so $d=\dim Z_{a,c}$. We assume $d\geq2$. For an ordered configuration $p=(p_1,\ldots,p_N)$ of distinct points
of $Z_{a,c}$, we write
\[ X(p)=X_{a,b,c}(p)=\Bl_{p_1,\ldots,p_N}Z_{a,c}. \]
We omit $p$ when the configuration is understood.
Let $H_j$ be the pullback of the hyperplane class from the $j$th factor, and let $E_i$ be the exceptional
divisor over $p_i$.
We use the same notation for a divisor and its Picard class when the meaning is clear, and write
$H^0(X,D)=H^0(X,\cO_X(D))$.
The Picard group and canonical class are
\begin{equation}\label{eq:Picard-canonical}
\begin{gathered}
\Pic(X)=\bigoplus_{j=1}^{a-1}\ZZ H_j\oplus\bigoplus_{i=1}^{N}\ZZ E_i,\qquad
\rank\Pic(X)=a+b+c-1,\\
-K_X=c\sum_{j=1}^{a-1}H_j-(d-1)\sum_{i=1}^{N}E_i.
\end{gathered}
\end{equation}
Indeed, blowing up a smooth point adds $(d-1)E_i$ to the pullback of the canonical divisor.

A \emph{geometric marking} is an ordered blow-down presentation up to
the action of $(\PGL_c)^{a-1}$. It identifies the abstract lattice
with ordered basis
\[
 \mathbf h_1,\ldots,\mathbf h_{a-1},\ \mathbf e_1,\ldots,\mathbf e_N
\]
with $\Pic(X)$ by sending the basis elements to the $H_j$ and $E_i$.
For $a>2$, the formula for $K_X$ recovers only the sum of the
hyperplane classes from the canonical and exceptional classes. The
marking distinguishes the individual projections.

We restrict to configurations for which any $c+1$ projected points in each factor form a projective frame.
In each factor, a unique projectivity sends the first $c$ points to the coordinate points and the next point
to $[1:\cdots:1]$.
The change of coordinates depends algebraically on the projected frame. We denote the space of normalized
configurations by $\mathcal M_{a,b,c}$. Its $b-1$ remaining points each contribute $d$ parameters, so
$\dim\mathcal M_{a,b,c}=(b-1)d$. The $N$ marked points give disjoint sections of
$Z_{a,c}\times\mathcal M_{a,b,c}\to\mathcal M_{a,b,c}$. Blowing up their union gives the universal marked
family. In each construction we will specify a nonempty open subset of this base.

\subsection{The Dolgachev--Mukai form and birational transformations}
\label{S:Mukai-lattice}

On the marked Picard lattice we use the \emph{Dolgachev--Mukai form}, the symmetric bilinear form given by
\begin{equation}\label{eq:Mukai-form}
 (H_i,H_j)=c-1-\delta_{ij},\qquad (H_i,E_j)=0,\qquad (E_i,E_j)=-\delta_{ij}.
\end{equation}
The classes
\[ E_i-E_{i+1}\ (1\leq i<N),\qquad H_1-E_1-\cdots-E_c,\qquad H_{j+1}-H_j\ (1\leq j<a-1) \]
have square $-2$ and are orthogonal to $K_X$. Together with $E_N$, they form an integral basis of
$\Pic(X)$: the differences first recover all $E_i$, the middle class then recovers $H_1$, and the
remaining differences recover the other $H_j$. Since $(E_N,-K_X)=d-1\ne0$, a class in this basis is
orthogonal to $K_X$ precisely when its $E_N$-coefficient is zero. The listed classes therefore form
an integral basis of $K_X^\perp$. They are the simple roots of the \emph{Mukai root system}, with diagram
$T_{a,b,c}$ and arm lengths $a-1,b-1,c-1$. They define the Weyl group $W_{a,b,c}$
through the reflections
\[ s_\alpha(D)=D+(D,\alpha)\alpha. \]

A birational map is an \emph{isomorphism in codimension one} if it restricts to an isomorphism between open
subsets whose complements have codimension at least two.
We use Mukai's geometric realization of the reflections in the form given by \cite[Theorem~1]{Mu} and
\cite[Lemma~2.2]{CT}.
Interchanging adjacent centers realizes the reflections in $E_i-E_{i+1}$, and interchanging adjacent factors
realizes those in $H_{j+1}-H_j$. For the reflection in $H_1-E_1-\cdots-E_c$, we take the first $c$ centers to
the diagonal coordinate points. Writing $x$ for the first factor and $y^{(j)}$ for the $j$th, we use the
rational involution
\begin{equation}\label{eq:Cremona}
 (x;y^{(2)},\ldots,y^{(a-1)})\dashrightarrow
 (x^{-1};y^{(2)}/x,\ldots,y^{(a-1)}/x),
\end{equation}
where the operations are componentwise and the resulting tuples are interpreted projectively.
We take the first $c$ target centers to be the diagonal coordinate points of the inverse transformation and
apply the map to the remaining centers.
The diagonal point with all coordinates equal to one is fixed.

On the locus where all coordinates of $x$ are nonzero, \eqref{eq:Cremona} is its own inverse. To verify
that it lifts to an isomorphism in codimension one, it remains to examine the exceptional divisors and
coordinate hyperplanes.
Near the $i$th diagonal coordinate point, take affine coordinates
\[ u_k=x_k/x_i,\qquad v_k^{(j)}=y_k^{(j)}/y_i^{(j)}\quad(k\ne i). \]
On a blow-up chart we write $u_k=tU_k$ and $v_k^{(j)}=tV_k^{(j)}$, with $t=0$ defining the exceptional divisor.
At its general point, all $U_k$ are nonzero.
The target first-factor coordinates are then proportional to $(t,(U_k^{-1})_{k\ne i})$, while the target
ratios in factor $j$ are $V_k^{(j)}/U_k$.
On the target hyperplane $x_i'=0$, the first factor determines the ratios of the $U_k$. The other factors
then determine the $V_k^{(j)}$ up to the same scale. Thus the exceptional divisor maps birationally onto the
strict transform of this hyperplane. The inverse has the same description. Away from these divisors the
map is an isomorphism at the generic point of every divisor, including those over the remaining centers.

Write $E_{[c]}=\sum_{i=1}^c E_i$ and use primes for the target classes. To compute hyperplane pullbacks,
clear the denominators in \eqref{eq:Cremona}. The first factor has coordinates $\prod_{k\ne i}x_k$,
while factor $j>1$ has coordinates $y_i^{(j)}\prod_{k\ne i}x_k$. Their minimum orders at each of the first
$c$ centers are $c-2$ and $c-1$, respectively. Together with the exceptional-divisor calculation this gives
\[
\begin{aligned}
 H_1'&\longmapsto(c-1)H_1-(c-2)E_{[c]},\\
 H_j'&\longmapsto H_j+(c-1)H_1-(c-1)E_{[c]}\quad(j>1),\\
 E_i'&\longmapsto H_1-E_{[c]}+E_i\quad(i\leq c),\\
 E_i'&\longmapsto E_i\quad(i>c).
\end{aligned}
\]
These formulas give the reflection in $H_1-E_{[c]}$.

\begin{lemma}\label{L:marked-Mukai-uniqueness}
Let $p,q\in\mathcal M_{a,b,c}$, and let $\varphi:X(p)\dashrightarrow X(q)$ be an isomorphism in codimension
one that preserves every marked class $H_j$ and $E_i$.
Then $p=q$ and $\varphi$ is the identity.
\end{lemma}
\begin{proof}
Strict transform identifies complete linear systems by preserving the orders along prime divisors. Each system
$|H_j|$ therefore induces a projectivity between the corresponding factors of the two blow-downs. Since
$|E_i|=\{E_i\}$, these projectivities identify each labeled center with its counterpart. They fix the
normalized frame in every factor, so they are the identity. Thus $p=q$, and $\varphi$ restricts to the
identity away from the exceptional divisors.
\end{proof}

\begin{proposition}[Mukai transformations of marked configurations]\label{T:Mukai-geometric-realization}
The simple Mukai transformations define a rational right action of $W_{a,b,c}$ on $\mathcal M_{a,b,c}$.
Where a word representing $w$ is defined, it lifts to an isomorphism in codimension one
\[ \Psi_{w,p}:X(p)\dashrightarrow X(p\cdot w) \]
whose pullback on the marked Picard lattices is $w$.
On common domains we have $\Psi_{wv,p}=\Psi_{v,p\cdot w}\circ\Psi_{w,p}$.
If $W_{a,b,c}$ is finite, there is a nonempty invariant open subset of $\mathcal M_{a,b,c}$ on which all base
transformations are regular automorphisms.
\end{proposition}
\begin{proof}
Compose the simple transformations along a word. If two words act in the same way on the Picard lattice,
the inverse of the first map followed by the second gives a map between their targets that fixes every
marked class. Lemma~\ref{L:marked-Mukai-uniqueness} identifies the targets and shows that the original
maps agree. This gives the Coxeter relations and the composition law. Formula~\eqref{eq:Cremona} and
the normalization of frames show that each transformation depends rationally on the configuration.

If $W_{a,b,c}$ is finite, all group elements and their inverses are defined on a common dense open $U$.
Intersect $U$ with all its inverse images under these maps. The composition law makes the resulting dense open
invariant.
\end{proof}

This is the relative Cremona action on marked configurations \cite{Mu}. For its classical formulation in
projective space, see \cite[Chapter~VI, Section~1]{DO88}. The source and target configurations of
$\Psi_{w,p}$ may differ. Part~III tracks the chosen seed sections under these maps, together with the
transported geometric markings.

\subsection{Finite generation, level one, and Fano type}

We set
\[ \mu_{a,b,c}=ab+ac+bc-abc=ac-b(d-1),\qquad \ell(D)=\frac{(D,-K_X)}{d-1}. \]
Equations~\eqref{eq:Picard-canonical} and \eqref{eq:Mukai-form} give
\[ \ell(H_j)=c,\qquad \ell(E_i)=1,\qquad \ell(-K_X)=\mu_{a,b,c},\qquad (-K_X,-K_X)=(d-1)\mu_{a,b,c}. \]
Thus $\ell:\Pic(X)\to\ZZ$ is an integral grading. We call $\ell(D)$ the \emph{anticanonical level} of
$D$. It agrees with the anticanonical degree of \cite{CT,LeP}.

We write
\[ \Eff_{\ZZ}(X)=\{D\in\Pic(X):H^0(X,D)\ne0\} \]
for the monoid of effective classes and $\Eff_{\RR}(X)\subseteq\Pic(X)\otimes\RR$ for the cone it spans. We
use the \emph{Cox ring}, the direct sum of the section spaces $H^0(X,D)$ over the Picard lattice with
multiplication specified in Section~\ref{SS:strong-Cox-functoriality}. Castravet and Tevelev characterize
finite generation as follows.

\begin{theorem}[{\cite[Theorems~1.3 and 2.7]{CT}}]\label{T:CT}
For very general configurations, finite generation of the Cox ring, finite generation of $\Eff_{\ZZ}(X_{a,b,c})$,
finiteness of $W_{a,b,c}$, and the inequality $\mu_{a,b,c}=abc(1/a+1/b+1/c-1)>0$ are equivalent.
In this \emph{finite range}, the effective classes of level one generate $\Eff_{\ZZ}(X)$ and the orbit $W_{a,b,c}E_N$
generates $\Eff_{\RR}(X)$.
\end{theorem}

We call the classes in $\mathcal E_X=W_{a,b,c}E_N$ \emph{exceptional classes}. For $D\in\mathcal E_X$, a Mukai
transformation identifies $H^0(X,D)$ with the one-dimensional space of sections of a tautological exceptional
divisor on a marked model. We call a nonzero section in this space an \emph{exceptional section} of degree
$D$.

We need the monoid description of Theorem~\ref{T:CT} simultaneously
in all levels on a single open set. Let
$\mathcal M^{\mathrm W}_{a,b,c}$ be an invariant open set as in
Proposition~\ref{T:Mukai-geometric-realization} on which the simple maps and
all their compositions are defined.

\begin{lemma}\label{L:marked-monoid}
Assume that $W=W_{a,b,c}$ is finite and $p\in\mathcal M^{\mathrm W}_{a,b,c}$.
Write $P=\operatorname{conv}(WE_N)$ and let $D^+$ be the member of $WD$
with $(D^+,\alpha_i)\geq0$ for all simple roots. For $r=\ell(D)$ the
following are equivalent, with $\NN=\{0,1,\ldots\}$.
\begin{enumerate}
\item[(i)] $D$ is effective on $X(p)$.
\item[(ii)] $r\geq0$ and $D^+-rE_N\in\sum_i\NN\alpha_i$.
\item[(iii)] $r\geq0$ and $D\in rP$.
\end{enumerate}
Every such $D$ is a sum of $r$ effective level-one classes. In particular,
only the zero class is effective at level zero.
\end{lemma}
\begin{proof}
First, $\ell(A)>0$ for every nonzero effective class $A$ on any
of the marked models. It suffices to check prime divisors. The
average of $wA$ over $W$ is $\ell(A)(-K_X)/\mu_{a,b,c}$, since the
roots span $K_X^\perp$. Each $wA$ is effective on a marked model
and has nonnegative hyperplane coefficients. For a strict transform
at least one coefficient is positive already in $A$, and
$\ell(E_i)=1$.

Next, for every effective $A$,
$A-\ell(A)E_N$ is a nonnegative integral combination of the simple roots.
Again reduce to prime divisors. For $E_i$ this follows by telescoping.
For a strict transform $A=\sum_j a_jH_j-\sum_i m_iE_i$, put $s=\sum_j a_j$.
We have $a_j\geq0$ and $0\leq m_i\leq s$ by the total degree in affine
coordinates. The coefficients at $H_{j+1}-H_j$, $H_1-E_{[c]}$ and
$E_i-E_{i+1}$ are respectively
\[
 \sum_{k>j}a_k,\qquad s,\qquad \min(i,c)s-\sum_{h=1}^i m_h .
\]
For $i>c$ the last expression is $\ell(A)+\sum_{h>i}m_h$.
This proves the assertion and gives (ii) from (i) by changing the marking.

The same coefficient test holds for the vertices of $P$ and hence,
with real coefficients, on $rP$. Integrality follows from the basis of
$K_X^\perp$, proving (iii) $\Rightarrow$ (ii).

Assume (ii). Start with $B=rE_N$ written as a sum of $r$ copies of $E_N$.
As long as $T=D^+-B$ is a nonzero nonnegative sum of simple roots,
\[
 (B,T)=(D^+,T)-(T,T)>0.
\]
Choose a root $\alpha_i$ occurring in $T$ and a summand $Y$ of $B$
with $(Y,\alpha_i)>0$. Replace $Y$ by $Y+\alpha_i$. This lies on the
segment from $Y$ to $s_iY$, so all summands stay in $P$. Their projections
to $K_X^\perp$ remain weights of the representation in
\cite[Theorem~2.7]{CT} by the root string property. Indeed, for the
positive form $\langle x,y\rangle=-(x,y)$ on $K_X^\perp$ and simple roots $-\alpha_i$, the coroot
pairing is $(Y,\alpha_i)$, and the step subtracts $-\alpha_i$.
The sum of the coefficients of $T$ decreases by one at each step.
Upon reaching $D^+$, undo the Weyl transformation. This gives (iii)
and a decomposition of $D$ into integral classes of level one whose
projections are weights. Each is effective for very general configurations
by \cite[Theorem~2.7]{CT}, hence for every configuration by upper
semicontinuity in the universal marked family. This proves (i).
\end{proof}
\begin{corollary}\label{C:exceptional-level-one}
Suppose $W_{a,b,c}$ is finite and $p\in\mathcal M^{\mathrm W}_{a,b,c}$. Then
every $D\in\Eff_{\RR}(X)$ of level one satisfies $(D,D)\geq-1$, with equality precisely when $D\in\mathcal E_X$.
In particular,
\[ \mathcal E_X=\{D\in\Eff_{\ZZ}(X):\ell(D)=1,\ (D,D)=-1\}. \]
Every exceptional class has a unique effective representative, and this divisor is prime.
\end{corollary}
\begin{proof}
By Lemma~\ref{L:marked-monoid}, write $D=\sum_Et_EE$ with $E\in\mathcal E_X$ and $t_E\geq0$. Each $E$ has level
one and square $-1$, so $\sum_Et_E=1$. The differences $E-F$ lie in $K_X^\perp$, where the finite-type
Cartan form gives the positive definite norm $\|v\|^2=-(v,v)$. Expanding the square gives
\[ (D,D)+1=\tfrac12\sum_{E,F}t_Et_F\|E-F\|^2. \]
The sum vanishes precisely when all $E$ with $t_E>0$ coincide. Strict transform under a Mukai map carries the
unique divisor in $|E_N|$ to the unique divisor in the corresponding exceptional class and preserves
primality.
\end{proof}

Recall that $X$ is \emph{of Fano type} if there is an effective $\QQ$-divisor $B$ such that $(X,B)$ is
Kawamata log terminal and $-(K_X+B)$ is ample. Lesieutre and Park prove the following results.
\begin{theorem}[{\cite[Theorems~1.1 and 1.2]{LeP}}]\label{T:LeP}
For general configurations in the finite range, $-K_X$ is big and movable, and $X$ is of Fano type.
Moreover, for $X_{2,3,4}$ and $X_{3,2,3}$, the Cox ring is generated by the spaces $H^0(X,D)$ with $\ell(D)=1$.
\end{theorem}
For $X_{2,3,5},X_{3,2,4},X_{3,2,5}$, Lemma~\ref{L:III-exceptional-finiteness} bounds the
generator levels by $12,12,16$, respectively, on a nonempty open set.
We use these bounds in Theorem~\ref{T:III-level-one} to prove
generation in level one for the three remaining types.

For $b\geq2$, representatives of the finite types up to $a\leftrightarrow c$ are
\begin{equation}\label{eq:finite-list}
\begin{gathered}
 (2,2,c)\ (c\geq3),\qquad (2,3,3),\ (2,4,3),\ (2,5,3),\\
 (2,3,4),\ (2,3,5),\qquad
 (3,2,3),\ (3,2,4),\ (3,2,5).
\end{gathered}
\end{equation}
The case $b=1$ is the Grassmannian family.
Mukai's outer symmetry gives an isomorphism in codimension one $X_{a,b,c}\dashrightarrow X_{c,b,a}$, with the
full marking transported \cite{Mu,CT}.
Other permutations of $(a,b,c)$ can change the dimension of $X_{a,b,c}$.

\subsection{Cox rings and pullback}
\label{SS:strong-Cox-functoriality}

Let $X$ be smooth and projective with free Picard group of finite rank. We choose a lattice $\mathscr D$ of
Cartier divisors that maps isomorphically to $\Pic(X)$. Writing $\CC(X)$ for the function field, we define the
Cox ring associated to this choice by
\begin{equation}\label{eq:divisorial-Cox}
 R(X,\mathscr D)=\bigoplus_{D\in\mathscr D}\{f\in\CC(X):\divisor(f)+D\geq0\}\,\mathbf t^D
 \ \subset\ \CC(X)[\mathscr D].
\end{equation}
Here $\CC(X)[\mathscr D]$ is the group algebra of $\mathscr D$ over $\CC(X)$, and the symbols $\mathbf t^D$
record the Picard degree. We write $\Cox(X)$ for this ring. It is factorial with unit group $\CC^*$
\cite[Proposition~1.4.1.5]{ADHL}. A nonzero homogeneous section $s=f\mathbf t^D$ has zero divisor
$\divisor_X(s)=\divisor(f)+D$.
The \emph{characteristic torus} $T_X=\Hom(\Pic(X),\GGm)$ acts on homogeneous sections by their Picard
degrees.

\begin{proposition}\label{P:Mukai-linear-systems-Cox-lifts}
Let $\psi:X\dashrightarrow Y$ be an isomorphism in codimension one between smooth projective varieties with
free Picard groups, and let $\mathscr D$ be a divisor lattice on $Y$ as above. Use the pullback lattice
$\psi^*\mathscr D$ on $X$, obtained by strict transform of the divisors in $\mathscr D$. Pullback identifies the
complete linear systems and induces a graded isomorphism
\[ R(Y,\mathscr D)\longrightarrow R(X,\psi^*\mathscr D),\qquad f\mathbf t^D\longmapsto\psi^*f\,\mathbf t^{\psi^*D}. \]
For a composition, choose the divisor lattice on the final variety and pull it back successively. The
resulting lattice and Cox ring isomorphism agree with those obtained by pullback along the composite.
If we choose another divisor lattice on $X$, two identifications of the resulting Cox rings inducing the
identity on $\Pic(X)$ and $\CC(X)$ differ by a character in $\Hom(\Pic(X),\CC^*)$.
\end{proposition}
\begin{proof}
The common open subsets identify the prime divisors and their orders. Thus $\divisor(f)+D\geq0$ if and only if
$\divisor(\psi^*f)+\psi^*D\geq0$, which proves the assertion degree by degree. Pullback respects
multiplication and composition.

For a different divisor lattice, choose rational functions realizing the principal differences between
representatives of the basis classes and extend multiplicatively. To compare two such identifications,
compose one with the inverse of the other. The resulting automorphism fixes ratios of sections of equal
degree, so on each nonzero $H^0(X,D)$ it is multiplication by a rational function. This linear
automorphism of a finite-dimensional complex vector space has a nonzero eigenvector. Its eigenvalue
equation forces the rational function to be constant. The resulting scalars multiply under addition of
effective degrees. Every Picard class is a difference of effective classes, obtained by adding a sufficiently
ample divisor, so these scalars extend to a character of $\Pic(X)$. Conversely, every such character
defines an automorphism of the required kind.
\end{proof}

\begin{lemma}\label{L:Cox-fraction-field}
If $\rank\Pic(X)=\rho$, then
\[ \Frac\Cox(X)\simeq\CC(X)(t_1,\ldots,t_\rho). \]
For $X=X_{a,b,c}$, this field has transcendence degree $ac+b$ over $\CC$.
\end{lemma}
\begin{proof}
Equation~\eqref{eq:divisorial-Cox} embeds the fraction field in $\CC(X)(t_1,\ldots,t_\rho)$. For the reverse
inclusion, ratios of sections of a very ample divisor generate $\CC(X)$. For each basis degree $D_i$, choose
an ample multiple $A$ for which both $A+D_i$ and $A$ have nonzero sections. The ratio of two such sections
has the form $f t_i$ with $f\in\CC(X)^*$, so the fraction field also contains $t_i$.
The transcendence degree on a Mukai blow-up is therefore $\dim X+\rho=d+a+b+c-1=ac+b$.
\end{proof}

The homogeneous fractions of degree zero form the field $\CC(X)$. Since $X$ is projective, the degree-zero
component of $\Cox(X)$ is $\CC$.

\begin{proposition}\label{P:Cox-field-generation}
Let $\mathbf x=(x_1,\ldots,x_M)$ be nonzero homogeneous elements of $\Frac\Cox(X)$, of degrees
$D_1,\ldots,D_M$. For $u\in\ZZ^M$ write $x^u=\prod_i x_i^{u_i}$, and define
\[ \cK_0(\mathbf x)=\CC\bigl(x^u:u\in\ZZ^M,\ \textstyle\sum_i u_iD_i=0\bigr). \]
Then $\CC(\mathbf x)=\Frac\Cox(X)$ if and only if the $D_i$ generate $\Pic(X)$ integrally and $\cK_0(\mathbf
x)=\CC(X)$.
\end{proposition}
\begin{proof}
Let $L=\sum_i\ZZ D_i$. For each member $B_j$ of a basis of $L$, choose a Laurent monomial $y_j$ in the $x_i$
of degree $B_j$. Dividing each $x_i$ by a monomial of the same degree in the $y_j$ leaves an element of
$\cK_0(\mathbf x)$. Thus $\CC(\mathbf x)=\cK_0(\mathbf x)(y_1,\ldots,y_s)$, where $s=\rank L$.
Under the characteristic-torus action, the $y_j$ have independent weights, so the invariant subfield of
$\CC(\mathbf x)$ is $\cK_0(\mathbf x)$. If
$L$ is a proper sublattice of $\Pic(X)$, a nontrivial character of $\Pic(X)/L$ fixes every $x_i$ but acts
nontrivially on $\Frac\Cox(X)$. Equality of the fields therefore forces $L=\Pic(X)$ and $\cK_0(\mathbf
x)=\CC(X)$. Conversely, under these conditions each $y_j$ is the corresponding character $\mathbf t^{B_j}$
times an element of $\CC(X)^*$, and Lemma~\ref{L:Cox-fraction-field} gives equality.
\end{proof}

\subsection{Exceptional localization}
\label{S:exceptional-localization}

Let $\pi:X=\Bl_qV\to V$ be the blow-up of a smooth projective variety of dimension at least two, with
$\Pic(V)$ free of finite rank.
Choose a divisor lattice $\mathscr D_V$ on $V$ and use $\pi^*\mathscr D_V\oplus\ZZ E$ on $X$, where $E$ is
the exceptional divisor. Let $e$ be its canonical section, with zero divisor $E$. We identify sections on
$V$ with their pullbacks. The following localization is due to
Castravet and Tevelev \cite[Proposition~3.1]{CT}. For related projection procedures in graded upper cluster
algebras and semi-invariant rings, see \cite{FeiProj}.

\begin{proposition}\label{P:exceptional-localization}
With the grading $\Pic(X)=\pi^*\Pic(V)\oplus\ZZ E$, we have
\[ \Cox(X)[e^{-1}]=\Cox(V)[e,e^{-1}]. \]
If $s\in H^0(V,D)$ has exact vanishing order $m$ at $q$, its strict transform is $se^{-m}$, of degree
$\pi^*D-mE$.
\end{proposition}
\begin{proof}
Divide a section of $\pi^*D+kE$ by $e^k$ off $E$. It becomes a section of $D$ on $V\setminus\{q\}$, which
extends across $q$ by normality and the codimension assumption. This proves one inclusion. Pullback of
sections and inversion of $e$ give the other. Removing the order-$m$ exceptional factor from a total transform
gives the strict-transform formula.
\end{proof}

For distinct points $q_1,\ldots,q_b$ and $S\subseteq\{1,\ldots,b\}$, let $X_S=\Bl_{q_s:s\in S}V$ and denote
the exceptional sections by $e_s$.
If $|S|\geq2$ and $u_{s,S}=\prod_{t\in S\setminus\{s\}}e_t$, then, inside the common Cox fraction field,
\begin{equation}\label{eq:Cox-exceptional-intersection}
\Cox(X_S)=\bigcap_{s\in S}\Cox(X_S)[u_{s,S}^{-1}]
=\bigcap_{s\in S}\Cox(\Bl_{q_s}V)[e_t^{\pm1}:t\in S\setminus\{s\}].
\end{equation}
To prove the first equality, consider a reduced fraction in the intersection of the localizations. Any prime
factor of its denominator would divide every $u_{s,S}$, whereas each exceptional prime is omitted from one of
the products. The denominator is therefore a unit. The second equality follows by successive one-point
localizations. Geometrically, these principal open sets cover every codimension-one point of $\Spec\Cox(X_S)$.

\subsection{The Grassmannian member and its grading}
\label{S:Grassmannian-Cox-seeds}

Mukai realizes these Cox rings as invariant rings of generalized Nagata actions \cite[Theorem~2]{Mu}.
When $b=1$, the quotient construction gives the Grassmannian presentation
\[ \Cox(X_{a,1,c})\simeq R_{a,c}:=\CC[\widehat{\Gr}(a,a+c)], \]
where $\widehat{\Gr}(a,a+c)$ is the affine cone over the Grassmannian of $a$-planes in $\CC^{a+c}$ in its
Pl\"ucker embedding \cite[Remark~3.9]{CT}.

We label the columns by
\[ \Omega=\{1,\ldots,c+1\}\sqcup\{\bar1,\ldots,\overline{a-1}\},\qquad E_{\mathrm{tot}}=\sum_{i=1}^{c+1}E_i. \]
For an $a$-element subset $I\subset\Omega$, let $p_I$ be the corresponding Pl\"ucker coordinate, let $s$ be
the number of its unbarred labels, and set
\begin{equation}\label{eq:Grassmannian-Pluecker-degree}
 D_I=\sum_{\bar j\notin I}H_j-(s-1)E_{\mathrm{tot}}+\sum_{i\in I\cap\{1,\ldots,c+1\}}E_i.
\end{equation}
In the marked Cox--Pl\"ucker presentation, $\deg p_I=D_I$. To see the exceptional multiplicities when
$s\geq2$, write each projective factor as $\PP(\CC^{c+1}/\CC\mathbf1)$ with the $c+1$ frame points represented
by the coordinate vectors. On the blow-down the minor is the determinant on the $s$ unbarred columns with
first row $\mathbf1$ and one row for each missing barred label. Subtracting one column from the others gives
$s-1$ difference columns. At a frame point outside $I$ all $s-1$ differences vanish. At a frame point in $I$
exactly one independent difference remains. The other differences can be chosen independently to first order,
giving orders $s-1$ and $s-2$, respectively. The multidegree in the product factors is one for each missing
barred label. For $s=1$, the minor is a nonzero scalar multiple of the canonical exceptional section,
and we normalize it by
$p_{i\bar1\cdots\overline{a-1}}=e_i$.

\begin{lemma}\label{L:integral-Pluecker-grading}
The column multidegree of a Pl\"ucker coordinate $p_I$ is the indicator vector of $I$. Sending this vector to
$D_I$ induces an isomorphism
\[ L_\Omega:=\{v\in\ZZ^\Omega:\textstyle\sum_\omega v_\omega\in a\ZZ\}\ \simeq\ \Pic(X_{a,1,c}). \]
It sends $(a,\ldots,a)$ to $-K_{X_{a,1,c}}$ and makes every Pl\"ucker relation homogeneous.
\end{lemma}
\begin{proof}
For $v\in L_\Omega$, we write $k=(\sum_\omega v_\omega)/a$ and $h_j=k-v_{\bar j}$.
The extension of \eqref{eq:Grassmannian-Pluecker-degree} is
\[ v\longmapsto\sum_jh_jH_j+\sum_i\bigl(v_i-\textstyle\sum_jh_j\bigr)E_i. \]
For $D=\sum_jh_jH_j+\sum_i u_iE_i$, the inverse is
\[ v_i=u_i+\sum_jh_j,\qquad v_{\bar j}=\ell(D)-h_j,\qquad \ell(D)=c\sum_jh_j+\sum_i u_i. \]
Indeed the inverse gives $\sum_\omega v_\omega=a\ell(D)$. Substitution of $(a,\ldots,a)$ gives
\eqref{eq:Picard-canonical}. All terms of a Pl\"ucker relation have the same column multidegree, hence the
same Picard degree.
\end{proof}

On $X_{a,1,c}$ the usual Pl\"ucker degree is therefore the anticanonical level.
Blowing up a further center where a section has order $m$ lowers the level of its strict
transform by $m$.

Scott's Grassmannian seed has $d$ mutable variables. Its $a+c$ frozen variables are the Pl\"ucker coordinates
indexed by cyclic intervals of length $a$ \cite{Scott}. Each column label thus occurs in exactly $a$ frozen
coordinates. Lemma~\ref{L:integral-Pluecker-grading} shows that their Picard degrees sum to $-K_{X_{a,1,c}}$.

For a finite target $X_{a,b,c}$ with $b\geq2$, we choose a Grassmannian seed with $\mu=\mu_{a,b,c}$ frozen
variables and a distinguished mutable exceptional section (a pointed seed in Section~\ref{S:pointed-seeds}).
By Lemma~\ref{L:Cox-fraction-field}, the Grassmannian Cox fraction field has transcendence degree
$ac+1$, so an extended cluster with $\mu$ frozen variables has $ac+1-\mu$ mutable variables.
Before and after replacing the distinguished section by the $b$ exceptional sections, these counts are
\begin{equation}\label{eq:pointed-counts}
 m_0=ac+1-\mu=1+b(d-1),\qquad m_0+b-1=bd
\end{equation}
respectively. Since mutation preserves the frozen count, a pointed seed with a different count cannot be
obtained by mutation from Scott's seed.

On the Grassmannian member, the outer symmetry $a\leftrightarrow c$ is realized by
graded Grassmannian duality.

\section{Pointed Grassmannian seeds}
\label{S:pointed-seeds}

We use $\kk=\CC$ for a fixed variety and the appropriate parameter function field for a generic fiber.
In either case, $\kk$ has characteristic zero. The scalar exchange coefficients lie in $\kk^*$.
The frozen variables are homogeneous sections in the Cox ring. They
generate a polynomial coefficient ring and remain uninverted in the
upper bounds and upper cluster algebras.

\subsection{Seed conventions and the initial upper bound}

An \emph{extended cluster} is an algebraically independent tuple that generates the ambient field over $\kk$.
We order it as $(x_1,\ldots,x_m;f_1,\ldots,f_\nu)$, where the $x_i$ are mutable and the $f_j$ are frozen. Its
\emph{extended exchange matrix} has one row for each mutable position and one column for each extended cluster
variable, so $\widetilde B=(b_{ij})\in\op{Mat}_{m\times(m+\nu)}(\ZZ)$.
We write $B^\circ$ for the skew-symmetric $m\times m$ submatrix on the mutable positions. For $z=(\mathbf
x,\mathbf f)$ and $[u]_+=\max(u,0)$, mutation at $i$ replaces $x_i$ by its \emph{exchange partner} $x_i'$
defined by
\[ x_ix_i'=p_i^+\prod_jz_j^{\pos{b_{ij}}} +p_i^-\prod_jz_j^{\pos{-b_{ij}}},\qquad p_i^\pm\in\kk^*. \]
The monomials have no common variable factor. We require the exchange numerator to be nonzero. A \emph{seed}
$\Sigma$ consists of the extended cluster, the matrix and the coefficient pairs. Mutation at $k$, denoted by
$\mu_k$, gives the matrix
\[
b_{ij}'=\begin{cases}
-b_{ij},&i=k\text{ or }j=k,\\
b_{ij}+\pos{b_{ik}}\pos{b_{kj}}-\pos{-b_{ik}}\pos{-b_{kj}},&\text{otherwise}.
\end{cases}
\]
We use non-normalized coefficient pairs as in \cite{BFZ,FZ4}.
In this row convention, for $i\ne k$ their ratios satisfy
\[
\frac{p_i'^+}{p_i'^-}=\frac{p_i^+}{p_i^-}
 \begin{cases}(p_k^+)^{b_{ik}},&b_{ik}\geq0,\\ (p_k^-)^{b_{ik}},&b_{ik}\leq0,
 \end{cases}
 \qquad (p_k'^+,p_k'^-)=(p_k^-,p_k^+).
\]
For $i\ne k$ this rule leaves a common factor in the two coefficients
undetermined. Multiplying both by a scalar rescales the next exchange
partner at $i$ by that scalar.

Accordingly, the Laurent ring of a seed and its initial upper bound are
\[ \cL_\Sigma=\kk[\mathbf f][x_1^{\pm1},\ldots,x_m^{\pm1}],\qquad \Ub(\Sigma)=\cL_\Sigma\cap\bigcap_{i=1}^m\cL_{\mu_i\Sigma}. \]
A
\emph{seed pattern} specifies a seed after every finite mutation sequence, with adjacent seeds related by
mutation. Its \emph{upper cluster algebra} $\cU(\Sigma)$ is the intersection of all the Laurent rings
$\cL_\tau$ in the pattern. Its \emph{cluster algebra} $\cA(\Sigma)$ is generated by all mutable and frozen
variables occurring in the pattern. For the seeds constructed here, the Laurent phenomenon \cite{FZ1} gives
\[ \cA(\Sigma)\subseteq\cU(\Sigma)\subseteq\Ub(\Sigma). \]

We justify the first inclusion for specialized scalar coefficients at the end of Section~\ref{SS:full-upper}.
Gekhtman, Shapiro and Vainshtein compare adjacent upper bounds over a polynomial ground ring under their
coprimality hypotheses \cite[Lemma~4.2 and Theorem~4.1]{GSV}. Taking their exchange multiplicities equal to
one gives the ordinary cluster case. Proposition~\ref{P:polynomial-upper-invariance} below also passes from
inverted to polynomial frozen coefficients.

A \emph{Cox seed} on $X$ is a seed in $\Frac\Cox(X)$ whose extended variables are homogeneous.
Choose a basis of $\Pic(X)$. The \emph{degree matrix} $\mathsf D$ has the coordinate vector of each variable's
Picard degree as a row, with the variables ordered as in the columns of $\widetilde B$.
Thus $\mathsf D$ has size $(m+\nu)\times\rank\Pic(X)$.
We call a Cox seed \emph{homogeneous} if the two monomials of each exchange have the same Picard degree,
or equivalently $\widetilde B\mathsf D=0$. We call it \emph{regular} if all initial extended variables and the first
exchange partner at each mutable position belong to $\Cox(X)$.
A \emph{pointed seed} has one distinguished mutable variable equal to a nonzero canonical section of a
specified exceptional divisor.
Its frozen divisor is \emph{reduced and anticanonical} if the frozen sections have distinct prime zero
divisors and their Picard classes sum to $-K_X$.

\subsection{Section parameters and specialization}
\label{SS:seed-parameter-covers}

For each construction in Part~II, the initial sections and their first exchange partners determine a locus
in the product of the corresponding relative projective section spaces. We take $T_\Sigma$ to be the
normalization of an irreducible component that dominates $\mathcal M_{a,b,c}$. A point of $T_\Sigma$
therefore specifies ordered section lines. Over a fixed configuration, these lines arise from finitely many
auxiliary choices, such as a nodal member of a pencil, an ordering of its branches, or an ordering of the
factors of an incidence equation. The map $T_\Sigma\to\mathcal M_{a,b,c}$ is thus generically finite
and, in characteristic zero, becomes finite \'etale after restriction to suitable open sets.

After restricting to an affine open of $T_\Sigma$, we choose nonzero representatives of the section lines.
The initial representatives give the seed variables. Together with the representatives of
their first exchange partners, they determine the scalar exchange coefficients.
Choose a finitely generated $\CC$-algebra $A$ over which the sections and coefficients are defined.
For a fixed finite list of exchanges, choose finitely many nonzero elements of $A$ whose inversion
defines every expression in the list and makes all scalar exchange coefficients units. We call a
homomorphism $\phi:A\to\CC$ \emph{admissible} for the list if it sends each of these elements to a
nonzero scalar. Evaluation gives a seed if its variables generate the Cox fraction field and the
variables and their first exchange partners are regular.
On each fiber, we define the upper cluster algebra by intersecting that fiber's own cluster Laurent rings.

\begin{lemma}\label{L:finite-cover-descent}
Let $\pi:T\to M$ be a finite dominant morphism of integral varieties.
For every nonempty open subset $T^\circ\subseteq T$, there is a nonempty open subset $M^\circ\subseteq M$ such
that $\pi^{-1}(M^\circ)\subseteq T^\circ$.
\end{lemma}
\begin{proof}
Since $\pi$ is finite, $\pi(T\setminus T^\circ)$ is closed and has dimension strictly less than $\dim T=\dim
M$. We take $M^\circ$ to be its complement.
\end{proof}

Finitely many nonempty open subsets of the integral cover have nonempty intersection. Applying the lemma to
that intersection gives one open subset of the base over which every lift satisfies the prescribed conditions.
Different lifts may still specify different section lines.

\subsection{Recognizing the Grassmannian Cox ring as an upper bound}
\label{SS:Grassmannian-criterion}

The following lemma recognizes a Laurent polynomial chart from its unit group and a top differential form.
\begin{lemma}\label{L:volume-localization}
Let $L=\kk[z_1,\ldots,z_\nu][t_1^{\pm1},\ldots,t_m^{\pm1}]$, and suppose
$L\subseteq A\subseteq\Frac L$, where $A$ is a finitely generated factorial $\kk$-domain.
Assume that $A^*=L^*$.
If the pullback of a nowhere-vanishing top form on $\Spec L$ has no zero along any prime divisor of $\Spec A$,
then $A=L$.
\end{lemma}
\begin{proof}
If $g/h\in A\setminus L$ is reduced in $L$, take an irreducible factor $p$ of $h$. Since $A^*=L^*$, $p$ has a
prime factor $q$ in $A$. Then $q$ divides $g=h(g/h)$ as well. The center of the prime divisor $V(q)$ on
$\Spec L$ lies in $V(p,g)$,
which has codimension at least two because $p\nmid g$.

At the generic point of the center, take regular parameters $v_1,\ldots,v_r$, $r\geq2$, and lift a separating
transcendence basis of the residue field to the local ring. By smoothness their differentials, together
with the $dv_i$, form a basis of the cotangent module there. These functions are regular in the discrete
valuation ring at $q$. Write $v_i=\pi^{a_i}u_i$, where $\pi$ is a uniformizer, $a_i\geq1$, and $u_i$
is a unit. Each differential is $\pi^{a_i}du_i+a_i\pi^{a_i-1}u_i\,d\pi$. Since $d\pi\wedge d\pi=0$,
each nonzero term in their exterior product contains at most one $d\pi$. The pullback thus has order at
least $\sum_i a_i-1\geq r-1>0$, contrary to the
hypothesis.
\end{proof}

\begin{proposition}[Grassmannian upper bound]\label{P:Grassmannian-upper-bound}
Let $R=\kk[\widehat{\Gr}(a,a+c)]$ with its Picard grading, and let $\Sigma$ be a homogeneous Cox seed in
$\Frac R$.
Assume that its mutable entries are pairwise nonassociated primes in $R$, its frozen entries and first
exchange partners belong to $R$, and each partner is coprime to the entry it replaces.
Assume also that every row of $\widetilde B$ is primitive and that the frozen Picard degrees sum to
$-K_{X_{a,1,c}}$.
Then
\[ \Ub(\Sigma)=R. \]
More precisely, the initial and adjacent Laurent rings equal the localizations of $R$ obtained by inverting
their respective mutable entries.
\end{proposition}
\begin{proof}
Choose a Pl\"ucker coordinate $e$ and let $z_{ij}$, $1\leq i\leq a$, $1\leq j\leq c$, be the signed minors
obtained by replacing one of its columns by a complementary column. Up to sign, the canonical form on the
punctured cone is
\begin{equation}\label{eq:Grassmannian-canonical-form}
 \eta_{\Gr}=e^{-(a-1)(c-1)}\,de\wedge\bigwedge_{i,j}dz_{ij}.
\end{equation}
Indeed, for the tautological subbundle $\mathcal S$ and quotient bundle $\mathcal Q$, the formula
$T_{\Gr}=\Hom(\mathcal S,\mathcal Q)$ gives $K_{\Gr}=\cO(-(a+c))$. On the chart $e\ne0$, the ratios $z_{ij}/e$
are affine coordinates on the Grassmannian. On the punctured tautological line bundle, the $(a+c)$th power
of the tautological vector trivializes the pullback of $K_{\Gr}=\cO(-(a+c))$. Wedging this base form with
$d\log e$ gives a nowhere-vanishing top form. Changing the fiber coordinate adds a base differential to
$d\log e$, which drops out of the wedge. Its expression on this chart is
$e^{a+c-1}de\wedge\bigwedge_{i,j}d(z_{ij}/e)$, giving \eqref{eq:Grassmannian-canonical-form} of column
multidegree $(a,\ldots,a)$. The omitted vertex has codimension at least two.

We compare this canonical form with the seed form
\[ \Theta=d\log x_1\wedge\cdots\wedge d\log x_m \wedge df_1\wedge\cdots\wedge df_\nu. \]
Write $P_i^{\mathrm{ex}}=x_ix_i'$ for the exchange numerator. It involves only the unchanged variables, so
$dP_i^{\mathrm{ex}}$ wedges to zero with their differentials. The identity
$d\log x_i'=d\log P_i^{\mathrm{ex}}-d\log x_i$ therefore changes the sign of $\Theta$ under mutation.
In the initial variables, $\Theta$ is regular away from the mutable prime divisors. At the generic point
of $V(x_i)$ the other mutable variables are units, as is $x_i'$ by coprimality. The adjacent expression is
therefore regular at this point. Normality gives $\Theta/\eta_{\Gr}\in R$. Its Picard degree is zero by
the frozen-degree assumption and Lemma~\ref{L:integral-Pluecker-grading}, so it lies in $\kk$.
The seed coordinates are algebraically independent, so their differentials are independent in
characteristic zero. Hence this scalar is nonzero.

We now apply Lemma~\ref{L:volume-localization} to
\[ L_0=\kk[\mathbf f][\mathbf x^{\pm1}] \ \subseteq\ A_0=R[(x_1\cdots x_m)^{-1}]. \]
Both rings have units $\kk^*x_1^{\ZZ}\cdots x_m^{\ZZ}$, by factoriality and primality of the $x_i$. The form
$\Theta$ is nowhere vanishing on $\Spec L_0$ and a nonzero multiple of $\eta_{\Gr}$ on $\Spec A_0$. The lemma
gives $L_0=A_0$.

Fix a mutable direction $i$. After inverting the frozen variables, the exponent difference in
$P_i^{\mathrm{ex}}=x_ix_i'$ is a primitive lattice vector. A unimodular change of variables turns the
numerator, up to a Laurent unit, into a linear binomial. It is therefore irreducible, and remains irreducible
in $L_0$ because its terms have no common frozen factor. In $L_0=A_0$ the factor $x_i$ is a unit, so
$x_i'$ is irreducible there. Factoring in $R$ and using coprimality with $x_i$ gives
$x_i'=c_iq_i\prod_{j\ne i}x_j^{a_j}$ with $c_i\in\kk^*$, $a_j\geq0$, and $q_i$ a prime nonassociated to
all initial mutable primes. Up to associates, $q_i$ is the only prime factor of $x_i'$ that remains
a nonunit in $A_0$. In
$A_i=R[(x_i'\prod_{j\ne i}x_j)^{-1}]$ the units are generated over $\kk^*$ by $q_i$ and the $x_j$ for
$j\ne i$. The factorization lets us replace $q_i$ by $x_i'$ in this list, giving exactly the units of the
adjacent Laurent ring $L_i$. Every generator of $L_i$ belongs to $A_i$, and the reverse exchange recovers
$x_i$ in $\Frac L_i$. Applying Lemma~\ref{L:volume-localization} to $L_i\subseteq A_i\subseteq\Frac L_i$
and the adjacent expression for $\Theta$ gives $L_i=A_i$.

Each Laurent ring contains $R$. Since $L_0=A_0$, a fraction in $L_0$ can have poles only
along the divisors $V(x_i)$. Membership in $L_i=A_i$ rules out a pole along $V(x_i)$,
since the mutable variables inverted there are coprime to $x_i$. A fraction in the
intersection therefore has no divisorial poles and lies in $R$ by normality.
\end{proof}

\begin{corollary}\label{C:frozen-volume}
Under the hypotheses of Proposition~\ref{P:Grassmannian-upper-bound}, suppose in addition that the frozen
sections are pairwise nonassociated primes.
The rational top form
\[ \omega=\bigwedge_i d\log x_i\wedge\bigwedge_j d\log f_j \]
on $\Spec R$ has divisor $-\sum_jV(f_j)$.
\end{corollary}
\begin{proof}
We have proved that $\Theta$ is a nonzero scalar multiple of a canonical form with no divisorial zero or pole.
Since $\omega=\Theta/(f_1\cdots f_\nu)$, each frozen prime contributes one simple pole and there are no other
divisorial zeros or poles.
\end{proof}

We next descend the logarithmic form from the characteristic space to the projective variety. For mutation
invariance of the cluster form, see \cite[Section~1 and Proposition~2.4]{GHK}; for its relation to Cox
rings, see \cite{Man}.

\begin{proposition}\label{P:descended-frozen-boundary}
Let $X$ be smooth and projective with free Picard group of finite rank, and let $\Sigma=(\mathbf x;\mathbf f)$
be a homogeneous Cox seed. On the \emph{characteristic space}, the torus torsor associated to the Picard
grading, suppose that the logarithmic top form
\[ \Omega_\Sigma=\bigwedge_i d\log x_i\wedge\bigwedge_jd\log f_j \]
has divisor $-\sum_jV(f_j)$, where the frozen sections define distinct prime divisors.
Let $\Delta=\sum_j\divisor_X(f_j)$.
Contracting $\Omega_\Sigma$ with a basis of the characteristic-torus directions gives a form that
descends to a rational top form
$\omega_X$ with
\[ \divisor(\omega_X)=-\Delta,\qquad K_X+\Delta\sim0. \]
In particular, $\omega_X$ trivializes the canonical bundle of $X\setminus|\Delta|$.
\end{proposition}
\begin{proof}
For the chosen divisor lattice $\mathscr D$, the characteristic space is the locally
trivial torsor
\[ \pi:\widehat X=\Spec_X\!\left(\bigoplus_{D\in\mathscr D}\cO_X(D)\right)\longrightarrow X \]
under the characteristic torus $T_X=\Hom(\Pic(X),\GGm)$ \cite[Section~1.6]{ADHL}.
Homogeneity makes $\Omega_\Sigma$ invariant. Contract it with the Euler fields of a basis of the
cocharacter lattice. In a local trivialization, contraction removes
$d\log t_1\wedge\cdots\wedge d\log t_\rho$ and leaves the pullback of a form on the base. These forms agree
on overlaps because the contraction is invariant and horizontal. The removed factor is a nowhere-vanishing
relative top form, so the orders on the base are those along the pulled-back divisors.
Thus $\divisor(\omega_X)=-\Delta$, as claimed.
\end{proof}

\section{Exceptional \texorpdfstring{$b$}{b}-plication}
\label{S:exceptional-plication}

Suppose that each one-point blow-up $\Bl_{q_s}V$ carries a pointed seed. We combine these seeds on the
blow-up of all the $q_s$ by taking simultaneous strict transforms of their common sections and adjoining
one exceptional section for each center. The common sections come from $V$, and each has the same
vanishing order at every $q_s$.

The proof compares the initial upper bounds after inverting all but one exceptional variable. Each such
localization is determined by a one-point seed, and intersecting these localizations recovers the Cox ring
of the simultaneous blow-up. The argument works both over $\CC$ and over the parameter function fields.
The passage from the initial upper bound to the full upper cluster algebra is treated in
Section~\ref{SS:full-upper}.

\subsection{The pointed matrix}

For a pointed seed $(z_1,\ldots,z_r,e;f_1,\ldots,f_\nu)$, write the extended exchange matrix as
\[
\widetilde B_0=\begin{pmatrix}A&v&C\\-v^{\mathsf T}&0&\eta\end{pmatrix},
\]
where $A=(a_{ij})$ is skew-symmetric, $v\in\ZZ^r$, $C$ has size $r\times\nu$, and $\eta$ is a row of length
$\nu$. For $b\geq1$, its \emph{exceptional $b$-plication} at $e$ is the matrix
\begin{equation}\label{eq:plication-matrix}
 \plica_b(\widetilde B_0,e)=
 \begin{pmatrix}
 A&v\mathbf1_b^{\mathsf T}&C\\
 -\mathbf1_bv^{\mathsf T}&0_{b\times b}&\mathbf1_b\eta
 \end{pmatrix}.
\end{equation}
Here $\mathbf1_b$ is the column vector of $b$ ones, and the new order is
$(z_1,\ldots,z_r,e_1,\ldots,e_b;f_1,\ldots,f_\nu)$.
Every copy $e_s$ is mutable and receives its own scalar coefficient pair.

Each exceptional position has the same entries against the common variables, and all entries between
exceptional positions are zero. The principal part is therefore skew-symmetric. Subtracting the first
exceptional row from the other exceptional rows, and doing the same with the exceptional columns, leaves
$\widetilde B_0$ together with zero rows and columns. Thus plication preserves the ranks of both the
principal and extended matrices. The sections $e_s$ can nevertheless have different Picard degrees.

The two monomials in the distinguished exchange involve only common variables. Write
\[ M=\prod_jz_j^{\pos{-v_j}}\prod_lf_l^{\pos{\eta_l}},\qquad N=\prod_jz_j^{\pos{v_j}}\prod_lf_l^{\pos{-\eta_l}}. \]
For $a_s,b_s\in\kk^*$, the exchange at $e_s$ takes the form $e_se_s'=a_sM+b_sN$.
If the distinguished row is nonzero, $M$ and $N$ are distinct monomials in algebraically independent
variables, so they are linearly independent. The ratio $(a_s:b_s)$ therefore specifies the member
$[a_sM+b_sN]$ of the pencil $\PP\langle M,N\rangle$. After rescaling $e_s'$, we can write its
numerator as $M-\lambda_sN$, where $\lambda_s=-b_s/a_s$ for our ordering of the monomials.

\subsection{Common sections on the individual blow-ups}

Let $V$ be a smooth projective variety of dimension $d\geq2$ with free Picard group of finite rank, and let
$q_1,\ldots,q_b$ be distinct points.
For $s\in\{1,\ldots,b\}$ and nonempty $S\subseteq\{1,\ldots,b\}$, write
\[ Y_s=\Bl_{q_s}V,\qquad X_S=\Bl_{q_s:s\in S}V, \]
and for each blow-up pull back the divisor lattice on $V$ and adjoin the corresponding exceptional divisors,
as in Proposition~\ref{P:exceptional-localization}.
Suppose that the homogeneous sections $s_1,\ldots,s_{r+\nu}\in\Cox(V)$ satisfy $\ord_{q_s}(s_j)=m_j\geq0$ for
all $s,j$.
Their strict transforms on $Y_s$ are
\[ z_{j,s}=s_je_s^{-m_j}\quad(1\leq j\leq r),\qquad f_{l,s}=s_{r+l}e_s^{-m_{r+l}}\quad(1\leq l\leq\nu). \]

We say that the common sections give \emph{compatible pointed seeds} if the tuples
\[ \Sigma_s=(z_{1,s},\ldots,z_{r,s},e_s;f_{1,s},\ldots,f_{\nu,s}) \]
are regular homogeneous Cox seeds with the same extended matrix $\widetilde B_0$. At each common mutable
position, we require the same coefficient pair for all $s$. At the distinguished position, we require
pairwise nonproportional coefficient pairs. These requirements concern the chosen sections, compared using
pullback from $V$ and the specified exceptional factors. The common sections themselves may depend on
the entire configuration. In Part~II, for example, several marked points together determine a frozen divisor.

On $X_S$ the simultaneous strict transforms are
\[ x_{j,S}=s_j\prod_{t\in S}e_t^{-m_j},\qquad f_{l,S}=s_{r+l}\prod_{t\in S}e_t^{-m_{r+l}}. \]
We equip $(\mathbf x_S,(e_t)_{t\in S};\mathbf f_S)$ with the matrix \eqref{eq:plication-matrix}, using $|S|$
copies, and the inherited coefficient pairs.
We denote this tuple with its exchange data by $\Sigma_S$.

\begin{example}\label{E:plication-five-points}
Blow up $P,A,B$ in the plane to obtain $V$, then $q_i$ to obtain
$Y_i$, or both $q_1,q_2$ to obtain $X=S_5$. Assume the five points
are general. In each $\Cox(Y_i)$, the Pl\"ucker ring of $\Gr(2,5)$,
use the mutable sections $e_A,e_B,e_i$ and freeze $e_P$ and the strict
transforms of $PA,PB,q_1q_2$.

Of the six common sections only the section $s$ of $q_1q_2$ on $V$
vanishes at either new center. Its strict transforms are $s_i=s/e_i$
and $s_X=s/(e_1e_2)$. Put $R=PA\cap q_1q_2$, and let $\ell_{BR},\ell_{PA}$
cut out the strict transforms of the indicated lines. The lines through
$R$ form a pencil, so a single linear relation gives
\[
\begin{aligned}
e_B\ell_{BR}&=\alpha s+\beta e_Pe_A\ell_{PA} &&\text{on }V,\\
e_B\ell_{BR}&=\alpha e_i s_i+\beta e_Pe_A\ell_{PA} &&\text{on }Y_i\quad(i=1,2),\\
e_B\ell_{BR}&=\alpha e_1e_2s_X+\beta e_Pe_A\ell_{PA} &&\text{on }X.
\end{aligned}
\]
The seed on $X$ has the strict transforms of the four frozen sections and the mutable variables
$e_A,e_B,e_1,e_2$. The exchange partners of $e_1$ and $e_2$ come from the strict transforms
of $Pq_1$ and $Pq_2$, respectively (Section~\ref{SS:II-projective-localization}).
\end{example}

\begin{theorem}[Seeds on the simultaneous blow-up]\label{T:plication-sections}
Compatible pointed seeds determine a regular homogeneous Cox seed $\Sigma_S$ on every $X_S$.
Fix $s\in S$, and invert all $e_t$ with $t\in S\setminus\{s\}$.
The initial Laurent ring and the rings obtained by mutation at a common position or at
$e_s$ then agree with the corresponding rings of $\Sigma_s$ after adjoining these same $e_t^{\pm1}$.
\end{theorem}
\begin{proof}
Fix $s\in S$. The tuple $(s_1,\ldots,s_{r+\nu},e_s)$ is an invertible monomial change of the extended cluster
of $\Sigma_s$, so it is algebraically independent and generates $\Frac\Cox(Y_s)=\Frac\Cox(V)(e_s)$. Let
$F_0=\kk(s_1,\ldots,s_{r+\nu})$. Since $e_s$ is transcendental over $\Frac\Cox(V)$, we have
$F_0(e_s)\cap\Frac\Cox(V)=F_0$ by comparison of coefficients after clearing denominators. Thus
$F_0=\Frac\Cox(V)$. Adjoining the independent exceptional characters $e_t$ for $t\in S$ and taking the
simultaneous monomial change proves algebraic independence and field generation for $\Sigma_S$.

We write $m_{\mathrm{mut}}=(m_1,\ldots,m_r)^{\mathsf T}$ and
$m_{\mathrm{fr}}=(m_{r+1},\ldots,m_{r+\nu})^{\mathsf T}$.
The $E_s$-coordinate of homogeneity for $\Sigma_s$ gives
\begin{equation}\label{eq:multiplicity-homogeneity}
 v=Am_{\mathrm{mut}}+Cm_{\mathrm{fr}},\qquad
 -v^{\mathsf T}m_{\mathrm{mut}}+\eta m_{\mathrm{fr}}=0.
\end{equation}
These equalities prove homogeneity in every exceptional coordinate of $\Sigma_S$. Homogeneity in $\Pic(V)$
follows from the original exchanges.

For a common mutable position $k$, let $\alpha_k^+$ and $\alpha_k^-$ be the orders contributed by the
common sections in the two exchange monomials, and let $h_k$ be the smaller order. Thus
\[ \alpha_k^\pm=\sum_{j=1}^r\pos{\pm a_{kj}}m_j+ \sum_{l=1}^\nu\pos{\pm C_{kl}}m_{r+l},\qquad h_k=\min(\alpha_k^+,\alpha_k^-). \]
Then
\[ v_k=\alpha_k^+-\alpha_k^-,\qquad \pos{v_k}-\alpha_k^+=\pos{-v_k}-\alpha_k^-=-h_k. \]
Relative to the seed on $Y_s$, each common section $s_j$ acquires the additional exceptional factor
$\prod_{t\in S\setminus\{s\}}e_t^{-m_j}$ in its strict transform. Both terms of the $k$th exchange are
therefore multiplied by $\prod_{t\in S\setminus\{s\}}e_t^{-h_k}$. On dividing by $x_{k,S}$, we obtain
\begin{equation}\label{eq:common-exchange-projection}
 x_{k,S}'=z_{k,s}'\prod_{t\in S\setminus\{s\}}e_t^{m_k-h_k}.
\end{equation}
For the distinguished exchange, the second identity in \eqref{eq:multiplicity-homogeneity} says that the two
common monomials have the same order at each center. Write this order as $h_e$, and denote the partner at
$e_s$ by $e_{s,S}'$ on $X_S$. Then
\begin{equation}\label{eq:exceptional-exchange-projection}
 e_{s,S}'=e_{s,\{s\}}'\prod_{t\in S\setminus\{s\}}e_t^{-h_e}.
\end{equation}
After inversion of the $e_t$ for $t\ne s$, these extra factors are Laurent units.
Equations~\eqref{eq:common-exchange-projection} and~\eqref{eq:exceptional-exchange-projection} therefore
identify the indicated Laurent rings.

The prescribed vanishing orders make the initial sections regular. We check the exchange partners in the
localizations of \eqref{eq:Cox-exceptional-intersection}. For a common partner,
\eqref{eq:common-exchange-projection} gives regularity in every such localization. For the partner at
$e_s$, use \eqref{eq:exceptional-exchange-projection} in the localization where all other $e_t$ are
inverted. In each remaining localization, $e_s$ itself is invertible, so the exchange relation gives
regularity. If $|S|\geq2$, the intersection formula gives global regularity. For a singleton $S$,
regularity is part of the hypothesis.
\end{proof}

\subsection{The finite localization argument}

\begin{theorem}[Exceptional plication]\label{T:exceptional-plication}
Suppose that the compatible pointed seeds satisfy
\[ \Ub(\Sigma_s)=\Cox(Y_s)\qquad(1\leq s\leq b). \]
Then, for every nonempty subset $S\subseteq\{1,\ldots,b\}$,
\[ \Ub(\Sigma_S)=\Cox(X_S). \]
\end{theorem}
\begin{proof}
The case $|S|=1$ is the hypothesis. Otherwise fix $s\in S$, put
$u_{s,S}=\prod_{t\in S\setminus\{s\}}e_t$ and write $U=\Ub(\Sigma_S)$.
The exchange relations put every initial variable in every adjacent
Laurent ring, so $u_{s,S}\in U$. Localization at this product commutes
with the finite intersection defining $U$, since a common power clears
all denominators.

In the chart mutated at $e_t$ for $t\ne s$, all other factors of
$u_{s,S}$ are already units. After localization this chart contains
the initial ring and imposes no further condition. By
Theorem~\ref{T:plication-sections}, each remaining chart is its
one-point counterpart with $e_t^{\pm1}$ adjoined for $t\ne s$ in $S$.
These variables are algebraically independent over $\Frac\Cox(Y_s)$,
so we may intersect coefficient by coefficient. The hypothesis gives
\[
 U[u_{s,S}^{-1}]=\Ub(\Sigma_s)[e_t^{\pm1}:t\in S\setminus\{s\}]
               =\Cox(Y_s)[e_t^{\pm1}:t\in S\setminus\{s\}].
\]
Every chart defining $U$ inverts some $u_{s,S}$. In particular the chart
mutated at $e_s$ inverts $u_{s,S}$ itself. Hence intersecting the left
sides over $s$ recovers $U$, and \eqref{eq:Cox-exceptional-intersection}
identifies the intersection on the right with $\Cox(X_S)$.
\end{proof}

\begin{corollary}\label{C:plication-boundary}
If the frozen divisor on each $Y_s$ is reduced and anticanonical, then so is the frozen divisor on $X_S$.
\end{corollary}
\begin{proof}
A prime divisor of a frozen section on $Y_s$ cannot be $E_s$, since then its section would be a scalar
multiple of $e_s$, contrary to algebraic independence. The distinct frozen primes thus have distinct prime
images on $V$, and their simultaneous strict transforms remain distinct and prime. Comparing the $\Pic(V)$ and
$E_s$ components of $-K_{Y_s}$ gives
\[ \sum_l\deg_V s_{r+l}=-K_V,\qquad \sum_lm_{r+l}=d-1. \]
The second equality holds at each center. The blow-up formula for $K_{X_S}$ now gives the assertion.
\end{proof}

The same localizations also determine the logarithmic top form. Suppose the one-point seeds satisfy
Proposition~\ref{P:Grassmannian-upper-bound} and their frozen sections are distinct primes. Start with the
one-point form of Corollary~\ref{C:frozen-volume} and wedge it with $d\log e_t$ for the adjoined variables. The monomial
changes in Theorem~\ref{T:plication-sections} are unimodular, so they preserve this form up to sign.
The exceptional localizations cover all codimension-one points of the Cox space. Thus the form on the
Cox space of the simultaneous blow-up has simple poles precisely along the frozen primes and has no divisorial zeros.
Proposition~\ref{P:descended-frozen-boundary} gives the descended form on $X_S$.

Part~II applies this construction to the blow-ups in \eqref{eq:finite-list}.
For a subset of the centers, we use the strict transforms of the same common frozen sections on $V$.
Thus the construction on a smaller blow-up depends on the original choice of sections; a separate
construction for that smaller blow-up may choose different ones.

\subsection{Common mutations and doubled presentations}

\begin{proposition}\label{P:plication-naturality}
For a mutation at a common position $k\leq r$, we have
\[ \plica_b(\mu_k\widetilde B_0,e)=\mu_k\plica_b(\widetilde B_0,e). \]
In particular, the exceptional rows of the extended exchange matrix remain equal along any mutation sequence
at common positions.
With compatible scalar normalizations, common mutations also commute with plication of the
sections whenever the successive pointed presentations satisfy the regularity and exact-order conditions.
\end{proposition}
\begin{proof}
The mutation formula gives the same correction at each copy of $e$, including in the frozen columns. For an
entry between two copies, the two matrix entries through $k$ have opposite signs or both vanish. The
correction is therefore zero, proving the matrix identity. For the sections, we iterate
\eqref{eq:common-exchange-projection} using the common coefficient pair.
\end{proof}

This observation applies to a \emph{doubled presentation} with extended matrix
\[
\widetilde B^{\mathrm{dbl}}=
 \begin{pmatrix}A&-A&C\\-A&A&-C\end{pmatrix},\qquad A^{\mathsf T}=-A.
\]
Assume the mutable variables are ordered as $(x_1,\ldots,x_r,y_1,\ldots,y_r)$. The matrix entries from $x_i$
and $y_i$ to every other position have opposite signs and equal absolute values, while their mutual entry is
zero. Mutation at $x_i$ negates its row and leaves the row at $y_i$ fixed. The two rows then agree, as do
their columns by skew-symmetry. Delete the row and column at $y_i$ to obtain a pointed matrix with $x_i$
distinguished. Duplicating its row and column recovers the mutated matrix up to the order of the copies.
In a geometric application we also identify the paired variables
with the required exceptional sections.

\subsection{Upper cluster algebras and coefficient specialization}
\label{SS:full-upper}

\begin{proposition}\label{P:polynomial-upper-invariance}
Suppose the initial upper bounds of two adjacent seeds agree after all frozen variables are inverted. Then
their initial upper bounds with polynomial frozen coefficients also agree. If the inverted upper bounds are
invariant throughout a seed pattern, the upper bounds with polynomial frozen coefficients are invariant as
well, and
\[ \cU(\Sigma)=\Ub(\Sigma). \]
This applies in particular to a \emph{totally coprime} pattern, meaning that in every seed the exchange
polynomials are pairwise coprime with the frozen variables inverted \cite[Theorem~1.5 and Corollary~1.7]{BFZ}.
\end{proposition}
\begin{proof}
Let $\nu_j$ be the order along $f_j=0$ in the initial chart. If an exchange involves $f_j$, reducing its
numerator modulo $f_j$ leaves the one monomial not divisible by $f_j$. Otherwise the numerator is unchanged.
In either case its residue is nonzero and independent of the variable being replaced. The residue exchange
is therefore birational, with the reverse exchange as inverse. Thus $\nu_j$ is the $f_j$-coordinate
valuation in every seed. Write $L_\tau^{\mathrm{pol}}$ and $L_\tau^{\mathrm{inv}}$ for the Laurent rings
of a seed $\tau$ with the frozen variables polynomial and inverted, respectively. Then
\[ L_\tau^{\mathrm{pol}}=L_\tau^{\mathrm{inv}} \cap\bigcap_j\{g:\nu_j(g)\geq0\}. \]
The valuation conditions are common to all charts. Equality of the inverted upper bounds thus gives equality
of the polynomial ones, and invariance throughout the pattern makes the common bound equal to $\cU(\Sigma)$.
\end{proof}

The possible failures of coprimality have a simple description in
terms of the scalar ratios $q_i=p_i^+/p_i^-$. Write $\widetilde b_i$
for row $i$ of $\widetilde B$ and set
$K_{\widetilde B}=\ker_{\ZZ}\widetilde B^{\mathsf T}$.
For $u\in K_{\widetilde B}$ the monomial $q^u$ is unchanged by
diagonal rescaling of the extended variables.

\begin{lemma}\label{L:generic-coefficient-augmentation}
Suppose all exchange rows are nonzero. Two exchange polynomials can
have a common prime factor only if their rows are parallel. In that
case write $\widetilde b_i=r_i v$ and $\widetilde b_j=r_j v$ for
a primitive $v$ and nonzero signed integers $r_i,r_j$. Put
$g=\gcd(|r_i|,|r_j|)$. The two polynomials have a common factor
over the algebraic closure precisely when
\begin{equation}\label{eq:exchange-coincidence}
 q_i^{r_j/g}q_j^{-r_i/g}=(-1)^{(r_j-r_i)/g}.
\end{equation}
The left side is a nonconstant invariant character of the ratios.
\end{lemma}
\begin{proof}
No exchange polynomial has a variable factor, so we may invert
all the variables. Up to a unit the $i$th polynomial becomes
$1+q_i z^{\widetilde b_i}$. Over the algebraic closure its factors
are linear in the primitive monomial $z^v$, which can be taken as
one of the Laurent coordinates. On setting this coordinate equal
to a root, the other binomial can vanish identically only if its
exponent row is parallel to $v$. In that case we need
$t^{r_i}=-1/q_i$ and $t^{r_j}=-1/q_j$ for the same $t\ne0$.
B\'ezout's identity for $r_i/g,r_j/g$, followed by taking a $g$th
root, gives exactly~\eqref{eq:exchange-coincidence}. The exponent
vector $(r_j\varepsilon_i-r_i\varepsilon_j)/g$ is a nonzero element
of $K_{\widetilde B}$.
\end{proof}

For the Cox seeds constructed here, each initial exchange row is nonzero. Under mutation at $k$, the $k$th row
changes sign. Each other row either has a nonzero entry in column $k$, which changes sign, or has a zero there
and stays fixed. Thus every exchange has two distinct monomials with nonzero coefficients. Since each mutation
is birational, the specialized pattern is defined along every finite mutation sequence.

Fix such a sequence. We lift the initial scalar pairs and the free common factors in successive coefficient
mutations to independent formal parameters. The coefficient-ratio rule involves only monomials in these
parameters, which specialize to the prescribed nonzero scalars. By the Laurent phenomenon \cite{FZ1}, every
mutable variable reached along the sequence is Laurent in the starting variables, with coefficients Laurent
in the formal parameters. Evaluation preserves this expression. A mutable variable has order zero along
each frozen coordinate in any seed containing it. The invariance of these valuations, proved in
Proposition~\ref{P:polynomial-upper-invariance}, therefore excludes frozen denominators from its reduced
Laurent expression in the starting seed. Since the starting seed was arbitrary, this proves
$\cA(\Sigma)\subseteq\cU(\Sigma)$.

\part{Seeds on the blow-ups}
\label{part:geometric-construction}

Assume $b\geq2$. We first blow up $c$ of the marked points. Adding
any one of the remaining $b$ points gives a variety of type
$X_{a,1,c}$, with Cox ring
\[
 R_{a,c}=\CC[\widehat{\Gr}(a,a+c)].
\]
We construct $b$ pointed seeds in these rings and identify their
common sections before applying Theorem~\ref{T:exceptional-plication}.
The choice of the first $c$ labels is immaterial. In
Section~\ref{S:projective-duplication}, for instance, the two
additional labels are $3$ and $N$.

The cone over $\Gr(a,a+c)$ has dimension $ac+1$. With $\mu$ frozen
entries, a pointed seed therefore has $m_0=ac+1-\mu$ mutable entries.
Plication raises this count to $m_0+b-1=bd$ and leaves $\mu$ unchanged
(Theorem~\ref{T:II-finite-construction}). Section~V1 lists the counts
by family.

\section{Point configurations and sections on blow-ups}\label{S:construction-conditions}

\subsection{The intermediate blow-ups and their sections}\label{D:realization-data}
Fix general ordered points $P_1,\ldots,P_{b+c}$ of $Z=(\PP^{c-1})^{a-1}$, and set
\[ V=\Bl_{P_1,\ldots,P_c}Z,\qquad X=\Bl_{P_1,\ldots,P_{b+c}}Z. \]
For $c<s\leq b+c$, let $Y_s=\Bl_{P_1,\ldots,P_c,P_s}Z$.
Since the centers are distinct, $P_s$ has a unique lift to $V$, which we also denote by $P_s$. The
blow-down maps are $X\to Y_s\to V$, and $\Cox(Y_s)\simeq R_{a,c}$. The exceptional section over $P_s$
is the distinguished variable on $Y_s$.

A common section $s$ on $V$ may depend on the entire configuration, including the centers not yet blown up.
If its order at an additional center $P_i$ is $m_i$, its simultaneous strict transform is
$s^{\mathrm{st}}=s\prod_i e_i^{-m_i}$, where the product runs over the additional centers and $e_i$ is the
exceptional section over $P_i$. In all section formulas we treat
the coordinates of the marked points as parameters. The variables
are the ambient coordinates or the Cox coordinates.

We can verify the Grassmannian criterion at just one of the $b$
centers. The following observation isolates what has to be checked
at the others. In an exchange row write $M_k^\pm$ for the two
monomials in the common sections on $V$, omitting the distinguished
exceptional factor. Let $h_k$ be the smaller of their two orders at
a center, as in the proof of Theorem~\ref{T:plication-sections}.

\begin{lemma}[Changing the distinguished center]\label{L:transfer-pointed}
Suppose the strict transforms of the common sections, together
with $e_s$, form a homogeneous seed on one $Y_s$, with pairwise
nonassociated prime entries, satisfying the hypotheses of
Proposition~\ref{P:Grassmannian-upper-bound}. Assume the following.
\begin{enumerate}
\item Each common section has the same exact order at all $b$
centers, so $h_k$ is independent of the center.
\item For the distinguished row $e$, choose pairwise
nonproportional coefficient pairs $(a_i,b_i)$ with nonzero entries,
including the given pair at $P_s$, such that
\[
 \ord_{P_i}(a_iM_e^++b_iM_e^-)=h_e+1.
\]
\end{enumerate}
Use the same matrix and the same common coefficient pairs on
each $Y_i$. The resulting pointed seeds are compatible, and
\[
 \Ub(\Sigma_i)=\Cox(Y_i),\qquad \Ub(\Sigma_X)=\Cox(X).
\]
\end{lemma}
\begin{proof}
Exact orders give prime strict transforms with the same degrees
under $E_s\leftrightarrow E_i$. In particular, homogeneity and the
anticanonical sum of the frozen classes are preserved. The common
sections generate $\Frac\Cox(V)$ by the monomial change and
coefficient comparison at the start of the proof of
Theorem~\ref{T:plication-sections}. This argument uses just one
pointed seed. Adjoining $e_i$ and taking strict transforms gives
field generation and algebraic independence on $Y_i$.

For a common mutable section $s_k$ of order $m_k$, consider the
rational section on $V$
\[
 G_k=(p_k^+M_k^++p_k^-M_k^-)/s_k.
\]
The partner on $Y_s$ is $e_s^{m_k-h_k}G_k$ by
\eqref{eq:multiplicity-homogeneity}. Thus $G_k$ is regular away
from $P_s$ and extends there by normality, since $\dim V\ge2$.
Its order at $P_i$ is at least $h_k-m_k$, so the partner
$e_i^{m_k-h_k}G_k$ is regular on $Y_i$. It is coprime to the
strict transform of $s_k$, since the generic point of this
divisor is the same on both models. In the distinguished row the
two orders are equal by \eqref{eq:multiplicity-homogeneity}.
The partner is $(a_iM_e^++b_iM_e^-)/e_i^{h_e+1}$, and the
second hypothesis gives regularity and coprimality to $e_i$.
Proposition~\ref{P:Grassmannian-upper-bound} now applies on every
$Y_i$, and Theorem~\ref{T:exceptional-plication} gives the last
equality.
\end{proof}

The proof of Theorem~\ref{T:II-finite-construction} gives a
common open set on which these conditions hold for every lift.

\subsection{Gale duality and curves through the points}\label{SS:residual-Gale}
Let $k\ge n+2$ and represent $k$ points in linear general position in $\PP^n$ by the columns of $A$.
Choose the rows of $G$ to be a basis of $\ker A$. Its columns give the \emph{Gale-dual configuration}
in $\PP^{k-n-2}$, with the same labels \cite{EP}. Changing the kernel basis acts by one projectivity.
Rescaling a column of $A$ amounts to rescaling the corresponding column of $G$ inversely. Since
$\ker G$ is the row space of $A$, dualizing twice recovers the original configuration. For a product,
we dualize in each factor and keep the labels paired. We compute these kernels explicitly in
Sections~\ref{SS:II-fourfold-incidence}, \ref{SS:II-product-E6}, and~\ref{SS:II-product-E8}.

When the marked points lie on a curve, Goppa duality realizes the Gale transform by a residual linear series
\cite[Corollary~3.2]{EP}. The following formulation also applies to the nodal curves used below.
\begin{lemma}[Goppa duality]\label{L:residual-Gale}
Let $C$ be a reduced connected projective Gorenstein curve, let $D=q_1+\cdots+q_k$ be a sum of distinct smooth
points, and let $L$ be a line bundle. Set $M=\omega_C(D)\otimes L^{-1}$. Suppose that $H^0(C,L(-D))=0$ and
$H^1(C,L)=0$. After trivializing the fibers at the $q_i$, the evaluation images of $H^0(C,L)$ and $H^0(C,M)$
are mutual annihilators for a nondegenerate diagonal pairing. In particular, $h^0(C,M)=k-h^0(C,L)$.
When these evaluations give configurations in linear general position, the configurations are Gale dual.
\end{lemma}
\begin{proof}
The restriction sequence gives
\[ 0\longrightarrow H^0(C,L)\longrightarrow\bigoplus_i L|_{q_i}\longrightarrow H^1(C,L(-D))\longrightarrow0. \]
By Serre duality, the dual of the last term is $H^0(C,M)$. The dual connecting map evaluates a section of $M$
and pairs its values with those of $L$ by residues. At each smooth point this pairing is nondegenerate. Thus
the second evaluation map is injective, and its image is exactly the annihilator of the first.
After choosing bases of sections, the two evaluation matrices therefore have orthogonal row spaces for this
diagonal pairing. Absorbing the diagonal factors into the columns of one matrix makes its row space the
kernel of the other. This gives the asserted Gale duality.
\end{proof}

For a plane cubic through $n+4$ marked points, we take $L=\cO_C(1)$. For a curve of bidegree $(2,2)$ through
$n+3$ marked points, we take $L_1=\cO_C(1,0)$ and $L_2=\cO_C(0,1)$. In both cases adjunction gives
$\omega_C\simeq\cO_C$. Under the hypotheses of the lemma, each residual line bundle
\[ M=\cO_C(D)\otimes L^{-1},\qquad M_j=\cO_C(D)\otimes L_j^{-1} \]
has degree $n+1$ and $n+1$ independent sections. The residual evaluations give the Gale-dual points in $\PP^n$
when the configurations are in linear general position. In the
product case the two evaluations use the same marked divisor, so
the labels remain paired.

On an integral such curve, a line bundle $M$ of degree $n+1\ge3$
embeds $C$ by its complete linear system, even when $C$ has a node.
Indeed, for any subscheme $Z\subset C$ of length at most two,
$\mathcal I_ZM$ is torsion-free of rank one and has positive Euler
characteristic. A nonzero map $\mathcal I_ZM\to\cO_C$ would be
injective with finite cokernel, contradicting $\chi(\cO_C)=0$.
Duality gives $H^1(C,\mathcal I_ZM)=0$, so sections separate
every subscheme of length two.

\subsection{Nodal curves in a pencil}\label{SS:II-nodal-incidence}
We choose a nodal curve in three constructions. For $\Bl_8\PP^2$ the $q_i$ are the original eight points in
$\PP^2$. For $\Bl_8\PP^4$ they are the eight Gale-dual points in $\PP^2$, and for $\Bl_7(\PP^4\times\PP^4)$
they are the seven paired Gale-dual points in $\PP^1\times\PP^1$. Let $S$ denote the surface containing the
$q_i$, and let $L=-K_S$. For general marked points, the vector space
\[ W_q=\ker\left(H^0(S,L)\longrightarrow\bigoplus_i L|_{q_i}\right) \]
has dimension two. To choose a singular member of the pencil $\PP(W_q)$, we consider the incidence scheme
\[ \mathscr N_q=\{([F],z)\in\PP(W_q)\times S:j_z^1F=0\}. \]
The condition $j_z^1F=0$ says that, in a local trivialization, the value and both first derivatives of $F$
vanish at $z$.

\begin{lemma}\label{L:II-nodal-cover}
For general marked points, $\mathscr N_q$ consists of twelve reduced
points. Each represents an integral curve with one ordinary node,
away from the marked points. Over a suitable open configuration
locus the choices of a curve form an irreducible finite \'etale
cover of degree twelve, with no rational section. Ordering the
branches gives an irreducible finite \'etale cover of degree
twenty-four over the same locus.
\end{lemma}
\begin{proof}
We first show that every singular member of a general pencil in $|L|$ is integral with one ordinary node.
The reducible members of $|L|$ form a locus of
codimension at least two. For cubics, a line and a conic depend on at most seven parameters in
$|\cO_{\PP^2}(3)|=\PP^9$. For bidegree $(2,2)$, any splitting into two nonzero effective classes has
at most six parameters in $\PP^8$. An integral singular member has just one singular point, since its
arithmetic genus is one. At a fixed point the vanishing of the first jet imposes three conditions, and a
degenerate quadratic term imposes a fourth because $L$ spans second jets. Allowing the point to vary still
leaves codimension at least two for the locus of integral curves with a nonnodal singularity. A general
pencil avoids both loci.

At a node $z$, the invertible Hessian determines the first-order motion of the singular point. The
remaining condition on a deformation $\dot F$ is $\dot F(z)=0$. Thus the discriminant is smooth at
this member, and a general pencil meets it transversely. The two generators of a general pencil meet
transversely at their base points, so every member is smooth there.

We next recover such a pencil from marked points. Choose all but one of its base points.
There are nine base points in the plane and eight on $\PP^1\times\PP^1$. On a smooth member $C$ their
sum is a divisor of $L|_C$. If $q$ is the omitted point, the residual system on $C$ is $|\cO_C(q)|$,
which has dimension zero. Thus the sections vanishing at the marked points restrict to a one-dimensional
space on $C$, and the kernel of restriction is spanned by the equation of $C$. The marked points recover
the original pencil. In particular, maximal rank of evaluation and transversality of the resulting pencil
hold on a nonempty open subset of the configuration space.

To count its singular members, take degrees in the first jet sequence and use $L=-K_S$. This gives
\[ \int_S c_2(J^1L)=\int_S c_2(S)+2K_S\cdot L+3L^2=\int_S c_2(S)+K_S^2=12. \]
On $S\times\PP^1$, the first jet of the universal pencil member in the $S$-direction is a section of
$p_S^*J^1L\otimes p_{\PP^1}^*\cO(1)$, where the $p$'s are the projections. Its zeros are the singular
incidences, and its top Chern number is $\int_S c_2(J^1L)$.
At each zero, differentiation with respect to the pencil parameter
and the two coordinates of $z$ gives an invertible Jacobian by
transversality and nondegeneracy of the Hessian. Thus the incidence
is \'etale over the open configuration locus. Properness makes it
finite. Ordering the two distinct tangent lines gives a further
\'etale double cover.

Finally, we prove that the two finite covers are irreducible. Start with the space of a point of $S$ and an ordered pair of distinct
tangent lines there. This space is irreducible. In affine coordinates, $1,x,y,x^2,xy,y^2$ show that both
linear systems span second jets. Requiring the first jet to vanish and the quadratic term to be proportional
to the product of the two tangent equations therefore defines a projective bundle. Inside it the curves
with nonzero quadratic term that are integral with just one node form a nonempty open subset. Adding
ordered distinct points of the smooth locus preserves irreducibility, since the resulting family is smooth
with geometrically irreducible fibers. Restricting to the general configuration locus gives the irreducible
cover of degree twenty-four. Forgetting the branch order gives a surjection onto the degree-twelve cover,
so the latter is also irreducible.

A rational section of the degree-twelve cover would embed its
function field into the function field of the configuration space
over the latter field. This is impossible for an extension of
degree twelve.
\end{proof}

On the ordered cover, choose the coordinate on the normalization $\PP^1$ that sends the two branch preimages
to $0,\infty$ in order and the first marked point to $1$.

\section{Blowing up \texorpdfstring{$n+3$}{n+3} points of \texorpdfstring{$\PP^n$}{Pn}}
\label{S:projective-duplication}

Fix an integer $n\geq2$ and $N=n+3$ general ordered points $P_1,\ldots,P_N$ of $\PP^n$. Write $[N]=\{1,\ldots,N\}$ and let
\[ X=\Bl_{P_1,\ldots,P_N}\PP^n,\qquad V=\Bl_{P_i:\,i\ne3,N}\PP^n. \]
We compare the two Grassmannian models
\[ Y_3=\Bl_{P_3}V,\qquad Y_N=\Bl_{P_N}V, \qquad \Cox(Y_3)\simeq\Cox(Y_N)\simeq R_{2,n+1}=\kk[\widehat{\Gr}(2,N)]. \]
Write $Y=Y_3$ and $R=\Cox(Y)$. On $X$, let $t=s_{E_N}$ and $e_3=s_{E_3}$ be the exceptional sections for $X\to Y_3$ and $X\to Y_N$, respectively. Using the divisor lattices pulled back from $V$ and the exceptional divisors, Proposition~\ref{P:exceptional-localization} gives
\[ \Cox(X)[t^{-1}]=R[t^{\pm1}],\qquad \Cox(X)[e_3^{-1}]=\Cox(Y_N)[e_3^{\pm1}]. \]
We first construct the seed sections on $Y_3$ and compute their orders at $P_N$. Comparing their strict transforms on $Y_3$ and $Y_N$ will give a seed on $X$ with $2n$ mutable and four frozen variables.

\subsection{Gale parameters and invariant determinants}
\label{SS:II-projective-determinants}

Choose an affine coordinate on the Gale line in which the ordered points have distinct finite parameters
$\tau_1,\ldots,\tau_N$. These are elements of $\kk$, complex numbers for a fixed configuration and rational
functions for the generic one. The variable columns $v_i=(x_i,y_i)^{\mathsf T}$ of a $2\times N$ matrix have
minors
\[ p_{ij}=x_i y_j-x_j y_i,\qquad R=\kk[x_1,y_1,\ldots,x_N,y_N]^{\mathrm{SL}_2}. \]
The extra Grassmannian label is $N$, and the marking of
Section~\ref{S:Grassmannian-Cox-seeds} gives $p_{iN}=e_i$ for $i<N$.

The column torus gives a multigrading on $R$. For a label set
$S\subseteq[N]$, its component of weight $\mathbf1_S$ is
\[ R_{\mathbf1_S} =H^0\!\left((\PP^1)^N,\cO(\mathbf1_S)\right)^{\mathrm{SL}_2}. \]
For an even subset $S$, write $h=|S|/2$. The weight space $R_{\mathbf1_S}$ need not be a line, so its
column weight alone does not specify the required section. The Gale parameters select the even determinant
$\Psi_S$ of Sturmfels and Velasco \cite[Lemma~5.1]{SV}. On $X$ the
section is $p_S=t^{1-h}\Psi_S$. Castravet and Tevelev obtained
the same generator lines from odd determinants
\cite[Theorem~1.1]{CT}. We fix scalar representatives of the determinants so that their identities also
determine the scalar exchange coefficients.

For the seed construction, label the Gale points by
\[ r=1,\quad s=2,\quad u_0=3,\quad u_1=N,\quad u_j=j+2\quad(2\leq j\leq n), \]
and order the elements of each subset as they occur in $(r,s,u_0,u_1,\ldots,u_n)$.
For $|S|=2h\geq2$, each choice of columns $v_i$ over $\kk$ gives a square evaluation map
\[ \Phi_S:\kk[z]_{<h}\oplus\kk[z]_{<h}\longrightarrow\kk^S, \qquad(f,g)\longmapsto \bigl(x_i f(\tau_i)+y_i g(\tau_i)\bigr)_{i\in S}. \]
As the columns vary, the determinant of this map in the monomial bases defines the \emph{interpolation
determinant}
\[ \Psi_S=\det\bigl( x_i,x_i\tau_i,\ldots,x_i\tau_i^{h-1}, y_i,y_i\tau_i,\ldots,y_i\tau_i^{h-1} \bigr)_{i\in S},\qquad \Psi_\varnothing=1. \]
Equivalently, the row indexed by $i$ is $v_i\otimes c_h(\tau_i)$, where
$c_h(z)=(1,z,\ldots,z^{h-1})$ is the Veronese vector in divided-power coordinates.
Applying $g\in\mathrm{GL}_2$ to every variable column multiplies the
determinant by $(\det g)^h$. Hence $\Psi_S$ is an $\mathrm{SL}_2$-invariant of column weight $\mathbf1_S$. For
$h=1$, it is the ordinary minor $\Psi_{\{i,j\}}=p_{ij}$, with $i,j$ in the chosen order.

The larger determinants give the remaining seed sections. Their order at $P_N$ will identify $t^{1-h}\Psi_S$
as a regular exceptional section on $X$. Proposition~\ref{P:III-classical-generation} treats generation of the
Cox ring by these sections.

\paragraph{The last point in Grassmannian coordinates.}
To compute the order at $P_N$, we need an explicit Cox--Pl\"ucker identification. Write $M=N-1$ and represent
the first $M$ projective points by the images of the coordinate vectors in
\[ Q=\kk^M/\kk(1,\ldots,1),\qquad\PP(Q)\simeq\PP^n. \]
A variable point is $Z=[z\bmod\kk\mathbf1]$. With the last original
column represented by $-Z$, the two kernel rows of
$(P_1,\ldots,P_M,-Z)$ are
\[ (1,\ldots,1,0),\qquad(z_1,\ldots,z_M,1). \]
Thus the Gale columns over $Z$ are $([1:z_i])_{i<N},[0:1]$. At $Z=P_N$, these are the prescribed Gale points
in coordinates that place the last one at infinity.

Let $L_{ij}(Z)=z_j-z_i$. The marked Cox identification can be chosen as
\[ p_{iN}\longmapsto e_i,\qquad p_{ij}\longmapsto \frac{L_{ij}}{\prod_{k<N,\,k\ne i,j}e_k} \quad(i,j<N). \]
The equation $L_{ij}=0$ defines the hyperplane through the frame points other than $P_i,P_j$. These sections
satisfy the Pl\"ucker identities and give the standard marked Grassmannian realization. After we invert the
$e_i$, they recover all differences $z_j-z_i$ and all exceptional characters. Setting these exceptional units
to $1$ recovers the kernel columns above.

The homogeneous version of the determinant uses
$c_h(a,b)=(a^{h-1},a^{h-2}b,\ldots,b^{h-1})$.
A change of coordinates on the Gale line multiplies $\Psi_S$ by a nonzero scalar. Rescaling the representative
of its $i$-th fixed point multiplies it by the $(h-1)$-st power of that scalar. These changes preserve
vanishing orders, so we may pass between the chart with the last point at infinity and our finite affine
parameters. On the locus of distinct variable columns, fixing three projective coordinates gives a local slice
for $\mathrm{PGL}_2$. The remaining column coordinates, together with the exceptional units, compute the local
orders of the corresponding Cox sections on $Y$.

\subsection{The pointed seed on \texorpdfstring{$Y$}{Y}}
With $\triangle$ denoting symmetric difference, define the even sets
\[
 I_0=\{r,3\},\qquad I_{i+1}=I_i\triangle\{s,u_i\}\quad(0\le i\le n),
 \qquad J_i=I_i\triangle\{r,s\}\quad(0\le i\le n+1).
\]
Write $X_i=\Psi_{I_i}$ and $Y_i=\Psi_{J_i}$ in $R$. In particular, $X_1=p_{rs}$ and $Y_1=1$. Taking $e=p_{u_0u_1}=e_3$ as the
distinguished exceptional variable gives the ordered extended tuple
\begin{equation}\label{eq:II-projective-tuple}
 (e,X_2,\ldots,X_n,Y_2,\ldots,Y_n;
       X_0,Y_0,X_{n+1},Y_{n+1}).
\end{equation}
The tuple has $2n-1$ mutable and four frozen entries. The label $u_0$ occurs in $X_0,Y_0$ and each $u_j$ with
$j\geq1$ occurs in $X_{n+1},Y_{n+1}$. Each of $r,s$ occurs once in each of these two pairs. Thus the frozen
determinants have total column degree $(2,\ldots,2)$, corresponding to $-K_Y$. Their four supports are
distinct, so they are pairwise nonassociated.

\subsection{Primality, exceptional orders, and the fraction field}

\begin{lemma}\label{L:II-interpolation-prime}
For pairwise distinct parameters and every nonempty even subset
$S\subseteq[N]$, the polynomial $\Psi_S$ is absolutely irreducible
in the column variables. It is therefore a prime element of $R$.
\end{lemma}
\begin{proof}
Work over an algebraic closure of $\kk$ and let $\mathcal V=\kk[z]_{<h}\oplus\kk[z]_{<h}$. On $(\PP^1)^S$, the
determinant vanishes precisely when some $[f:g]\in\PP(\mathcal V)$ satisfies
\[ x_i f(\tau_i)+y_i g(\tau_i)=0\qquad(i\in S). \]
When $f,g$ have no marked common zero, these equations determine each column as
$(-g(\tau_i):f(\tau_i))$. The image of this open subset of $\PP(\mathcal V)$ has irreducible closure.
We compare its dimension with the strata where marked common zeros occur. If exactly $j\geq1$ specified
marked points are common zeros, their $j$ linear factors divide both polynomials, leaving at most
$2h-1-2j$ projective parameters. Only the $j$ corresponding columns are free. The image of this stratum
therefore has dimension at most $2h-1-j$.

Taking $h$ columns in each coordinate direction gives a product of
two nonzero Vandermonde determinants. Thus the determinant is
nonzero, and every component of its zero locus in $(\PP^1)^S$
has dimension $2h-1$, so none
can come from a stratum with a marked common zero. The zero locus is therefore the closure of the image
of pairs $[f:g]$ with no common zero at a marked point. This closure is irreducible. Degree one in each
column forces multiplicity one.

Passing to affine column space introduces no factor, since the locus where a column is zero has codimension
two. This proves absolute irreducibility of the column polynomial. A factorization in $R$ would give one in
the column polynomial ring, and $R$ is factorial. Thus $\Psi_S$ is prime in $R$.
\end{proof}

\begin{lemma}\label{L:II-projective-orders}
For $|S|=2h\geq2$, the section $\Psi_S$ on $Y$ has exact order
$h-1$ at $P_N$. Hence
\[ p_S=t^{1-h}\Psi_S\in\Cox(X),\qquad p_\varnothing=t, \]
are regular prime sections. Their degrees are
\begin{equation}\label{eq:II-halfspin-degrees}
 D_N(S)=
 \begin{cases}
 h\bigl(H-\sum_{j=1}^NE_j\bigr)
       +\displaystyle\sum_{j\in S\cup\{N\}}E_j,&N\notin S,\\[1mm]
 (h-1)\bigl(H-\sum_{j=1}^NE_j\bigr)
       +\displaystyle\sum_{j\in S\setminus\{N\}}E_j,&N\in S.
 \end{cases}
\end{equation}
As $S$ ranges over all even subsets, including $\varnothing$, these degrees form the exceptional Weyl orbit.
\end{lemma}
\begin{proof}
Let $U=\kk^2$, and choose homogeneous representatives
$\zeta_i\in U\setminus\{0\}$ of the Gale points. The Cox chart above identifies the center with the column configuration $v_i=\zeta_i$, after identifying the two copies of the standard representation. Suppose first that $h\geq2$. In
$U\otimes\operatorname{Sym}^{h-1}U$, the unperturbed rows
$\zeta_i\otimes \zeta_i^{h-1}$ lie in the image of
$\operatorname{Sym}^{h}U$, of dimension $h+1$. Any $h+1$ of these rows span that image, by the Vandermonde determinant. Thus a nonzero term in the determinant expansion must vary at least $2h-(h+1)=h-1$ rows. This proves order at least $h-1$.

The quotient by this image is
$\operatorname{Sym}^{h-2}U\otimes\det U$. Under the quotient map a
variation $\dot v_i\otimes \zeta_i^{h-1}$ maps to a nonzero fixed multiple of
$(\dot v_i\wedge \zeta_i)\zeta_i^{h-2}$. Keep $h+1$ rows fixed and vary the other $h-1$ projective
columns transversely. Their images in the quotient are independent, again by the Vandermonde determinant.
The coefficient of the product of these $h-1$ variations is therefore nonzero, proving that the order in
column space is exactly $h-1$.

Since $h+1\geq3$, three of the fixed columns in $S$ can be used to
define the projective slice. The variations just used lie in that
slice, and the exceptional
factors are units at $P_N$. Hence the order on $Y$ is also $h-1$. For $h=1$, the determinant at the
center is the nonzero bracket of two distinct Gale points, so its order is zero.

The quotient by $t^{h-1}$ is the regular strict transform. Its zero divisor is prime by Lemma~\ref{L:II-interpolation-prime}, and the exact order ensures that no exceptional component remains. For the empty set we take the exceptional section itself, $p_\varnothing=t$.

Write $d_S=h-\mathbf1_{N\in S}$. The column grading gives
\[
 \deg_Y\Psi_S=d_SH+
 \sum_{i<N}(\mathbf1_{i\in S}-d_S)E_i.
\]
Subtracting $(h-1)E_N$ proves \eqref{eq:II-halfspin-degrees}.
To compute the orbit, let $L=H-\sum_iE_i$ and
\[ \omega_i=E_i+L/2\quad(i<N),\qquad \omega_N=-E_N-L/2. \]
These vectors form an orthonormal basis of $K_X^\perp\otimes_{\ZZ}\QQ$ for the negative of the
Dolgachev--Mukai form. In this basis,
\[ D_N(S)+K_X/4 =\frac12\left(\sum_{i\in S}\omega_i-\sum_{i\notin S}\omega_i\right). \]
The integral roots $\omega_i\pm\omega_j$ give the type-$D_N$ Weyl action by permutations and even sign
changes. Hence these degrees form one orbit, containing $D_N(\varnothing)=E_N$. Their section spaces are
one-dimensional by the Mukai realization recalled in Section~\ref{S:Cox-preliminaries}.
\end{proof}

\paragraph{The distinguished exchange and field generation.}
The first Pl\"ucker identity is
\begin{equation}\label{eq:II-projective-exceptional}
 e\,p_{rs}=X_0Y_2-X_2Y_0.
\end{equation}
Thus $p_{rs}$ is the first exchange partner of $e$. Every common entry in \eqref{eq:II-projective-tuple} is
independent of $\tau_{u_0}$. The only common entries involving the column $u_0$ are $X_0,Y_0$, and their
size-two determinants use no Gale parameters.

\begin{lemma}[Recovery of the Grassmannian field]\label{L:II-projective-field}
The entries in \eqref{eq:II-projective-tuple} generate the Grassmannian fraction field for general distinct
parameters.
\end{lemma}
\begin{proof}
We recover $p_{rs}$ from \eqref{eq:II-projective-exceptional}. On the chart $p_{rs}\ne0$, we use the
$\mathrm{SL}_2$ action to normalize columns $r,s$ to $(1,0)^{\mathsf T},(0,p_{rs})^{\mathsf T}$. The minors
$X_0,Y_0,X_2,Y_2$ then determine the columns $u_0,u_1$. For $j\geq2$, the determinants $X_{j+1},Y_{j+1}$ give
two linear equations in the entries of $u_j$, with coefficients in the earlier columns. We show that this
$2\times2$ system is generically invertible.

For odd $j$, the determinants have the same size. Specialize half
of $u_1,\ldots,u_{j-1}$ to each coordinate direction. One determinant
then depends only on the first entry of $u_j$ and the other only
on its second. Both coefficients are nonzero Vandermonde products.
For even $j$ the sizes differ by two. Specialize one earlier
column $u_i$, $1\le i<j$, to $(1,1)^{\mathsf T}$ and divide the
others equally between the two directions. Expansion in $u_i$
reduces the coefficient determinant, up to nonzero Vandermonde
factors, to
\[ (\tau_r-\tau_{u_j})(\tau_s-\tau_{u_i}) -(\tau_r-\tau_{u_i})(\tau_s-\tau_{u_j}) =(\tau_r-\tau_s)(\tau_{u_j}-\tau_{u_i}). \]
Distinctness of the parameters makes this determinant nonzero. Successive $2\times2$ inversions recover all
the columns, so the $2n+3$ entries generate the Grassmannian field of transcendence degree $2n+3$.
\end{proof}

\subsection{The four-label pencil and the common exchanges}
\begin{lemma}\label{L:II-four-label-pencil}
Let $A\subseteq[N]$ be even and let $Q\subseteq[N]$ have four elements. The four products
\[ \Psi_{A\triangle T}\Psi_{A\triangle(Q\setminus T)},\qquad T\subseteq Q,\quad |T|\text{ even}, \]
where complementary choices are identified, span a two-dimensional space. Any two form a basis.
\end{lemma}
\begin{proof}
We apply the determinant--Pfaffian identity of Okada \cite[Theorem~4.7]{Okada} in the homogeneous form of
Sturmfels and Velasco \cite[Theorem~3.1]{SV}. Let $P,P'$ be independent variable column matrices. For an
ordered even subset $S=(i_1,\ldots,i_{2h})$, write
\[ V_S=\prod_{a<b}(\tau_{i_b}-\tau_{i_a}),\qquad \Omega_{ij}=\frac{p_{ij}(P)p_{ij}(P')}{\tau_j-\tau_i}. \]
We use the same index order in the determinant and Pfaffian, with $V_\varnothing=1$.
The skew-symmetric matrix $\Omega$ satisfies
\[ \operatorname{Pf}(\Omega_S)=\frac{\Psi_S(P)\Psi_S(P')}{V_S}. \]
For $T\subseteq Q$ of even size, let $S_T=A\triangle T$ and $S'_T=A\triangle(Q\setminus T)$. Substitution in
the four-term Pfaffian relation gives
\[ \sum_T\frac{\epsilon_T}{V_{S_T}V_{S'_T}}F_T(P)F_T(P')=0,\qquad F_T=\Psi_{S_T}\Psi_{S'_T}. \]
The four summands correspond to complementary pairs, and $\epsilon_T\in\{1,-1\}$ is the Pfaffian sign.
Since the parameters are distinct, every diagonal coefficient is nonzero. As $P,P'$ vary independently,
the evaluation vectors $(F_T(P))_T$ therefore span a totally isotropic subspace of $\kk^4$ for a
nondegenerate bilinear form. This subspace has dimension at most two. The four polynomials span a space of the
same dimension, since a linear relation among them is exactly a linear form annihilating all their evaluation
vectors.

No two products are proportional, since their unordered prime
factorizations are distinct by Lemma~\ref{L:II-interpolation-prime},
with $\Psi_\varnothing=1$ omitted when it occurs. Their span thus has
dimension at least two. It follows that the dimension is exactly two and that any pair is a basis.
\end{proof}

For $2\leq i\leq n$, define
\[ Q_i=\{r,s,u_{i-1},u_i\},\qquad X_i^*=\Psi_{I_i\triangle Q_i},\qquad Y_i^*=\Psi_{J_i\triangle Q_i}. \]
Taking the two products on the right as a basis of the four-label pencil gives
\[
X_iX_i^*=a_iX_{i+1}Y_{i-1}+b_iX_{i-1}Y_{i+1},\qquad
Y_iY_i^*=c_iX_{i+1}Y_{i-1}+d_iX_{i-1}Y_{i+1}.
\]
To compute their coefficients, write $\alpha=\tau_r$, $\beta=\tau_s$, $\gamma=\tau_{u_{i-1}}$, and
$\delta=\tau_{u_i}$. With our determinant order, we obtain
\[
\begin{array}{c|cccc}
&a_i&b_i&c_i&d_i\\\hline
 i\text{ even}&
 \dfrac1{(\alpha-\beta)(\gamma-\delta)}&\dfrac{(\alpha-\gamma)(\beta-\delta)}{(\alpha-\beta)(\gamma-\delta)}&
 \dfrac1{(\alpha-\beta)(\gamma-\delta)}&\dfrac{(\alpha-\delta)(\beta-\gamma)}{(\alpha-\beta)(\gamma-\delta)}\\[3mm]
 i\text{ odd}&\dfrac{\beta-\gamma}{\gamma-\delta}&\dfrac{\gamma-\alpha}{\gamma-\delta}&
 \dfrac{\beta-\delta}{\gamma-\delta}&\dfrac{\delta-\alpha}{\gamma-\delta}.
\end{array}
\]
Each coefficient in the table is nonzero, and $a_id_i-b_ic_i\ne0$. To verify the coefficients we use two
evaluations in the pencil of Lemma~\ref{L:II-four-label-pencil}. Write $u=u_{i-1}$ and $v=u_i$. For even $i$,
specialize half the $i-2$ common columns to each coordinate direction. In the first evaluation take $r,s$ in
the first direction and $u,v$ in the second. In the second evaluation interchange $s$ and $u$. For odd $i$,
take $(i-1)/2$ common columns in the first direction and $(i-3)/2$ in the second. Of the four remaining
columns, take only $r$ in the first direction for one evaluation and only $s$ for the other. Every determinant
is then zero or a Vandermonde product. Cancelling the common factors gives the coefficients in the table. The
two evaluations determine each relation because the relevant products form a basis of the pencil.

For $i\geq3$, these are already the exchanges in the pointed seed. At $i=2$, we eliminate $X_1=p_{rs}$ by
\eqref{eq:II-projective-exceptional}. The resulting polynomial partners are
\[ \widehat X_2=e\,p_{su_2}+b_2Y_0Y_3,\qquad \widehat Y_2=e\,p_{ru_2}-d_2X_0Y_3, \]
and
\[ X_2\widehat X_2=a_2eX_3+b_2X_0Y_2Y_3,\qquad Y_2\widehat Y_2=c_2eX_3-d_2X_2Y_0Y_3. \]
The same formulas apply when $n=2$, with $X_3,Y_3$ frozen. In that case they give the two common exchanges, in
addition to the distinguished exchange at $e$.

For $m=n-1$, let $A_m$ be the skew-symmetric path matrix with $(A_m)_{i,i+1}=1$ and all other entries above
the diagonal zero, and let $v=\varepsilon_1$, $w=\varepsilon_m$ be the indicated standard basis vectors of
$\ZZ^m$. In the order~\eqref{eq:II-projective-tuple}, the exchange matrix is
\begin{equation}\label{eq:II-projective-matrix}
\widetilde B_0^{(n)}=
\left(\begin{array}{ccc|rrrr}
0&-v^{\mathsf T}&v^{\mathsf T}&1&-1&0&0\\
v&A_m&-A_m-vv^{\mathsf T}&-v&0&w&-w\\
-v&-A_m+vv^{\mathsf T}&A_m&0&v&-w&w
\end{array}\right).
\end{equation}
The scalar pairs are $(1,-1)$ at $e$, $(a_i,b_i)$ at $X_i$, $(-d_2,c_2)$ at $Y_2$, and $(d_i,c_i)$ at $Y_i$
for $i\geq3$.

\begin{proposition}\label{T:II-projective-local}
For every $n\geq2$, the tuple~\eqref{eq:II-projective-tuple}, with the exchanges above, is a homogeneous seed
with prime extended variables and reduced anticanonical frozen divisor. It satisfies
\[ \Ub(\Sigma_0^{(n)})=R_{2,n+1}. \]
\end{proposition}
\begin{proof}
The lemmas above prove primality and field generation. The partner of $e$ is the distinct prime $p_{rs}$. For
$i\geq3$, each partner is a different prime interpolation determinant. The modified partners $\widehat
X_2,\widehat Y_2$ are polynomial. Since $\widehat X_2$ has column degree zero at $r$, it cannot be divisible
by $X_2$, whose degree there is positive. The same argument at $s$ applies to $\widehat Y_2$. Thus every first
partner is regular and coprime to its initial variable.

The exchange identities are homogeneous, the mutable principal part is skew-symmetric, and every extended row
is primitive. The frozen classes sum to $-K_Y$, as computed above.
Proposition~\ref{P:Grassmannian-upper-bound} now gives the claimed equality.
\end{proof}

\subsection{The second Grassmannian chart and exceptional duplication}
\label{SS:II-projective-localization}

Let $\mathcal C$ be the even subsets indexing the common entries
$X_2,\ldots,X_n,Y_2,\ldots,Y_n;X_0,Y_0,X_{n+1},Y_{n+1}$.
For $S\in\mathcal C$, write $m_S=|S|/2-1$. The coefficient of $E_3$ in $\deg_Y\Psi_S$ is $-m_S$. Indeed,
the sets with index at least two contain $N$ and exclude $3$, while $I_0,J_0$ have size two and contain $3$.
None of the corresponding prime divisors is $E_3$. It follows that
\[ s_S=e_3^{m_S}\Psi_S\in\Cox(V) \]
is a regular section on $V$ with exact order $m_S$ at $P_3$. Lemma~\ref{L:II-projective-orders} gives the same
order at $P_N$, where $e_3$ is a unit. Thus its strict transforms on the two Grassmannian models and on $X$
are
\[ z_{S,3}=s_Se_3^{-m_S}=\Psi_S,\qquad z_{S,N}=s_St^{-m_S},\qquad z_{S,X}=s_S(e_3t)^{-m_S}=p_S. \]
All three come from the single section $s_S$ on $V$, so their scalar normalizations are compatible.

Lemma~\ref{L:transfer-pointed} transports the common exchanges to
$Y_N$ with $t$ in place of $e_3$. It remains to compare the two
distinguished exchanges.

\paragraph{The two exceptional exchanges.}
Let $M_+=s_{I_0}s_{J_2}$ and $M_-=s_{I_2}s_{J_0}$. All four factors
have order zero at either center. The distinguished equation on $Y_3$
is $e_3p_{rs}=M_+-M_-$.
The hyperplane section $M_+-M_-$ has exact order one at $P_3$.
For the other center, define
\[ A=(\tau_r-\tau_{u_0})(\tau_s-\tau_{u_1}),\qquad B=(\tau_r-\tau_{u_1})(\tau_s-\tau_{u_0}). \]
The four-row determinant identity is
$\Psi_{rsu_0u_1}=A M_--BM_+$.
The left-hand section descends to $V$ and has exact order one at $P_N$, by Lemma~\ref{L:II-projective-orders}.
The distinguished exchange on $Y_N$ therefore has the regular partner $t^{-1}(AM_--BM_+)$. Both distinguished
partners are strict transforms of hyperplanes, so neither is divisible by its exceptional variable. Their
coefficient pairs, $(1,-1)$ and $(-B,A)$ in the order $(M_+,M_-)$, are nonproportional because
\[ A-B=(\tau_r-\tau_s)(\tau_{u_0}-\tau_{u_1})\ne0. \]
Thus the distinguished pencil satisfies
Lemma~\ref{L:transfer-pointed} with $h_e=0$. Both pointed seeds
have extended matrix \eqref{eq:II-projective-matrix}, and
\[ \Ub(\Sigma_3)=\Cox(Y_3),\qquad \Ub(\Sigma_N)=\Cox(Y_N). \]

\begin{theorem}\label{T:II-projective-duplication}
Exceptional duplication of these pointed seeds gives a regular seed
$\Sigma_{\mathrm{dup}}$ on $X$, with $2n$ mutable variables and
four distinct prime frozen sections of total degree $-K_X$, and
\[ \Ub(\Sigma_{\mathrm{dup}})=\Cox(X). \]
\end{theorem}
\begin{proof}
Apply Theorem~\ref{T:exceptional-plication} to the two pointed
seeds just constructed and Corollary~\ref{C:plication-boundary}
to their frozen divisors. Duplication adds one mutable entry.
\end{proof}

\paragraph{The linear doubled presentation.}
Write $\widetilde X_i=p_{I_i}$, $\widetilde Y_i=p_{J_i}$.
The duplicated seed has mutable entries
$e_3,t,\widetilde X_2,\ldots,\widetilde X_n,
\widetilde Y_2,\ldots,\widetilde Y_n$.
Mutating $e_3$ replaces it by $p_{rs}=\widetilde X_1$. After
reordering, the extended cluster is
\[ (\widetilde X_1,\ldots,\widetilde X_n, \widetilde Y_1,\ldots,\widetilde Y_n; \widetilde X_0,\widetilde Y_0, \widetilde X_{n+1},\widetilde Y_{n+1}),\qquad \widetilde Y_1=t. \]
Let $A_n$ be the skew-symmetric path matrix with
$(A_n)_{i,i+1}=1$, and let $C_n$ have first row $(-1,1,0,0)$,
last row $(0,0,1,-1)$, and all other rows zero. The matrix is
\[
\begin{pmatrix}A_n&-A_n&C_n\\-A_n&A_n&-C_n\end{pmatrix}.
\]
This follows by mutating the duplicated matrix \eqref{eq:II-projective-matrix} and applying this reordering,
including the frozen columns.

We denote the doubled seed by $\Sigma_{2,2,n+1}$. To compare
upper bounds we first determine the possible exchanges of its
sections. The same argument will apply after reordering the labels.
\subsection{Canonical sections indexed by even subsets}\label{SS:II-halfspin-labels}
Suppress tildes on the lifted sections. The empty set indexes $t$
on $X$ and the constant $1$ on $Y$. Now allow any ordering
$\boldsymbol u=(u_0,\ldots,u_n)$ of $[N]\setminus\{r,s\}$.
Keep $I_0=\{r,3\}$ fixed and apply the same symmetric-difference
recursion as in the construction of~\eqref{eq:II-projective-tuple}.
The sections $X_i=p_{I_i}$ and $Y_i=p_{J_i}$ have classes
$D_N(I_i)$ and $D_N(J_i)$ from \eqref{eq:II-halfspin-degrees}.
The ordering $(3,N,4,\ldots,N-1)$ gives the linear doubled seed above.
Every ordering gives the same four frozen lines. For each $S$ we
keep the representative $p_S$ fixed by the original determinant
order. Put $Q_i=\{r,s,u_{i-1},u_i\}$ for $1\le i\le n$. The
four pairs
\[
 (I_i,I_i\triangle Q_i),\quad (J_i,J_i\triangle Q_i),\quad
 (I_{i-1},J_{i+1}),\quad (J_{i-1},I_{i+1})
\]
agree off $Q_i$ and are complementary on $Q_i$. For instance,
$I_{i-1}=I_i\triangle\{s,u_{i-1}\}$ and
$J_{i+1}=I_i\triangle\{r,u_i\}$. By the signed-coordinate
description in Lemma~\ref{L:II-projective-orders}, all four sums
of Picard classes coincide. Their four section products form the
pencil of Lemma~\ref{L:II-four-label-pencil}, since passage from
$\Psi_S$ to $p_S$ introduces the same power of $t$ in every
product.

Suppose this tuple has been reached by mutation from
$\Sigma_{\mathrm{dup}}$ with the displayed doubled matrix.
Both partners at position $i$ are regular by
$\cA\subseteq\cU\subseteq\Ub(\Sigma_{\mathrm{dup}})=\Cox(X)$.
The matrix prescribes the two cross products
$X_{i-1}Y_{i+1},Y_{i-1}X_{i+1}$ in each numerator. Homogeneity
and the common degree just computed force the partners to lie
in the one-dimensional components of $p_{I_i\triangle Q_i}$ and
$p_{J_i\triangle Q_i}$, respectively. Since the cross products
form a basis of the pencil, this determines each coefficient
ratio uniquely. The two numerators are nonproportional.

In particular the doubled seed is coprime. Its only parallel rows
are the opposite rows of each pair, and they are primitive.
Before the mutation the only parallel rows are those at $e_3,t$
and the opposite pairs with $i\geq3$. Their numerators are
nonproportional by $A-B\ne0$ and $a_id_i-b_ic_i\ne0$,
respectively. Lemma~\ref{L:generic-coefficient-augmentation}
therefore gives coprimality in both charts. By
\cite[Theorem~1.5]{BFZ} and Proposition~\ref{P:polynomial-upper-invariance},
\[
 \Ub(\Sigma_{2,2,n+1})=\Ub(\Sigma_{\mathrm{dup}})=\Cox(X).
\]
We now construct the seeds $\Sigma(\boldsymbol u)$ for every
ordering by adjacent transpositions.
\begin{proposition}\label{P:II-halfspin-paired}
For $1\leq i\leq n$, let $s_i$ interchange $u_{i-1},u_i$, and let $\rho_i$ interchange the mutable positions $X_i,Y_i$. Then
\[ \rho_i\circ\mu_{Y_i}\circ\mu_{X_i}: \Sigma(\boldsymbol u)\longrightarrow\Sigma(s_i\boldsymbol u) \]
restores the extended matrix and identifies the section lines. Normalizing by the sections $p_S$ also
identifies the scalar coefficient ratios. The four frozen lines are fixed.

For every even $S\subseteq[N]$, the line $\kk p_S$ occurs in this mutation class. More precisely, write
$r_S=|(S\mathbin\triangle I_0)\cap([N]\setminus\{r,s\})|$. Starting from the standard ordering, we can
reach an extended cluster containing $\kk p_S$ in at most $2r_S(n+1-r_S)$ individual mutations, allowing
mutable relabelings.
\end{proposition}
\begin{proof}
The rows at $X_i,Y_i$ are opposite and their mutual entry is zero, so the two mutations commute. Their
corrections outside the pair cancel, including in the frozen columns. Interchanging the two positions then
restores the extended matrix.

The new labels at $X_i,Y_i$ before the interchange are
$I_i\triangle Q_i,J_i\triangle Q_i$, by the preceding argument.
The interchange gives exactly the labels for $s_i\boldsymbol u$.
Indeed, changing the order of $u_{i-1},u_i$ alters only the
prefix of length $i$, by symmetric difference with
$\{u_{i-1},u_i\}$. We choose the fixed representatives $p_S$,
as allowed by the nonnormalized coefficient convention. The
pencil argument determines the resulting ratios at every position,
including the two neighboring pairs when present. Thus the
normalized data depend only on the new ordering. Induction on
adjacent transpositions proves the first assertion.

To reach $p_S$, move $(S\triangle I_0)\cap([N]\setminus\{r,s\})$ into the first $r_S$ positions, preserving
the relative order within that set and its complement. Parity then makes $S$ the label of $X_{r_S}$ or
$Y_{r_S}$. When $r_S=0$ or $r_S=n+1$, that entry is frozen. This requires at most $r_S(n+1-r_S)$ adjacent
interchanges, each realized by two mutations.
\end{proof}

\section{Blowing up \texorpdfstring{$n+4$}{n+4} points of \texorpdfstring{$\PP^n$}{Pn}}
\label{S:II-projective-exceptional}
For $n=2,3,4$, let $X=\Bl_{P_1,\ldots,P_{n+4}}\PP^n$ for general ordered points $P_i$. First blow up $P_1,\ldots,P_{n+1}$ to obtain $V$. Blowing up just one of the three remaining points gives
\[ Y_j=\Bl_{P_1,\ldots,P_{n+1},P_j}\PP^n,\qquad j=n+2,n+3,n+4. \]
Each $\Cox(Y_j)$ is the Grassmannian ring $R_{2,n+1}$. We construct a pointed seed on
$Y_{n+2}$ using common sections from $V$. Their strict transforms on the other two blow-ups
give the common sections required by Theorem~\ref{T:exceptional-plication}. The frozen divisors on the cubic surface are an exceptional divisor, a
line, and a conic. On $\Bl_7\PP^3$ they are two quadrics, and on $\Bl_8\PP^4$ the frozen divisor is a single
secant hypersurface.

\subsection{Six points in the plane}
Let $X=\Bl_{P_1,\ldots,P_6}\PP^2$. We normalize the first four points to
\[ P_1=(1:0:0),\quad P_2=(0:1:0),\quad P_3=(0:0:1),\quad P_4=(1:1:1). \]
We use the unique conic through $P_1,P_3,P_4,P_5,P_6$ and its tangent at $P_1$ to choose the sections. In
these coordinates the conic has equation
\[ XY+\beta XZ+\gamma Y^2-(1+\beta+\gamma)YZ=0. \]
We work on the open subset where this conic is smooth and $\beta(1+\beta)\gamma(1+\gamma)\ne0$. Here
$\beta,\gamma$ are fixed scalars determined by the marked points, whereas $[X:Y:Z]$ are coordinates on the
ambient plane.

On $Y_4=\Bl_{P_1,\ldots,P_4}\PP^2$, we use
\[ R=\Cox(Y_4)=\CC[\widehat{\Gr}(2,5)],\qquad e_i=p_{i5}. \]
We express the chosen curves as homogeneous Cox sections by setting
\[ u=e_3p_{24}+\beta e_2p_{34},\qquad l=p_{24},\qquad g=p_{34},\qquad h=p_{12}u+(1+\gamma)e_1lp_{23}. \]
The extended cluster, with the frozen variables after the semicolon, is
\begin{equation}\label{eq:II-surface-three}
 (u,l,e_2,e_4;e_1,g,h).
\end{equation}
Here $h$ and $u$ cut out the strict transforms of the conic and its tangent at $P_1$, respectively. Of the
three frozen divisors only the conic passes through $P_5,P_6$.

The four initial exchange relations are
\begin{equation}\label{eq:II-surface-three-exchanges}
\begin{aligned}
 uu'&=(1+\beta)(1+\gamma)e_1e_2gl+e_4h,&
 u'&=e_4p_{12}+(1+\gamma)e_1l,\\
 ll'&=\beta e_2g-u,&l'&=-e_3,\\
 e_2e_2'&=e_4h-\gamma e_1lu,&
 e_2'&=up_{14}-(1+\beta)(1+\gamma)e_1gl,\\
 e_4e_4'&=u-(1+\beta)e_2g,&e_4'&=p_{23}.
\end{aligned}
\end{equation}
These identities follow from
\[ e_4p_{23}=e_3p_{24}-e_2p_{34},\qquad e_4p_{12}+e_1p_{24}=e_2p_{14}. \]
Here and in the remaining pointed seeds, read the extended exchange
matrix directly from the displayed binomials. For $z_i z_i'=p_i^+M_i^+
+p_i^-M_i^-$, row $i$ is the exponent vector of $M_i^+/M_i^-$ in
the full seed order. The first monomial is $M_i^+$ unless we specify
otherwise. For instance, the $u$-row in \eqref{eq:II-surface-three-exchanges}
is $(0,1,1,-1,1,1,-1)$. Section~V1 records all eight matrices.

\begin{proposition}\label{P:II-surface-three}
The tuple \eqref{eq:II-surface-three} is a regular Cox seed and $\Ub(\Sigma)=R$.
\end{proposition}
\begin{proof}
The mutable entries are nonassociated primes, since they define distinct exceptional divisors or strict
transforms of lines. The formulas for all four partners are polynomial. For coprimality in the $u$ and $e_2$
directions, use the Pl\"ucker chart $e_4=p_{45}\ne0$, with Laurent polynomial coordinates
\[ e_4^{\pm1},e_1,e_2,e_3,p_{14},l,g. \]
In this chart, $u'=e_2p_{14}+\gamma e_1l$ is nonzero and independent of $e_3$, whereas $u=e_3l+\beta e_2g$ has
degree one in $e_3$. Hence $u$ does not divide $u'$. For the other partner, reduction modulo $e_2$ gives
\[ e_2'\equiv l\bigl(e_3p_{14}-(1+\beta)(1+\gamma)e_1g\bigr)\ne0. \]
The pivot $e_4$ is a different prime from $u$ and $e_2$, so these nondivisibility statements also hold in $R$.
The remaining partners, $-e_3$ and $p_{23}$, are Pl\"ucker primes distinct from $l$ and $e_4$, respectively.

The following formulas recover the remaining Pl\"ucker coordinates in order.
\[
\begin{aligned}
 e_3&=(u-\beta e_2g)/l,&
 p_{23}&=(u-(1+\beta)e_2g)/e_4,\\
 p_{12}&=(h-(1+\gamma)e_1lp_{23})/u,&
 p_{14}&=(e_4p_{12}+e_1l)/e_2,\\
 p_{13}&=(p_{14}e_3-e_1g)/e_4.
\end{aligned}
\]
Thus the seven entries generate the Grassmannian field, since all ten Pl\"ucker generators are rational in them. Only mutable variables occur in the denominators. The field has transcendence degree seven. The frozen degrees are
\[ \deg(e_1,g,h)=\bigl(E_1, H-E_1-E_2, 2H-E_1-E_3-E_4\bigr). \]
Their sum is $3H-\sum_{i=1}^4E_i=-K_{Y_4}$. The exceptional divisor, line, and smooth conic are distinct and
prime, and every row of the extended exchange matrix is primitive.
Proposition~\ref{P:Grassmannian-upper-bound} therefore gives the claimed equality.
\end{proof}

\paragraph{The pencil of lines through $P_1$.}
On $V=\Bl_{P_1,P_2,P_3}\PP^2$, the conic has a section whose pullback to $Y_4$ is $e_4h$. The distinguished
pencil is generated by $u,e_2g$. Projection from $P_1$ gives the conic parameter $t=Y/Z$. The pencil member
through its point of parameter $t$ is
\[ u-(t+\beta)e_2g. \]
At $P_4$ this parameter is $1$. The common mutable sections have
order zero at $P_4,P_5,P_6$. Among the frozen sections, only the
conic vanishes there, simply at each center. The lines through
the three centers are distinct and have order $h_e+1=1$ at
their respective centers. Lemma~\ref{L:transfer-pointed} gives
$\Ub(\Sigma_X)=\Cox(X)$. Using pullbacks of the sections
named on $Y_4$, the resulting extended cluster is
\[ (u,l,e_2,e_4,e_5,e_6;e_1,g,h/(e_5e_6)). \]
The last division removes the two additional exceptional factors of the conic.

The reduced frozen divisor on $X$ is a nodal cycle of arithmetic genus one. In the plane, the frozen line
$P_1P_2$ and the conic meet transversely at $P_1$ and at one further point. Blowing up $P_1$
separates their branches there, and $E_1$ meets their strict transforms in two distinct points. Together
with their remaining intersection, these give the three nodes of the cycle. Thus the exceptional component
$E_1$ is part of the curve to which we restrict line bundles in Section~\ref{SS:III-periods}.

\subsection{Seven points in \texorpdfstring{$\PP^3$}{P3}}
Normalize $P_1,\ldots,P_4$ to the coordinate points of $\PP^3$ and $P_5$ to $(1:1:1:1)$. On
$Y_5=\Bl_{P_1,\ldots,P_5}\PP^3$ the Cox ring is $R_{2,4}$. We seek two frozen quadrics through all seven
points. The required factorizations give a Segre quadric in a projective three-space of
quadrics. The conditions at $P_6,P_7$ cut out a line. Its two intersections with the
Segre quadric give the frozen sections.

In $R_{2,4}=\CC[\widehat{\Gr}(2,6)]$, write $e_i=p_{i6}$, $z_1=p_{25}$, and $z_2=p_{15}$. Consider the two
pencils
\[ U(a,b)=ap_{35}e_4+be_3p_{45},\qquad T(c,d)=ce_1z_1+de_2z_2. \]
Their product satisfies
\begin{equation}\label{eq:II-Segre-product}
 U(a,b)T(c,d)=e_5F(a,b;c,d)+(a+b)(c+d)e_3e_4z_1z_2,
\end{equation}
where
\[
 F(a,b;c,d)={}-acp_{13}p_{25}p_{46}-adp_{23}p_{15}p_{46}
 -bcp_{14}p_{25}p_{36}-bdp_{24}p_{15}p_{36}.
\]
In the chosen projective frame, $F(a,b;c,d)$ represents the strict transform of the quadric
\[ (aX_3+bX_4)(dX_1+cX_2)-(a+b)(c+d)X_1X_2. \]
Its four coefficients depend on $(a:b)$ and $(c:d)$ through the Segre coordinates $(ac:ad:bc:bd)$. Evaluation
at $P_6,P_7$ cuts out a line in this projective three-space. This line meets the Segre quadric transversely
for general points. For example, take $P_6=(1:2:3:5)$ and $P_7=(1:7:11:13)$. With $a=1,b=z$, the two
evaluation conditions are
\[ (4+8z)c+(1+3z)d=0,\qquad (70+84z)c+(4+6z)d=0. \]
Their determinant is $-(204z^2+238z+54)$, whose discriminant is $12580\ne0$. We work on this transverse locus,
order the two intersection points, and write
\[ F_i=F(a_i,b_i;c_i,d_i),\quad U_i=U(a_i,b_i),\quad T_i=T(c_i,d_i),\quad \sigma_i=a_i+b_i,\quad \tau_i=c_i+d_i. \]
We also require $a_i,b_i,c_i,d_i,\sigma_i,\tau_i$ to be nonzero and the two pairs of pencil members to be distinct:
\[ a_1b_2-a_2b_1\ne0,\qquad c_1d_2-c_2d_1\ne0. \]
The example satisfies these conditions. Its two roots $z$ are irrational, and the first evaluation gives
$(c:d)=(1+3z:-4-8z)$. This is a projectivity over $\QQ$ with determinant $4$, so it takes distinct
irrational values of $z$ to distinct points avoiding the three rational points
$(0:1),(1:0),(1:-1)$. The same statements hold for $(a:b)=(1:z)$.
Choose scalar representatives for these section lines and write $k_i=\sigma_i\tau_i$. The pointed extended
cluster is
\begin{equation}\label{eq:II-threefold-tuple}
 (U_1,U_2,e_3,e_4,e_5,z_1,z_2;F_1,F_2).
\end{equation}
The section $F_i$, cubic in Pl\"ucker coordinates, has Cox degree $2H-\sum_{j=1}^5E_j$. It is the strict
transform of a quadric in $\PP^3$.

\begin{proposition}\label{P:II-threefold-local}
The tuple \eqref{eq:II-threefold-tuple} is a regular Cox seed. Its two frozen sections are distinct primes
whose degrees sum to $-K_{Y_5}$, and its initial upper bound is $R_{2,4}$.
\end{proposition}
\begin{proof}
The seven initial exchange relations are
\begin{equation}\label{eq:II-threefold-exchanges}
\begin{aligned}
 U_1T_1&=e_5F_1+k_1e_3e_4z_1z_2,\qquad
 U_2T_2=k_2e_3e_4z_1z_2+e_5F_2,\\
 e_3e_3'&=a_2U_1-a_1U_2,\quad
 e_4e_4'=b_2U_1-b_1U_2,\quad
 e_5e_5'=\sigma_1U_2-\sigma_2U_1,\\
 z_1z_1'&=d_1F_2U_1-d_2F_1U_2,\qquad\
 z_2z_2'=c_1F_2U_1-c_2F_1U_2.
\end{aligned}
\end{equation}

The first two relations are instances of \eqref{eq:II-Segre-product}. The next three partners are nonzero
scalar multiples of $p_{45},p_{35},p_{34}$, respectively. For the last two, substitute
\eqref{eq:II-Segre-product} in the chart $e_5\ne0$. The resulting numerators are divisible by $z_1,z_2$,
respectively. These are primes distinct from $e_5$, so divisibility in the localization implies divisibility
in $R_{2,4}$. Thus all seven partners are regular.

To check the remaining primality and coprimality assertions, we invert the five exceptional sections. In a
trivialization of their torus factors, set them equal to one and use the independent coordinates $p_{i5}=v_i$,
$1\leq i\leq4$. Then
\[ U_i=a_iv_3+b_iv_4,\quad T_i=c_iv_2+d_iv_1,\quad F_i=U_iT_i-k_iv_1v_2. \]
The nonexceptional mutable entries are distinct linear forms. In the independent coordinates $U_i,v_1,v_2$,
the quadric $F_i$ has rank three because $k_ic_id_i\ne0$, so it is irreducible. It has exact order one at each
of the five frame points on our open locus. Its strict transform therefore has no exceptional component and is
prime. The two quadrics are distinct because the two Segre points are distinct. For the last two exchange
partners, restriction to $v_2=0$ and $v_1=0$ gives polynomials containing the terms
\[ (d_1c_2-d_2c_1)U_1U_2,\qquad (c_1d_2-c_2d_1)U_1U_2. \]
Both coefficients are nonzero, and the other terms contain $v_1$ and $v_2$, respectively. These restrictions
are therefore nonzero, proving coprimality with $z_1,z_2$. The first two partners $T_i$ are linear forms
distinct from $U_i$. The other three assertions follow from the Pl\"ucker formulas above.

Inverting the matrix with rows $(a_i,b_i)$ recovers $p_{35}e_4,e_3p_{45}$ from $U_1,U_2$ and hence gives
$p_{35},p_{45}$. The first two exchanges give $T_i=(e_5F_i+k_ie_3e_4z_1z_2)/U_i$.
Inverting the matrix with rows $(c_i,d_i)$ then gives $e_1z_1,e_2z_2$ and hence $e_1,e_2$. We have recovered
the pivot $e_5=p_{56}$ and all eight Pl\"ucker coordinates differing from it in one index. The remaining
minors follow from
\[ e_5p_{ij}=p_{i5}e_j-e_ip_{j5}\qquad(1\leq i<j\leq4). \]
The nine entries therefore generate the Grassmannian field of transcendence degree nine. The two frozen
degrees $2H-\sum_{j=1}^5E_j$ sum to $4H-2\sum_{j=1}^5E_j=-K_{Y_5}$. Since every matrix row is primitive,
Proposition~\ref{P:Grassmannian-upper-bound} gives $\Ub(\Sigma)=R_{2,4}$.
\end{proof}

\paragraph{The residual twisted cubic and the distinguished pencil.}
The two quadrics contain the line $P_3P_4$. Their residual intersection is a twisted cubic. To see this
directly, write $(v_1:v_2)=(u:v)$ and set $L_i=d_i u+c_i v$. The quadric equations give a parametrization
whose coordinates, after the invertible change from $(v_3,v_4)$ to $(U_1,U_2)$, are
\[ (uL_1L_2:vL_1L_2:k_1uvL_2:k_2uvL_1). \]
The last two forms span $u^2v,uv^2$, since $L_1,L_2$ are independent. Modulo their span, the first two
forms are nonzero multiples of $u^3,v^3$. The four coordinates therefore give the complete cubic series on
$\PP^1$, and their image is a twisted cubic. Together with the line $P_3P_4$, it accounts for the full
degree four of the intersection of the two distinct irreducible quadrics.

The twisted cubic meets $P_3P_4$ at the two parameters for which $L_1L_2=0$. The two intersections are
distinct and transverse, so their union is a nodal cycle of arithmetic genus one. For a general configuration
its nodes are disjoint from the marked points. The strict transform of this cycle is the incidence curve in
Section~\ref{SS:III-periods}.

The twisted cubic contains $P_1,P_2,P_5,P_6,P_7$. The plane pencil spanned by $U_1,U_2$ has base line
$P_1P_2$. After removing its fixed divisor $P_1+P_2$ on the cubic, the ratio $U_2/U_1=(k_2/k_1)L_1/L_2$ is a
projective parameter. Thus the members through $P_5,P_6,P_7$ are distinct and vanish simply at their
respective centers.

On $V=\Bl_{P_1,\ldots,P_4}\PP^3$, the common mutable sections have
order zero at $P_5,P_6,P_7$, and the frozen quadrics have order
one. For the distinguished row $h_e=0$, and the plane pencil
just described gives the three pairs required by
Lemma~\ref{L:transfer-pointed}. Hence
\[ \Ub(\Sigma_{2,3,4})=\Cox(X_{2,3,4}). \]
The seed parameter cover records the order of the two chosen quadrics.

\subsection{Eight points in \texorpdfstring{$\PP^4$}{P4}}\label{SS:II-fourfold-incidence}
Let $q_1,\ldots,q_8\in\PP^2$ be the ordered Gale duals of the blowup centers of
$X=\Bl_{P_1,\ldots,P_8}\PP^4$. Choose a nodal cubic through the $q_i$ and order its
branches as in Lemma~\ref{L:II-nodal-cover}. It determines a nodal quintic through the
$P_i$ \cite[Section~2.2.1 and Lemma~3.1]{Xi}. The quadrics, cubics, and quintics adapted
to this curve give the pointed seed on $Y_6=\Bl_{P_1,\ldots,P_6}\PP^4$. The same ambient
forms serve for the other two pointed seeds, with $P_7$ or $P_8$ as the distinguished
blowup center.

After a projective change of coordinates, the normalization map of the plane cubic is
\[ q_\delta(t)=[t:t^2:t^3+\delta],\qquad \delta\ne0. \]
The marked parameters $t_1,\ldots,t_8$ are finite, nonzero, and distinct. Write $\Pi=\prod_i t_i$ and
$\kappa=\Pi/\delta$. Up to projective equivalence, the original eight points are
\begin{equation}\label{eq:II-fourfold-curve}
\gamma_\kappa(t_i)=[t_i:t_i^2:t_i^3:t_i^4:t_i^5+\kappa].
\end{equation}
To check the Gale relation, set $w_i=(\prod_{j\ne i}(t_i-t_j))^{-1}$. The matrix whose columns are
\[ \frac{w_i}{t_i}(t_i,t_i^2,t_i^3+\delta)^{\mathsf T} \]
multiplies the transpose of the five-row matrix in \eqref{eq:II-fourfold-curve} to zero. Indeed, Lagrange
interpolation gives $\sum_iw_it_i^j=0$ for $0\leq j\leq6$, $\sum_iw_it_i^7=1$, and $\sum_iw_i/t_i=-1/\Pi$. The
last entry vanishes because $1-\kappa\delta/\Pi=0$. The matrices have ranks three and five on the frame locus,
so their columns recover the prescribed Gale-dual configurations over the finite cover.

Let $V_0=\Bl_{P_1,\ldots,P_5}\PP^4$ and $Y=Y_6=\Bl_{P_6}V_0$, so that $\Cox(Y)=R_{2,5}$. We will also use
$Y_7=\Bl_{P_7}V_0$ and $Y_8=\Bl_{P_8}V_0$. In the Grassmannian marking with barred label $7$, we have
$e_i=p_{i7}$, and the sections
\[ X_i=p_{i6}\prod_{j\leq5,\ j\ne i}e_j\quad(1\leq i\leq5) \]
have degree $H$. Form the scalar matrix $\mathsf F=(\gamma_\kappa(t_1),\ldots,\gamma_\kappa(t_5))$ from these
column representatives, and set $T=\mathsf F\diag(\mathsf F^{-1}\gamma_\kappa(t_6))$.
On the frame locus, $T$ is invertible and takes the five coordinate points and the unit point to the six
marked points. We therefore obtain homogeneous coordinate sections
\[ (m_1,m_2,m_3,m_4,h)^{\mathsf T}=T(X_1,\ldots,X_5)^{\mathsf T} \]
in the Grassmannian ring. Until we take strict transforms below, the symbols $m_1,\ldots,m_4,h$ denote these
degree-$H$ sections, and the formulas are homogeneous polynomials in them.

\subsubsection{Quadrics and cubics through the marked points}
Projecting $\gamma_\kappa$ from its node gives the twisted cubic $T_0\subset\PP^3$ parametrized by $[1:t:t^2:t^3]$.
For each point of $T_0$, there is a unique quadric containing $T_0$ and singular at that point. Indeed,
projection from the point gives a plane conic, and the required quadric is the cone over it. The quadrics $U$
and $V$ are singular at the branch images $t=0$ and $t=\infty$, respectively. Together with the quadrics at
the first three marked points, their equations are
\[
\begin{aligned}
 U&=m_3^2-m_2m_4,&V&=m_2^2-m_1m_3,\\
 D_i&=(m_3-t_im_2)^2-(m_2-t_im_1)(m_4-t_im_3)\quad(i=1,2,3).
\end{aligned}
\]
The plane in $\PP^3$ through the first three projected marked points has equation
\[ C=-\mathcal L\left(t\prod_{i=1}^3(t-t_i)\right),\qquad \mathcal L(t^j)=m_j\quad(1\leq j\leq4), \]
where $\mathcal L$ is linear on $\langle t,t^2,t^3,t^4\rangle$. The same equation cuts out the inverse-image
hyperplane through the node in $\PP^4$.

For a four-element set $I$ of marked-point indices, let $\mathcal W_I$ be the vector space of cubic forms in
$m_1,\ldots,m_4$ that vanish on $T_0$ and have multiplicity at least two at the four specified points.

\begin{lemma}\label{L:II-fourfold-cubics}
The space $\mathcal W_I$ has dimension two. For either branch tangent, require the restriction of a cubic
to that line to vanish to order at least three at the branch image. Each requirement selects a
one-dimensional subspace of $\mathcal W_I$, and the two subspaces are distinct. For general parameters, a
nonzero form in either subspace is irreducible, has order exactly two at the four prescribed points, and has
order one at a general point of $T_0$ outside them.
\end{lemma}
\begin{proof}
Choose coordinates $(z_i)_{i\in I}$ in which the four marked points are the coordinate points of $\PP^3$. A
cubic double at all four is a linear combination of the four squarefree monomials $\prod_{j\in
I\setminus\{i\}}z_j$. On the twisted cubic, $z_i$ restricts, up to a nonzero scalar, to $p_I(t)/(t-t_i)$,
where $p_I(t)=\prod_{i\in I}(t-t_i)$. The four monomials therefore restrict to scalar multiples of
$p_I(t)^2(t-t_i)$. Their restrictions span a two-dimensional space, so the kernel of restriction has dimension
two.

Write $p_I(t)=t^4-\sigma_1t^3+\sigma_2t^2-\sigma_3t+\sigma_4$. To describe the two selected cubics, introduce
the auxiliary moments
\[ \widehat m_0=\frac{-m_4+\sigma_1m_3-\sigma_2m_2+\sigma_3m_1}{\sigma_4},\qquad \widehat m_5=\sigma_1m_4-\sigma_2m_3+\sigma_3m_2-\sigma_4m_1. \]
The selected forms are
\begin{equation}\label{eq:II-fourfold-cubic-determinants}
 B_+^I=-\det\begin{pmatrix}m_1&m_2&m_3\\m_2&m_3&m_4\\m_3&m_4&\widehat m_5\end{pmatrix},\qquad
 B_-^I=-\sigma_4\det\begin{pmatrix}\widehat m_0&m_1&m_2\\m_1&m_2&m_3\\m_2&m_3&m_4\end{pmatrix}.
\end{equation}
Both matrices have rank at most two on $T_0$ and rank one at the four selected points. Their determinants
therefore belong to $\mathcal W_I$. On the tangent line at infinity, the restrictions of $B_+^I,B_-^I$ are
$m_3^3$ and $(-m_4+\sigma_1m_3)m_3^2$, respectively. On the tangent line at zero, they are
$(\sigma_3m_2-\sigma_4m_1)m_2^2$ and $\sigma_4m_2^3$. Since $\sigma_4\ne0$, the first contact condition
selects $B_+^I$ and the second selects $B_-^I$. The same restrictions show that the two forms are independent.

To check irreducibility, choose the frame coordinates so that $m_j=\sum_{i\in I}z_it_i^j$. Define
\[ \delta_i=\prod_{\substack{j<k\\j,k\in I\setminus\{i\}}}(t_j-t_k)^2. \]
Cauchy--Binet gives
\[ B_+^I=-\sum_{i\in I}\left(\prod_{j\in I\setminus\{i\}}t_j\right)\delta_i\prod_{j\in I\setminus\{i\}}z_j, \qquad B_-^I=-\sigma_4\sum_{i\in I}\delta_i\prod_{j\in I\setminus\{i\}}z_j. \]
Every coefficient is nonzero. After relabeling the four coordinates as $z_1,\ldots,z_4$, each form is linear
in $z_4$ with coprime leading and constant coefficients, hence irreducible. Its quadratic tangent cone at each
coordinate point is nondegenerate, so the order there is exactly two.

To determine the order at the other marked points, differentiate
\eqref{eq:II-fourfold-cubic-determinants}. This gives
\begin{equation}\label{eq:II-fourfold-conormal}
 dB_+^I=-t p_I(t)\,dV,\qquad dB_-^I=-p_I(t)\,dU
\end{equation}
as conormal vectors along the degree-five curve, using the affine representatives $m_j=t^j$. At a general
unselected point, $t p_I(t)$ and $p_I(t)$ are nonzero, as are $dV$ and $dU$. Thus both cubics have exact order
one there.
\end{proof}

We now take $I=\{1,2,3,4\}$ and write $B_\pm=B_\pm^I$. By \eqref{eq:II-fourfold-conormal}, the quadratic terms
of $UB_+$ and $VB_-$ at the fifth point differ by the scalar $t_5$. Consequently, up to a nonzero scalar, the
unique combination with order at least three there is
\[ A=UB_+-t_5VB_-. \]

\subsubsection{The quintic hypersurfaces and their multiplicities}
Set
\[
A_0=\det\begin{pmatrix}0&m_1&m_2\\m_1&m_2&m_3\\m_2&m_3&m_4\end{pmatrix},\qquad
 A_1=\det\begin{pmatrix}m_1&m_2&m_3\\m_2&m_3&m_4\\m_3&m_4&0\end{pmatrix}.
\]
The relation between the two branches of the nodal quintic leads to the frozen ambient equation
\[ F_\kappa=UVh-\kappa VA_0-UA_1. \]
To identify this hypersurface, introduce end moments $m_0,m_5$ satisfying $m_5+\kappa m_0=h$. The two Hankel
determinants are
\[ H_0=-Um_0+A_0,\qquad H_1=-Vm_5+A_1,\qquad F_\kappa=-\kappa VH_0-UH_1. \]
On a linear combination of the moment sequences at two points, both Hankel matrices have rank at most two.
Thus $H_0=H_1=0$, and $F_\kappa$ vanishes on every secant line to the curve \eqref{eq:II-fourfold-curve}.

\begin{lemma}\label{L:II-fourfold-primes}
The polynomial $F_\kappa$ is irreducible and defines the secant hypersurface of \eqref{eq:II-fourfold-curve}.
For general parameters, $A$ is also irreducible. At the marked points,
$A$ has order three at the first five and two elsewhere. Each of $B_+,B_-$
has order two at the first four and one elsewhere. The orders of $U,V$
are uniformly one and that of $F_\kappa$ is uniformly three.
The hyperplane $C$ has order one at $P_1,P_2,P_3$ and order zero at the other marked points. The quadric $D_i$
has order two at $P_i$ and order one at the other marked points.
\end{lemma}
\begin{proof}
Viewed as a polynomial in $h$, the leading coefficient of $F_\kappa$ is $UV$. The constant coefficient is
divisible by neither $U$ nor $V$. Indeed, modulo these primes it is $-\kappa VA_0$ and $-UA_1$, respectively,
and direct substitution shows that $U\nmid A_0$ and $V\nmid A_1$. Hence $F_\kappa$ is primitive and linear in
$h$, so it is irreducible.

The secant variety is irreducible: it is the closure of the union of lines parametrized by pairs of points on
the curve. Its projection from the node contains the general secant to $T_0$, and these secants fill
$\PP^3$. The secant variety therefore has dimension at least three. Since it lies in the irreducible
hypersurface $F_\kappa=0$, it equals that hypersurface.

At an affine representative of a smooth point of the curve, set the auxiliary moment $m_0=1$ and hence
$m_5=h-\kappa$. Both Hankel matrices have rank one at that point, so their determinants vanish to order at
least two. Since $U,V$ vanish there, the identity $F_\kappa=-\kappa VH_0-UH_1$ gives order at least
three. To show that this bound is exact, note that both quadrics are smooth at the projected point, which is
neither branch image. Thus $\partial_hF_\kappa=UV$ has exact order two, and $F_\kappa$ has order exactly
three.

Let $\rho=\prod_{i=1}^5t_i$, and write
\[ \prod_{i=1}^5(t-t_i)=t^5-\tau_1t^4+\tau_2t^3-\tau_3t^2+\tau_4t-\rho,\qquad h_{[5]}=\tau_1m_4-\tau_2m_3+\tau_3m_2-\tau_4m_1. \]
Expansion gives $A=UVh_{[5]}+\rho VA_0-UA_1$. Thus $A$ is the restriction of $F_{-\rho}$ to the hyperplane
$h=h_{[5]}$. For this irreducibility argument, we may vary the scale of $t$, since rescaling it induces a
diagonal projective coordinate change, which preserves irreducibility. For fixed $\rho\ne0$, a general monic quintic with constant term $-\rho$ has five distinct nonzero roots. Its four remaining coefficients therefore fill an open subset of affine four-space, so $h=h_{[5]}$ ranges over a dense open set of hyperplanes. Bertini's
irreducibility theorem shows that $A$ is irreducible for general parameters, and the same conclusion holds
after normalizing the first marked parameter.

The five simple roots $t_1,\ldots,t_5$ of $\prod_{i=1}^5(t-t_i)$ give transverse intersections of the
hyperplane with $\gamma_{-\rho}$. Near each intersection the secant equation vanishes to order at least three
all along the smooth curve. In local coordinates along and normal to the curve, its degree-three initial form
therefore involves only normal coordinates. It is nonzero by the exact order just proved. Since the tangent
space of the hyperplane maps isomorphically to the normal space, restriction preserves this initial form,
giving exact order three for $A$. At any other general parameter, \eqref{eq:II-fourfold-conormal} gives the
nonzero quadratic term $(t_5-t)p_I(t)dU\,dV$, so the order is two. The remaining orders follow from
Lemma~\ref{L:II-fourfold-cubics} and the equations of the hyperplane and rank-three quadrics.
\end{proof}

\subsubsection{Sections on the blow-up at six points}
For a three-element set $S$ of marked-point indices, write $p_S(t)=\prod_{i\in S}(t-t_i)$ and $C_S=-\mathcal
L(tp_S)$. For distinct indices $x,y$ outside $S$, set $I=S\cup\{x\}$ and $J=S\cup\{y\}$. The first identity below holds for every $i\in I$ and follows by expanding \eqref{eq:II-fourfold-cubic-determinants}. The other three describe how the forms change when $x$ is replaced by $y$.
\[
\begin{aligned}
 B_-^I-t_iB_+^I&=D_iC_{I\setminus\{i\}},\\
 A_{Sxy}&=UB_+^I-t_yVB_-^I=UB_+^J-t_xVB_-^J,\\
 B_+^IB_-^J&=A_{Sxy}C_S+t_y\prod_{i\in S}D_i,\\
 B_-^IB_+^J&=A_{Sxy}C_S+t_x\prod_{i\in S}D_i.
\end{aligned}
\]
These identities hold in the ambient polynomial ring. They follow by substituting $B_+^I=V\widehat m_5-A_1$
and $B_-^I=\sigma_4U\widehat m_0-\sigma_4A_0$, and comparing the expressions in the coefficients of $p_I,p_J$.
In geometric terms, they replace one of the four interpolation points. The last two identities will give the
cubic exchange partners.

The exchange partners of the branch quadrics $U,V$ are represented by
\begin{equation}\label{eq:II-fourfold-polar-partners}
\begin{aligned}
 R_+&=V(h_{[5]}+\rho h/\kappa)-(1+\rho/\kappa)A_1,&
 UR_+&=A+(\rho/\kappa)F_\kappa,\\
 R_-&=U(h_{[5]}-h)+(\rho+\kappa)A_0,&
 VR_-&=A-F_\kappa.
\end{aligned}
\end{equation}
The coefficient of $h$ in $R_+$ is $(\rho/\kappa)V$, which is not divisible by $U$. The coefficient of $h$ in
$R_-$ is $-U$, which is not divisible by $V$. Thus each partner is coprime to the quadric it replaces.

On $Y$ the strict transforms of the secant and branch quadrics are
\[ f=\frac{F_\kappa}{(e_1\cdots e_6)^3},\qquad Q_+=\frac{U}{e_1\cdots e_6},\qquad Q_-=\frac{V}{e_1\cdots e_6}. \]
We now use $A,B_\pm,C,D_i$ for their strict transforms on $Y$,
with multiplicities as in Lemma~\ref{L:II-fourfold-primes}.
The extended cluster is
\begin{equation}\label{eq:II-fourfold-tuple}
 (A,B_+,B_-,Q_+,Q_-,C,D_1,D_2,D_3,e_6;f).
\end{equation}
Set $E_{\mathrm{tot}}=E_1+\cdots+E_6$. The degrees are
\[
\begin{array}{c|l}
 A&5H-3(E_1+\cdots+E_5)-2E_6\\
 B_+,B_-&3H-2(E_1+\cdots+E_4)-E_5-E_6\\
 Q_+,Q_-&2H-E_{\mathrm{tot}}\\
 C&H-E_1-E_2-E_3\\
 D_i&2H-E_{\mathrm{tot}}-E_i\quad(i=1,2,3)\\
 e_6&E_6\\
 f&5H-3E_{\mathrm{tot}}.
\end{array}
\]
The ten initial exchange relations are
\begin{equation}\label{eq:II-fourfold-exchanges}
\begin{aligned}
 AA'&=B_+Q_+-t_5B_-Q_-,&A'&=e_5,\\
 B_+B_+'&=AC+t_5e_6D_1D_2D_3,\\
 B_-B_-'&=AC+t_4e_6D_1D_2D_3,\\
 Q_+Q_+'&=A+(\rho/\kappa)e_6f,&Q_-Q_-'&=A-e_6f,\\
 CC'&=B_--t_4B_+,\\
 D_iD_i'&=t_iB_+-B_-\quad(i=1,2,3),\\
 e_6e_6'&=B_+Q_+-t_6B_-Q_-.
\end{aligned}
\end{equation}

In \eqref{eq:II-fourfold-exchanges}, the monomial from the positive part of the matrix row comes first except in the $A,B_-,Q_-$ directions. We list the scalar for the positive part first, so the pair for $A$ is $(-t_5,1)$.

Here and below, a string of indices in a subscript or superscript denotes the corresponding index set. The
cubic partners have ambient equations $B_-^{1235}$ and $B_+^{1235}$, respectively. The partner of $C$ is the
strict transform of $D_4$. The partner of $D_i$ is minus the strict transform of the complementary hyperplane
$C_{\{1,2,3,4\}\setminus\{i\}}$. The partners of the branch quadrics come from
\eqref{eq:II-fourfold-polar-partners}. Those identities, together with the exact orders of $U,V$, show that
$R_\pm$ have order at least two at $P_1,\ldots,P_5$ and at least one at $P_6$, as required for their
exceptional divisions. Finally, $e_6'$ is the strict transform of $A_{1234,6}$, to which
Lemma~\ref{L:II-fourfold-primes} applies after replacing point five by point six. Thus every first exchange
partner is regular.

The distinct irreducible cubic equations give coprimality in the $B_\pm$ directions. The hyperplane and
quadric partners are likewise different from the sections they replace, and the $h$-coefficient argument above
gives coprimality in the two polar directions. The partner of $A$ is the exceptional section $e_5$. Since $A_{1234,6}$ has exact order three at $P_6$, its strict transform $e_6'$ has no $e_6$ factor.

\subsubsection{Field generation and the blow-up at eight points}
The last ingredient is field generation. Appendix~\ref{A:fourfold-inverse} recovers the ambient projective
coordinates from degree-zero ratios and exhibits a Picard-degree minor of determinant $-1$.

\begin{proposition}\label{T:II-fourfold-local}
The tuple~\eqref{eq:II-fourfold-tuple} is a homogeneous seed with prime extended variables, regular first
exchange partners, each coprime to the section it replaces, and
\[ \Ub(\Sigma_0)=R_{2,5}. \]
Applying exceptional triplication to the pointed seeds for $P_6,P_7,P_8$ gives
\[ \Ub(\Sigma_{2,3,5})=\Cox(X_{2,3,5}). \]
\end{proposition}
\begin{proof}
By Lemma~\ref{L:II-fourfold-field}, the eleven entries generate the Cox field of transcendence degree eleven.
The preceding calculations give prime entries and regular, coprime exchange partners. Each extended row is
primitive, and the unique frozen section has degree $-K_Y$. Proposition~\ref{P:Grassmannian-upper-bound} gives
the first equality.

The common ambient forms do not depend on which of $P_6,P_7,P_8$ is chosen as the distinguished center. At
each of these points, the exact orders of $A,B_\pm,(U,V),C,D_i,F_\kappa$ are $2,1,1,0,1,3$, respectively. The
common exchanges use only $t_1,\ldots,t_5,\kappa$. The two
monomials $B_+U,B_-V$ on the base have order $h_e=2$. Their
combination with coefficients $(1,-t_j)$ is $A_{1234,j}$, of
order three at $P_j$ by Lemma~\ref{L:II-fourfold-primes}.
Since $t_6,t_7,t_8$ are distinct,
Lemma~\ref{L:transfer-pointed} gives the second equality.
\end{proof}

The order of $P_1,\ldots,P_5$ is part of the section choices. On $X$, the three exceptional variables
correspond to $P_6,P_7,P_8$, and their exchanges use the evaluations at those points.

\section{Blowing up seven or eight points of the plane}\label{S:II-surfaces}
Let $V_0=\Bl_{P_1,P_2,P_3}\PP^2$, and write $Y_j=\Bl_{P_j}V_0$ for each remaining center. For seven general points the frozen divisors come from a line and a conic. For eight general points there is just one frozen divisor, coming from a nodal cubic. We use coordinates adapted to each construction, but both pointed seeds lie in $R=\Cox(Y_4)=R_{2,3}=\CC[\widehat{\Gr}(2,5)]$.

\subsection{Seven points and a conic}
Normalize $P_1,P_2,P_3$ to the coordinate points and $P_4$ to the unit point, and write $e_i=p_{i5}$. Let
$\Gamma$ be the conic through $P_1,P_4,P_5,P_6,P_7$. We order its two intersections with $P_2P_3$ and join
each intersection to $P_1$. The sections of these two lines will be mutable. The sections of $P_2P_3$ and of
the conic will be frozen. The following formulas express these choices in Pl\"ucker coordinates on $Y_4$.

Set
\[ R_0=e_3p_{24},\quad S_0=e_2p_{34},\quad \bar R_0=e_3p_{12},\quad\bar S_0=e_2p_{13},\quad g=p_{14}, \]
and form the corresponding linear combinations
\[
\begin{aligned}
 u&=rR_0+(1-r)S_0,&\bar u&=r\bar R_0+(1-r)\bar S_0,\\
 v&=sR_0+(1-s)S_0,&\bar v&=s\bar R_0+(1-s)\bar S_0.
\end{aligned}
\]
Write $\delta_{rs}=r-s$ and $h=u\bar v+\omega v\bar u$. We take the extended cluster
\begin{equation}\label{eq:II-surface-four}
 (u,v,e_2,e_3,e_4;g,h).
\end{equation}
We assume $rs(1-r)(1-s)\delta_{rs}\omega(1+\omega)\ne0$. The parameters $r,s$ specify the two ordered lines,
and $\omega$ specifies the conic. Explicitly, let
\[ U=rY+(1-r)Z,\qquad V=sY+(1-s)Z. \]
Then the conic equation is $X(U+\omega V)-(1+\omega)UV=0$. Its intersections with $X=0$, the line $P_2P_3$,
lie on $U=0$ and $V=0$, as required.

The identities
\[ e_4\bar u=e_2e_3g-e_1u,\qquad e_4\bar v=e_2e_3g-e_1v \]
give the five initial exchange relations
\begin{equation}\label{eq:II-surface-four-exchanges}
\begin{aligned}
 uu'&=\omega e_2e_3gv-e_4h,&u'&=(1+\omega)e_1v-e_2e_3g,\\
 vv'&=e_4h-e_2e_3gu,&v'&=\omega e_2e_3g-(1+\omega)e_1u,\\
 e_2e_2'&=rv-su,&e_2'&=\delta_{rs} p_{34},\\
 e_3e_3'&=(1-r)v-(1-s)u,&e_3'&=-\delta_{rs} p_{24},\\
 e_4e_4'&=u-v,&e_4'&=\delta_{rs} p_{23}.
\end{aligned}
\end{equation}

\begin{proposition}\label{P:II-surface-four}
The tuple \eqref{eq:II-surface-four} is a regular Cox seed and $\Ub(\Sigma)=R$.
\end{proposition}
\begin{proof}
The first two mutable entries define distinct lines through $P_1$, and the other three define exceptional
divisors. They are therefore nonassociated primes. All five partners are regular by the exchange formulas. To test the first two for coprimality we can work away from the exceptional divisors. In the coordinates $X,U,V$ the partner of $u$ restricts on $U=0$ to $(1+\omega)V-X$, and the partner of $v$ restricts on $V=0$ to $\omega X-(1+\omega)U$. Both are nonzero. The remaining partners are strict transforms of lines
and hence are distinct from the exceptional sections they replace. This proves the required coprimality.

For field generation, we first recover
\[ R_0=\frac{(1-s)u-(1-r)v}{\delta_{rs}},\qquad S_0=\frac{rv-su}{\delta_{rs}},\qquad e_1=\frac{e_2e_3g(u+\omega v)-e_4h}{(1+\omega)uv}. \]
Then $p_{24}=R_0/e_3$, $p_{34}=S_0/e_2$, and
\[ p_{23}=\frac{u-v}{\delta_{rs} e_4},\qquad p_{12}=\frac{e_2g-e_1p_{24}}{e_4},\qquad p_{13}=\frac{e_3g-e_1p_{34}}{e_4}. \]
Thus the seven entries recover all ten Pl\"ucker generators using only mutable denominators. Since the field has transcendence degree seven, the entries are algebraically independent. The frozen degrees are
\[ \deg g=H-E_2-E_3,\qquad \deg h=2H-E_1-E_4. \]
Their sum is $3H-\sum_{i=1}^4E_i=-K_{Y_4}$. The line and the smooth conic are distinct prime divisors, and
every matrix row is primitive. Proposition~\ref{P:Grassmannian-upper-bound} proves the equality.
\end{proof}

\paragraph{Projection of the conic from $P_1$.}
Projection of $\Gamma$ from $P_1$ gives the parameter $t=V/U$. The pencil member through the point with parameter $t$ is $v-tu$. At $P_4$ we have $t=1$, so this is the distinguished exchange in \eqref{eq:II-surface-four-exchanges} up to sign. The conic section on $V_0$ pulls back to $e_4h$ on $Y_4$. It has order one at $P_4,P_5,P_6,P_7$, and the common mutable sections and the frozen line $g$ have order zero there.

The four pencil members are distinct and each vanishes simply at
its center. Since $h_e=0$, Lemma~\ref{L:transfer-pointed} gives
$\Ub(\Sigma_X)=\Cox(X)$. On $X$, the frozen conic section is the pullback of $h$
divided by $e_5e_6e_7$. The line $g$ misses $P_5,P_6,P_7$, so its pullback is already its strict transform.
A point of the parameter cover specifies an ordering of the two points of $\Gamma\cap P_2P_3$.

The frozen line and conic meet transversely at those two points. Neither is a blow-up center, so their strict
transforms on $X$ form the two-component nodal cycle used in Section~\ref{SS:III-periods}.

\subsection{Eight points and a nodal cubic}
Let $X=\Bl_{P_1,\ldots,P_8}\PP^2$. By Lemma~\ref{L:II-nodal-cover}, we may choose an integral nodal cubic
$\Gamma$ through the eight points and order its branches. We use projective coordinates adapted to this cubic.
Its normalization and defining equation are
\[ [t:t^2:t^3+\delta],\qquad F=xyz-y^3-\delta x^3,\qquad \delta\ne0. \]
All marked parameters are finite, nonzero, and distinct. The two tangent lines at the node are $x=0$ and
$y=0$. On $Y_4=\Bl_{P_1,\ldots,P_4}\PP^2$, we also write $x,y,z$ for the pullback coordinate sections and
define
\[ l_i=(y-t_ix)/e_i\quad(1\leq i\leq3),\qquad f=F/(e_1e_2e_3e_4). \]
The extended cluster is
\begin{equation}\label{eq:II-surface-five}
 (x,y,l_1,l_2,l_3,e_4;f).
\end{equation}
Let $s_j$ be the $j$-th elementary symmetric function of $t_1,t_2,t_3$. The six initial exchange relations are
\begin{equation}\label{eq:II-surface-five-exchanges}
\begin{aligned}
 xx'&=l_1l_2l_3+e_4f,&
 yy'&=\delta l_1l_2l_3-s_3e_4f,\\
 l_ie_i&=y-t_ix\quad(1\leq i\leq3),&
 e_4e_4'&=y-t_4x.
\end{aligned}
\end{equation}
The first two partners are regular sections represented by the quadrics
\[
\begin{aligned}
 x'&=\frac{yz-s_1y^2+s_2xy-(s_3+\delta)x^2}{e_1e_2e_3},\\
 y'&=\frac{(\delta+s_3)y^2-\delta s_1xy+\delta s_2x^2-s_3xz}{e_1e_2e_3}.
\end{aligned}
\]

In the exchanges at $y$ and $e_4$, the scalar pairs are $(-s_3,\delta)$ and $(-t_4,1)$, respectively,
when ordered by the positive and negative parts of the exchange row. Both exchanges are written with
those monomials in reverse order in \eqref{eq:II-surface-five-exchanges}.

\begin{proposition}\label{P:II-surface-five}
The tuple \eqref{eq:II-surface-five} is a regular Cox seed with reduced anticanonical frozen divisor, and
$\Ub(\Sigma)=R$.
\end{proposition}
\begin{proof}
Let $\Pi_3=\prod_{i=1}^3(y-t_ix)$. The two quadrics are $(\Pi_3+F)/x$ and $(\delta \Pi_3-s_3F)/y$. At the
first three marked points $\Pi_3=F=0$ and $xy\ne0$, so the quadrics vanish there and division by $e_1e_2e_3$
gives regular sections. On $x=0$ the first restricts to $y(z-s_1y)\ne0$, and on $y=0$ the second restricts to
$x(\delta s_2x-s_3z)\ne0$. This proves coprimality in the first two directions. Each remaining exchange pairs
a line with a distinct exceptional divisor.

For field generation, we recover
\[ e_i=(y-t_ix)/l_i\ (1\leq i\leq3),\qquad F=f e_1e_2e_3e_4,\qquad z=(F+y^3+\delta x^3)/(xy). \]
The sections $x,y,z,e_1,e_2,e_3,e_4$ generate the Cox field of transcendence degree seven, so the original
tuple does too. Its degrees generate the Picard group integrally, since $H=\deg x$, $E_i=H-\deg l_i$ for
$i\leq3$, and $E_4=\deg e_4$.

The mutable entries define distinct lines and one exceptional divisor, hence are nonassociated primes. The
chosen cubic is irreducible and smooth at the four marked points, so its strict transform is a prime section
of degree $3H-\sum_{i=1}^4E_i=-K_{Y_4}$. Every row of the exchange matrix is primitive.
Proposition~\ref{P:Grassmannian-upper-bound} therefore gives the equality.
\end{proof}

\paragraph{Five lines through the node.}
At $P_4,\ldots,P_8$ the common sections $x,y,l_1,l_2,l_3$ have
order zero. The cubic section on $V_0$ has order one because the
marks are smooth on $\Gamma$. The exceptional numerator $y-t_jx$
restricts to $t(t-t_j)$ on the normalization. Thus we have five
distinct lines, each with a simple zero at its marked point.
Lemma~\ref{L:transfer-pointed} with $h_e=0$ gives
\[ \Ub(\Sigma_{2,5,3})=\Cox(X_{2,5,3}). \]
The five one-point blow-ups are $Y_4,\ldots,Y_8$. The frozen section on $X$ is $F/(e_1\cdots e_8)$.
Lemma~\ref{L:II-nodal-cover} ensures that this construction applies to general eight-point configurations
after the finite choice of the cubic and its ordered branches.

\section{Blowing up points of \texorpdfstring{$\PP^n\times\PP^n$}{Pn x Pn}}
\label{S:II-products}

For $n=2,3,4$, let $P_1,\ldots,P_{n+3}$ be general ordered points of $\PP^n\times\PP^n$, and set $X=\Bl_{P_1,\ldots,P_{n+3}}(\PP^n\times\PP^n)$. Write
\[ V=\Bl_{P_1,\ldots,P_{n+1}}(\PP^n\times\PP^n),\qquad Y_j=\Bl_{P_j}V\quad(j=n+2,n+3). \]
Both intermediate Cox rings are $R_{3,n+1}$. We construct the pointed seed on $Y_{n+2}$ and
compare the strict transforms of sections from $V$ on both models to apply exceptional
plication. Write $H_1,H_2$ for the hyperplane classes of the factors.

\subsection{Five points in \texorpdfstring{$\PP^2\times\PP^2$}{P2 x P2}}
Let $X=\Bl_{P_1,\ldots,P_5}(\PP^2\times\PP^2)$ and $Y=Y_4$. Our three frozen sections lie in specified pencils
of class $H_1+H_2-E_1-\cdots-E_4$. In each pencil, we choose the member through $P_5$. The resulting seed has
seven mutable variables on $Y$. Exceptional duplication adds the eighth on $X$.

Work in $R=\Cox(Y)=\CC[\widehat{\Gr}(3,6)]$, with exceptional sections $e_i=p_{i56}$. We use the mutable order
\[ (x,e,a,b,c,d,h)=(p_{256},p_{456},p_{156},p_{245},p_{346},p_{345},p_{146}) \]
and the frozen sections
\[
 F_1=dp_{126}-\lambda_1ap_{234},\quad
 F_2=cp_{125}-\lambda_2xp_{134},\quad
 F_3=bp_{136}-\lambda_3hp_{235}.
\]
Away from the zero loci of its two generators, the ratio defining each pencil gives $\lambda_i$ by evaluation at $P_5$. The ratio is nonconstant, so in characteristic zero its differential is nonzero at a general point. Thus for general $P_5$ each $\lambda_i$ avoids $0,1$ and the member through $P_5$ vanishes simply there. Write
\[ M=xdh,\quad N=abc,\quad j=p_{246},\quad l=p_{145},\quad k=p_{356}. \]
The common quadratic section is
\[
 Q=p_{126}p_{345}-p_{156}p_{234}
  =p_{125}p_{346}-p_{134}p_{256}
  =p_{136}p_{245}-p_{146}p_{235}.
\]
Short Pl\"ucker relations give
\[
\begin{aligned}
 eQ&=M-N,\\
 eF_1&=M-\lambda_1N+(\lambda_1-1)adj,\\
 eF_2&=\lambda_2M-N+(1-\lambda_2)xcl,\\
 eF_3&=\lambda_3M-N+(1-\lambda_3)bhk.
\end{aligned}
\]
These identities give the seven exchange relations, with regular partners as follows.
\begin{equation}\label{eq:II-product-D4-exchanges}
\begin{aligned}
 xx'&=N+eF_2,&x'&=\lambda_2dh+(1-\lambda_2)cl,\\
 ee'&=M-N,&e'&=Q,\\
 aa'&=eF_1-M,&a'&=(\lambda_1-1)dj-\lambda_1bc,\\
 bb'&=eF_3-\lambda_3M,&b'&=(1-\lambda_3)hk-ac,\\
 cc'&=eF_2-\lambda_2M,&c'&=(1-\lambda_2)xl-ab,\\
 dd'&=\lambda_1N+eF_1,&d'&=xh+(\lambda_1-1)aj,\\
 hh'&=N+eF_3,&h'&=\lambda_3xd+(1-\lambda_3)bk.
\end{aligned}
\end{equation}
We use the frozen order $(F_1,F_2,F_3)$.

\begin{proposition}\label{P:II-product-D4-local}
The seed $(x,e,a,b,c,d,h;F_1,F_2,F_3)$, pointed at $e$, has reduced anticanonical frozen divisor and initial
upper bound $R_{3,3}$.
\end{proposition}
\begin{proof}
The seven mutable sections are pairwise nonassociated Pl\"ucker primes. Their partners are regular by
\eqref{eq:II-product-D4-exchanges}. To check coprimality, use the pivot chart $e=p_{456}\ne0$. Its nine
one-column replacement coordinates $x,a,k,b,d,l,c,h,j$ are algebraically independent over $\kk[e^{\pm1}]$.
The partner of each of the six mutable coordinates other than $e$ is a nonzero polynomial in the other coordinates. The coordinate it replaces therefore cannot divide it, either in the pivot chart or in $R$. For the exceptional direction, take a matrix with columns $(v_1,v_2,v_2,v_1,v_3,v_3)$, where $v_1,v_2,v_3$ are the standard basis of $\kk^3$. Here $p_{456}=p_{156}=0$, $p_{126}=1$, and $p_{345}=-1$. Thus $Q=-1$ where $e=0$, so $e$ does not divide $Q$.

The remaining three coordinates on this chart are given by
\[
 j=\frac{eF_1-M+\lambda_1N}{(\lambda_1-1)ad},\quad
 l=\frac{eF_2-\lambda_2M+N}{(1-\lambda_2)xc},\quad
 k=\frac{eF_3-\lambda_3M+N}{(1-\lambda_3)bh}.
\]
The tuple therefore generates the function field of the chart, namely $\Frac R$.
The ten entries are independent because this field has transcendence degree ten. Moreover, every denominator
is a scalar times a mutable monomial, so the initial Laurent ring contains every pivot coordinate and
therefore every Pl\"ucker generator.

Each frozen section has degree $H_1+H_2-\sum_{i=1}^4E_i$. We check its irreducibility using the corresponding
bilinear form. Set the four exceptional sections equal to one, take the two barred columns to be the last two
coordinate vectors, and write the ordinary columns as $(1,u_i,v_i)^{\mathsf T}$, with $u_4=v_4=0$. The frozen
forms become
\[
\begin{aligned}
 F_1&=(1-\lambda_1)u_2v_3+\lambda_1u_3v_2-u_1v_3,\\
 F_2&=-\lambda_2u_1v_3+(\lambda_2-1)u_3v_1+u_3v_2,\\
 F_3&=(\lambda_3-1)u_1v_2-\lambda_3u_1v_3+u_3v_2.
\end{aligned}
\]
Their coefficient matrices have rank two for $\lambda_i\ne0$, so each form is irreducible. At the four
centers, their first-order terms are nonzero on the stated open set. Their strict transforms are therefore
prime, with no exceptional factor. Their monomials also distinguish the three forms when $\lambda_i\ne0,1$,
even when the pencil choices are dependent. Their degrees sum to $3H_1+3H_2-3\sum_{i=1}^4E_i=-K_Y$. The
extended matrix has primitive rows, so Proposition~\ref{P:Grassmannian-upper-bound} gives the asserted
equality. Its frozen divisor is reduced because the frozen sections are distinct primes.
\end{proof}

\paragraph{The incidence curve.}\label{SS:II-product-D4-incidence}
The three frozen hypersurfaces also determine the curve to which we restrict line bundles in
Section~\ref{SS:III-periods}. The coordinates
$(u_1:u_2:u_3)$, $(v_1:v_2:v_3)$ of the preceding proof give the chosen projective frames in the two
factors. The common zero locus of the frozen forms contains the two lines
\[ \ell_1=\{u_3=0,\ (v_1:v_2:v_3)=(1:0:0)\},\qquad \ell_2=\{(u_1:u_2:u_3)=(0:1:0),\ v_3=0\}. \]
They have bidegrees $(1,0)$ and $(0,1)$ and meet at
$((0:1:0),(1:0:0))$. The residual component has bidegree $(2,2)$. To see it explicitly, set
$t=u_3/u_1$ and $\Delta(t)=t+\lambda_3-1$. Solving the three bilinear equations gives
\[
\begin{aligned}
(u_1:u_2:u_3)&=((1-\lambda_1)\Delta:\Delta-\lambda_1\lambda_3t:(1-\lambda_1)t\Delta),\\
(v_1:v_2:v_3)&=((\lambda_2-\lambda_3)t+\lambda_2(\lambda_3-1):\lambda_3(\lambda_2-1)t:(\lambda_2-1)t\Delta).
\end{aligned}
\]
After homogenizing in $t$, each triple is a basis of the quadratic forms in two variables under the existing
assumptions $\lambda_i\ne0,1$. Thus each projection embeds this
component as a smooth conic. For $u_1u_3\ne0$ the third equation
gives $\Delta v_2=\lambda_3v_3$, so $\Delta=0$ would force
$v_3=v_2=v_1=0$. With $\Delta\ne0$ substitution gives precisely
the displayed parametrization. For $u_1=0$, $u_3\ne0$, we obtain
$P_3$ at $t=\infty$. For $u_3=0$ the equations reduce to
$v_3=u_1v_2=0$. This gives $\ell_1\cup\ell_2$ and exhausts the
reduced intersection.

The residual component meets $\ell_1$ at $t=0$ and $\ell_2$ at $t=1-\lambda_3$, away from
$\ell_1\cap\ell_2$. At either point the line is constant in one factor, and the residual
component projects immersively to both conics. The branches have distinct tangents, so the
three components form a nodal cycle of arithmetic genus one.
The marked points $P_1,P_2$ lie on $\ell_1,\ell_2$, respectively,
and $P_3,P_4,P_5$ lie on the residual component. For a general
configuration, all five are smooth points of the cycle.
Its strict transform on $X$ is the incidence curve $\Gamma$. On its $(2,2)$-component, $P_3$ has
parameter $t=\infty$ and $P_4$ has parameter $t=1$. The coordinate
$z=t/(t+\lambda_3-1)$ sends the two nodes to $0,\infty$ and gives $z_3=1$, $z_4=1/\lambda_3$, as
used in Section~\ref{SS:III-periods}.

\paragraph{The distinguished pencil on the product.}
On $V=\Bl_{P_1,P_2,P_3}(\PP^2\times\PP^2)$ the common mutable
sections have order zero at $P_4,P_5$, and the three frozen
sections have order one. The distinguished pencil has ratio
\[
 \frac{M}{N}=\frac{u_1v_3}{u_3v_2}
\]
in the chosen frames. Its value at $P_4$ is $1$ and its
differential is nonzero on the coordinate torus. Thus the members
through $P_4$ and a general $P_5$ are distinct and vanish simply
at their respective centers. Lemma~\ref{L:transfer-pointed}
gives $\Ub(\Sigma_{3,2,3})=\Cox(X)$.
After pullback from $Y_4$, the three frozen sections on $X$ are $F_i/e_5$.

\subsection{Six points in \texorpdfstring{$\PP^3\times\PP^3$}{P3 x P3}}
\label{SS:II-product-E6}
Let $X=\Bl_{P_1,\ldots,P_6}(\PP^3\times\PP^3)$. Taking the Gale transform in each factor gives six pairs
$(r_i,s_i)$ on $\PP^1\times\PP^1$. We divide the labels into two triples. Each triple determines a
projectivity from the first Gale line to the second, and the intersections of their graphs provide coordinates
on both lines. In these coordinates we recover the original marked points and construct the required sections.

\paragraph{The two projectivities and the marked points.} Use the partition
\[ I=\{1,5,6\},\qquad J=\{2,3,4\}. \]
For $K=I,J$, let $h_K$ be the unique projectivity taking $r_i$ to $s_i$ for $i\in K$. Their
graphs meet over the fixed points of $h_I^{-1}h_J$. On the open set where these points are distinct, order
them and choose a source coordinate sending them to $0,\infty$. Use $h_I$ to give the target
line the same coordinate. In these coordinates $h_J(t)=\kappa t$. Rescale both coordinates
so that $t_1=1$. Then
\[ s_i=t_i\ (i\in I),\qquad s_j=\kappa t_j\ (j\in J),\qquad \kappa\ne0,1. \]
Set
\[
G=\frac{t_1t_5t_6}{t_2t_3t_4},\qquad H=G/\kappa,\qquad
 v_G(i)=\begin{cases}(t_i^2,G,t_i,0)^{\mathsf T},&i\in I,\\
 (t_i^2,1,0,t_i)^{\mathsf T},&i\in J.\end{cases}
\]
Define $v_H$ by replacing $G$ with $H$. Both four-row matrices have rank four. Indeed, a linear form
vanishing on the three $I$-columns gives a quadratic in $t$ with three distinct roots. Its first three
coefficients therefore vanish, leaving only the fourth coordinate, which is nonzero on the $J$-columns.

We verify their Gale transforms explicitly. For either triple $K$, write
$w_i^K=\prod_{j\in K\setminus\{i\}}(t_i-t_j)^{-1}$.
The identities
\[ \sum_{i\in K}w_i^K=\sum_{i\in K}t_iw_i^K=0,\qquad \sum_{i\in K}t_i^2w_i^K=1,\qquad \sum_{i\in K}w_i^K/t_i=(\prod_{i\in K}t_i)^{-1} \]
show that $\ker(v_G(1),\ldots,v_G(6))$ is spanned by $(\rho_i)$ and $(\rho_it_i)$, where $\rho_i=w_i^I/t_i$ on
$I$ and $\rho_j=-w_j^J/t_j$ on $J$. For $v_H$, set $\widetilde\rho_i=\rho_i$ on $I$ and
$\widetilde\rho_j=-w_j^J/(\kappa t_j)$ on $J$. Its kernel is spanned by $(\widetilde\rho_i)$ and
$(\widetilde\rho_i s_i)$. The kernel columns thus represent $(r_i,s_i)$. By Gale duality the pairs $([v_G(i)],[v_H(i)])$ give the original configuration up to a projectivity in each factor.

Let $V=\Bl_{P_1,\ldots,P_4}(\PP^3\times\PP^3)$ and $Y=Y_5=\Bl_{P_5}V$. We first work in
$R=\Cox(Y)=\CC[\widehat{\Gr}(3,7)]$.
Use $e_i=p_{i67}$, $\epsilon=\prod_{i=1}^5e_i$, and $L=H_1+H_2-\sum_{i=1}^5E_i$. The pullback coordinate
sections in the two factors are
\[
X_i=p_{i57}\prod_{\substack{j\leq4\\j\ne i}}e_j,\qquad
 Y_i=p_{i56}\prod_{\substack{j\leq4\\j\ne i}}e_j\quad(i\leq4).
\]
In the following matrix products, $X$ and $Y$ denote the columns of sections $(X_i)_{i=1}^4$ and
$(Y_i)_{i=1}^4$. Let $D_G=(v_G(1),\ldots,v_G(4))$ and define
\[ T_G=D_G\diag(D_G^{-1}v_G(5)),\qquad \xi=T_GX,\qquad \eta=T_HY. \]
Here $D_H$ and $T_H$ are given by the same formulas with $H$ in place of $G$. Both frame matrices are
invertible on our open set. The entries of $\xi,\eta$, indexed by $0,1,2,3$, are coordinate sections on the
blow-up. The quantities $t_i,G,H,\kappa$ are scalars.

\paragraph{Bilinear forms and their strict transforms.}
Let $t$ vary in each of the two formulas for $([v_G(i)],[v_H(i)])$. This gives two smooth rational
curves of bidegree $(2,2)$ in $\PP^3\times\PP^3$, one through the $I$-points and one through the
$J$-points. They meet transversely at the common images of $t=0,\infty$, so their union is a nodal cycle
of arithmetic genus one. Its strict transform is the incidence curve used in Section~\ref{SS:III-periods}.
The following six bilinear forms vanish on both components.
\[
\begin{aligned}
 P_0&=\xi_2\eta_3-\xi_3\eta_2,& R_0&=\xi_2\eta_3-(H/G)\xi_3\eta_2,\\
 Q_1&=\xi_2\eta_0-\xi_0\eta_2,& Q_2&=\xi_3\eta_0-\xi_0\eta_3,\\
 Q_3&=G\xi_2\eta_1-H\xi_1\eta_2,& Q_4&=\xi_3\eta_1-\xi_1\eta_3.
\end{aligned}
\]
Each form vanishes at all six marked points. Dividing by the exceptional product on $Y$ gives
\[ P=P_0/\epsilon,\qquad R_*=R_0/\epsilon,\qquad q_i=Q_i/\epsilon \]
as regular Cox sections. We use $R_*$ to distinguish this section from the ring $R$. There is also a direct
check in the Pl\"ucker ring. In frame coordinates, a bilinear form through the diagonal coordinate points has
zero diagonal coefficients. Vanishing at the diagonal unit point makes the remaining coefficients sum to zero.
After division by $e_1\cdots e_4$, its terms are scalar multiples of
\[ p_{i57}p_{j56}\prod_{\substack{1\leq k\leq4\\k\notin\{i,j\}}}e_k\quad(1\leq i\ne j\leq4). \]
These terms agree modulo $e_5$ by the short Pl\"ucker relations. Their coefficient sum is zero, so the
remaining division by $e_5$ is exact.

Write $\alpha=t_1,\ \beta=t_2,\ \gamma=t_3,\ \delta=t_4$. We choose four combinations with higher order at
one marked point. The forms $Q_2+\alpha P_0$ and $R_0+(\alpha/G)Q_4$ vanish to order two at $P_1$,
while $P_0-Q_1/\gamma$ and $Q_3-(G/\gamma)R_0$ vanish to order two at $P_3$. Their strict transforms
give the sections $a,b,c,d$ below. The hyperplanes $\eta_3=0$ and $\eta_2=0$ contain the marked points
indexed by $I$ and $J$, respectively. Their strict transforms give $z,w$.

We define the frozen numerators by
\[
\Phi_A=\det\begin{pmatrix}Q_2&GP_0\\R_0&Q_4\end{pmatrix},\qquad
 \Phi_B=\det\begin{pmatrix}Q_1&GP_0\\R_0&Q_3\end{pmatrix}.
\]
Each determinant eliminates the parameter from the two linear interpolation equations on one component.
The resulting form has higher order along that component, which accounts for the additional exceptional
factors in its strict transform.

Dividing by the exceptional sections at the higher-multiplicity points gives the following sections. We prove
the exact orders below.
\begin{equation}\label{eq:II-E6-sections}
\begin{aligned}
 a&=(q_2+\alpha P)/e_1,& b&=(R_*+(\alpha/G)q_4)/e_1,\\
 c&=(P-q_1/\gamma)/e_3,& d&=(q_3-(G/\gamma)R_*)/e_3,\\
 z&=\eta_3/(e_1e_5),& w&=\eta_2/(e_2e_3e_4),\\
 T&=(Pd-(G/\delta)cR_*)/e_4,\\
 f_A&=(q_2q_4-GPR_*)/(e_1e_5),&
 f_B&=(q_1q_3-GPR_*)/(e_2e_3e_4).
\end{aligned}
\end{equation}
The pointed tuple is
\begin{equation}\label{eq:II-E6-tuple}
 (c,a,e_2,e_5,P,z,d,b,T,R_*,w;f_A,f_B).
\end{equation}
The distinguished variable is $e_5$, and $f_A,f_B$ are frozen.

\paragraph{Orders and primality.}
For a parameter $t$, define
\[ A_t=Q_2+tP_0,\quad B_t=R_0+(t/G)Q_4,\quad C_t=P_0-Q_1/t,\quad D_t=Q_3-(G/t)R_0, \]
and
\[
T^A_{s,t}=tP_0B_s+R_0A_s,\qquad T^B_{s,t}=P_0Q_3-G(s^{-1}+t^{-1})P_0R_0+\frac G{st}R_0Q_1.
\]
Both expressions are symmetric in $s,t$. We compute their orders at a smooth point of either component,
writing $d$ for the first-order term there. At a point of the first component, represented by
$(t^2,G,t,0)\times(t^2,H,t,0)$, the six bilinear forms have exact order one and
\[ dQ_2=-t\,dP_0,\qquad dQ_4=-(G/t)dR_0. \]
At a point of the second component $(t^2,1,0,t)\times(t^2,1,0,t)$, one has
\[ dQ_1=t\,dP_0,\qquad dQ_3=(G/t)dR_0. \]
The first-order terms cancel in $A_t,B_t$ at the selected point of the first component, and in $C_t,D_t$
at the selected point of the second. Each is a nonzero bilinear form, so its order there is exactly two.

We next compute the orders of the expressions quadratic in these bilinear forms. For $s\ne t$, the form
$T^B_{s,t}$ has order three at the two selected points of the second component and order two at its other
general points. Indeed, its quadratic term at parameter $z$ is
\[ \frac{G(z-s)(z-t)}{zst}\,dP_0\,dR_0. \]
On the first component, the corresponding term for $T^A_{s,t}$ is $-(z-s)(z-t)dP_0dR_0/z$. Thus the order
rises to at least three at either selected point. The derivatives
\[ \partial_{\xi_0}T^B_{s,t}=-\frac G{st}R_0\eta_2,\qquad \partial_{\xi_0}T^A_{s,t}=-R_0\eta_3 \]
have exact order two at the corresponding selected points, so the cubic orders are exact. On the other
component the same derivative has order one, proving that the form has order two there.

Finally, the first-order identities above make the quadratic term of $\Phi_A$ vanish on the first
component and that of $\Phi_B$ vanish on the second. The derivatives
$\partial_{\xi_0}\Phi_A=-\eta_3Q_4$ and $\partial_{\xi_0}\Phi_B=-\eta_2Q_3$ have order two on the
respective components and order one on the other component. Thus the exact orders of $\Phi_A$ are
$(3,2)$, and those of $\Phi_B$ are $(2,3)$. All these calculations take place in projective charts
where $\xi_1,\eta_1$ are fixed and nonzero.

These orders justify all the exceptional divisions in~\eqref{eq:II-E6-sections}. To prove primality, first
note that $P_0,R_0,A_t,B_t,C_t,D_t$ are bilinear forms of rank two and hence irreducible. The sections
$z,w$ come from hyperplanes.

We treat $T^B_{s,t}$ and the frozen numerators by viewing them as polynomials in $\xi_0$. The polynomial
$T^B_{s,t}$ is linear, with coefficient $-GR_0\eta_2/(st)$. Modulo $R_0$, its constant term is
$P_0Q_3\ne0$, and setting $\eta_2=0$ gives
\[ G\xi_2^2\eta_3\left(\eta_1-(s^{-1}+t^{-1})\eta_3+\frac{\eta_0}{st}\right). \]
Thus the leading and constant coefficients are coprime, and Gauss' lemma gives irreducibility.

For $\Phi_A$, the coefficient of $\xi_0$ is $-\eta_3Q_4$, the constant term modulo $Q_4$ is
$-GP_0R_0$, and the restriction at $\eta_3=0$ is $\xi_3^2(\eta_0\eta_1-H\eta_2^2)$. For
$\Phi_B$, the corresponding coefficient is $-\eta_2Q_3$, the constant term modulo $Q_3$ is again
$-GP_0R_0$, and the restriction at $\eta_2=0$ is $G\xi_2^2(\eta_0\eta_1-\eta_3^2)$. In each case the
leading and constant coefficients are coprime, so both frozen numerators are irreducible.

The exact orders ensure that the strict transforms are prime.
The degrees distinguish the entries except within $(a,b),(c,d)$
and $(P,R_*)$. In each pair the defining equations are
nonproportional.

The degree table is
\[
\begin{array}{c|c@{\qquad}c|c}
 a,b&L-E_1&c,d&L-E_3\\
 P,R_*&L&T&2L-E_3-E_4\\
 z&H_2-E_1-E_5&w&H_2-E_2-E_3-E_4\\
 f_A&2L-E_1-E_5&f_B&2L-E_2-E_3-E_4.
\end{array}
\]
In particular, $\deg f_A+\deg f_B=4H_1+4H_2-5\sum E_i=-K_Y$.

\paragraph{The first exchanges.}
Write $u=e_2$, $e=e_5$. The exchange identities are
\begin{equation}\label{eq:II-E6-exchanges}
\begin{aligned}
 cc'&=T-\gamma^{-1}u f_B,& aa'&=GPb+e f_A,\\
 uu'&=Pd-(G/\beta)cR_*,& ee'&=t_5Pb+aR_*,\\
 PP'&=ezT-\frac G{\gamma\delta}uaR_*w,& zz'&=R_*-(H/G)P,\\
 dd'&=T-\delta^{-1}u f_B,& bb'&=aR_*+(\alpha/G)e f_A,\\
 Te_4&=Pd-(G/\delta)cR_*,\\
 R_*R_*'&=(GH/\alpha)uPbw-ezT,& ww'&=R_*-P.
\end{aligned}
\end{equation}
The partners of $a,b$ are $q_4,q_2$, respectively. Those of $c,d$ are $D_\delta/(\epsilon e_4)$ and
$C_\delta/(\epsilon e_4)$. The exceptional partners are
\[ u'=\frac{T^B_{\beta,\gamma}}{\epsilon^2e_2e_3},\qquad e'=\frac{T^A_{\alpha,t_5}}{\epsilon^2e_1e_5}. \]
The partners of $z,w$ are $(G-H)\xi_2/(G e_2e_3e_4)$ and $(G-H)\xi_3/(G e_1e_5)$. For the directions $P,R_*$,
define
\[
\begin{aligned}
 K_P&=\eta_3Q_3+\frac G{\gamma\delta}R_0
       (\eta_0-(\gamma+\delta)\eta_3-\alpha\eta_2),\\
 K_R&=GP_0\left(\frac H\alpha\eta_2-\eta_1+
       \frac{\gamma+\delta}{\gamma\delta}\eta_3\right)
       -\frac G{\gamma\delta}\eta_3Q_1.
\end{aligned}
\]
Then $P'=K_P/(\epsilon e_1e_3e_4)$ and $R_*'=K_R/(\epsilon e_1e_3e_4)$. Their polynomial identities are
\[
\begin{aligned}
 P_0K_P&=\eta_3T^B_{\gamma,\delta}-\frac G{\gamma\delta}\eta_2A_\alpha R_0,\\
 R_0K_R&=\frac{GH}{\alpha}\eta_2P_0B_\alpha-\eta_3T^B_{\gamma,\delta}.
\end{aligned}
\]
They follow by expansion from $\eta_3Q_1-\eta_2Q_2=\eta_0P_0$ and $H\eta_2Q_4-\eta_3Q_3=-G\eta_1R_0$. The
other exchanges follow from
\[
\begin{aligned}
 C_\gamma D_\delta&=T^B_{\gamma,\delta}-\Phi_B/\gamma,&
 D_\gamma C_\delta&=T^B_{\gamma,\delta}-\Phi_B/\delta,\\
 A_\alpha Q_4&=GP_0B_\alpha+\Phi_A,&
 B_\alpha Q_2&=A_\alpha R_0+(\alpha/G)\Phi_A.
\end{aligned}
\]
Since $P_0,R_0$ have exact order one at each center, their identities give orders at least $(2,1,2,2,1)$ for
$K_P,K_R$. These are the multiplicities required by the denominators of $P',R_*'$. Moreover,
\[ \partial_{\xi_1}K_P=-H\eta_2\eta_3,\qquad \partial_{\xi_0}K_R=\frac G{\gamma\delta}\eta_2\eta_3 \]
exclude $P_0\mid K_P$ and $R_0\mid K_R$. Indeed, $P_0$ is independent of $\xi_1$ and $R_0$
of $\xi_0$, so either prime would also divide the corresponding derivative. Neither prime divides
$\eta_2\eta_3$.

The exact cubic orders similarly exclude $u\mid u'$ and $e\mid e'$. In the $T$-direction the
partner is the exceptional prime $e_4$. In the remaining directions the bilinear forms or hyperplanes are
nonproportional. Thus each first partner is regular and coprime to the section it replaces.

In \eqref{eq:II-E6-exchanges}, the monomial from the positive part of the matrix row comes second in the $c,e,b,T,w$ directions and first in the others. The scalar pairs, with the coefficient of the positive part first, are
\[
\begin{gathered}
(-\gamma^{-1},1),\ (G,1),\ (1,-G/\beta),\ (1,t_5),\
(1,-G/(\gamma\delta)),\ (1,-H/G),\\
(1,-\delta^{-1}),\ (\alpha/G,1),\ (-G/\delta,1),\
(GH/\alpha,-1),\ (-1,1).
\end{gathered}
\]

\paragraph{Recovering the coordinate sections.}
The exchanges first give
\[ q_2=\frac{aR_*+(\alpha/G)e f_A}{b},\qquad q_4=\frac{GPb+e f_A}{a}, \]
\[ e_1=\frac{q_2+\alpha P}{a},\qquad e_4=\frac{Pd-(G/\delta)cR_*}{T},\qquad e_3=\frac{\gamma Pd-GcR_*-u e_4f_B}{\gamma cd}. \]
These formulas determine $q_1=\gamma(P-e_3c)$, $q_3=e_3d+(G/\gamma)R_*$, all five exceptional sections, and
\[ \eta_3=ze_1e_5,\qquad \eta_2=we_2e_3e_4. \]
The product $\epsilon=\prod_{i=1}^5e_i$ is now known, so we also recover the ambient forms
$P_0=\epsilon P$, $R_0=\epsilon R_*$, and $Q_i=\epsilon q_i$.
Writing $\theta=H/G$, we obtain from the two mixed minors
\[ \xi_2\eta_3=\frac{R_0-\theta P_0}{1-\theta},\qquad \xi_3\eta_2=\frac{R_0-P_0}{1-\theta}. \]
Since $\eta_2,\eta_3$ are already known, these identities give $\xi_2,\xi_3$. We then recover the remaining
coordinates from
\[
\begin{aligned}
 \xi_0&=(\xi_3Q_1-\xi_2Q_2)/P_0,&
 \eta_0&=(\eta_3Q_1-\eta_2Q_2)/P_0,\\
 \xi_1&=(\xi_3Q_3-G\xi_2Q_4)/(GR_0),&
 \eta_1&=(\eta_3Q_3-H\eta_2Q_4)/(GR_0).
\end{aligned}
\]
Inverting the frame matrices gives $X_i,Y_i$. Division by the known exceptional products gives
$p_{i57},p_{i56}$. Together with the $e_i$ these are the pivot and all one-column replacements on the
$p_{567}$-chart. Thus the thirteen entries of \eqref{eq:II-E6-tuple} recover every Pl\"ucker coordinate and
generate $\Frac R$, a field of transcendence degree thirteen.

\begin{proposition}\label{T:II-E6-local}
On the nonempty open subset of the marked parameter space specified above, \eqref{eq:II-E6-tuple} is a
homogeneous seed and
\[ \Ub(\Sigma_0)=\CC[\widehat{\Gr}(3,7)]. \]
Its exceptional duplication has initial upper bound $\Cox(X_{3,2,4})$.
\end{proposition}
\begin{proof}
The rational inverse proves field generation. The degree table gives homogeneity and the anticanonical sum of
the frozen degrees. The exchange matrix has skew-symmetric principal part and primitive rows. With the
primality and coprimality proved above, Proposition~\ref{P:Grassmannian-upper-bound} gives the equality on
$Y_5$.

Both labels $5,6$ lie in $I$, and $G,H$ depend on them only
through $t_5t_6$. At both centers the common sections
$a,b,c,d,P,R_*,z$ have order one, $e_2,w$ have order zero,
$T,f_B$ have order two, and $f_A$ has order three. The
distinguished monomials have order two. Their combination
$aR_*+t_jPb$ on the base is represented by $T^A_{\alpha,t_j}$
and has order three at $P_j$, for $j=5,6$. The coefficient pairs
$(1,t_5),(1,t_6)$ are nonproportional. The equality on $X$
follows from Lemma~\ref{L:transfer-pointed}.
\end{proof}

\subsection{Seven points in \texorpdfstring{$\PP^4\times\PP^4$}{P4 x P4}}
\label{SS:II-product-E8}
Let $X=\Bl_{P_1,\ldots,P_7}(\PP^4\times\PP^4)$. Its seed has sixteen mutable variables and one frozen
variable. To construct the frozen divisor, we parametrize a quintic in each factor with the same parameter at
corresponding marked points. A general triple of parameters spans a plane in each factor. The closure of the
union of the products of these paired planes is the \emph{common-trisecant hypersurface}.

At a general point of this hypersurface, a cubic has the three supporting parameters as its roots.
It vanishes at a marked parameter exactly when that parameter belongs to the triple. The seed sections
are strict transforms of the polynomial forms for these evaluations.

\paragraph{The curves through the seven points.}
The two Gale transforms give seven paired points $q_i\in\PP^1\times\PP^1$. Choose a nodal
$(2,2)$-curve $C$ through them and order its branches as in Lemma~\ref{L:II-nodal-cover}. Send the two
preimages of the node to $0,\infty$ on the normalization. The $j$th projection pulls back $\cO(1)$ to
a degree-two line bundle on $C$. A quadratic $b_0+b_1z+b_2z^2$ on the normalization descends precisely
when its values at $0,\infty$ satisfy $b_0=\delta_jb_2$, where $\delta_j\ne0$ is the gluing scalar.
Choosing the basis $z,z^2+\delta_j$ gives the two projections
\[ ([z:z^2+\delta_1],[z:z^2+\delta_2]),\qquad \delta_1\delta_2(\delta_1-\delta_2)\ne0. \]
If $\delta_1=\delta_2$, the two maps agree up to projectivity and their paired image lies on a
$(1,1)$-curve. For distinct nonzero $\delta_j$, two distinct nonzero parameters with the same paired
image would have product $\delta_j$ for both $j$, which is impossible. In the affine target coordinates
$z/(z^2+\delta_j)$, the two branch slopes are $\delta_1/\delta_2$ and $1$. The image therefore has
the required node.

Let $\zeta_1,\ldots,\zeta_7$ be the distinct nonzero marked parameters. We now apply Goppa duality to
recover the curves in the original factors. The polynomial $\prod_i(z-\zeta_i)$ has constant
coefficient $-\prod_i\zeta_i$ and leading coefficient $1$, so the gluing scalar of
$\cO_C(\sum_iq_i)$ is $-\prod_i\zeta_i$. Dividing by $\delta_j$ gives
$\kappa_j=-\prod_i\zeta_i/\delta_j$, the gluing scalar of the residual degree-five bundle in
Lemma~\ref{L:residual-Gale}. A basis of its sections gives
\[ \gamma_j(z)=[z^4:z^3:z^2:z:z^5+\kappa_j],\qquad j=1,2. \]
For a direct verification of the Gale relation, set $w_i=\prod_{l\ne i}(\zeta_i-\zeta_l)^{-1}$. The two kernel rows have columns
$\frac{w_i}{\zeta_i}(\zeta_i,\zeta_i^2+\delta_j)^{\mathsf T}$.
Lagrange interpolation gives
\[ \sum_iw_i\zeta_i^l=0\quad(0\leq l\leq5),\qquad \sum_iw_i\zeta_i^6=1,\qquad \sum_i\frac{w_i}{\zeta_i}=\frac1{\prod_i\zeta_i}. \]
The last kernel equation is $1+\kappa_j\delta_j/\prod_i\zeta_i=0$. A linear relation among the five rows would give a polynomial of degree at most five vanishing at all seven $\zeta_i$, hence the zero polynomial. The two kernel rows therefore give the full Gale kernel and recover the original configuration in each factor.

\paragraph{Coordinate sections on the blow-up at six points.}
Let $V=\Bl_{P_1,\ldots,P_5}(\PP^4\times\PP^4)$, $Y=Y_6=\Bl_{P_6}V$, and $Y_7=\Bl_{P_7}V$. The pointed seed on
$Y$ will have fifteen mutable entries and one frozen entry. We construct it in
$R=\Cox(Y)=\CC[\widehat{\Gr}(3,8)]$.
Write $e_i=p_{i78}$. For $1\leq i\leq5$, the pullback coordinate sections of degrees $H_1,H_2$ are
\[
X_i=p_{i68}\prod_{\substack{l\leq5\\l\ne i}}e_l,\qquad
 Y_i=p_{i67}\prod_{\substack{l\leq5\\l\ne i}}e_l.
\]
If $D_j=(\gamma_j(\zeta_1),\ldots,\gamma_j(\zeta_5))$, the frame matrix is
$T_j=D_j\diag(D_j^{-1}\gamma_j(\zeta_6))$.
For the columns $X=(X_i)_{i=1}^5$, $Y=(Y_i)_{i=1}^5$ of coordinate sections, these frame changes give
\[ (a,b,c,d,h)^{\mathsf T}=T_1X,\qquad (r,t,s,u,v)^{\mathsf T}=T_2Y. \]
The letters $s,t$ in these tuples are coordinate sections. The $\zeta_i$ are the fixed parameters of the
marked points.

\paragraph{Pairs of trisecant planes.}
For a variable point of the product, we ask when each of its projections belongs to the plane spanned by the
same three parameters on the respective quintic. Eliminating the unordered triple gives the ambient equation
$F$.

Write $k=\kappa_1/\kappa_2$ and define
\[
\begin{aligned}
Q&=rs-t^2,&R_1&=tu-s^2,&S&=ru-st,&J&=ct-bs,\\
Q^\vee&=ac-b^2,&R^\vee&=bd-c^2,&S^\vee&=ad-bc.
\end{aligned}
\]
Define the mixed forms
\[
\begin{aligned}
A&=bR_1-cS+dQ,&B&=-aR_1+bS-cQ,\\
A^\vee&=tR^\vee-sS^\vee+uQ^\vee,&
B^\vee&=rR^\vee-tS^\vee+sQ^\vee.
\end{aligned}
\]
To interpret these forms, project each quintic from its node. The resulting twisted cubics have the same
parameter. The unique secant through a general point $(r:t:s:u)$ on the second side meets its cubic at the
roots of $R_1z^2-Sz+Q$. On the first side, those two parameters and one of the branch images span the plane
$A=0$ or $B=0$. Interchanging the factors gives $A^\vee,B^\vee$. Next define
\[
\begin{aligned}
U={}&Jh+a^2s-abt-acr+b^2r
 +\kappa_1(bdu-c^2u+cds-d^2t),\\
T={}&-Jv-ars+at^2-brt+cr^2
 +\kappa_2(-bu^2+csu-ds^2+dtu),
\end{aligned}
\]
and
\[
\begin{aligned}
C&=BA^\vee+kAB^\vee,&C_0&=BA^\vee+AB^\vee,\\
D&=BU+kB^\vee T,&D^*&=(A^\vee T-AU)/\kappa_2.
\end{aligned}
\]
The equation for the incidence of corresponding planes is
\[ F=(DD^*-C^2)/J. \]
Appendix~\ref{A:E8-coefficients} carries out the elimination. In particular, it proves that the quotient by
$J$ is polynomial and that
\begin{equation}\label{II-E8-eq:basic}
AD+\kappa_2BD^*=CT,\qquad DD^*=C^2+JF.
\end{equation}

Lemma~\ref{L:II-E8-incidence} proves that $F$ is absolutely irreducible of bidegree $(5,5)$ and has exact
order seven at a general smooth point of the paired curve. Its strict transform will be the sole frozen
divisor.

\paragraph{Cubics that recover the supporting triple.}

For the cubic construction, use the six mixed minors
\[ n=br-at,\quad \ell_0=cr-as,\quad J=ct-bs,\quad \nu=dt-bu,\quad w=ds-cu,\quad q=dr-au. \]
They satisfy $\ell_0\nu-nw=Jq$. Define
\[ H(z)=Jz^3-\ell_0 z^2+nz,\qquad G(z)=wz^2-\nu z+J, \]
and the two cubics
\begin{equation}\label{II-E8-eq:pq}
\cP(z)=\frac{CH(z)+DG(z)}J,\qquad
\cQ(z)=\frac{D^*H(z)+CG(z)}J.
\end{equation}

Both quotients are polynomial by Appendix~\ref{A:E8-coefficients}. Their constant and leading coefficients
satisfy
\[ [z^3]\cP(z)=\cQ(0)=C,\qquad \cP(0)=D,\qquad [z^3]\cQ(z)=D^*. \]
At a general point of $F=0$, the two cubics are nonzero and proportional. Their common roots
are the three parameters supporting the two planes, so evaluation detects whether a marked parameter
belongs to the triple. The polynomial coefficients define these sections on the whole product.

For two parameters $x,y$, define
\begin{equation}\label{II-E8-eq:L}
\begin{split}
L(x,y)={}&(b-(x+y)c+xy d)(r-(x+y)t+xy s)\\
 &-(a-(x+y)b+xy c)(t-(x+y)s+xy u).
\end{split}
\end{equation}
We also use the symmetric polynomial
\[ K(x,y)=\cP(x)\cQ(y)-yFL(x,y) =\frac{x\cP(x)\cQ(y)-y\cP(y)\cQ(x)}{x-y}. \]

The defining identity is
\[ \cP(x)\cQ(y)-\cP(y)\cQ(x)=(y-x)F L(x,y). \]
Geometrically, $L$ comes from projecting both quintics from the points with parameters $x,y$.
Appendix~\ref{A:E8-coefficients} explains this interpretation and proves the identity.

\paragraph{Evaluation at the marked points.}
We apply the determinant construction of Appendix~\ref{SS:evaluation-determinants} with $P=\cP$, $Q=\cQ$, and
the kernels $L,K$ above. An index $i$ in an evaluation subscript denotes the parameter $\zeta_i$. For example,
\[ \cP_i=\cP(\zeta_i),\quad\cQ_i=\cQ(\zeta_i),\quad\cE_{ij}=L(\zeta_i,\zeta_j),\quad\cG_{ij}=K(\zeta_i,\zeta_j). \]
For four indices, $\cE_I$ is the determinant of a $2\times2$ matrix of $L$-values divided by two scalar
Vandermonde factors. For $\cG_I$ we use $K$ in place of $L$ and divide by the same Vandermonde factors and by
$F$. For three or five indices, adjoin a $\cP$-column to the $L$-matrix or a $\cQ$-column to the
matrix whose $(x,y)$-entry is $xL(x,y)$. All matrices have size at most three.
Proposition~\ref{P:evaluation-identities} proves polynomiality
and the exchange identities for lists of arbitrary length.
For our cubics the sequence terminates at six parameters, where
the $\cE$-determinant becomes the determinant $C_0$ of the
$3\times3$ B\'ezout matrix. This gives the last two exchanges
in Appendix~\ref{A:E8-identities}.

The seed uses the successive marked lists $(\zeta_1,\ldots,\zeta_j)$, $1\leq j\leq5$, abbreviated by $1\cdots
j$ in subscripts. Evaluation at $\zeta_6$ gives the distinguished exceptional exchange.

\paragraph{The pointed seed and its first exchanges.}\label{II-E8-sec:seed}
Writing $\epsilon=e_1\cdots e_6$, we obtain, for example, the strict transforms
\[ A^{\mathrm{st}}=A/\epsilon^2,\qquad \cP_{12345}^{\mathrm{st}}=\cP_{12345}/(\epsilon^6e_1e_2e_3e_4e_5),\qquad f=F/\epsilon^7. \]
The Cox degrees below specify the exceptional factors of every strict transform. We write
$E_{\mathrm{tot}}=E_1+\cdots+E_6$ and $E_I=\sum_{i\in I}E_i$ for divisor classes, and $\cE_I$ for the
evaluation section. Appendix~\ref{A:E8-regularity} proves the multiplicity assertions.
\[
\begin{array}{c|c}
\text{section}&\text{Cox degree}\\ \hline
A^{\mathrm{st}},B^{\mathrm{st}}&H_1+2H_2-2E_{\mathrm{tot}}\\
C^{\mathrm{st}},C_0^{\mathrm{st}}&3H_1+3H_2-4E_{\mathrm{tot}}\\
\cE_I^{\mathrm{st}}\ (|I|=2r)&r(H_1+H_2)-rE_{\mathrm{tot}}-E_I\\
\cG_I^{\mathrm{st}}\ (|I|=2r)&(r+5)(H_1+H_2)-(r+7)E_{\mathrm{tot}}-E_I\\
\cP_I^{\mathrm{st}},\cQ_I^{\mathrm{st}}\ (|I|=2r+1)&(r+3)(H_1+H_2)-(r+4)E_{\mathrm{tot}}-E_I\\
f&5H_1+5H_2-7E_{\mathrm{tot}}.
\end{array}
\]
We use $r=1,2$ for the even families and $r=0,1,2$ for the odd ones. In particular,
\[ \deg\cG_I^{\mathrm{st}}-\deg\cE_I^{\mathrm{st}}=\deg f=-K_Y. \]
Thus the two $\cG$-entries differ from their paired $\cE$-entries by the frozen degree in the doubled
presentation.

With $e_6$ distinguished, we order the sections as follows.
\begin{equation}\label{eq:II-E8-tuple}
\begin{gathered}
(B^{\mathrm{st}},e_6,C^{\mathrm{st}},\cP_{12345}^{\mathrm{st}},
\cG_{1234}^{\mathrm{st}},\cP_{123}^{\mathrm{st}},\cG_{12}^{\mathrm{st}},\cP_1^{\mathrm{st}},\\
 A^{\mathrm{st}},C_0^{\mathrm{st}},\cQ_{12345}^{\mathrm{st}},\cE_{1234}^{\mathrm{st}},
 \cQ_{123}^{\mathrm{st}},\cE_{12}^{\mathrm{st}},\cQ_1^{\mathrm{st}};f).
\end{gathered}
\end{equation}

In this order, write the mutable entries as
\[ (x_1,e,x_3,x_4,x_5,x_6,x_7,x_8, y_1,y_3,y_4,y_5,y_6,y_7,y_8). \]
With $\rho=\zeta_1\cdots\zeta_5$, the following exchanges determine the extended matrix.
\begin{equation}\label{II-E8-eq:exchanges}
\begin{aligned}
x_1x_1'&=\kappa_2x_3-\kappa_1y_3,&
ee'&=x_4+\zeta_6y_4,\\
x_3x_3'&=\rho x_4y_1+\kappa_2x_1y_4,&
y_1y_1'&=y_3-x_3,\\
x_4x_4'&=ex_5y_3+x_3y_4y_5,&
y_3y_3'&=x_1y_4-x_4y_1,\\
x_5x_5'&=x_6y_4-\zeta_4x_4y_6,&
y_4y_4'&=-x_3x_4y_5-\zeta_5ex_5y_3,\\
x_6x_6'&=-\zeta_4x_7y_5-x_5y_7,&
y_5y_5'&=x_6y_4-\zeta_5x_4y_6,\\
x_7x_7'&=x_8y_6-\zeta_2x_6y_8,&
y_6y_6'&=-x_5y_7-\zeta_3x_7y_5,\\
x_8x_8'&=x_7+\zeta_2y_7f,&
y_7y_7'&=x_8y_6-\zeta_3x_6y_8,\\
&&y_8y_8'&=x_7+\zeta_1y_7f.
\end{aligned}
\end{equation}
The partners in the interpolation directions are strict transforms of the following ambient polynomials.
\[
\begin{array}{c|c@{\qquad}c|c}
x_4'&q_{1234}&y_4'&-p_{1234}\\
x_5'&-\cE_{1235}&y_5'&-\cG_{1235}\\
x_6'&\cQ_{124}&y_6'&\cP_{124}\\
x_7'&\cE_{13}&y_7'&\cG_{13}\\
x_8'&\cQ_2&y_8'&\cP_2.
\end{array}
\]
The partners of $x_1,y_1,x_3,y_3,e$ have ambient representatives
\[ (\kappa_2-\kappa_1)A^\vee,\quad (1-k)B^\vee,\quad N_{12345},\quad N^0_{12345},\quad \cP_{12345}+\zeta_6\cQ_{12345}, \]
respectively. Appendix~\ref{A:E8-identities} defines $p_I,q_I,N_I,N_I^0$. The ambient identities follow from
\eqref{II-E8-eq:basic}, \eqref{eq:odd-product}, \eqref{eq:even-product}, \eqref{II-E8-eq:fiveexchanges}, and
\eqref{II-E8-eq:headpartners}. Homogeneity in \eqref{II-E8-eq:exchanges} determines the exceptional powers to
divide out.

\begin{proposition}\label{T:II-E8-local}
On a nonempty open subset of the cover parametrizing the marked nodal curves with ordered branches, the
tuple~\eqref{eq:II-E8-tuple} is a regular Cox seed and
\[ \Ub(\Sigma_0)=\CC[\widehat{\Gr}(3,8)]. \]
Exceptional duplication at $e_6$ gives a seed with initial upper bound $\Cox(X_{3,2,5})$.
\end{proposition}
\begin{proof}
The rational inverse in Appendix~\ref{II-E8-sec:field} recovers both
projective points. Since the degrees of the first eight entries form an
integral Picard basis, this gives the full Cox fraction field.
Appendix~\ref{A:E8-regularity} proves primality of the initial sections,
regularity of the fifteen exchange partners and coprimality in each pair.
In particular, the adjugate identity gives the extra order of vanishing
at the sixth point in the distinguished exchange. The matrix
\eqref{eq:II-E8-matrix} has primitive rows, and the degrees above give
homogeneity and frozen degree $-K_Y$. Proposition~\ref{P:Grassmannian-upper-bound}
now gives the equality on $Y$.

To compare $Y_6$ and $Y_7$, observe that their common sections come from the same polynomials on $V$.
No evaluation set $I\subseteq\{1,\ldots,5\}$ involves $6$ or $7$.
By Appendix~\ref{A:E8-regularity} the orders at both centers are
$r$ for $\cE_I$, $r+7$ for $\cG_I$, and $r+4$ for either odd
family. They are two for $A,B$, four for $C,C_0$, and seven for
$F$. In the distinguished row $h_e=6$. The two numerators are
\[ \cP_{12345}+\zeta_6\cQ_{12345},\qquad \cP_{12345}+\zeta_7\cQ_{12345}. \]
Each has exact order seven at the corresponding point by the
same calculation in Appendix~\ref{A:E8-regularity}. The pairs
are nonproportional since $\zeta_6\ne\zeta_7$, so
Lemma~\ref{L:transfer-pointed} gives the equality on $X$.
\end{proof}

In particular, the frozen section on $X$ is $F/(e_1\cdots e_7)^7$, and its degree is $-K_X$. We denote the
resulting seed by $\Sigma_{X_4^\times}$.

\section{Cox rings and frozen divisors of the finite Mukai family}
\label{SS:II-assembly}

\subsection{The construction theorem}

\begin{theorem}[Cox seeds for the finite family]\label{T:II-finite-construction}
Let $(a,b,c)$ be a representative in~\eqref{eq:finite-list} with $b\geq2$, and write
\[ d=(a-1)(c-1),\qquad m_0=1+b(d-1),\qquad \mu=ac-b(d-1). \]
There is a nonempty open subset of the configuration space such that, for every lift to the finite marked cover of Sections~\ref{S:projective-duplication}--\ref{S:II-products}, the constructions give compatible pointed seeds in $R_{a,c}=\CC[\widehat{\Gr}(a,a+c)]$.
Each pointed seed has $m_0$ mutable entries and $\mu$ frozen entries. Its extended variables are pairwise
nonassociated primes, and every first exchange partner is regular and coprime to the section it replaces. The
rows of its extended exchange matrix are primitive, its frozen divisors form a reduced anticanonical divisor,
and its initial upper bound is $R_{a,c}$.

Exceptional $b$-plication gives a regular Cox seed $\Sigma_{a,b,c}$ with $bd$ mutable entries and $\mu$ frozen
entries, satisfying
\[ \Ub(\Sigma_{a,b,c})=\Cox(X_{a,b,c}). \]
More generally, we may use any choice of $k$ of the remaining centers, where $1\leq k\leq b$. The resulting
seed has $m_0+k-1$ mutable entries, the same $\mu$ frozen entries, and initial upper bound equal to the Cox
ring of the corresponding blow-up at $c+k$ points.
\end{theorem}

\begin{proof}
Each construction verifies the Grassmannian criterion of Proposition~\ref{P:Grassmannian-upper-bound} for the
pointed seed on $Y_s$. Proposition~\ref{T:II-projective-local} covers $(2,2,c)$ in every dimension.
Propositions~\ref{P:II-surface-three}, \ref{P:II-surface-four}, and~\ref{P:II-surface-five} cover $(2,b,3)$
for $b=3,4,5$, and Propositions~\ref{P:II-threefold-local} and~\ref{T:II-fourfold-local} cover $(2,3,4)$ and
$(2,3,5)$. For the three products, see Propositions~\ref{P:II-product-D4-local}, \ref{T:II-E6-local},
and~\ref{T:II-E8-local}.

To obtain a common open set valid for every lift, we verify that the covers are integral.
In the seven-point plane construction,
choosing one intersection of the conic with $P_2P_3$ orders the pair. With the frame fixed, first choose
this point on the line. The conics through it and $P_1,P_4$ form a
projective plane. Over its smooth-conic locus, choosing $P_5,P_6,P_7$
on the conic gives an irreducible incidence space.

In the threefold construction, first choose a general point of the Segre quadric, then choose $P_6,P_7$ on
the integral rank-three quadric it represents. On the transverse locus, this irreducible incidence space
orders the two Segre points.

For the two projectivities, the normalized parameters $(t_2,\ldots,t_6,\kappa)$ range over an open subset
of $(\GGm)^6$. Reversing the order of the fixed points inverts all six parameters, giving the ordered
double cover. In the nodal cases, Lemma~\ref{L:II-nodal-cover} supplies integral covers with ordered branches.

Restrict the configuration space so that these incidence maps are finite. Lemma~\ref{L:finite-cover-descent}
then gives a nonempty open subset above which every choice satisfies the required conditions. This argument
does not require distinct choices to give distinct seed lines.

In every case Lemma~\ref{L:transfer-pointed} gives compatible
pointed seeds at all the additional centers. For any nonempty
subset of them, Theorem~\ref{T:exceptional-plication} gives the
Cox ring equality, and
Corollary~\ref{C:plication-boundary} gives the reduced anticanonical frozen divisor. The counts in
\eqref{eq:pointed-counts} give
\[ m_0+\mu=ac+1,\qquad m_0+b-1=bd. \]
For $k$ centers, plication adds $k-1$ mutable entries and keeps the $\mu$ frozen entries.
\end{proof}

\subsection{Degenerations of the frozen divisor}\label{SS:boundary-specialization}

The frozen hypersurfaces for $\Bl_8\PP^4$ and $\Bl_7(\PP^4\times\PP^4)$ admit explicit reducible
limits on their intermediate Grassmannian models. Each model is a blow-up at six frame points. We first
describe the reducible curves and their secant hypersurfaces, then smooth the curves while keeping one node.
During the deformation we fix the frame by projective normalization and allow the other marked points to
move on the curve. The frozen equations therefore vary in a fixed anticanonical linear system on the
six-point blow-up.

\paragraph{The projective fourfold.}
Consider a genus-one cycle consisting of a smooth conic and three lines, embedded in $\PP^4$ by a line bundle
of multidegree $(2,1,1,1)$. The divisorial components of its secant locus are a rank-three quadric $Q$ and
three distinct hyperplanes $L_1,L_2,L_3$. The quadric is the join of the conic with the opposite line. The
joins with the two adjacent lines give two of the hyperplanes, and the join of the two lines adjacent to the
conic gives the third. The remaining component pairs have joins of dimension at most two. Thus the reduced
secant equation is $QL_1L_2L_3$.

Choose a six-point frame with three points on the conic and one on each line. At a general point of the conic
or of either adjacent line, three factors vanish simply. On the opposite line the quadric has order two and
the third hyperplane has order one. The product has degree five and order three at each mark, so its strict
transform is anticanonical. To identify the four factors after a seventh blow-up, label the conic marks
$4,5,6$, the two adjacent line marks $1,2$, and the marks on the opposite line $3,7$. The joins of the conic
with its adjacent lines give the hyperplanes through $4,5,6$ and one of $1,2$. The remaining hyperplane passes
through $1,2,3,7$, and the quadric is double along $P_3P_7$. These are precisely the four frozen classes of
Section~\ref{S:projective-duplication}, whose section spaces are one-dimensional by
Lemma~\ref{L:II-projective-orders}.

\paragraph{The product construction.}
Index the standard basis vectors $\mathbf e_i$ cyclically modulo five. We use the following cycle of paired
lines, one line for each $i$.
\[ z\longmapsto \bigl([\mathbf e_i+z\mathbf e_{i+1}], [\mathbf e_i+\rho_i z\mathbf e_{i+1}]\bigr), \qquad \rho_i\ne0. \]
Choose six smooth marked points, two on one component and one on each of the others, forming a frame in each
factor. The reduced equation of its common-trisecant locus is
\[ \prod_{i=1}^5\bigl(x_i y_{i+1}-\rho_i x_{i+1}y_i\bigr). \]
Consider a triple with one point on edge $i$ and one on each of the opposite edges $a=i+2$ and $b=i+3$, and
write $c=i+4$. The bilinear equation on edge $i$ gives the common parameter $x_{i+1}/x_i$. If $t,u$ are the
parameters on edges $a,b$, the two plane conditions in the remaining three coordinates are
\[ x_b=t x_a+u^{-1}x_c,\qquad y_b=\rho_a t y_a+\rho_b^{-1}u^{-1}y_c. \]
This linear system for $t,u^{-1}$ is invertible at a general point of the bilinear divisor, since $x_a
y_c/\rho_b-\rho_a y_a x_c$ is generically nonzero there. Thus this type of triple sweeps out the divisor. A
triple on three consecutive edges or on at most two edges leaves a common vertex coordinate zero in both
factors, so it too satisfies one of the five equations. Each factor is irreducible of rank two, and their
supports are distinct.

At a smooth point of any edge, three factors have nonzero linear initial forms and the other two have nonzero
quadratic initial forms. The product therefore has exact order seven. Its bidegree is $(5,5)$, so its strict
transform is anticanonical on the blow-up at the six paired frame points.

\paragraph{Smoothing the cycles.}
Here is a one-parameter smoothing that keeps one node. Cut the
cycle at that node, obtaining a chain of $r$ rational curves with
a marked point on each end. Start with $\PP^1$ over
$\CC[[\varepsilon]]$ and its disjoint sections $0,\infty$.
Blow up the point where the section $\infty$ meets the special
fiber, then repeat at the successive strict transforms of that
section, for $r-1$ blow-ups in all. The special fiber is the
required reduced chain, with the two sections marking its ends.
All smooth marked points lift to sections.

For each polarization choose a divisor of smooth points with the
prescribed multidegree on the chain. Its line bundle is the given
one on the chain, since a tree of rational curves has trivial
$\Pic^0$. Lift the divisor and identify the fibers at the two end
sections by a unit lifting the original gluing scalar. The
degree-five bundle on the chain has six independent sections and
no $H^1$, by the normalization sequence. Evaluation at the two
ends is onto, since each component has positive degree. Thus by
base change the sections satisfying the gluing condition form a
free module of rank five. They recover the given embedding on
the special cycle and embed the nodal quotient of the generic
$\PP^1$ by the argument after Lemma~\ref{L:residual-Gale}.
In the product case we can vary the two gluing units independently,
so that the generic line bundles are distinct. Finally, the
unique projectivity in each factor restoring the six-point frame
is defined over the base because any five frame vectors
remain independent modulo $\varepsilon$.

Choose an equation for the secant or common-trisecant hypersurface whose coefficients are regular in the
base parameter. Remove their largest common power of that parameter. The resulting primitive equation
has a nonzero specialization at the central point.
A general pair or triple of smooth points on the cycle lifts after base change. The lifted points remain
linearly independent in each relevant projective space, so their spans specialize to the corresponding
secant line or planes. Every hypersurface component described above therefore divides the specialized
equation. Their degrees already sum to five, or their bidegrees to $(5,5)$, so the specialization is their
product up to scalar, with every factor occurring once.

The prescribed vanishing orders at the frame points impose closed linear conditions on the equation, and
the central product has exactly those orders. Dividing out the corresponding exceptional factors therefore
gives the asserted specialization in the anticanonical system of the fixed six-point blow-up.

\part{Weyl geometry and theta bases}\label{part:III}

\section{Coefficient parameters and Jacobian coordinates}\label{S:III-coefficients}

For the seeds of Part~II with $b\geq2$, rescaling the sections changes the exchange coefficient ratios.
Their class in the coefficient quotient gives birational coordinates on the seed parameter
cover. In the eight exceptional constructions, characters of the quotient give the Jacobian coordinates
of line bundles restricted to the chosen nodal curves of arithmetic genus one. We use the coefficient
quotient for the Weyl action
and for specialization in the theta arguments (Sections~\ref{S:III-Weyl}, \ref{S:III-theta},
and~\ref{S:III-cones}).

\subsection{The coefficient quotient}
Let $\widetilde b_i=(b_{ij})_{j=1}^{n_\Sigma}$ be the $i$th row of the extended exchange matrix $\widetilde
B$, for $1\leq i\leq m$. We write the exchange relations as
\[ z_i z_i'=p_i^+z^{[\widetilde b_i]_+}+p_i^-z^{[-\widetilde b_i]_+}, \qquad q_i=p_i^+/p_i^-. \]
The scalar coefficients $p_i^\pm$ are nonzero. Rescaling $z_j$ by $c_j$ replaces $q_i$ by
$q_i\prod_jc_j^{-b_{ij}}$. A common scalar factor in $p_i^+,p_i^-$ rescales $z_i'$. We therefore define the
\emph{coefficient quotient}
\[ Q_\Sigma=(\GGm)^m/\op{im}\rho_{\widetilde B},\qquad \rho_{\widetilde B}(c)_i=\prod_jc_j^{-b_{ij}}, \qquad X^*(Q_\Sigma)=K_\Sigma:=\ker_{\ZZ}\widetilde B^{\mathsf T}. \]
Its characters are precisely the monomials $q^u$, $u\in K_\Sigma$, invariant under rescaling.

On the seed parameter cover of Section~\ref{SS:seed-parameter-covers}
we have
\[ \pi:T_\Sigma\longrightarrow\mathcal M_{a,b,c},\qquad \chi:T_\Sigma\dashrightarrow Q_\Sigma. \]
After shrinking the base, $\pi$ is finite and surjective. Choosing
representatives of the section lines determines the scalar coefficients.
Their class $\chi(t)$ is independent of the representatives.

\begin{lemma}[Rigidity of the marked Cox ring]\label{L:III-Cox-rigidity}
An isomorphism of geometrically marked Mukai Cox rings fixing the hyperplane and exceptional classes
identifies the underlying ordered configurations. On a fixed normalized configuration it acts on each
homogeneous component by the value of a single Picard character in that degree. In particular, two homogeneous
Cox seeds with the same ordered exchange matrix, Picard degrees and coefficient class determine the same
ordered section lines whenever their initial upper bounds are their Cox rings.
\end{lemma}
\begin{proof}
The complete linear system $R_{H_j}$ recovers the $j$-th projective factor, and $e_iR_{H_j-E_i}\subset
R_{H_j}$ recovers the hyperplanes through the projection of the $i$-th marked point. Thus a degree-preserving
Cox isomorphism identifies the ordered configurations by projectivities of their factors. After frame
normalization these projectivities are the identity, so the induced automorphism of the ordinary
function field is the identity as well.

The last assertion of Proposition~\ref{P:Mukai-linear-systems-Cox-lifts},
applied to the identity map, now shows that the automorphism acts by
a single Picard character.

Finally, rescale two seeds of the same coefficient class so that their coefficient ratios agree.
Identifying their extended transcendence bases identifies the initial Laurent rings. Corresponding exchange
partners then differ only by scalars, so the adjacent Laurent rings agree as well. Their intersection is the
Cox ring by hypothesis. The resulting graded isomorphism identifies the ordered section lines.
\end{proof}

\begin{theorem}[Birational coefficient parameters]\label{T:III-coefficient-chart}
For every construction of Part~II with $b\geq2$, the map $\chi:T_\Sigma\dashrightarrow Q_\Sigma$ is birational.
The extended exchange matrix
has rank $d=(a-1)(c-1)$ and saturated row lattice. The sequence
\[ 0\longrightarrow\op{im}\widetilde B^{\mathsf T} \longrightarrow\ZZ^{n_\Sigma}\xrightarrow{\deg}\Pic(X)\longrightarrow0 \]
is exact. In particular,
\[ \dim Q_\Sigma=d(b-1)=\dim\mathcal M_{a,b,c}. \]
The assertions persist along any fixed finite mutation sequence on a suitable common open locus.
\end{theorem}
\begin{proof}
Let $L\subset\ZZ^{n_\Sigma}$ be the lattice generated by the exchange
rows. The degree map is surjective by Proposition~\ref{P:Cox-field-generation}
and vanishes on $L$ by homogeneity. To prove integral exactness, consider
the diagonal rescalings of the extended cluster that preserve all the
coefficient ratios. They form the group
\[
 \Hom(\ZZ^{n_\Sigma}/L,\CC^*).
\]
Each such rescaling multiplies the two terms of any exchange by the
same scalar. Hence it rescales the corresponding exchange partner
and preserves the initial and adjacent Laurent rings. It acts by a
graded automorphism of their intersection, which is $\Cox(X)$ by
Part~II. By Lemma~\ref{L:III-Cox-rigidity} it comes from a Picard
character. Thus every character of $\ZZ^{n_\Sigma}/L$ factors through
$\Pic(X)$. Characters into $\CC^*$ separate points of a finitely
generated abelian group, including its torsion points. This proves
$L=\ker(\deg)$ and in particular saturation. The rank is
$n_\Sigma-\rank\Pic(X)=d$.

Suppose two general points of $T_\Sigma$ have the same coefficient class. Diagonal rescaling identifies their
seed coordinates, and the upper-bound results of Part~II extend this to a graded Cox isomorphism.
Lemma~\ref{L:III-Cox-rigidity} identifies the normalized configurations and then their ordered section lines.
Hence $\chi$ is generically injective.

Since $\pi$ is generically finite and dominant, $\dim T_\Sigma=\dim\mathcal M_{a,b,c}=d(b-1)$. The rank
calculation gives the same dimension for $Q_\Sigma$. Thus $\chi$ is dominant and, by generic injectivity in
characteristic zero, birational.

Mutation preserves the row lattice up to a unimodular change of
coordinates. More explicitly, in the basis of formal variable degrees,
replace the $k$th basis vector by
$-\varepsilon_k+\sum_j[b_{kj}]_+\varepsilon_j$ and keep the others.
In the old basis the new exchange rows are the negative of row $k$
and, for $i\ne k$, row $i$ plus $[-b_{ik}]_+$ times row $k$.
This proves integral exactness throughout the mutation class.

The coefficient quotients are also identified by mutation. Normalize
$p_k^-=1$. Then $q'_k=q_k^{-1}$ and
$q'_i=q_iq_k^{[b_{ik}]_+}$ for $i\ne k$. A different common factor
in $p_k^\pm$ rescales the new variable, and a diagonal rescaling of
the initial cluster induces one on the adjacent cluster. Hence the
monomial map descends to the quotients. Applying it twice multiplies
$q_i$ by $q_k^{b_{ik}}$ for $i\ne k$, a rescaling at $k$. Thus the
induced map is a torus isomorphism. This proves birationality for
every prescribed path.
\end{proof}

The pointed charts also give explicit inverse formulas. For the blow-up of $\PP^n$ at $n+3$ points, the
invariant coordinates are
\[ z_i=\frac{(\tau_r-\tau_{u_i})(\tau_s-\tau_{u_{i-1}})} {(\tau_r-\tau_{u_{i-1}})(\tau_s-\tau_{u_i})},\qquad 2\leq i\leq n. \]
With $\tau_r=\infty,\tau_s=0,\tau_{u_1}=1$, their inverse is
$\tau_{u_i}=(z_2\cdots z_i)^{-1}$. The distinguished exchange at the second additional center
supplies the remaining cross ratio.

For the two conic surface charts we obtain
\[
\begin{array}{c|c|c}
 &\text{coefficient coordinates}&\text{inverse}\\\hline
 S_6&z_1=\beta/(1+\beta),\quad
 z_2=(1+\beta)(1+\gamma)/(\beta\gamma)
 &\beta=z_1/(1-z_1),\quad\gamma=(z_1z_2-1)^{-1}\\[1mm]
 S_7&z_1=\omega,\quad z_2=r/s,\quad z_3=(1-r)/(1-s)
 &s=(1-z_3)/(z_2-z_3),\quad r=z_2s.
\end{array}
\]
Write the two Segre intersection points of the threefold construction as
$([1:u_i],[1:v_i])$, $i=1,2$. Define
\[ \mathsf a=\frac{u_1}{u_2},\qquad \mathsf b=\frac{1+u_2}{1+u_1},\qquad \mathsf c=\frac{v_2}{v_1},\qquad \mathsf d=\frac{(1+u_1)(1+v_1)}{(1+u_2)(1+v_2)}. \]
We recover the pencil parameters from
\[ u_2=\frac{1-\mathsf b}{\mathsf a\mathsf b-1},\quad u_1=\mathsf a u_2,\qquad v_1=\frac{1-\mathsf b\mathsf d}{\mathsf b\mathsf c\mathsf d-1},\quad v_2=\mathsf c v_1. \]
For $X_2^\times$, the pencil parameters $\lambda_1,\lambda_2,\lambda_3$ are the values of coefficient
characters of the pointed seed. In the nodal cases the normalized point parameters and the constants at the nodes are Laurent
monomials in a basis of the character lattice, up to fixed signs. Multiplying a character by $-1$ translates
its value in $\GGm$.

\subsection{Coefficient characters of the exceptional copies}
Write $K_0=\ker_{\ZZ}\widetilde B_0^{\mathsf T}$, and let $K_b$ denote the integral coefficient-character
lattice after $b$-plication. Summing the $b$ coordinates at the exceptional copies gives
\begin{equation}\label{eq:III-coefficient-exact}
 0\longrightarrow\{(v_1,\ldots,v_b)\in\ZZ^b:\sum v_s=0\}
 \longrightarrow K_b\longrightarrow K_0\longrightarrow0.
\end{equation}
Indeed, let $j$ repeat the exceptional coordinate of an extended exponent vector, and let $\sigma$ sum the $b$
exceptional coordinates of a coefficient character. Then $\widetilde B_b^{\mathsf T}=j\widetilde B_0^{\mathsf
T}\sigma$, with $j$ injective. Assigning the pointed exceptional coordinate to one chosen copy splits the
sequence. Consequently
\[ Q_{\Sigma_b}\simeq Q_{\Sigma_0}\times(\GGm)^{b-1},\qquad \chi_s=q_{e_s}/q_{e_1}\quad(s\ne1). \]
Choosing copy $s$ as the reference replaces $\chi_t$ by $\chi_t/\chi_s$ and multiplies the lift of a pointed
character of exceptional exponent $a$ by $\chi_s^a$.

\subsection{Restriction to the incidence curve}\label{SS:III-periods}
For each of the eight exceptional constructions, let $\Gamma\subset X$ be the corresponding nodal curve
of arithmetic genus one from Part~II. In the three surface cases it is the reduced frozen divisor; on
$S_6$ this includes the exceptional component $E_1$. In the higher-dimensional cases it is the strict
transform of the incidence curve; the three-component curve for $X_2^\times$ is described in
Section~\ref{SS:II-product-D4-incidence}. Write $\Gamma_j$ for its irreducible components, all of which have
rational normalizations. Consider the lattice of classes of degree zero on every component,
\[ \Lambda_\Gamma=\ker\bigl(\Pic(X)\longrightarrow\ZZ^{\{\Gamma_j\}}, D\longmapsto(\deg\cO_X(D)|_{\Gamma_j})_j\bigr). \]
Restriction of line bundles gives a homomorphism from $\Lambda_\Gamma$ to the generalized Jacobian
$\Pic^0(\Gamma)$. An orientation identifies $\Pic^0(\Gamma)$ with $\GGm$. We write $\phi_\Gamma$ for
the composite, so $\phi_\Gamma(D)$ is the Jacobian coordinate of $\cO_X(D)|_\Gamma$.

\begin{theorem}[Jacobian coordinates and coefficient characters]\label{T:III-periods}
For the eight exceptional constructions, the component-degree map has rank equal to the number of components.
The table gives the root lattice $\Lambda_\Gamma$ with the negative Dolgachev--Mukai form, its chain of
exceptional differences, and the lattice spanned by the remaining simple roots for the pointed seed.
\[
\begin{array}{c|c|c|c}
 X&\Lambda_\Gamma&\text{exceptional chain}&\text{pointed lattice}\\\hline
 S_6&D_4&A_2&A_1\oplus A_1\\
 S_7&E_6&A_3&A_1\oplus A_2\\
 S_8&E_8&A_4&A_4\\
 X_3^7&E_6&A_2&A_2\oplus A_2\\
 X_4^8&E_8&A_2&A_6\\
 X_2^\times&D_4&A_1&A_1^{\oplus3}\\
 X_3^\times&E_6&A_1&A_4\oplus A_1\\
 X_4^\times&E_8&A_1&A_7.
\end{array}
\]
There is an integral isomorphism $\iota_\Sigma:\Lambda_\Gamma\xrightarrow{\sim}K_\Sigma$ such that, at
each point $t$ of the common construction locus,
\[ \phi_{\Gamma_t}(D)=\chi(t)^{\iota_\Sigma(D)}\qquad(D\in\Lambda_\Gamma). \]
The differences of consecutive exceptional classes form the indicated $A_{b-1}$ chain.
\end{theorem}
\begin{proof}
Write a Picard class as $D=hH+\sum_i u_iE_i$, or as $D=h_1H_1+h_2H_2+\sum_i u_iE_i$ on a product.
Restricting the hyperplane bundles to the parametrized components and recording the component containing
each center gives the following component degrees of $D$ for the reducible curves.
\[
\begin{aligned}
 S_6:\quad &-u_1,\quad h+u_1+u_2,\quad 2h+u_1+u_3+u_4+u_5+u_6,\\
 S_7:\quad &h+u_2+u_3,\quad 2h+u_1+u_4+u_5+u_6+u_7,\\
 X_3^7:\quad &h+u_3+u_4,\quad 3h+u_1+u_2+u_5+u_6+u_7,\\
 X_2^\times:\quad &h_1+u_1,\quad h_2+u_2,\quad 2h_1+2h_2+u_3+u_4+u_5,\\
 X_3^\times:\quad &2h_1+2h_2+u_1+u_5+u_6,\quad 2h_1+2h_2+u_2+u_3+u_4 .
\end{aligned}
\]
The other three curves are irreducible. The degree is $3h+\sum_{i=1}^8u_i$ for $S_8$,
$5h+\sum_{i=1}^8u_i$ for $X_4^8$, and $5h_1+5h_2+\sum_{i=1}^7u_i$ for $X_4^\times$.

To read the ordered bases below, replace each list $(i_1,\ldots,i_s)$ by the successive differences
$E_{i_1}-E_{i_2},\ldots,E_{i_{s-1}}-E_{i_s}$, then append the roots in the next column. The last column
gives the positions of the exceptional chain in this basis, counting from one.
\[
\begin{array}{c|l|l|c}
X&\text{index lists}&\text{remaining roots}&\text{chain positions}\\\hline
S_6&(3,4,5,6)&H-E_2-E_3-E_4&2,3\\
S_7&(2,3),\ (1,4,5,6,7)&H-E_1-E_2-E_4&3,4,5\\
S_8&(1,\ldots,8)&H-E_1-E_2-E_3&4,5,6,7\\
X_3^7&(3,4),\ (1,2,5,6,7)&H-E_1-E_2-E_3-E_5&4,5\\
X_4^8&(1,\ldots,8)&H-\sum_{i=1}^5 E_i&6,7\\
X_2^\times&(3,4,5)&H_1-E_1-E_3-E_4,\ H_2-E_2-E_3-E_4&2\\
X_3^\times&(1,5,6),\ (2,3,4)&H_1-H_2,\ H_2-E_1-E_2-E_3-E_5&2\\
X_4^\times&(1,\ldots,7)&H_1-H_2,\ H_2-\sum_{i=1}^5 E_i&6
\end{array}
\]

First subtract multiples of the roots involving hyperplane classes. Their hyperplane coordinates form a
basis of $\ZZ$ or $\ZZ^2$, so integer multiples suffice. The remaining component equations say that the
exceptional coefficients sum to zero in each group. Consecutive differences form an integral basis of each
such lattice, including the zero lattice for a singleton. This proves that the listed roots form an integral
basis of $\Lambda_\Gamma$. Removing the exceptional chain leaves the pointed simple roots. The pairings
give the Cartan matrices of the types in the theorem, with determinants $4,3,1$ for $D_4,E_6,E_8$.
Changing the additional center distinguished in the pointed construction changes the splitting
in~\eqref{eq:III-coefficient-exact}.

To compute $\phi_\Gamma$, orient the cycle. On the normalization of each component choose a coordinate
that is zero at the incoming branch and infinite at the outgoing branch. For a divisor supported away
from the nodes, multiply the coordinates of its points, each raised to its multiplicity. If the divisor
has multidegree zero, rescaling a component coordinate leaves this product unchanged. The product is
the Jacobian coordinate of its divisor class. For a component parametrized in the opposite direction,
use reciprocal coordinates. Reversing the orientation of the cycle inverts $\phi_\Gamma(D)$.

We compute the periods in the root orders above. On the $S_6$ conic
use $z=t+\beta$. On the twisted cubic for $X_3^7$ use
$z=(X_2/X_1+v_1)/(X_2/X_1+v_2)$ with $([1:u_i],[1:v_i])$
the ordered Segre points. On the $(2,2)$-component for $X_2^\times$
use $z=t/(t+\lambda_3-1)$, where $t=u_3/u_1$. Write $z_i=z(P_i)$.
The resulting periods are
\[
\begin{array}{c|l}
 S_6&\displaystyle
 \frac\beta{1+\beta},\quad\frac{1+\beta}{t_5+\beta},\quad
 \frac{t_5+\beta}{t_6+\beta},\quad\frac{1+\gamma}{\gamma}\\[2mm]
 S_7&\displaystyle
 \frac{r(1-s)}{s(1-r)},\quad-\frac1\omega,\quad
 \frac1{t_5},\quad\frac{t_5}{t_6},\quad\frac{t_6}{t_7},\quad\frac sr\\[2mm]
 X_3^7&\displaystyle
 \mathsf a^{-1},\quad \mathsf c^{-1},\quad(\mathsf b\mathsf d)^{-1},\quad
 \frac{z_5}{z_6},\quad\frac{z_6}{z_7},\quad \mathsf b^{-1}\\[2mm]
 X_2^\times&\displaystyle
 \lambda_3,\quad\frac{1}{\lambda_3z_5},\quad\lambda_1^{-1},\quad\lambda_2\\[2mm]
 X_3^\times&\displaystyle
 \frac{t_1}{t_5},\quad\frac{t_5}{t_6},\quad\frac{t_3}{t_2},\quad
 \frac{t_4}{t_3},\quad\frac GH,\quad\frac{Ht_2t_3}{t_1t_5}.
\end{array}
\]
On the $S_6$ conic the nodes have parameters $-\beta,\infty$, and
$z_3=\beta$, $z_4=1+\beta$. The residual intersection with $P_2P_3$
has coordinate $(1+\beta)(1+\gamma)/\gamma$. On the $S_7$ conic,
$t=V/U$ gives nodes $0,\infty$ and $t_1=-1/\omega$, $t_4=1$.
On $P_2P_3$ use the reciprocal coordinate $U/V$. The line $P_1P_2$
cuts the conic again at $t=s/r$.

For $X_3^7$ the coordinate on the line $P_3P_4$ is $U_1/U_2$.
It has values $1,u_1/u_2$ at $P_3,P_4$. The plane through
$P_1,P_2,P_5$ cuts the line at $U_1/U_2=\sigma_1/\sigma_2=\mathsf b^{-1}$.
On the cubic we have $z_1=v_1/v_2$, $z_2=1$, $z_5=\mathsf b\mathsf d$.
For $X_2^\times$ the parametrization in Section~\ref{SS:II-product-D4-incidence}
gives $z_3=1$, $z_4=1/\lambda_3$. The residual intersections with
$u_2=0$ and $v_1=0$ on the conic have coordinates
$1/(\lambda_1\lambda_3)$ and $\lambda_2/\lambda_3$, respectively.

For the two-component curve on $X_3^\times$, the parametrizations have opposite orientations and give
\[ \phi_\Gamma\left(h_1H_1+h_2H_2+\sum u_iE_i\right) =G^{h_1}H^{h_2} \frac{\prod_{i\in\{1,5,6\}}t_i^{u_i}} {\prod_{i\in\{2,3,4\}}t_i^{u_i}}. \]
In the common Gale normalization of Part~II, $G=t_1t_5t_6/(t_2t_3t_4)$ and $H=G/\kappa$.
The product of the last two entries is $t_6/t_4$. Together with
the ratios within $(t_1,t_5,t_6)$ and $(t_2,t_3,t_4)$, this expresses every $t_i/t_1$ as a Laurent monomial
in the Jacobian coordinates listed above.
Independent changes of parameter on the two components rescale $G$ and $H$.

Take $(m,\eta)=(3,\delta)$ for the nodal cubic on $S_8$ and $(m,\eta)=(5,\kappa)$ for the nodal quintic on
$X_4^8$. In both cases
\[ \phi_\Gamma(hH+\sum u_iE_i)=(-\eta)^h\prod t_i^{u_i}, \qquad mh+\sum u_i=0. \]
For example, on $S_8$ we obtain $\phi_\Gamma(H-E_1-E_2-E_3)=-\delta/(t_1t_2t_3)=(q_xq_y)^{-1}$.
For the nodal curve of $X_4^\times$, write $t_i=\zeta_i$ for the marked parameters of
Section~\ref{SS:II-product-E8}. Then
\[ \phi_\Gamma(h_1H_1+h_2H_2+\sum u_iE_i) =(-\kappa_1)^{h_1}(-\kappa_2)^{h_2}\prod t_i^{u_i}. \]
These identities follow by taking the product of the roots of a hyperplane section on the normalization.
Differences of consecutive exceptional classes give ratios of point coordinates. Once $t_1=1$, the remaining
values of $\phi_\Gamma$ on the simple roots recover the constants at the nodes.

For clarity, the following table writes each period as a character.
Number the ratios $q_i=p_i^+/p_i^-$ in the mutable order of Part~II,
replacing the distinguished entry by the $b$ copies in increasing
order of the centers. Read each row in the simple-root order above.
{\small\setlength{\arraycolsep}{4pt}\renewcommand{\arraystretch}{1.58}
\[
\begin{array}{c|l|l}
 X & \text{Coefficient characters in root order}&\text{Rows}\\ \hline
S_6 & q_2q_4,\,\dfrac{q_5}{q_4},\,\dfrac{q_6}{q_5},\,q_1q_3q_4 & 1,2,4,5 \\[1.8mm]
S_7 & \dfrac{q_3}{q_4},\,\dfrac{1}{q_1q_2q_5},\,\dfrac{q_5}{q_6},\,\dfrac{q_6}{q_7},\,\dfrac{q_7}{q_8},\,\dfrac{1}{q_3q_5} & 1,3,4,5,6,7 \\[1.8mm]
S_8 & \dfrac{q_4}{q_3},\,\dfrac{q_5}{q_4},\,\dfrac{1}{q_5q_6},\,\dfrac{q_6}{q_7},\,\dfrac{q_7}{q_8},\,\dfrac{q_8}{q_9},\,\dfrac{q_9}{q_{10}},\,\dfrac{1}{q_1q_2} & 1,3,4,5,6,7,8,9 \\[1.8mm]
X_3^7 & \dfrac{q_4}{q_3},\,\dfrac{q_8}{q_9},\,q_1q_2q_5q_9,\,\dfrac{q_6}{q_5},\,\dfrac{q_7}{q_6},\,q_3q_5 & 1,3,4,5,6,8 \\[1.8mm]
X_4^8 & \dfrac{q_7}{q_8},\,\dfrac{q_8}{q_9},\,q_6q_9,\,q_2q_3,\,q_1q_{10},\,\dfrac{q_{11}}{q_{10}},\,\dfrac{q_{12}}{q_{11}},\,q_4q_5 & 1,2,4,6,7,8,10,11 \\[1.8mm]
X_2^\times & \dfrac{1}{q_2q_5q_8},\,\dfrac{q_2}{q_3},\,\dfrac{1}{q_2q_4q_7},\,\dfrac{1}{q_1q_2q_6} & 1,2,3,4 \\[1.8mm]
X_3^\times & q_2q_4q_9,\,\dfrac{q_5}{q_4},\,\dfrac{1}{q_1q_3q_8q_{10}},\,q_1q_8,\,q_7q_{12},\,q_3q_4q_6q_{10}q_{11} & 1,2,3,4,5,7 \\[1.8mm]
X_4^\times & \dfrac{1}{q_9q_{16}},\,\dfrac{1}{q_8q_{15}},\,\dfrac{1}{q_7q_{14}},\,\dfrac{1}{q_6q_{13}},\,\dfrac{1}{q_2q_5q_{12}},\,\dfrac{q_2}{q_3},\,\dfrac{1}{q_1q_{10}},\,\dfrac{1}{q_4q_{11}} & 1,2,3,4,6,7,8,9
\end{array}
\]
}%
For example, in the $S_7$ chart $q_1=-\omega$, $q_2=q_5=-1$,
so the second entry is $-1/\omega$. Substitution of the scalar
pairs gives the displayed periods, including their signs.
Let $K$ be the matrix whose columns are the exponent vectors
in one row of the table. Multiplication gives
$\widetilde B^{\mathsf T}K=0$ and the submatrix on the indicated
rows has determinant $\pm1$. Thus the columns span a saturated
sublattice of $K_\Sigma$ of rank $d(b-1)=\rank K_\Sigma$.
Sending each simple root to its column gives $\iota_\Sigma$.
The supplement's \path{shared/verification/verify_period_characters.py} checks
the character identities symbolically and verifies saturation.
\end{proof}

\begin{corollary}[Degrees of the seed covers]\label{C:seed-degrees}
For fixed labels and the choices of Part~II, the degree of
$T_\Sigma\to\mathcal M_{a,b,c}$ is
\[
 \begin{cases}
 24 & \text{for } S_8,\ X_4^8,\ X_4^\times,\\
 2  & \text{for } S_7,\ X_3^7,\ X_3^\times,\\
 1  & \text{in the other cases}.
 \end{cases}
\]
Here we use the representatives in \eqref{eq:finite-list} and the
Grassmannian family, with their markings transported under the outer
symmetry.
\end{corollary}
\begin{proof}
It suffices to recover the auxiliary choices from the ordered section
lines on a general fiber. These lines determine the coefficient class
and hence all the periods of Theorem~\ref{T:III-periods}.

In the first row normalize the first marked parameter to $1$.
The consecutive ratios recover all marked parameters. For $S_8$ the
last period recovers $\delta$. For $X_4^8$ it recovers $\kappa$ and
hence $\delta=\prod_i t_i/\kappa$ on the Gale cubic. For $X_4^\times$
the last two periods recover $\kappa_1,\kappa_2$ and hence both
$\delta_j=-\prod_i t_i/\kappa_j$ on the Gale curve.
The parametrizations of Part~II now determine the nodal member
with the ordered branches $0,\infty$, since the projectivities
matching the marked frames are unique. Lemma~\ref{L:II-nodal-cover}
therefore gives degree $24$ in each case.

For $S_7$ the lines $u,v$ order the two intersections with $P_2P_3$.
For $X_3^7$ the frozen lines order the two quadrics. For $X_3^\times$
the period $G/H=\kappa$ distinguishes the two orderings of the
fixed points, since reversal gives $\kappa^{-1}$ and $\kappa^2\ne1$
generically. These are precisely the double covers used in the proof
of Theorem~\ref{T:II-finite-construction}. In all remaining cases the
section lines are rational in the marked configuration.
\end{proof}
For the family $\Bl_{n+3}\PP^n$, identifying $\tau_r$ with $\tau_s$ on the parameter line gives a nodal
curve. The cross ratios above are the Jacobian coordinates of consecutive differences of marked points
in the sum-zero lattice $A_n$ on the other $n+1$ points.

\subsection{Finite paths and specialization}\label{SS:III-finite-paths}
\begin{proposition}\label{P:III-finite-path-invariance}
The generic seed of every family in Theorem~\ref{T:III-coefficient-chart} is totally coprime. For any
specified finite collection of mutation words, there is a nonempty open subset of the seed parameter space on
which the upper bound at every intermediate seed equals the Cox ring. The original frozen variables are not
inverted.
\end{proposition}
\begin{proof}
At each seed the exceptions to coprimality lie in the finitely many
character level sets~\eqref{eq:exchange-coincidence}. Each is proper
in the coefficient quotient by Lemma~\ref{L:generic-coefficient-augmentation}.
Mutation induces a torus isomorphism on quotients, so the pullbacks
to $Q_\Sigma$ are proper as well. By Theorem~\ref{T:III-coefficient-chart}
the generic point of the parameter cover avoids every one of these
sets. For a finite collection of words, avoiding the sets at all
intermediate seeds imposes only finitely many open conditions.
On this open set the initial upper bound stays unchanged across
each step by \cite[Theorem~1.5]{BFZ} and
Proposition~\ref{P:polynomial-upper-invariance}. The starting
upper bound is the Cox ring by Part~II.
\end{proof}
We apply the proposition to the finite words that realize Weyl transformations and reach exceptional sections.
The passage to all seeds in Theorem~\ref{T:III-Cox-upper} uses integrality.

\section{Returning transformations and Weyl geometry}\label{S:III-Weyl}

\subsection{Mutation words returning the exchange matrix}
A \emph{return} is a mutation word followed by an extended relabeling that restores the ordered extended
exchange matrix. A \emph{signed return} also allows its negative, provided the two scalar coefficients in each
exchange are interchanged.
Each return thus gives a birational self-map $\overline{\mathbf m}$ of $Q_\Sigma$. We test greenness
before the final relabeling, in the initial framing. On the coefficient chart write
$t'=\chi^{-1}(\overline{\mathbf m}(\chi(t)))$. By
Theorem~\ref{T:III-coefficient-chart} the exchange row lattice is a
direct summand of $\ZZ^{n_\Sigma}$. The map $\rho_{\widetilde B}$
therefore splits over its image by an integral monomial map. In
particular, the diagonal rescaling that identifies the terminal
ratios with those of $\Sigma(t')$ can be chosen over $\CC(T_\Sigma)$.
Any two choices differ by an element of $\Hom(\Pic(X),\CC(T_\Sigma)^*)$.

\begin{theorem}[Mukai pullback from a returning word]\label{T:III-geometric-return}
Suppose a return or signed return has Picard degree action $w\in W_{a,b,c}$. On a suitable nonempty open
subset of the seed parameter cover, mutation followed by a diagonal rescaling gives a $w$-graded Cox
isomorphism
\[ \Phi_{\mathbf m,t}:\Cox(X(\pi(t')))\xrightarrow{\sim}\Cox(X(\pi(t))). \]
Its induced map on homogeneous fractions of degree zero is Mukai's pullback $\Psi_{w,\pi(t)}^*$, and
$\pi(t')=\pi(t)\cdot w$.
Two diagonal rescalings differ by a character of $\Pic(X)$ and therefore induce the same map on homogeneous
fractions of degree zero. The Weyl relations hold on ordinary function fields. After transporting the
divisor lattices as in Proposition~\ref{P:Mukai-linear-systems-Cox-lifts}, we can choose the rescalings
to agree with Mukai pullback; with these compatible choices the Weyl relations hold on the Cox rings as well.
Auxiliary section lines on the parameter cover may depend on the lift.
\end{theorem}
\begin{proof}
Restrict to the common domain of $\overline{\mathbf m}$, the diagonal rescaling, and
Proposition~\ref{P:III-finite-path-invariance} for the word and its inverse. The rescaling identifies the
upper bounds of the initial and terminal seeds, giving the required graded Cox isomorphism.

Write $p=\pi(t)$. Transporting the divisor lattices as in
Proposition~\ref{P:Mukai-linear-systems-Cox-lifts}, consider
\[
 (\Psi_{w,p}^*)^{-1}\circ\Phi_{\mathbf m,t}\colon
 \Cox(X(\pi(t')))\longrightarrow\Cox(X(p\cdot w)).
\]
Both pullbacks have degree action $w$, so this isomorphism fixes the
marked hyperplane and exceptional classes. Lemma~\ref{L:III-Cox-rigidity}
gives $\pi(t')=p\cdot w$ and identifies the composite with a Picard
character. The character acts trivially on degree-zero fractions.
Absorbing it into the rescaling gives the stated equality on Cox rings,
including the composition law of Proposition~\ref{P:Mukai-linear-systems-Cox-lifts}.
\end{proof}

\subsection{Elementary returns}
Write $D_j=\deg z_j$. Suppose the exchange rows at $p,q$ are opposite and $b_{pq}=0$. Mutating both variables
and interchanging their positions restores the extended exchange matrix. Define
\[ N_p=\sum_j[b_{pj}]_+D_j, \qquad \alpha=N_p-D_p-D_q. \]
The new degrees at $p,q$ are $D_p+\alpha,D_q+\alpha$, respectively. Reflection in $\alpha$ gives this change
if $(\alpha,\alpha)=-2$, $(D_p,\alpha)=(D_q,\alpha)=1$, and $(D_j,\alpha)=0$ at every other position,
including the frozen ones. We check these conditions on the full degree matrix $\mathsf D$ by
\[ (\alpha,\alpha)=-2,\qquad \mathsf D_{\rm new}=\mathsf D+(\mathsf D G\alpha^{\mathsf T})\alpha, \]
where $G$ is the Picard Gram matrix. For equal exchange rows, interchanging $p$ and $q$ already returns the
matrix. The same reflection identity applies with $\alpha=D_q-D_p$.

Appendix~\ref{A:Weyl-calculations} gives the mutation sequences and Picard roots, including the opposite-pair
returns in the doubled half-spin and product presentations and the returns obtained by conjugating a short
word.

\begin{theorem}[Realization of the Mukai Weyl group]\label{T:III-Weyl-atlas}
In every finite family, returns of the specified seed presentations and geometric relabelings together realize
a simple system of the full Mukai Weyl group on Cox sections. A geometric relabeling transports the sections
with the point or factor marking. Every finite composition is defined by regular sections on its common
domain, and its map on the ordinary function field is the corresponding Mukai pullback. Starting with
the chosen divisor lattice on the final variety, we pull it back along each map in reverse order and
choose the seed rescalings to agree with these pullbacks. The Weyl relations then hold on the function
fields and the Cox rings. Comparisons with Cox rings
defined by independently chosen divisor lattices are unique up to the characteristic torus.
\end{theorem}
\begin{proof}
In the Grassmannian case, order the $M=a+c$ columns as in
Section~\ref{S:Grassmannian-Cox-seeds}, with the $c+1$ unbarred
labels first. Permutations within the two blocks come from point
and factor relabelings, respectively. Put $k=\min(a,c)$.
Lemma~\ref{L:III-Grassmannian-longest} below gives a signed
return acting by $r(v)=k+1-v$ modulo $M$, before its final cyclic
shift. Since $r(1)=k$ and $r(k+1)=M$, conjugating the point
transposition $(1\ \ k+1)$ by $r$ interchanges an unbarred and a
barred column. We can therefore realize the transposition
$(c+1\ \ \bar1)$. The grading of Lemma~\ref{L:integral-Pluecker-grading}
sends $\varepsilon_{c+1}-\varepsilon_{\bar1}$ to
$H_1-\sum_{i=1}^c E_i$. Its pairing with the class of a column
degree $v$ is $v_{\bar1}-v_{c+1}$, so the transposition gives the
missing simple reflection.

In the half-spin family let $N=n+3$.
The labels $N,4$ are consecutive in the ordering $(3,N,4,\ldots,N-1)$, and their interchange fixes
$I_0=\{1,3\}$. By the recursion for $I_j,J_j$ in Section~\ref{SS:II-halfspin-labels}, the corresponding
paired return acts on every seed label by the transposition $(4\,N)$. In the weight coordinates of
Lemma~\ref{L:II-projective-orders} this is reflection in
$\omega_4-\omega_N=H-\sum_{j\notin\{4,N\}}E_j$. The sum has $n+1$ terms, so a point permutation carries
this root to the standard Cremona root. Point permutations also give the reflections in $E_i-E_{i+1}$,
completing the Mukai simple system.

For the exceptional families, the mutation words and relabelings of vertices with equal exchange rows in
Appendix~\ref{A:Weyl-calculations} give reflections of the fixed presentations. For $S_6,S_7$ these words give
the respective Cremona roots, and geometric permutations of the point labels complete the surface Weyl group.
For $S_8$ the opposite pair $x,y$ gives $H-E_1-E_2-E_3$. Relabeling vertices with equal exchange rows
interchanges consecutive $l_i$ or consecutive $e_j$, and the opposite pair $l_3,e_4$ gives $E_3-E_4$. Thus all
eight simple reflections occur in this presentation. On $X_3^7$ the indicated pair acts by reflection in
$H-E_1-E_2-E_3-E_5$ in the marking of Appendix~\ref{A:computation-coordinates}. Transport by $(4\ 5)$ gives
the standard Cremona root. On $X_4^8$ the eight listed returns already give an $E_8$ simple system. In the
doubled product presentations the paired returns give $D_4,E_6,E_8$, respectively. For the first two products
the point and factor relabelings complete the full systems $E_6,E_7$. We verify each reflection on all mutable
and frozen degrees.

Theorem~\ref{T:III-geometric-return} identifies the returning transformations in the non-Grassmannian
families with their geometric pullbacks. Point and factor relabelings pull back the sections and the chosen divisor lattices.
For $b\geq2$, Part~II and the Laurent phenomenon give $\mathcal A\subseteq\Ub=\Cox(X)$, so every variable
in these words is regular. For $b=1$ regularity follows directly from
Scott's presentation. Since the Weyl group is finite, we can choose one
word for every group element, intersect the domains of all these words
and their intermediate comparisons, and apply
Lemma~\ref{L:finite-cover-descent}. Intersecting the Weyl translates
on the base gives a common invariant open set for every lift, as in
Theorem~\ref{T:intro-Weyl}.
\end{proof}

A geometric relabeling may change the chosen frozen boundary and the coefficient fiber. Strict transform
still identifies the complete linear systems and their section rings, so it transports Mori chambers.
A Picard character acts by a scalar in each degree and hence trivially on the Proj of each section ring.

\subsection{Exceptional sections in a fixed cluster algebra}\label{SS:III-exceptional-reachability}
Geometric changes of marking can change the frozen boundary. To identify the full upper
cluster algebra, we must reach the exceptional sections in the mutation class of $\Sigma_X$
with its original frozen variables.

\begin{proposition}\label{P:III-exceptional-reachability}
For each of the eight exceptional constructions, every canonical exceptional section occurs up to scalar in
the mutation class of the fixed seed.
\end{proposition}
\begin{proof}
We start with the exceptional degrees of the initial variables and their first exchange partners. We use each
interchange of equal rows and each paired return that satisfies the reflection identity above. For $X_3^7$ we
also use the conjugated return specified in Appendix~\ref{A:Weyl-calculations}, with root $E_1-E_5$. In the order
$S_8,X_3^7,X_4^8,X_2^\times,X_3^\times,X_4^\times$, closure under the resulting reflections gives
$240,126,2160,72,576,17280$ degrees, respectively. Independent enumeration of each Mukai orbit
gives the same set. Recording
the preceding degree and reflection at each step gives a mutation word for each degree. For $S_6,S_7$ we
conjugate elementary returns of adjacent seeds back to the initial seed, reaching all $27$ and $56$
exceptional degrees, respectively. Appendix~\ref{A:Weyl-calculations} gives the reflections, and the
supplement gives the individual words.

At each step the extended matrix returns to its original ordering. We can therefore apply the next word in
the same specialized seed pattern, using the current scalar coefficients. An interchange of equal rows renames positions
in the reached seed. The degree-mutation rule commutes with linear maps on $\Pic(X)$, so the resulting degree
matrix records the product of the reflections. Each reached variable lies in $\mathcal A\subseteq\Ub=\Cox(X)$
and spans its one-dimensional exceptional section space.
\end{proof}

\begin{proposition}\label{P:III-classical-generation}
For the Grassmannian and projective half-spin families, and for the surfaces with four through seven blown-up
points, $\cA(\Sigma_X)$ equals the Cox ring on the construction locus.
\end{proposition}
\begin{proof}
For the Grassmannian, Scott's theorem identifies the cluster algebra over the polynomial ring in the
frozen coordinates with the Pl\"ucker ring \cite[Theorem~3]{Scott}. In the half-spin family, the paired
mutations of Proposition~\ref{P:II-halfspin-paired} produce every section $p_S$ and keep the four frozen
variables fixed. By
\cite[Theorem~1.2]{CT}, applied to the rational normal curve through the $n+3$ general points, the
exceptional sections generate $\Cox(X)$. Their degrees are those of \eqref{eq:II-halfspin-degrees}. Write
$N=n+3$ and $h=|S|/2$. In the notation
of that theorem, take
\[
 (k,I)=\begin{cases}
 (h,[N]\setminus(S\cup\{N\})),&N\notin S,\ h\geq1,\\
 (h-1,[N]\setminus(S\setminus\{N\})),&N\in S,\ h\geq2.
 \end{cases}
\]
In either case $|I|=n+2-2k$, as required. The remaining labels
$\varnothing$ and $\{i,N\}$ give the $N$ exceptional divisors. Hence
\[ \kk[p_S:S\subseteq[N],\ |S|\text{ even}] =\Cox(X)=\cA(\Sigma_X). \]

The four-point surface is a Grassmannian case and the five-point surface is the first half-spin case.
For six and seven points, every exceptional section occurs up to scalar in the fixed mutation class
(Proposition~\ref{P:III-exceptional-reachability}). These sections generate the Cox rings
\cite[Theorem~3.2]{BP}. Part~II gives
$\cA(\Sigma_X)\subseteq\Ub(\Sigma_X)=\Cox(X)$ in these two cases.
\end{proof}

\subsection{Exceptional sections and normal cluster charts}
\label{SS:III-upper-geometric}
\label{S:III-normalization}

Let
\[ R_X=\Cox(X),\qquad S_X=\CC[s_E:E\in\mathcal E_X]\subseteq R_X, \]
where $s_E$ is a nonzero canonical exceptional section. Each $s_E$ has anticanonical level one.
For the localization argument of Castravet and Tevelev
\cite[Proposition~3.1 and Claim~3.7]{CT}, start on the nonempty invariant
open set $\mathcal M^{\mathrm W}_{a,b,c}$ of Lemma~\ref{L:marked-monoid}.
Let $r=b+c$. For $b\geq2$, let
$\mathcal M^{\mathrm{exc}}_{a,b,c}$ consist of those
$p\in\mathcal M^{\mathrm W}_{a,b,c}$ for which, for every
$w\in W_{a,b,c}$, writing $q=p\cdot w$ and
\[ \beta_q:Y_q=\Bl_{q_1,\ldots,q_{r-1}}Z_{a,c} \longrightarrow Z_{a,c}, \]
we have
\[ \Cox(Y_q)=\CC[s_F:F\in\mathcal E_{Y_q}], \qquad q_r\notin\bigcup_{F\in\mathcal E_{Y_q}}\beta_q(F). \]
Here $F$ denotes the unique effective prime in its exceptional class. Up to the outer symmetry, the blow-ups
$Y_q$ are Grassmannian members, del Pezzo surfaces with at most seven blown-up points, $\Bl_6\PP^3$, or
$\Bl_7\PP^4$. On a nonempty open subset of each corresponding configuration space, their exceptional
sections generate by the Grassmannian presentation, \cite{BP}, or \cite[Theorem~1.2]{CT}, respectively. Over
these loci the last center must avoid only the finitely many proper closed images $\beta_q(F)$. Imposing
this condition for all $w$ gives a nonempty $W_{a,b,c}$-stable open subset $\mathcal
M^{\mathrm{exc}}_{a,b,c}$.
For $b=1$, set
$\mathcal M^{\mathrm{exc}}_{a,1,c}=\mathcal M^{\mathrm W}_{a,1,c}$.

\begin{lemma}\label{L:III-exceptional-finiteness}
For every $p\in\mathcal M^{\mathrm{exc}}_{a,b,c}$, let
$X=X(p)$. Then
\[ S_X[s_E^{-1}]=R_X[s_E^{-1}] \qquad(E\in\mathcal E_X). \]
The extension $S_X\subseteq R_X$ is finite and birational, and
$R_X/S_X$ is finite-dimensional over $\CC$. In particular,
$R_X$ is the integral closure of $S_X$ in their common fraction
field. If $X$ is of Fano type, then $R_X$ is generated as a
$\CC$-algebra by Picard-homogeneous elements of level at most $bd$.
\end{lemma}
\begin{proof}
For $b=1$, the Grassmannian presentation gives $S_X=R_X$.
For $b\geq2$, choose $w\in W_{a,b,c}$ with $w(E_r)=E$. Thus
$\Psi_{w,p}^*$ carries the last exceptional class on $X(q)$, where
$q=p\cdot w$, to $E$ on $X(p)$. By construction, the exceptional
sections of $Y_q$ generate its Cox ring.
The last center lies outside the images of their prime divisors, so their pullbacks are their strict
transforms and remain prime. Their classes are exceptional under the natural inclusion
$W_{a,b-1,c}\subseteq W_{a,b,c}$. With the divisor lattice pulled back from $Y_q$ and enlarged by the last exceptional divisor, Proposition~\ref{P:exceptional-localization} gives
\[ \Cox(X(q))[s_{E_r}^{-1}] =\Cox(Y_q)[s_{E_r}^{\pm1}] =S_{X(q)}[s_{E_r}^{-1}]. \]
Transport by the relative Mukai map gives the claimed equality after localization at $s_E$ on $X(p)$, and
hence equality of the fraction fields. We next deduce integrality from these localizations, following
the determinant argument of \cite[Claim~3.7]{CT}.

Write $S_X=\CC[s_1,\ldots,s_q]$. For homogeneous $z\in R_X$ of positive level, localization gives
$a_i\geq1$ with $z s_i^{a_i}\in S_X$. Set $M=1+\sum_i(a_i-1)$. Every monomial in the $s_i$ of
level at least $M$ is divisible by some $s_i^{a_i}$. Thus multiplication by $z$ preserves the nonzero
ideal $(S_X)_{\geq M}$. This ideal is a faithful finite $S_X$-module, so the determinant trick makes
$z$ integral over $S_X$. Because level zero consists of constants, $R_X$ is integral over $S_X$.
It is normal and has the same fraction field, hence is the normalization of $S_X$. This normalization is
finite because $S_X$ is an affine complex algebra.

The finite graded $S_X$-module $R_X/S_X$ vanishes after
localization at each $s_i$. Its support is therefore contained in
the vertex defined by $(S_X)_+$. A power of this ideal annihilates
the quotient, which is consequently finite-dimensional.

Suppose now that $X$ is of Fano type. Its Cox ring has log terminal singularities by
\cite[Theorem~1.1]{GOST}, so $R_X$ is Cohen--Macaulay. Since $X$ is smooth with free Picard group, the
canonical module of its Cox ring is free with a generator of Picard degree $-K_X$ by
\cite[Corollary~1.5]{HashKur}. In the positive level grading this gives $\omega_{R_X}\simeq R_X(-\mu)$,
where $\mu=\ell(-K_X)=ac-b(d-1)$.

Let $n=\dim R_X=\dim X+\rank\Pic(X)=ac+b$. Since $S_X$ is generated in level one and $R_X$ is finite
over it, a linear Noether normalization of $S_X$ supplies $n$ level-one parameters $y_1,\ldots,y_n$ for
$R_X$. They form a regular sequence, so the canonical module of the Artinian quotient
$Q=R_X/(y_1,\ldots,y_n)$ is $Q(n-\mu)$. It is also the graded dual of $Q$. Since $Q_0=\CC$, comparison
of the least degrees gives
\[ \max\{j:Q_j\ne0\}=n-\mu=bd. \]
By graded Nakayama, homogeneous lifts of a basis of $Q$ generate $R_X$ as a module over
$\CC[y_1,\ldots,y_n]$. The parameters and the lifts therefore generate it as an algebra. Taking all their
Picard-homogeneous components gives algebra generators with the same level bound.
\end{proof}

\begin{theorem}[The Cox ring as upper cluster algebra]\label{T:III-Cox-upper}
For every finite Mukai family there is a nonempty Weyl-stable open subset
of $\mathcal M^{\mathrm{exc}}_{a,b,c}$ on which the following holds for every
seed lift. For \emph{every} seed $\tau$ in the mutation class of $\Sigma_X$,
\[
 \cU(\Sigma_X)=\Ub(\tau)=R_X .
\]
The mutable variables are prime in $R_X$. The exchange rows of $\tau$
are primitive and its exchange polynomials are pairwise coprime. With $x_{1;\tau},\ldots,x_{m;\tau}$ mutable
and $f_1,\ldots,f_\nu$ frozen, where $\nu=\mu_{a,b,c}$, we have
\begin{equation}\label{eq:III-all-cluster-charts}
 \CC[f_1,\ldots,f_\nu]
 [x_{1;\tau}^{\pm1},\ldots,x_{m;\tau}^{\pm1}]
 =R_X[(x_{1;\tau}\cdots x_{m;\tau})^{-1}].
\end{equation}
After inverting all frozen variables, both upper algebras equal
$R_X[(f_1\cdots f_\nu)^{-1}]$.
\end{theorem}
\begin{proof}
For $b\geq2$, Part~II and the Laurent phenomenon give
$\cA(\Sigma_X)\subseteq\Ub(\Sigma_X)=R_X$. For $b=1$ we have
$\cA(\Sigma_X)=R_X$ by Scott's theorem \cite[Theorem~3]{Scott}.
Propositions~\ref{P:III-exceptional-reachability} and~\ref{P:III-classical-generation}
therefore give
\[
 S_X\subseteq\cA(\Sigma_X)\subseteq R_X .
\]
Fix any seed $\tau$ and abbreviate $x_i=x_{i;\tau}$ and
$L_\tau=\CC[\mathbf f][\mathbf x_\tau^{\pm1}]$. By the Laurent phenomenon
$S_X\subseteq L_\tau$. Every element of $R_X$ is integral over $S_X$ by
Lemma~\ref{L:III-exceptional-finiteness}, hence belongs to the integrally
closed ring $L_\tau$ in the common fraction field. Conversely, all the
variables of $\tau$ belong to $R_X$. This proves~\eqref{eq:III-all-cluster-charts}.

We claim that each $x_i$ is prime in $R_X$. A factorization in $R_X$
becomes a factorization of a unit in $L_\tau$, so both factors are scalar
multiples of Laurent monomials in the mutable variables. If such a
monomial has a negative exponent at $x_j$, substituting $x_j=P_j/x_j'$
leaves a power of the exchange polynomial $P_j$ in the denominator.
This polynomial is a nonunit even in the full Laurent ring on the other
variables, since its two monomials are distinct
(Section~\ref{SS:full-upper}). The monomial would therefore fail to
belong to $L_{\mu_j\tau}$, which also contains $R_X$. Both factors have
only nonnegative exponents, so one is constant. Factoriality of $R_X$
now proves the claim.

An element of $\Ub(\tau)$ can have poles on $\Spec R_X$ only at the primes
$(x_i)$. In $L_{\mu_i\tau}$ the variable $x_i'$ is a unit and $x_i$ is a
nonunit, so $x_i$ cannot divide $x_i'$ in $R_X$. The other $x_j$ are
nonassociated to $x_i$. Thus $L_{\mu_i\tau}\subseteq(R_X)_{(x_i)}$. Normality gives $\Ub(\tau)\subseteq R_X$, and the reverse
inclusion holds in every Laurent chart. This also proves the equality
with $\cU(\Sigma_X)$.

The exchange partners $x_i'$ are prime by the same argument in their own
seeds. They are pairwise nonassociated in $R_X$, since only $x_i'$ has a
negative $x_i$-exponent among these Laurent expressions and the units of
$R_X$ are scalars. They remain nonunit primes after localization to
$L_\tau$ and even after inverting the frozen variables there. Thus the
$P_i=x_i x_i'$ are nonassociated primes in that Laurent ring. As in
Lemma~\ref{L:generic-coefficient-augmentation}, a nonprimitive exponent
row would give a factorization over $\CC$. Thus every row is primitive. Finally,
localization commutes with the finite intersection defining $\Ub(\tau)$,
and every localized chart contains $R_X[(f_1\cdots f_\nu)^{-1}]$.
The construction and the reachability of the exceptional sections impose only finitely many open conditions.
We impose these conditions over $\mathcal M^{\mathrm{exc}}_{a,b,c}$ on the seed cover and descend them by
Lemma~\ref{L:finite-cover-descent}. Intersecting the finitely many Weyl translates on their common domains
gives the required Weyl-stable open set for all lifts.
\end{proof}

In particular, $\Spec L_\tau$ and its immediate neighbors cover every
codimension-one point of $\Spec R_X$. The argument applies to the entire
mutation class on one open set. On each chart the logarithmic top form
has simple poles precisely at the frozen primes and no zeros. Mutation
preserves it up to sign, so the covering determines its divisor also
for $b=1$. Proposition~\ref{P:descended-frozen-boundary} gives divisor
$-\Delta$ on the blow-up.

\begin{theorem}\label{T:III-normalization}
On the open locus of Theorem~\ref{T:III-Cox-upper}, the Cox ring is
the integral closure of $\cA(\Sigma_X)$ in their common fraction
field. Both $\cA(\Sigma_X)$ and $R_X$ are finite
$S_X$-modules, and
\[ \dim_\CC(R_X/\cA(\Sigma_X))<\infty. \]
Consequently $\cA(\Sigma_X)$ is finitely generated and agrees with $R_X$
in every sufficiently high level. For every nonzero homogeneous
$a\in\cA(\Sigma_X)$ of positive level,
\begin{equation}\label{eq:cofinite-localization}
  \cA(\Sigma_X)[a^{-1}]=R_X[a^{-1}].
\end{equation}
\end{theorem}
\begin{proof}
In the chain $S_X\subseteq\cA(\Sigma_X)\subseteq R_X$, the outer rings have the same fraction field and
$R_X$ is a finite $S_X$-module by Lemma~\ref{L:III-exceptional-finiteness}. Since $S_X$ is noetherian,
the $S_X$-submodule $\cA(\Sigma_X)$ of $R_X$ is finite. Every element of $R_X$ is integral over
$\cA(\Sigma_X)$, and normality identifies $R_X$ with the integral closure. The graded quotient
$R_X/\cA(\Sigma_X)$ is a quotient of the finite-dimensional space $R_X/S_X$, so it vanishes in
sufficiently high levels. For any homogeneous $s\in R_X$, the product
$a^ks$ lies in these levels for all large $k$. Dividing by $a^k$ proves
\eqref{eq:cofinite-localization}.
\end{proof}

\subsection{Green and reddening sequences for the construction seeds}\label{SS:III-reddening}
We use the principal coefficient framing $[B^\circ\mid I]$. A mutation is \emph{green} if the current
coefficient vector at its vertex is nonnegative. A \emph{reddening sequence} ends with all coefficient vectors
nonpositive. A \emph{maximal green sequence} is a reddening sequence in which every mutation is green
\cite[Section~2]{KellerMGS}.

\begin{lemma}\label{L:III-paired-green}
For an acyclic simply-laced Dynkin orientation $A$, replace each letter of a reduced longest Weyl word by the
two mutations of its opposite pair in the doubled quiver, interchanging the pair after each letter. Move these
interchanges to the terminal permutation. The resulting mutation word is maximal green and its final
coefficient matrix is the negative of a permutation matrix.
\end{lemma}
\begin{proof}
Map the two standard framing vectors in each pair $j$ to the simple root $\alpha_j$.
Initially both coefficient rows in pair $j$ project to $\alpha_j$. Suppose that after a reduced word for
$w$ they project to $\gamma_j=w\alpha_j$ for every $j$. If $i$ is the next letter, $\gamma_i$ is a positive
root. A nonpositive row would have nonpositive projection, so sign coherence
\cite[Theorem~2.3]{KellerMGS} makes both rows in pair $i$ nonnegative. The two vertices are unconnected,
so mutation at the first leaves the second green. In
the doubled matrix the two entries linking a row of pair $j\ne i$ to pair $i$ are $a_{ji}$ and
$-a_{ji}$. Green coefficient mutation adds $|a_{ji}|\gamma_i$ to $\gamma_j$ and negates $\gamma_i$.
Since $s_i\alpha_j=\alpha_j+|a_{ji}|\alpha_i$ for $j\ne i$ and $s_i\alpha_i=-\alpha_i$,
the new projections are $ws_i\alpha_j$. Interchanging the two positions restores the doubled matrix, so
the induction continues. At the longest element they are all negative, so every coefficient row is nonpositive. The final
coefficient matrix of a reddening sequence is the negative of a permutation matrix
\cite[Proposition~2.4]{KellerMGS}. Moving all interchanges to the end gives the word in the original labels.
\end{proof}

\begin{proposition}\label{P:III-reddening}
Each construction seed $\Sigma_X$ admits a maximal green sequence. Consequently, every seed in its mutation
class admits a reddening sequence.
\end{proposition}
\begin{proof}
For the rectangular Scott seed we use \cite[Theorem~11.17]{MarshScott}. The doubled half-spin construction
seed has the paired word of Lemma~\ref{L:III-paired-green}. For the eight exceptional cases, including the
product seeds before mutation to their doubled presentations, Appendix~\ref{A:green-words} gives words in the
construction order. We mutate the framed matrix to check that each chosen vertex is green and that the final
coefficient matrix is the negative of a permutation matrix. Mutation invariance of the existence of a
reddening sequence gives the last assertion \cite[Theorem~4.7]{KellerMGS}.
\end{proof}

\subsection{Maximal green sequences and longest Weyl elements}\label{SS:III-longest-green}
The choice of chamber determines the longest element. For the cubic surface and the odd-rank half-spin
system we use the simple roots of Appendix~\ref{A:longest-chambers}. For the other exceptional cases we use
the standard Mukai roots in the stated markings. Write $\Sigma_X^{\mathrm W}$ for the linear doubled seed
in the half-spin family, the doubled seed of Appendix~\ref{A:product-coordinates} in each product family,
and the construction seed for $S_6,S_7,S_8,X_3^7,X_4^8$. In a product, one mutation at the specified
exceptional vertex gives the doubled seed.

\begin{theorem}\label{T:III-longest-green}
Every finite Mukai family has a specified Cox presentation and a maximal green sequence which, after the
relabelings below, induces the relative Mukai pullback of the longest element of its full Weyl group on a
nonempty open subset of the marked parameter space.

For a non-Grassmannian representative use $\Sigma_X^{\mathrm W}$. Write $\widetilde B_X$ and $\mathsf D_X$ for its
extended exchange matrix and Picard-degree matrix, respectively. There are a mutation word $\mathbf m_X$, an
extended terminal ordering $\sigma_X$, and a sign $\varepsilon_X$ such that
\begin{equation}\label{eq:III-longest-endpoint}
 \widetilde B_{\mathbf m_X}^{\sigma_X}=\varepsilon_X\widetilde B_X,\qquad
 \mathsf D_{\mathbf m_X}^{\sigma_X}=\mathsf D_Xw_0(\Delta_X).
\end{equation}
Here $\Delta_X$ is the specified simple system, and the degree vectors are rows. In the Grassmannian
case, the resulting Weyl element is reversal of the ordered $a+c$ column labels.
\end{theorem}

The terminal orderings in the theorem are specified as follows. To compare $\sigma_X$ with the
permutation determined by the green sequence, write the final principal coefficient vector
at position $p$ as $-\epsilon_{\pi(p)}$. Then $\pi^{-1}(i)$ is the terminal position carrying initial label
$i$. For $S_6,S_7,S_8,X_3^7,X_4^8$ the mutable part of $\sigma_X$ is $\pi^{-1}$. For the three products it is
$\pi^{-1}\circ\lambda$, where $\lambda$ interchanges the two mutable layers. The frozen positions are
interchanged for $S_7,X_3^7,X_3^\times$ and fixed in the other five cases. In the half-spin case we reverse the order of
the vertices along the path as in Lemma~\ref{L:III-halfspin-longest} to obtain $-\widetilde B_X$, and we interchange the two
scalar coefficients in every exchange. Thus $\varepsilon_X=-1$ in the
half-spin case and $+1$ in the eight exceptional cases. Section~V3
gives the lengths, Weyl types and final orderings.
\begin{proof}
For the eight exceptional constructions, Appendix~\ref{A:longest-endpoints} specifies the words and final
orderings. Each mutation is green, and the terminal principal coefficient rows are $-\epsilon_{\pi(p)}$.
In the stated order the final exchange matrix and the degrees of all variables satisfy
\eqref{eq:III-longest-endpoint}. Lemma~\ref{L:III-halfspin-longest} gives the corresponding signed return
in every half-spin rank. Theorem~\ref{T:III-geometric-return} identifies these actions with Mukai pullback.

For the Grassmannian, Lemma~\ref{L:III-Grassmannian-longest} identifies the Scott word
\cite[Theorem~11.17]{MarshScott} followed by cyclic relabeling with reversal of the Pl\"ucker
columns, after Grassmannian duality if necessary. In each family only finitely many coefficient and section comparisons occur,
so they hold on a common nonempty open set. The outer $a$--$c$ symmetry gives the remaining representatives.
\end{proof}

\begin{lemma}\label{L:III-halfspin-longest}
The linear half-spin seed of Section~\ref{SS:II-halfspin-labels} admits a maximal green word of length
$n(n+1)$ whose signed return acts on the Picard group by $w_0(D_{n+3})$ for the compatible system in
Appendix~\ref{A:longest-chambers}.
\end{lemma}
\begin{proof}
Let $N=n+3$ and $L=n+1$. The paired lift of
\[ (1)(2,1)(3,2,1)\cdots(n,n-1,\ldots,1) \]
is maximal green by Lemma~\ref{L:III-paired-green}. Proposition~\ref{P:II-halfspin-paired} shows that the
paired mutations reverse $\boldsymbol u$ together with its section lines and coefficient ratios. Include
the pair interchanges in the final ordering, and use primes for labels in reversed order.
The first $L-i$ entries of the reversed list and the first $i$ entries of the original list partition
$[N]\setminus\{r,s\}$. In the recursion for $I_i$, the membership of $s$ changes at every step.
The two prefixes account for $L$ changes in all, so
\[
I'_{L-i}\mathbin\triangle I_i
   =([N]\setminus\{r,s\})\mathbin\triangle
       \begin{cases}\varnothing,&L\text{ even},\\\{s\},&L\text{ odd}.\end{cases}
\]
For even $n$, identify position $X_i$ with $X'_{L-i}$ and $Y_i$ with $Y'_{L-i}$. For odd $n$, identify them
with $Y'_{L-i}$ and $X'_{L-i}$, respectively. Apply the same prescription at the frozen endpoints $i=0,L$. The
resulting subset map is
\[
S\longmapsto
 \begin{cases}S^c,&N\text{ even},\\
 S\mathbin\triangle([N]\setminus\{r\}),&N\text{ odd}.\end{cases}
\]
In the centered weight formula in the proof of Lemma~\ref{L:II-projective-orders}, the coefficient of
$\omega_i$ in $D_N(S)+K_X/4$ is $1/2$ for $i\in S$ and $-1/2$ otherwise. Thus the subset map negates all
coordinates for even $N$ and all except $\omega_r$ for odd $N$. In the latter case order $\omega_r$ last.
The map then sends the compatible simple system to its negative as a set, so it is the longest element.

If $J$ reverses the path positions, then $JA_nJ=-A_n$. Applying this relabeling to the four frozen positions
gives $\widetilde B_{\mathbf m}^{\sigma}=-\widetilde B$, including its frozen columns. The simultaneous
interchange of the two scalar coefficients in every exchange is the signed return of
Theorem~\ref{T:III-geometric-return}.
\end{proof}

\begin{lemma}\label{L:III-Grassmannian-longest}
After Grassmannian duality if necessary, let $k=\min(a,c)$, $q=\max(a,c)$, and $M=k+q$. The maximal green
sequence on the standard rectangular Scott seed of $\Gr(k,M)$, followed by the final ordering of the rectangle
and the cyclic column relabeling $\rho^q$, induces the signed Pl\"ucker permutation associated with
$w_0(i)=M+1-i$. Here $\rho(i)=i+1$ cyclically, with the usual signs on cyclic Pl\"ucker coordinates.
\end{lemma}
\begin{proof}
In the coordinates of \cite[Section~11]{MarshScott}, the internal initial labels are
\[ M_{k,M}(i,j)=\{1,\ldots,i\}\cup\{i+j+1,\ldots,j+k\}, \quad 1\leq i\leq k-1,\quad1\leq j\leq q-1. \]
Marsh and Scott prove that the word of length $\binom{k}{2}(q-1)$ is maximal green
\cite[Theorem~11.17]{MarshScott}, and its terminal Pl\"ucker labels are
\[ \widetilde M_{k,M}(i,j)=\rho^{k-i}M_{k,M}(i,j); \]
see \cite[Lemma~11.8 and equation~(11.3)]{MarshScott}. For $k=2$ the formula follows from the
fan computation in the proof of their Theorem~11.17. We use Marsh and Scott's orientation and framing.

On the column labels modulo $M$, let $r(v)=k+1-v$. It takes the two intervals in $M_{k,M}(i,j)$ to
$[k-i+1,k]$ and $[1-j,k-i-j]$ in cyclic order. These are the intervals of $M_{k,M}(i,q-j)$ shifted by
$k-i$, since $k+q=M$. Hence
\[ \widetilde M_{k,M}(i,q-j)=rM_{k,M}(i,j),\qquad \rho^q r(v)=M+1-v. \]
Order the internal variables by $(i,j)\mapsto(i,q-j)$ and pair
each frozen cyclic interval with its image under $r$. The terminal
collection is the reflection by $r$ of the initial one, including
the boundary labels.

We check the arrows as well. Both collections come from Postnikov
diagrams by \cite[Theorem~11.17]{MarshScott}. The plabic tiling of
the face labels recovers the dual complex, including its colored
faces \cite[Section~9, Theorem~9.12 and Remark~9.13]{OPS}.
The two colors correspond to sets containing a fixed $(k-1)$-subset
and sets contained in a fixed $(k+1)$-subset. Around such a face
the varying index runs in cyclic order. Reflection preserves both
colors and reverses this order. Thus every arrow reverses, including
those incident to frozen vertices. A cyclic shift preserves the
arrows. This proves that the identification for $r$ is a signed
return and that the subsequent shift is a seed identification.

The extended cluster generates the fraction field. Consequently
the relabeled variables determine its map, which is the Pl\"ucker
permutation for $r$ up to column signs. For a cyclic shift give the
wrapped column the sign $(-1)^{k-1}$ to compensate for reordering
the wedge. Full reversal gives the common sign $(-1)^{\binom{k}{2}}$,
absorbed by a scalar normalization. Composing with $\rho^q$ thus
gives the stated reversal. Complementing subsets commutes with column
permutations. Lemmas~\ref{L:integral-Pluecker-grading}
and~\ref{L:III-Cox-rigidity} identify the Picard action with $w_0$
and the ordinary field map with the relative Mukai pullback.
\end{proof}

\subsection{The fourfold Bertini involution}
\begin{corollary}\label{C:III-Bertini}
For $X=X_4^8$, the $120$-letter word of Appendix~\ref{A:green-words}, followed by the relabeling in
Appendix~\ref{A:longest-endpoints}, restores the extended exchange matrix and acts on the Picard group by
\[ D\longmapsto-D+\frac{2(D,K_X)}3K_X. \]
On the ordinary function field this is the fourfold Bertini involution. On the Fano small modification it
preserves each member of the anticanonical linear system.
\end{corollary}
\begin{proof}
Theorem~\ref{T:III-longest-green} identifies the Picard action with $w_0$, which fixes $K_X$ and negates
$K_X^\perp$. Since $(K_X,K_X)=3$, this gives the formula.

For a general configuration $p$, let $\iota_X$ be the Bertini pseudo-automorphism of $X=X(p)$ constructed in
\cite[Proposition~8.9]{CCF}. Write $E=\sum_jE_j$. To compare the markings, use the associated degree-one del
Pezzo surface $S$ with plane class $h$ and exceptional classes $e_j$. The correspondence of
\cite[Proposition~1.12]{CCF} associates to a conic class a prime divisor on $X$ by
\[ C=kh-\sum_jm_je_j\quad\longmapsto\quad E_C=\frac{\sum_jm_j-k}{2}(H-E)+\sum_jm_jE_j. \]
In particular, $h-e_i$ corresponds to $E_i$. The surface Bertini involution induces $\iota_X$ and
carries this conic class to $-4K_S-(h-e_i)=11h-4\sum_j e_j+e_i$
\cite[Proposition~8.9 and proof of Corollary~8.10]{CCF}. Substitution in the correspondence gives
\[ \iota_X^*E_i=10(H-E)+4E-E_i=10H-6E-E_i. \]
Since $\iota_X$ fixes $K_X=-5H+3E$, it follows that $\iota_X^*H=49H-30E$. These are the values of $w_0$ on the
marked basis. Composing $\Psi_{w_0,p}:X(p)\dashrightarrow X(p\cdot w_0)$ with $\iota_X^{-1}$ on the source
fixes all marked classes. Lemma~\ref{L:marked-Mukai-uniqueness} now gives $p\cdot w_0=p$ and
$\Psi_{w_0,p}=\iota_X$. On the Fano model $\iota_X$ preserves every anticanonical member
\cite[Theorem~1.3]{Xi}.
\end{proof}

\section{Theta functions on coefficient fibers}\label{S:III-theta}

\subsection{Principal coefficients and the fixed frozen variables}
Let $M=\ZZ^{n_\Sigma}$ be the full extended exponent lattice, including the coordinates of the original
frozen variables. We adjoin independent principal coefficients
$u_1,\ldots,u_m$, with matrix $[\widetilde B\mid-I_m]$, so that the normalized initial exchanges are
\[ z_i z_i'=z^{[\widetilde b_i]_+}+u_i z^{[-\widetilde b_i]_+}. \]
For the Cox seed we specialize $u_i=p_i^-/p_i^+=q_i^{-1}$.
The normalized exchange partner is $z_k'/p_k^+$ if $z_k'$ denotes the original
partner. Its label, unchanged by this scalar, is
\[
 g(z_k')=-\varepsilon_k+\sum_{j=1}^{n_\Sigma}[b_{kj}]_+\varepsilon_j,
 \qquad \widehat g=-g .
\]
The principal lift uses $-I_m$ and the green framing uses $I_m$. To pass between the two
conventions, negate the framed matrix and reverse a maximal green word from its relabeled terminal seed.
Indeed, in our row convention the mutable matrix after a green prefix with coefficient matrix $C$ is
$CB^\circ C^{\mathsf T}$, by the matrix mutation rule. At the end $C$ is a negative permutation matrix.
After negation and relabeling, the reversed word thus starts with $[-B^\circ\mid I_m]$. Each reverse step
is green because its coefficient row was negated by the corresponding forward step. This gives a maximal
green word for the opposite mutable matrix. Throughout, the original frozen variables are among the $z_j$.

By Proposition~\ref{P:III-reddening} and \cite[Corollary~8.30]{GHKK},
the construction seeds have a \emph{large cluster complex}. This means
that the $g$-vectors of global monomials lie in no closed linear half-space
in a seed chart with all frozen variables inverted. By
\cite[Proposition~8.28]{GHKK}, every integral label defines a principal
theta function that is a Laurent polynomial in each seed chart.
We use only the principal parameters at mutable indices. Any additional
principal parameters at frozen indices give independent torus factors.

Let $\Theta_g(u,z)$ denote the principal theta function with initial label $(g,0)$. We write $\theta_{g,t}$
for its specialization at a point $t$ of the seed parameter cover, suppressing $t$ when the fiber is fixed.
The principal theta function has initial expansion
\begin{equation}\label{eq:III-principal-theta}
 \Theta_g(u,z)=z^g+
 \sum_{0\ne\beta\in\NN^m}a_{g,\beta}u^\beta z^{g-\widetilde B^{\mathsf T}\beta}.
\end{equation}
Only the unbent broken line has coefficient exponent zero, so $\Theta_g(0,z)=z^g$.

In the notation of \cite[Example~4.2]{CMMM}, take the exponent map
$P=-\widetilde B^{\mathsf T}$ and the normal map $Q$ given by the
inclusion of the mutable coordinates. Thus $Q^{\mathsf T}P=B^\circ$.
The following observation explains why the kernel of $P$ causes no
difficulty in specialization.

\begin{walllemma}
One can choose a representative of the scattering diagram in which
each nontrivial wall function is a series in a single monomial
$u^v z^{Pv}$ with $Pv\ne0$.
\end{walllemma}
\begin{proof}
The single-direction assertion is \cite[Lemma~4.3]{CMMM}.
For the nonvanishing, each initial row of $\widetilde B$ is nonzero.
All other directions in the scattering Lie algebra come from
iterated brackets. If $Pv=0$ then $B^\circ v=0$, so for
$v=v_1+v_2$ the final bracket has scalar factor
$v_1^{\mathsf T}B^\circ v_2=v_1^{\mathsf T}B^\circ v=0$.
Thus no such direction contributes to a wall logarithm. Exponentiating
only adds positive multiples of its direction.
\end{proof}

\begin{proposition}[Specialization of theta functions]\label{P:III-theta-specialization}
The functions $\Theta_g$, $g\in M$, specialize to theta functions
of the Cox coefficient seed. On every characteristic-zero coefficient
fiber with all $u_i\ne0$, their specializations are nonzero and linearly
independent. For any monomial valuation $\nu$ in a cluster chart
their values are independent of the nonzero coefficient parameters, and
\[ \nu\left(\sum_{g\in F}c_g\theta_g\right) =\min_{g\in F}\nu(\theta_g) \qquad(c_g\ne0, \ F\text{ finite}). \]
Their span is an algebra, and specialization commutes with theta multiplication.
\end{proposition}
\begin{proof}
On the Cox fiber we evaluate at $u_i=p_i^-/p_i^+$
\cite[Theorem~7.16 and its proof]{GHKK}. For the wall representative
above, different powers have different $z$-exponents, each with
coefficient an integer times a single $u$-monomial. This verifies
\cite[Assumption~3.9]{CMMM}. Evaluation at nonzero parameters in a
characteristic-zero field preserves every nonzero integer multiple
of a monomial as a nonzero element. Thus \cite[Theorem~3.10 and
Corollary~3.11]{CMMM} give preservation of tropicalizations,
valuative independence and linear independence. Here a monomial
valuation assigns to a Laurent polynomial the minimum of the weights
of its terms. The same argument applies after a change of chart,
where the coefficient parameters are again nonzero.

Products in the principal middle algebra are finite. Shifting a label
by $(0,\gamma)$ multiplies its function by $u^\gamma$, so we may write
\[
 \Theta_g\Theta_h=\sum_v a_{g,h}^v(u)\Theta_v .
\]
The structure constants are in $\NN[u_1,\ldots,u_m]$. Indeed,
the principal structure constants and Laurent expansions are
nonnegative by \cite[Theorem~0.3]{GHKK}, and each summand
$u^\gamma\Theta_v$ contributes $u^\gamma z^v$. A negative component
of $\gamma$ would contradict \eqref{eq:III-principal-theta} on the
left. Evaluation now gives the multiplication on the fiber.
\end{proof}

\subsection{Spanning after localization}
For a lift $t\in T_\Sigma$, write $R_t=\Cox(X(\pi(t)))$ and put
$f=f_1\cdots f_\mu$. Let $\Sigma_t^\circ$ denote the seed with all
frozen variables inverted. By Theorem~\ref{T:III-Cox-upper},
$\cU(\Sigma_t^\circ)=R_t^\circ:=R_t[f^{-1}]$.

\begin{theorem}[Spanning after localization]\label{T:III-open-spanning}
For every lift $t$ on the locus of Theorem~\ref{T:III-Cox-upper},
the functions $\theta_{g,t}$, $g\in M$, form a basis of $R_t^\circ$.
\end{theorem}
\begin{proof}
The frozen divisors sum to $-K_X$, so $\ell(\deg f)=\mu>0$.
By~\eqref{eq:cofinite-localization},
\[
 R_t^\circ=\cA(\Sigma_t)[f^{-1}]=\cA(\Sigma_t^\circ).
\]

The principal theta functions are Laurent polynomials in every cluster.
Their specializations therefore lie in $\cU(\Sigma_t^\circ)=R_t^\circ$.
Conversely, $\cA(\Sigma_t^\circ)$ is generated by the mutable cluster
variables and the elements $f_j^{\pm1}$. Each generator is a scalar
multiple of a theta function, since cluster monomials are theta functions
\cite[Theorem~0.3(5)]{GHKK} and rescaling a seed changes the representatives
by scalars. By Proposition~\ref{P:III-theta-specialization} the theta
span is a subalgebra and the functions are linearly independent. This
proves the assertion.
\end{proof}

\subsection{Restoring the frozen boundary}
By \eqref{eq:III-all-cluster-charts}, each seed chart is a principal open subset of $\Spec R_t$.
The frozen coordinate $f_j$ remains a nonunit prime there, so the chart contains the generic point of
$V(f_j)$. Its coordinate valuation is therefore $\operatorname{ord}_{V(f_j)}$, and the other
coordinates generate the residue field.

\begin{lemma}\label{L:III-boundary-regularity}
For every $g\in M$,
\[ \theta_{g,t}\in\mathcal U(\Sigma_t) \quad\Longleftrightarrow\quad \op{ord}_{V(f_j)}\theta_{g,t}\geq0\quad(1\leq j\leq\mu). \]
A finite linear combination of distinct theta functions lies in $R_t$ if and only if each summand with nonzero
coefficient lies in $R_t$.
\end{lemma}
\begin{proof}
Write $f=\prod_j f_j$. Each theta function lies in $R_t^\circ=R_t[f^{-1}]$, so its only possible
poles on $\Spec R_t$ occur along the primes $V(f_j)$. Since $R_t$ is normal, nonnegative order at these
primes is equivalent to membership in $R_t=\mathcal U(\Sigma_t)$. By Proposition~\ref{P:III-theta-specialization}, the order of a linear combination along each frozen
divisor is the minimum of the orders of its nonzero summands. This proves both assertions.
\end{proof}

\begin{theorem}[A homogeneous theta basis of the Cox ring]\label{T:III-Cox-theta}
For every lift $t$ on the locus of Theorem~\ref{T:III-Cox-upper},
the regular theta functions for $\Sigma_t$ form a Picard-homogeneous basis of
$\Cox(X(\pi(t)))=\cU(\Sigma_t)$. In particular,
\[ h^0(X,D)=\#\{g:\theta_g\text{ is regular},\ \deg\theta_g=D\}. \]
The basis and its labeling use the seed at $t$.
\end{theorem}
\begin{proof}
Lemma~\ref{L:III-boundary-regularity} selects the regular members of the basis of $R_t^\circ$ from
Theorem~\ref{T:III-open-spanning}. They form a basis of $R_t=\cU(\Sigma_t)$. Every term of
\eqref{eq:III-principal-theta} has the degree of $z^g$ because the exchange rows have degree zero. Grouping
the basis by Picard degree proves the dimension formula.
\end{proof}

\section{Regular theta cones and level-one generation}\label{S:III-cones}

\subsection{The regular theta cones}
For each frozen prime let $\varphi_j$ be the tropicalization of its dual theta function in the coordinates of
Appendix~\ref{A:computation-coordinates}. By Proposition~\ref{P:III-reddening} and
\cite[Proposition~8.28 and Corollary~8.30]{GHKK}, these dual theta functions on the $\mathcal X$-variety
are Laurent polynomials. At unit coefficients, theta reciprocity identifies the frozen order
of $\theta_g$ with $\varphi_j(g)$ \cite[Claim~4.16 and
Theorem~5.19]{CMMM}. Appendix~\ref{A:cone-calculations} specifies the dual seed and the sign of the pairing.
By Proposition~\ref{P:III-theta-specialization}, the frozen orders have the same values on every Cox
coefficient fiber. Their simultaneous nonnegativity defines the \emph{regular theta cone}
\[ \Xi_X=\{g\in M_\RR:\varphi_j(g)\geq0\text{ for all }j\}. \]
Each $\varphi_j$ is the minimum of finitely many integral linear forms, so
$\Xi_X$ is rational polyhedral. With the sign convention $\widehat g=-g$, the
inequalities are $H_X\widehat g^{\mathsf T}\leq0$ and the Picard degree is $-\widehat g \mathsf D_X$.

\begin{proposition}[Regular theta cones]\label{P:III-cone-data}
For $S_8,X_3^7,X_4^8,X_2^\times,X_3^\times,X_4^\times$, in the
coordinates of Appendix~\ref{A:computation-coordinates}, the cone
\[
 -\Xi_X=\{\widehat g:H_X\widehat g^{\mathsf T}\leq0\}
\]
is pointed and full-dimensional. Its primitive rays are as numerous
as the exceptional classes. The Hilbert basis in the full lattice
consists of the level-one labels and has cardinality
\[
 242,\quad129,\quad2\,886,\quad76,\quad800,\quad76\,856,
\]
respectively. Each integral point of $\Xi_X$ labels a regular theta
function.
\end{proposition}
\begin{proof}
By theta reciprocity and Lemma~\ref{L:III-boundary-regularity}, a theta function is regular precisely when every
exponent of every dual frozen function pairs nonnegatively with $g$. Appendix~\ref{A:cone-calculations}
reconstructs these exponents from the exchange matrices and mutation words and verifies that their
inequalities give $H_X\widehat g^{\mathsf T}\leq0$. The full-lattice
enumerations give the facet, ray and Hilbert-basis counts in Section~V4.
The ray counts agree with Proposition~\ref{P:III-exceptional-reachability}.
Every Hilbert-basis element has level one by its degree
$-\widehat g\mathsf D_X$. Conversely, a sum of two nonzero elements
has level at least two, so each level-one label is indecomposable.
\end{proof}

\subsection{Products of theta functions for Hilbert-basis elements}
A decomposition of a label as a sum does not give a factorization of its theta
function. To pass from additive generation to algebra generation, we test the
products for linear independence in the initial Laurent chart.

\begin{lemma}[A Laurent coefficient test]\label{L:III-Hilbert-generation}
Let $\mathcal S=\Xi_X\cap M$ have Hilbert basis $\mathcal H$. Suppose that the
principal theta functions indexed by $\mathcal S$ are Laurent polynomials with
expansion~\eqref{eq:III-principal-theta} and specialize to a Cox-ring basis on
a nonempty open parameter set. Assume that
$\chi:T_\Sigma\dashrightarrow Q_\Sigma$ is dominant.
For each of finitely many Picard degrees $D$, write
$\mathcal S_D=\{g\in\mathcal S:\deg z^g=D\}$ and choose, for every $g\in\mathcal S_D$,
a decomposition $g=h_1+\cdots+h_r$ with $h_i\in\mathcal S$.
In particular, we may take all $h_i$ in $\mathcal H$.
On a common nonempty open set the corresponding products
$\theta_{h_1}\cdots\theta_{h_r}$ form a basis in each prescribed degree.
\end{lemma}
\begin{proof}
Fix $D$. The set $\mathcal S_D$ is finite because it indexes a basis of the
finite-dimensional space $H^0(X,D)$. For $g\in\mathcal S_D$ put
\[
 F_g(u,z)=\prod_{i=1}^r\Theta_{h_i}(u,z),\qquad
 C_D(u)=\bigl([z^v]F_g(u,z)\bigr)_{v,g\in\mathcal S_D}.
\]
Here $[z^v]$ extracts a Laurent coefficient in the extended variables $z$.
We use the same order for the rows and columns. By
\eqref{eq:III-principal-theta}, every entry is a polynomial in $u$ and
$F_g(0,z)=z^g$. Thus $C_D(0)=I$ and $\Delta_D=\det C_D$ is a nonzero
polynomial. Evaluation at zero takes place in the polynomial ring and requires
no geometric seed with vanishing exchange coefficients.

For a diagonal rescaling $\lambda$, write
$(u\lambda^{-\widetilde B})_i=u_i\lambda^{-\widetilde b_i}$.
The same expansion gives
\[
 F_g(u,\lambda z)=\lambda^g F_g(u\lambda^{-\widetilde B},z).
\]
Comparing coefficients of $z^v$ shows that $C_D(u\lambda^{-\widetilde B})$
is conjugate to $C_D(u)$ by the diagonal matrix with entries $\lambda^v$.
Hence $\Delta_D$ is invariant under rescaling. Since inversion induces an
automorphism of the coefficient quotient, $\Delta_D(q^{-1})$ defines a nonzero
regular function on $Q_\Sigma$. Dominance of $\chi$ gives a nonempty open
set where its pullback is nonzero.

On this set, any linear relation among the specialized products would give a
vector in the kernel of $C_D(q^{-1})$ by extraction of the indicated coefficients.
The products are therefore independent. They are regular sections of degree $D$
and their number is $h^0(X,D)$ on the basis locus, so they span. Intersecting
the finitely many open sets proves the assertion.
\end{proof}

\begin{theorem}[Level-one generation]\label{T:III-level-one}
For every finite Mukai type, the Cox ring is generated by its level-one part on a nonempty open subset of the
marked configuration space. In the six families of Proposition~\ref{P:III-cone-data}, the theta functions
indexed by the Hilbert basis form a basis of the level-one part.
\end{theorem}
\begin{proof}
The classical cases follow from Proposition~\ref{P:III-classical-generation}, since their canonical generators
have level one. For $S_8$ the exceptional sections and a basis of the anticanonical pencil generate
\cite[Theorem~3.2]{BP}. Lesieutre and Park prove level-one generation for $X_3^7$ and $X_2^\times$
(Theorem~\ref{T:LeP}). For $X_3^7$, Belotti and Panizzut compute a Khovanskii basis and prove quadratic
generation of the ideal of relations \cite{BelPan}.

For $X_4^8,X_3^\times,X_4^\times$, work on the Fano type locus of
Theorem~\ref{T:LeP}. By Lemma~\ref{L:III-exceptional-finiteness} it
suffices to generate in levels at most $bd$, respectively $12,12,16$.
Lemma~\ref{L:marked-monoid} places all possible generator degrees in the fixed
finite set
\[
 \mathscr D_X=\Pic(X)\cap
 \bigcup_{j=1}^{bd} j\,\operatorname{conv}(\mathcal E_X).
\]
Indeed, each exceptional class has level one, so the level-$j$ slice of
the effective cone is the indicated dilate of a bounded polytope.
Apply Lemma~\ref{L:III-Hilbert-generation} to $\mathscr D_X$ using
Theorems~\ref{T:III-coefficient-chart} and~\ref{T:III-Cox-theta}.
The products span every required section space on a single nonempty
open set. Their factors have level one by Proposition~\ref{P:III-cone-data}.
Descend this open set by Lemma~\ref{L:finite-cover-descent}, intersect
the finitely many Weyl translates and apply the outer $a$--$c$ symmetry.

In each of the six cases, every nonzero regular label has positive integral
level. Indeed, the zero label gives $1$, so independence and $H^0(X,0)=\CC$
exclude any other label of degree zero. Now apply Lemma~\ref{L:marked-monoid}.
Thus every level-one label is indecomposable. Conversely, all Hilbert-basis
elements have level one by Proposition~\ref{P:III-cone-data}. The basis
assertion follows from Theorem~\ref{T:III-Cox-theta}.
\end{proof}

Since $R_0=\CC$, any homogeneous generating set must span $R_1$.
The Hilbert-basis counts in Proposition~\ref{P:III-cone-data} are
therefore the minimal numbers of homogeneous generators.

\begin{corollary}[Exceptional rays and the frozen boundary]\label{C:theta-interior}
For each of the six cones the primitive ray generators are exactly the labels of
the exceptional sections. If $\eta=\sum_{j=1}^{\mu}\varepsilon_{m+j}$ denotes
the label of the product of the frozen variables, then
\[
 \operatorname{int}(\Xi_X)\cap M=\eta+(\Xi_X\cap M),\qquad
 \deg z^\eta=-K_X .
\]
In particular, the number of interior labels of Picard degree $D$ is
$h^0(X,D+K_X)$.
\end{corollary}
\begin{proof}
The slice of $\Xi_X$ at level one is the convex hull of its Hilbert basis.
Indeed, the cone is rational and pointed, and all its Hilbert-basis
elements have level one. The degree map sends this slice onto the convex
hull of the exceptional classes by Lemma~\ref{L:marked-monoid} and
Theorem~\ref{T:III-Cox-theta}. Each exceptional class is a vertex by
Corollary~\ref{C:exceptional-level-one} and has a single label, because
its space of sections has dimension one. This label must be a vertex of
the slice. The exceptional counts in Proposition~\ref{P:III-exceptional-reachability}
exhaust the primitive rays in Proposition~\ref{P:III-cone-data}.

Every exponent of the dual frozen function at $f_j$ has frozen part
$\varepsilon_{m+j}$, since bending changes only mutable exponents
(Appendix~\ref{A:cone-calculations}). Each defining linear form therefore
takes the value one at $\eta$. On the lattice, strict positivity of all
these forms is equivalent to their nonnegativity after subtracting $\eta$.
The frozen divisors sum to $-K_X$, which proves the degree shift.
The dimension formula follows from Theorem~\ref{T:III-Cox-theta}.
\end{proof}

\begin{corollary}[A flat family with a toric fiber]\label{C:flat-theta-family}
In each of the six cases let $\mathcal S=\Xi_X\cap M$, let $\mathcal H$
be its Hilbert basis and put $P=\CC[u_1,\ldots,u_m]$.
Inside $P[z_1^{\pm1},\ldots,z_{n_\Sigma}^{\pm1}]$ there are graded algebras
\[
 \mathscr R=P[\Theta_h:h\in\mathcal H]\ \subseteq\
 \mathscr T=\bigoplus_{g\in\mathcal S} P\Theta_g .
\]
The algebra $\mathscr T$ is free as a $P$-module. Its fiber at the
origin is $\CC[\mathcal S]$, and on a dense open subset of the
coefficient torus its fibers are the Picard-graded Cox rings of
the corresponding marked configurations. The finite type algebra
$\mathscr R$ has the same fibers on these loci and is flat on
a Zariski-open neighborhood of the origin.
\end{corollary}
\begin{proof}
Give $P$ degree zero. Independence over $\Frac P$ follows from
Proposition~\ref{P:III-theta-specialization}. For $g,h\in\mathcal S$,
the product $\Theta_g\Theta_h$ has coefficients in $P$ in the
principal theta basis. Only labels in $\mathcal S$ occur. Indeed,
at unit coefficients every nonzero structure polynomial takes
a positive value. The product has nonnegative frozen orders, so
valuative independence gives the same for each term. This proves
the algebra assertion. Evaluation at zero sends $\Theta_g$ to
$z^g$, which proves the claim at the origin. For the assertion on
the torus, take the inverse image under $u\mapsto[u^{-1}]$ of the
good coefficient locus of Theorems~\ref{T:III-coefficient-chart}
and~\ref{T:III-Cox-theta}, allowing diagonal rescaling.

At the origin the images of the $\Theta_h$ generate the fiber of
$\mathscr T$ by the Hilbert basis property. On the good torus locus
they do so by Theorem~\ref{T:III-level-one}, after shrinking this locus.
Each $\mathscr T_D$ is a finite free $P$-module, since
$\#\mathcal S_D=h^0(X,D)$. At each of the indicated points,
Nakayama's lemma applied to $\mathscr T_D/\mathscr R_D$ gives equality
of the two modules after localization there. Taking the direct sum
identifies the localized algebras, proving flatness there and the
fiber statements for $\mathscr R$.

The nonflat locus in $\Spec\mathscr R$ is closed by
\cite[Tag~0399]{Stacks}. It is invariant under the level grading,
and the closure of each scaling orbit in a fiber contains the vertex
of that fiber. Its image in $\Spec P$ is therefore its inverse image
under the vertex section, hence closed. This gives the asserted open
neighborhood.
\end{proof}

The configuration varies with the coefficient class. The corollary
gives a toric specialization of this family and makes no assertion
that the nonzero fibers on a line through the origin are isomorphic.

\subsection{Hilbert series by Weyl orbits}\label{SS:Hilbert-series}
The cone description counts sections without constructing the
sections themselves. We use the Weyl group to keep the number of
Picard classes in the calculation small. Write $R_r$ for the
level-$r$ part of $R=\Cox(X)$.

\begin{theorem}\label{T:level-series}
For the six families of Proposition~\ref{P:III-cone-data},
\[
 \sum_{r\geq0}\dim R_r\,t^r
   =\frac{\sum_{i=0}^{bd}p_i t^i}{(1-t)^{ac+b}},\qquad
 p_0=1,\qquad p_i=p_{bd-i}.
\]
For $i\le\lfloor bd/2\rfloor$ the coefficients are given by
\[
 p_i=\sum_{j=0}^{i}(-1)^j\binom{ac+b}{j}
 \sum_{\substack{D\ {\rm dominant\ effective}\\ \ell(D)=i-j}}
       |W\cdot D|\, h^0(X,D),
\]
where \eqref{eq:dominant-series} and \eqref{eq:count-fiber} give finite
lattice counts for the degrees and dimensions. Section~V4 lists all six
numerators through their middle terms.
\end{theorem}

\begin{proof}
As in Lemma~\ref{L:III-exceptional-finiteness}, quotienting by
$ac+b$ linear parameters gives a graded Artinian Gorenstein algebra
of socle degree $bd$. Its Hilbert series is the numerator, and the
perfect pairing in complementary degrees gives the stated symmetry.
We therefore need only $\dim R_r$ through $r=\lfloor bd/2\rfloor$.

Order the simple roots $\alpha_i$ of Section~\ref{S:Mukai-lattice}
by taking first the differences of hyperplane classes, then the
Cremona root, then the differences of exceptional classes. Put
\[
 C=\bigl(-(\alpha_i,\alpha_j)\bigr)_{ij},\qquad
 u(D)=\bigl((D,\alpha_i)\bigr)_i,\qquad u_0=u(E_N).
\]
The column $u_0$ has last entry one and all other entries zero.
Each Weyl orbit has a unique dominant member $D$, characterized by
$u(D)\geq0$. Its stabilizer is the parabolic subgroup generated by
the reflections with $(D,\alpha_i)=0$.

By Lemma~\ref{L:marked-monoid}, the dominant effective classes of
level $r\ge0$ are given exactly by
\begin{equation}\label{eq:dominant-series}
 u\in\NN^{\rank\Pic(X)-1},\qquad
 v=C^{-1}(r u_0-u)\in\NN^{\rank\Pic(X)-1},\qquad
 D=rE_N+\sum_i v_i\alpha_i .
\end{equation}
Here $\NN$ includes zero. The entries of $C^{-1}$ are positive, so
$C^{-1}u\leq rC^{-1}u_0$ bounds every coordinate of $u$.

For each $D$ we count the labels in its fiber. Take an integral right
inverse to the degree map, written in row coordinates as a matrix $U$
with $U\mathsf D_X=I$. Let the rows of $K$ be a lattice basis of
the kernel. Then
\begin{equation}\label{eq:count-fiber}
 h^0(X,D)=\#\{x\in\ZZ^d:H_X(DU+xK)^{\mathsf T}\geq0\}.
\end{equation}
This follows from Theorem~\ref{T:III-Cox-theta}, since the labels
of degree $D$ are parametrized without repetition by $DU+xK$ before
imposing regularity. On the common Weyl-stable open set, the dimension
is constant on each orbit by Mukai pullback and the label count.
Multiplying \eqref{eq:count-fiber} by the orbit size and summing over
\eqref{eq:dominant-series} gives $\dim R_r$.

Multiplication by $(1-t)^{ac+b}$ now gives the formula for $p_i$.
For example, the $25$ dominant classes of level two on $X_4^\times$
contribute $101\,596\,681$ sections in total.

The calculation in \path{verification/relations/} checks that the
stacked matrix with blocks $U,K$ is unimodular. The level-$r$ slice
is $r$ times the convex hull of the primitive rays, so their kernel
coordinates give finite bounds after scaling by $r$. The programs
\path{hilbert.py} and \path{fibers.cpp} enumerate these slices and
record representatives, orbit sizes and counts in \path{dimensions.csv}.
\end{proof}

\subsection{Quadratic presentations}\label{SS:quadrics}

We turn to the question of Lesieutre and Park about the relations
among the level-one generators \cite[Remark~4.4]{LeP}. Write
$S=\operatorname{Sym}_{\CC}(R_1)$ and $I=\ker(S\to R)$, with
$R=\Cox(X)$ as above.

\begin{theorem}[Quadratic relations]\label{T:quadrics}
For a general finite Mukai blow-up the ideal $I$ is generated by its
degree-two part. In particular, the minimal number of relations is
\[
 \binom{\dim R_1+1}{2}-\dim R_2.
\]
For $S_8,X_3^7,X_4^8,X_2^\times$ and $X_3^\times$, the semigroup
algebra $\CC[\Xi_X\cap M]$ also has a quadratic presentation in its
Hilbert-basis generators.
\end{theorem}

The Pl\"ucker ideal is generated by quadrics. For del Pezzo surfaces
and for $\Bl_{n+3}\PP^n$ see \cite[Corollaries~6.2 and~7.11]{SX}
and, in degree one, \cite[Theorem~1.3]{TVV}. Belotti and Panizzut
proved the assertion for $X_3^7$ \cite{BelPan}. By
\eqref{eq:finite-list} it remains to treat $X_4^8$ and the three
products. We include $S_8$ and $X_3^7$ in the toric calculation.

Fix one of the six families of Proposition~\ref{P:III-cone-data}. In the notation of
Corollary~\ref{C:flat-theta-family}, let
\[
 I_{\mathcal S}=\ker\bigl(\CC[Y_h:h\in\mathcal H]\longrightarrow
 \CC[\mathcal S],\quad Y_h\longmapsto z^h\bigr),
 \qquad \mathfrak m=(Y_h:h\in\mathcal H).
\]
The level-one theta basis identifies $S$ with the same polynomial
ring. Write $W=W_{a,b,c}$. For a graded quotient $A$ of $S$ set
\[
 \beta_{i,D}(A)=\dim_{\CC}\operatorname{Tor}_i^S(A,\CC)_D .
\]
In particular, $\beta_{1,D}(R)=\dim(I/\mathfrak m I)_D$.

\begin{lemma}[Lifting syzygies]\label{L:lift-quadrics}
On a common nonempty Weyl-stable open set of marked configurations
there are integers $c_{i,D}\ge0$, zero for $i=0$, such that
\begin{equation}\label{eq:consecutive-cancellations}
 \beta_{i,D}(\CC[\mathcal S])-\beta_{i,D}(R)=c_{i,D}+c_{i+1,D}
 \qquad\text{for all }i,D.
\end{equation}
In particular,
\[
 \beta_{i,D}(R)\le\min_{w\in W}\beta_{i,wD}(\CC[\mathcal S]).
\]
The ideal $I$ has no minimal generator of level greater than $bd$.
\end{lemma}
\begin{proof}
Restrict the base in Corollary~\ref{C:flat-theta-family} to an affine
open neighborhood of the origin over which $\mathscr R$ is flat.
Form the Koszul complex on the $Y_h$ with coefficients in $\mathscr R$,
where $Y_h$ acts by $\Theta_h(u,z)$. In each Picard degree its terms
are finite locally free modules over the base. Only finitely many
degrees can contribute homology, even after passage to fibers.
Indeed, the homology modules are finite over the polynomial ring in
the $Y_h$ over this base and each $Y_h$ acts by a null homotopy.
Thus the homology is finite over the base, which has degree zero.
Outside its finite degree support the bounded complex is exact and
splits locally, so it stays exact on every fiber.

In the remaining degrees all the differentials simultaneously attain
their generic ranks on a dense open set. Let $c_{i,D}$ be the increase
from the rank at the origin to the generic rank of the differential
from position $i$ in degree $D$. Taking homology dimensions gives
\eqref{eq:consecutive-cancellations}. These dimensions are unchanged
by rescaling the variables. The image of the good open torus locus
in the coefficient quotient is open, and its inverse image under
$\chi$ contains a nonempty open set. Apply
Theorem~\ref{T:III-coefficient-chart} and Lemma~\ref{L:finite-cover-descent}.
In particular the Betti numbers are constant there. Intersect the
Weyl translates. Since Mukai pullback identifies the polynomial
presentations up to a change of basis and marking,
\[
 \beta_{i,D}\bigl(\Cox(X(p\cdot w))\bigr)
   =\beta_{i,wD}\bigl(\Cox(X(p))\bigr).
\]
This proves the bound by the minimum over the orbit.

For the level bound write $e=\dim R_1-(ac+b)>1$ and
$\delta=\sum_{h\in\mathcal H}\deg z^h+K_X$.
The Cohen--Macaulay property and the canonical module computation
in Lemma~\ref{L:III-exceptional-finiteness} give
\[
 \beta_{i,D}(R)=\beta_{e-i,\delta-D}(R),\qquad
 \ell(\delta)=e+bd .
\]
Indeed, dualizing the minimal free resolution into
$\omega_S=S(-\sum_h\deg z^h)$ resolves $\omega_R=R(K_X)$ in reverse
order. There are no linear relations, so minimality gives
$\ell(D)\ge i+1$ whenever $i>0$ and $\beta_{i,D}(R)\ne0$.
By symmetry $\ell(D)\le i+bd-1$ for $0<i<e$. Taking $i=1$ proves
the assertion.
\end{proof}

Write $h\preceq v$ if $v-h\in\mathcal S$. For $v\in\mathcal S$ put
\[
 \Delta_v=\left\{F\subseteq\mathcal H:
             \sum_{h\in F}h\preceq v\right\}.
\]
This is the squarefree divisor complex \cite[Section~1]{BrHe}.
In label sum $v$ the Koszul complex with coefficients in $\CC[\mathcal S]$
has a basis in position $i$ indexed by the $i$-element faces $F$,
with monomial coefficient $z^{v-\sum_{h\in F}h}$. Its differential
is the signed deletion of a vertex. Hence for $i\ge1$
\[
 \beta_{i,D}(\CC[\mathcal S])
   =\sum_{v\in\mathcal S_D}\dim_{\CC}\widetilde H_{i-1}(\Delta_v;\CC).
\]
In particular let $\Gamma_v$ be the graph with vertices
$h\preceq v$ in $\mathcal H$ and edges $h\ne k$ with $h+k\preceq v$.
It is the one-skeleton of $\Delta_v$, so
\begin{equation}\label{eq:divisor-components}
 \dim (I_{\mathcal S}/\mathfrak m I_{\mathcal S})_D
  =\sum_{v\in\mathcal S_D} \bigl(\#\pi_0(\Gamma_v)-1\bigr),
  \qquad \ell(D)\ge3 .
\end{equation}

\begin{proof}[Proof of Theorem~\ref{T:quadrics}]
For the five semigroup algebras in the statement,
Appendix~\ref{A:divisor-search} proves connectivity for all labels
of level at least three. The assertion for these algebras follows
from \eqref{eq:divisor-components}.

For $X_4^\times$ the essential reduction is to impose dominance on
the \emph{Picard degree} of $v$. By Lemma~\ref{L:lift-quadrics}
it suffices to test one degree per orbit. For a simple system
$\beta_i$ given by the eight opposite pairs in the doubled chart
of Appendix~\ref{A:product-coordinates}, we have
\begin{equation}\label{eq:pair-chamber}
 ((\deg v,\beta_i))_{i=1}^8=(v_i+v_{i+8})_{i=1}^8=:\lambda(v).
\end{equation}
Indeed the two variables of the $i$-th pair have pairing one with
$\beta_i$ and all others have pairing zero. These roots are the
simple roots of Section~\ref{S:Mukai-lattice} after interchanging
the two factors and reordering. We use the labels $v$, before
the sign change $\widehat v=-v$.

Appendix~\ref{A:dominant-search} proves connectivity for
\[
             3\le r\le17,\qquad \lambda(v)\ge0 .
\]
By \eqref{eq:divisor-components}, the toric ideal has no minimal
generators in these Picard degrees. Lemma~\ref{L:lift-quadrics}
now applies in all six families. For $X_4^\times$, $bd=16$, so the
calculation covers one level beyond the required range. Weyl transport
applies to the Cox fibers. Quadratic generation of the full toric ideal
in this case remains open.

Since $I$ has no linear relations, a basis of $I_2$ is a minimal set of
generators. The dimension formula follows by subtracting $\dim R_2$
from $\dim\operatorname{Sym}^2(R_1)$. For instance, $X_4^\times$ has
$2\,851\,864\,115$ independent quadrics by Theorem~\ref{T:level-series}.
Section~V4 gives the counts in all six cases. The outer symmetry
preserves the presentation up to graded isomorphism.
\end{proof}

The quadrics can be written down one Picard degree at a time. Choose
one pair for every sum $v=h+h'$ of level two. For each remaining
pair express the corresponding product in the chosen basis of products
of the same Picard degree. The coefficients are obtained by solving
with $C_D(u)$ in Lemma~\ref{L:III-Hilbert-generation}. Subtracting
these linear combinations gives independent quadrics, each with a
different unchosen pair.
\subsection{Section spaces of the nonexceptional level-one classes}
The exceptional degrees have square $-1$ and one section up to
scalar (Corollary~\ref{C:exceptional-level-one}). For the other
degrees, grouping the level-one labels by $-\widehat g\mathsf D_X$
gives $h^0(X,D)$ by Theorem~\ref{T:III-Cox-theta}. Section~V5 gives
representatives and orbit sizes. For $S_8,X_3^7,X_2^\times,X_3^\times$
there is one nonexceptional orbit in each family, with respective
section dimensions $2,3,4,4$. The first two systems consist of plane
cubics through eight points and quadrics through seven points of $\PP^3$.

For $X_4^8$, the two nonexceptional orbits are represented by
$2H-2E_1-\sum_{i=2}^8E_i$ and $-K_X$.
Translation by $K$ identifies the level-one effective slice with the convex hull of the vectors of
squared norm four in the positive $E_8$ lattice. Convexity bounds the squared norm by four, and the
lattice is even, so its points in the hull have squared norm $4,2$ or $0$. Symmetry puts the origin in
the hull. For each root $\alpha$, choose an orthogonal root $\beta$. Then $\alpha$ is the midpoint of the two
vectors of squared norm four $\alpha+\beta$ and $\alpha-\beta$.
Projection from the double point identifies the first nonexceptional
system with quadrics through seven points of $\PP^3$. The anticanonical
dimension six also follows from the Fano small modification \cite{Xi}.

For $X_4^\times$ there are four nonexceptional Weyl orbits, represented by
\[
\begin{aligned}
 D_1&=H_1+H_2-2E_1-2E_2-\sum_{3}^{7}E_i,&
 D_3&=H_1+2H_2-2\sum_{1}^{7}E_i,\\
 D_5&=3H_1+3H_2-5E_1-4\sum_{2}^{7}E_i,& D_7&=-K.
\end{aligned}
\]
The subscript on $D_j$ is its square. Translation by $K_X$ gives
squared norms $6,4,2,0$ in the positive $E_8$ lattice. The four
systems have dimensions $4,12,28,56$, respectively. Jet evaluation
modulo $1009$ gives independent upper bounds equal to these counts
(Section~V5 and \path{verification/jet_ranks/jet_ranks.csv}).
A nonzero minor modulo $1009$ remains nonzero in characteristic zero,
while the theta basis supplies the lower bounds.

\section{Strict inclusion in the Cox ring}\label{S:III-strictness}

By Lemma~\ref{L:marked-monoid}, every variable has positive integral
level, since its degree is effective and only scalars have degree zero. Hence the level-one part of the ordinary algebra is spanned by
single variables. As each is proportional to a theta function, it
suffices to find a regular level-one label that is neither a mutable
nor a frozen variable label.

\begin{lemma}[An obstruction from parallel arrows]\label{L:III-Kronecker-obstruction}
Suppose a skew-symmetric mutable quiver admits a reddening sequence. Let $P_i$ be the indecomposable
projective at vertex $i$. We choose the convention in which the initial variable at $i$ has weight
$-\varepsilon_i$, and $b_{pq}>0$ counts arrows giving maps $P_q\to P_p$. If $b_{pq}=a\geq2$, then
$\varepsilon_p-\varepsilon_q$ cannot be the mutable presentation weight of a reachable cluster variable of
the full quiver.
\end{lemma}
\begin{proof}
Choose a reduced nondegenerate potential. Its completed Jacobian algebra is finite-dimensional by
\cite[Corollary~5.2]{KellerMGS}. A reachable variable has a rigid minimal projective
presentation. We use the dual decorated representation, whose presentation weight
is $-g_{\rm mut}$ \cite[Section~7, preceding Lemma~7.2, and Corollary~7.3]{DF},
\cite[Theorem~5.1 and Corollary~7.2]{DWZII}. Its two terms share no indecomposable
summand. The identity on such a summand is nonzero modulo the arrow radical, whereas every composition
with the minimal differential vanishes there. It would therefore give a nonzero class in the space
$E(f,f)$ computed below. Thus a reachable variable of the proposed weight would have a presentation
$f:P_q\to P_p$ with $E(f,f)=0$.

Let $\mathfrak r$ be the arrow ideal. The reduced potential has no quadratic terms, so its Jacobian
relations lie in $\mathfrak r^2$. Hence the $a$ arrows in $\Hom(P_q,P_p)$ are independent modulo
$\mathfrak r^2$. Both endomorphism rings act by scalars modulo the radical, so
$\End(P_p)f+f\End(P_q)$ has image contained in $\CC\bar f$ modulo $\mathfrak r^2$. Thus
\[ \dim E(f,f)= \dim\frac{\Hom(P_q,P_p)} {\End(P_p)f+f\End(P_q)}\geq a-1>0, \]
contradicting rigidity.
\end{proof}

\begin{theorem}\label{T:III-strict}
For $S_8,X_3^7,X_4^8$, and $X_n^\times$ with $2\leq n\leq4$, on the common open locus of
Theorem~\ref{T:III-Cox-theta},
\[ \mathcal A(\Sigma_X)\subsetneq\mathcal U(\Sigma_X)=\Cox(X). \]
\end{theorem}
\begin{proof}
Use the coordinates of Appendix~\ref{A:computation-coordinates} and the sign convention
$\widehat g=-g$. Let $\varepsilon_i$ denote the $i$th coordinate row in the full extended lattice. For each
family we give the label, a mutation word read from left to right, and the ordered mutable positions
$(p,q)$ in the terminal seed.
\[
\begin{array}{c|c|c|c}
 X&\widehat g&\text{word}&(p,q)\\\hline
 S_8&-\varepsilon_1+\varepsilon_2-\varepsilon_{11}&(3,4)&(2,1)\\
 X_3^7&-\varepsilon_1+\varepsilon_2-\varepsilon_{11}&(5,6)&(2,1)\\
 X_4^8&-\varepsilon_4+\varepsilon_5-\varepsilon_{13}&(10,11)&(5,4)\\
 X_2^\times&-\varepsilon_2+\varepsilon_6&(8,7)&(6,2)\\
 X_3^\times&-\varepsilon_1+\varepsilon_7-\varepsilon_8&(9,12,11,4,7,1)&(5,7)\\
 X_4^\times&\varepsilon_4-\varepsilon_{12}-\varepsilon_{17}
 &(10,11)&(4,12).
\end{array}
\]
Each label differs from the frozen labels, has degree of level one, and satisfies
$H_X\widehat g^{\mathsf T}\leq0$. Proposition~\ref{P:III-cone-data} therefore gives regularity.

After the mutations in each row, the mutable part of the transported label is $\varepsilon_p-\varepsilon_q$,
and the terminal exchange matrix has $b_{pq}=+2$. With $\widehat g=-g$, mutation at $k$ gives
\begin{equation}\label{eq:signed-label-transport}
\widehat g'_k=-\widehat g_k,\qquad
 \widehat g'_j=\widehat g_j+
 \begin{cases}[b_{kj}]_+\widehat g_k,&\widehat g_k\geq0,\\
 [-b_{kj}]_+\widehat g_k,&\widehat g_k\leq0,
 \end{cases}\quad(j\ne k).
\end{equation}
For example, the $X_4^\times$ label has degree $-K_X$.
Its entries at $10,11$ vanish, so the two mutations leave it fixed
and give $b_{4,12}=2$.

By Proposition~\ref{P:III-reddening} the terminal mutable quiver
admits a reddening sequence in every case. Lemma~\ref{L:III-Kronecker-obstruction}
rules out a reachable variable of the indicated weight. The level-one
observation above and linear independence of the theta basis now give
strict inclusion.
\end{proof}

\begin{remark}
There is also a direct check of regularity. By theta reciprocity,
the nonnegative locus of each frozen order is convex and contains
all reachable labels. The first five labels above are midpoints of
two reachable labels. The last is a convex combination of four with
weights $(2,1,1,2)/6$. The file \path{cone_checks/strictness.py}
gives the paths and verifies these identities.
\end{remark}

\appendix
\section{Section identities and field generation}\label{A:terminal-proofs}
For the six-point blow-up of $\PP^4$, four degree-zero ratios recover the projective
coordinates. For $\PP^4\times\PP^4$, we prove the exchange identities of
Section~\ref{SS:II-product-E8}, check regularity and coprimality, and give a rational inverse
in Appendix~\ref{II-E8-sec:field}.

\subsection{The six-point blow-up of \texorpdfstring{$\PP^4$}{P4}}\label{A:fourfold-inverse}
\begin{lemma}\label{L:II-fourfold-field}
The tuple~\eqref{eq:II-fourfold-tuple} generates $\Frac R_{2,5}$.
\end{lemma}
\begin{proof}
We first recover a general point $[m_1:m_2:m_3:m_4:h]$ of $\PP^4$ from the degree-zero ratios
\[ q=\frac{B_-}{B_+},\qquad v=\frac VU,\qquad z=\frac{D_1D_2D_3}{AC},\qquad w=\frac{F_\kappa}{A}. \]
The corresponding ratios of Cox sections are $B_-/B_+$, $Q_-/Q_+$,
$e_6D_1D_2D_3/(AC)$, and $e_6f/A$. Only $w$ involves $h$, so $q,v,z$ suffice
to recover the four middle coordinates.

The hyperplanes through the first two projected points give convenient linear coordinates. Write
\[ \alpha=m_3-(t_1+t_2)m_2+t_1t_2m_1,\qquad \beta=-m_4+(t_1+t_2)m_3-t_1t_2m_2. \]
Then $C_{12j}=\beta+t_j\alpha$. Work in the affine chart $\alpha=1$ and set
$T=C_{123}C_{124}=(\beta+t_3)(\beta+t_4)$. The given ratios determine $D_1D_2/(UT)$:
the identities $A=UB_+(1-t_5vq)$ and $D_3C_{124}=B_+(q-t_3)$ imply
\[ \lambda:=\frac{D_1D_2}{UT}=\frac{z(1-t_5vq)}{q-t_3}. \]
Expanding the two cubic determinants in \eqref{eq:II-fourfold-cubic-determinants} on this chart gives
$B_+=D_1D_2-VT$ and $\beta B_-=UT-t_3t_4D_1D_2$. Divide both equalities by $UT$. The first gives
$B_+/(UT)=\lambda-v$, so the second becomes a linear equation for $\beta$:
$\beta q(\lambda-v)=1-t_3t_4\lambda$.

It remains to recover $m_2,m_3$. Multiplying out the definitions of $D_1,D_2$ gives
\[ (m_3-t_2m_2)D_1=U+t_1V\beta,\qquad (m_3-t_1m_2)D_2=U+t_2V\beta . \]
Multiplying these identities and using $D_1D_2=U\lambda T$ expresses a second ratio in the quantities already recovered:
\[ K:=\frac{(m_3-t_1m_2)(m_3-t_2m_2)}{U} =\frac{(1+t_1v\beta)(1+t_2v\beta)}{\lambda T}. \]
Using $\alpha=1$ and the definition of $\beta$, the numerator on the left can also be written as $m_3+t_1t_2V$ or as $U-m_2\beta$. Consequently,
$c=m_3/U=K-t_1t_2v$ and $d=m_2/U=(1-K)/\beta$ are known. The identity
$K=U(c-t_1d)(c-t_2d)$ then determines $U$, and hence $m_3=cU$ and
$m_2=dU$. Solving the defining equations of $\alpha,\beta$ gives the remaining middle coordinates:
\[ m_1=\frac{1-m_3+(t_1+t_2)m_2}{t_1t_2},\qquad m_4=-\beta+(t_1+t_2)m_3-t_1t_2m_2. \]
Finally, $F_\kappa=UVh-\kappa VA_0-UA_1$ gives $h=(wA+\kappa VA_0+UA_1)/(UV)$.

All divisions are valid on a nonempty open set. For example, take $t_i=i$, $\kappa=2$ and
$(m_1,m_2,m_3,m_4,h)=(2,3,7,11,17)$ before normalizing by $\alpha=2$. This gives
$\beta=2$, $q=23/12$, $v=-5/16$, and $\lambda=-1/80$ on the chart, with
$(c-t_1d)(c-t_2d)=1/16$. Thus $q,v,z,w$ generate $\CC(\PP^4)$.
The degrees of $A,B_+,Q_+,C,D_1,D_2,D_3$ form a Picard basis, since their coordinate matrix in
$(H,E_1,\ldots,E_6)$ has determinant $-1$. Proposition~\ref{P:Cox-field-generation} now gives the Cox fraction
field.
\end{proof}

\subsection{Evaluation determinants for the product construction}
\label{SS:evaluation-determinants}

The exchanges for the product in Section~\ref{SS:II-product-E8} use four determinants formed from a common
set of evaluation points. We first write them using a partition of the points. A second formula, using a
single alternating determinant on the whole list, will show that the partition does not affect the result.

Let $S$ be a domain over $\kk$, let $0\ne F\in S$, and suppose $P,Q\in S[z]$ satisfy
\[ P(x)Q(y)-P(y)Q(x)=(y-x)F L(x,y),\qquad L(x,y)\in S[x,y]. \]
This identity makes $L$ symmetric and gives
$K(x,y):=P(x)Q(y)-yFL(x,y)=P(y)Q(x)-xFL(x,y)$.
For a list $I=(z_1,\ldots,z_N)$ of distinct points of $\kk$, use the convention
$\Delta(I)=\prod_{i<j}(z_i-z_j)$. In a partition $I=A\sqcup B$, each sublist keeps its order in $I$.
The notation $Ix$ or $Ixy$ appends the indicated points in that order.

For $|I|=2r\geq2$, we take $|A|=|B|=r$ and define
\[ \cE_I=\frac{\det(L(a,b))_{a\in A,b\in B}}{\Delta(A)\Delta(B)},\qquad \cG_I=\frac{\det(K(a,b))_{a\in A,b\in B}}{F^{r-1}\Delta(A)\Delta(B)}. \]
We also set $\cE_\varnothing=1$ and $\cG_\varnothing=F$.
For $|I|=2r+1$, we take $|A|=r+1$ and $|B|=r$, and define
\[
 \cP_I=\frac{\det\bigl((L(a,b))_{b\in B}\mid P(a)\bigr)_{a\in A}}{\Delta(A)\Delta(B)},\qquad
 \cQ_I=\frac{\det\bigl((aL(a,b))_{b\in B}\mid Q(a)\bigr)_{a\in A}}{\Delta(A)\Delta(B)}.
\]

\begin{proposition}\label{P:evaluation-identities}
All four families lie in $S$ and are independent of the partition and the order of the arguments.
For any even list $I$, including the empty list, we have
\begin{equation}\label{eq:odd-product}
 \cP_{Ix}\cQ_{Iy}=(-1)^{|I|/2}
 \bigl(\cE_I\cG_{Ixy}+y\cG_I\cE_{Ixy}\bigr).
\end{equation}
For any odd list $J$, we have
\begin{equation}\label{eq:even-product}
\begin{aligned}
 \cG_{Jx}\cE_{Jy}&=(-1)^{(|J|-1)/2}
 (\cP_J\cQ_{Jxy}-x\cP_{Jxy}\cQ_J),\\
 \cE_{Jx}\cG_{Jy}&=(-1)^{(|J|-1)/2}
 (\cP_J\cQ_{Jxy}-y\cP_{Jxy}\cQ_J).
\end{aligned}
\end{equation}
All arguments occurring in each identity are assumed distinct.
\end{proposition}
\begin{proof}
Only $\cG_I$ has a possible nonunit denominator in its defining formula. Its numerator is the determinant
of $(P(a)Q(b))_{a,b}-F(bL(a,b))_{a,b}$. By multilinearity in the columns, we may expand the determinant
by choosing each column from one of the two matrices. The first matrix has rank at most one, so each
nonzero determinant uses at least $r-1$ columns from the second matrix. This proves
divisibility by $F^{r-1}$ in $S$.

To eliminate the partition, use an evaluation matrix with one row for each point in the whole list.
For $p,q\geq0$ and $\epsilon\in\{0,1\}$, let $D_{p,q}^{\epsilon}(I)$ be its determinant, with row at $z$
given by
\[ (z^\epsilon P(z),\ldots,z^{\epsilon+p-1}P(z), Q(z),\ldots,z^{q-1}Q(z)),\qquad p+q=|I|. \]
For the even list take $|I|=2r$ with $r\geq1$, and for the odd list take $|J|=2r+1$ with $r\geq0$. Then
\begin{equation}\label{eq:alternating-evaluation}
\begin{aligned}
 \cE_I&=(-1)^{r(r+1)/2}\frac{D_{r,r}^0(I)}{F^r\Delta(I)},&
 \cG_I&=(-1)^{r(r-1)/2}\frac{D_{r,r}^1(I)}{F^{r-1}\Delta(I)},\\
 \cP_J&=(-1)^{r(r+1)/2}\frac{D_{r+1,r}^0(J)}{F^r\Delta(J)},&
 \cQ_J&=(-1)^{r(r-1)/2}\frac{D_{r,r+1}^1(J)}{F^r\Delta(J)},
\end{aligned}
\end{equation}
It suffices to prove these formulas in $\Frac S$. The determinants on the right use the full list, and
permuting its points changes each determinant and its Vandermonde factor by the same sign.

For the common calculation take $|B|=r$, $|A|=r+\delta$ with $\delta=0$ or $1$. For two polynomials $U,V$,
let $D(U,V)$ be the alternant on the ordered list $(A,B)$ with columns $z^jU(z)$ for $0\leq j<r+\delta$,
followed by $z^jV(z)$ for $0\leq j<r$. Define
\[ C_{U,V}(a,b)=\frac{U(a)V(b)-U(b)V(a)}{b-a}. \]
Let $J_\delta$ be the determinant of $(C_{U,V}(a,b))_{a\in A,b\in B}$, with the column $(U(a))_{a\in A}$
appended when $\delta=1$. We claim
\[ D(U,V)=(-1)^{r(r+1)/2}\prod_{a\in A,\,b\in B}(a-b)\,J_\delta . \]
For the calculation use the row order $(A,B)$. Write $T(z)=\prod_{b\in B}(z-b)$. In each group of columns,
replace the successive powers of $z$ by $T(z)/(z-b)$ in the order of $B$, adding the monic polynomial
$T(z)$ to the $U$-columns when $\delta=1$. The change of basis has determinant $\Delta(B)$ in each group. Indeed, evaluation at
$B$ sends the new polynomials of degree $<r$ to the diagonal entries $T'(b)$, and the extra monic polynomial
does not change the determinant.

Now subtract $U(b)/V(b)$ times each new $V$-column from the corresponding $U$-column. In the rows $B$ only
the diagonal entries $V(b)T'(b)$ remain. In the rows $A$ the modified $U$-columns have entries
$-T(a)C_{U,V}(a,b)/V(b)$, with $T(a)U(a)$ in the extra column when present. Expanding along the rows $B$
and removing the factors $T(a)$ leaves $J_\delta$. The $r$ minus signs from the kernel columns and the sign
in $\prod_b T'(b)=(-1)^{r(r-1)/2}\Delta(B)^2$ give $(-1)^{r(r+1)/2}$. The two factors $\Delta(B)$ from the
basis changes cancel. This proves the claim, including when some $V(b)=0$, since the resulting identity
is polynomial in the evaluation values.

Divide by $\Delta(A,B)=\Delta(A)\Delta(B)\prod_{a,b}(a-b)$. Taking $(U,V)=(P,Q)$ gives the formulas
for $\cE$ and $\cP$ because $C_{P,Q}=FL$. Taking $(U,V)=(zP,Q)$ gives the formula for $\cG$ because
$C_{zP,Q}=-K$. For $\cQ$ use $(U,V)=(Q,zP)$ and the identity
\[ C_{Q,zP}(a,b)=P(b)Q(a)-aFL(a,b). \]
Subtract $P(b)$ times the appended $Q$-column from each kernel column. The remaining $r$ columns contribute
$(-F)^r$. Moving the $r+1$ multiples of $Q$ past the $r$ multiples of $zP$ contributes the sign
$(-1)^{r(r+1)}=1$. This gives the last formula in \eqref{eq:alternating-evaluation}.

Both products now follow from the Desnanot--Jacobi identity
\cite[Section~2.3]{Krattenthaler}. First let $|I|=2r$. Write
$\mathsf e,\mathsf g$ for $D^0_{r,r}(I),D^1_{r,r}(I)$,
$\mathsf e_+,\mathsf g_+$ for the corresponding determinants on
$Ixy$ with $r$ replaced by $r+1$, and
\[
 \mathsf p_t=D^0_{r+1,r}(It),\qquad
 \mathsf q_t=D^1_{r,r+1}(It)\quad(t=x,y).
\]
The empty determinants are one. Use the last two rows in both large
determinants, deleting the columns $P,z^r Q$ in $\mathsf e_+$
and $z^{r+1}P,Q$ in $\mathsf g_+$. This gives
\[
 \begin{aligned}
 \mathsf g\mathsf e_+&=\mathsf p_x\mathsf q_y-\mathsf p_y\mathsf q_x,\\
 \mathsf e\mathsf g_+&=x\mathsf p_x\mathsf q_y-y\mathsf p_y\mathsf q_x .
 \end{aligned}
\]
In the second identity, deleting the first $Q$-column leaves a
factor $z$ in each remaining row. Cancel the common product over
$I$, treating the arguments as indeterminates so the identity
persists at zero. Subtract $y$ times the first equation from the
second to obtain $(x-y)\mathsf p_x\mathsf q_y$. In
\eqref{eq:alternating-evaluation} the signs for
$\cE_I\cG_{Ixy},\cG_I\cE_{Ixy},\cP_{Ix}\cQ_{Iy}$ are
$+1,-1,(-1)^r$, respectively. The common power is $F^{2r}$ and
$\Delta(I)\Delta(Ixy)=(x-y)\Delta(Ix)\Delta(Iy)$, proving
\eqref{eq:odd-product}.

For \eqref{eq:even-product}, write $|J|=2r+1$ and abbreviate
\[
\begin{aligned}
 \mathsf e_t&=D_{r+1,r+1}^0(Jt),&
 \mathsf g_t&=D_{r+1,r+1}^1(Jt) \quad(t=x,y),\\
 \mathsf p&=D_{r+1,r}^0(J),&
 \mathsf q&=D_{r,r+1}^1(J),\\
 \mathsf p_+&=D_{r+2,r+1}^0(Jxy),&
 \mathsf q_+&=D_{r+1,r+2}^1(Jxy).
\end{aligned}
\]
Apply the same identity to $\mathsf p_+$ using the rows $x,y$
and the first and last $P$-columns, $P(z),z^{r+1}P(z)$. Deleting both pairs leaves $\mathsf q$. Deleting
one row leaves the list $Jt$ with $t=x$ or $y$. Deleting the first $P$-column shifts the powers of $P$ up
by one and gives $\mathsf g_t$, while deleting its last column gives $\mathsf e_t$. Thus
\begin{equation}\label{eq:evaluation-DJ-P}
 \mathsf p_+\mathsf q
 =\mathsf g_y\mathsf e_x-\mathsf e_y\mathsf g_x.
\end{equation}
For $\mathsf q_+$ use the same rows and the columns $Q(z),z^{r+1}Q(z)$. The doubly deleted minor is
$(\prod_{z\in J}z)\mathsf p$, by factoring $z$ from each remaining row. The corresponding singly deleted
minors are $(\prod_{z\in Jt}z)\mathsf e_t$ and $\mathsf g_t$. Canceling the common factor gives
\begin{equation}\label{eq:evaluation-DJ-Q}
 \mathsf p\mathsf q_+
 =y\mathsf e_y\mathsf g_x-x\mathsf g_y\mathsf e_x.
\end{equation}
We cancel with the arguments treated as indeterminates. The resulting polynomial identity holds even
when one of the arguments is zero. Adding $x$ or $y$ times \eqref{eq:evaluation-DJ-P} to \eqref{eq:evaluation-DJ-Q} gives
\[ \mathsf p\mathsf q_+ +x\mathsf p_+\mathsf q=(y-x)\mathsf g_x\mathsf e_y,\qquad \mathsf p\mathsf q_+ +y\mathsf p_+\mathsf q=(y-x)\mathsf e_x\mathsf g_y. \]
To normalize the first identity, \eqref{eq:alternating-evaluation} gives
\[ \cG_{Jx}\cE_{Jy}= \frac{(-1)^{r+1}\mathsf g_x\mathsf e_y}{F^{2r+1}\Delta(Jx)\Delta(Jy)},\qquad \cP_J\cQ_{Jxy}-x\cP_{Jxy}\cQ_J= \frac{\mathsf p\mathsf q_+ +x\mathsf p_+\mathsf q}{F^{2r+1}\Delta(J)\Delta(Jxy)}. \]
Since $\Delta(J)\Delta(Jxy)=(x-y)\Delta(Jx)\Delta(Jy)$, the resulting sign is $(-1)^r$. The second identity
has the same normalization. This proves \eqref{eq:even-product}.
\end{proof}

\subsection{The common supporting cubic and its coefficients}\label{A:E8-coefficients}

The common supporting triple can be recovered from a recurrence for the two moment sequences. In the coordinates of Section~\ref{SS:II-product-E8}, their middle terms are $(x_1,x_2,x_3,x_4)=(d,c,b,a)$ and $(y_1,y_2,y_3,y_4)=(u,s,t,r)$. A linear combination of the three points with parameters $z_1,z_2,z_3$ has moments $x_j=\sum_i\alpha_i z_i^j$; the second factor has the same form with its own weights.

Suppose the three parameters are the roots of $z^3-\sigma_1z^2+\sigma_2z-\lambda$. Both moment sequences then satisfy the associated order-three recurrence. The two equations involving only the middle coordinates are $a=\sigma_1b-\sigma_2c+\lambda d$ and $r=\sigma_1t-\sigma_2s+\lambda u$. On $J=ct-bs\ne0$, they determine $\sigma_1,\sigma_2$ in terms of $\lambda$:
\[ \sigma_1=\frac{cr-as+(ds-cu)\lambda}{J},\qquad \sigma_2=\frac{br-at+(dt-bu)\lambda}{J}. \]
The end coordinates impose the node relations $x_5+\kappa_1x_0=h$ and $y_5+\kappa_2y_0=v$. Substituting the expressions for $\sigma_1,\sigma_2$ reduces these relations to two quadratic equations, $\mathscr P(\lambda)=\mathscr Q(\lambda)=0$, where
\[ \mathscr P(\lambda)=A^\vee\lambda^2+U\lambda-\kappa_1B^\vee, \qquad \mathscr Q(\lambda)=A\lambda^2+T\lambda+\kappa_2B. \]
Indeed, the recurrence gives $x_0=(b-\sigma_1c+\sigma_2d)/\lambda$ and $x_5=\sigma_1a-\sigma_2b+\lambda c$. Multiplication by $J\lambda$ changes $x_5+\kappa_1x_0-h$ and $y_5+\kappa_2y_0-v$ into $-\mathscr P(\lambda)$ and $\mathscr Q(\lambda)$, respectively.

Eliminating $\lambda$ now gives the incidence equation. In descending powers of $\lambda$, the coefficient matrix of the two quadratics has minors $\kappa_2D^*,\kappa_2C,\kappa_2D$ in column pairs $12,13,23$. The resultant is the square of the middle minor minus the product of the other two,
so $\Res_\lambda(\mathscr P,\mathscr Q)=-\kappa_2^2JF$. The factor $J$ comes from the
solution for $\sigma_1,\sigma_2$. The next lemma shows that $F$ defines the incidence hypersurface.

\begin{lemma}\label{L:II-E8-incidence}
The expression $F$ defines an absolutely irreducible polynomial of bidegree $(5,5)$. It vanishes to order
exactly seven at a general smooth point of the paired nodal curve. Its zero locus is the closure of pairs
lying on the two planes spanned by the images of a common divisor of three points.
\end{lemma}
\begin{proof}
On the open subset $t\ne0$ of $J=0$, we have $c=bs/t$. Write
\[ n=br-at,\qquad \nu=dt-bu,\qquad Z=\kappa_2tR_1(as-bt)+\kappa_1Q(bs^2-dt^2). \]
Direct substitution gives
\[ C=-\frac{n\nu Z}{\kappa_2t^3},\qquad D=-\frac{n^2Z}{\kappa_2t^3},\qquad D^*=-\frac{\nu^2Z}{\kappa_2t^3}. \]
Thus the numerator $DD^*-C^2$ vanishes on a dense open subset of the irreducible hypersurface $J=0$.
Dividing by $J$ gives a polynomial of bidegree $(5,5)$.

For irreducibility, first pass to the fraction field of the middle coordinates. The affine map $(h,v)\mapsto(D,D^*)$ has determinant
$-J^2C/\kappa_2$, so it is invertible over this field. In these coordinates, $F$ is a nonzero scalar multiple of $DD^*-C^2$. Since $C\ne0$ in the coefficient field, this polynomial is absolutely irreducible.

It remains to exclude a factor depending only on the middle coordinates. The coefficients of $h^2,v^2$ in $F$ are $-JAB/\kappa_2$ and $\kappa_1JA^\vee B^\vee/\kappa_2^2$, respectively.
Each of the four mixed forms is prime: it is linear in one coordinate tuple, with relatively prime
coefficients given by the three minors of a two-row Hankel matrix. The forms $A,B$ are not proportional,
and the same holds for $A^\vee,B^\vee$; the two pairs have different bidegrees. Consequently, any prime dividing every coefficient of $F$, viewed as a polynomial in $h,v$, must divide $J$. The derivative
\[ \left.\partial_hF\right|_{J=0}=\frac{n\nu Z(nQ-\kappa_2\nu R_1)}{\kappa_2^2t^4} \]
is nonzero, so $J$ does not divide $F$. Gauss's lemma therefore proves absolute irreducibility in the full polynomial ring.

To identify the hypersurface, eliminate first the constant terms and then the quadratic terms of the two end equations. This gives
\[ B\mathscr P+kB^\vee\mathscr Q=C\lambda^2+D\lambda,\qquad A\mathscr P-A^\vee\mathscr Q=-\kappa_2(D^*\lambda+C). \]
At a general point of $F=0$, we have $JC\ne0$ and $DD^*=C^2$. Therefore $\lambda=-C/D^*=-D/C$ makes both right-hand sides zero. The coefficient matrix on the left has determinant $-C$, so $\mathscr P(\lambda)=\mathscr Q(\lambda)=0$. The second identity also shows that this common root is unique.

For fixed general middle coordinates, $(D,D^*)$ are affine coordinates in $(h,v)$, and $F=0$ becomes the hyperbola $DD^*=C^2$. Along this hyperbola, $\lambda=-D/C$ takes every nonzero value. The resulting planes form a dense open subset of the pencil through the two middle points in $\PP^3$. The plane with coefficients $(1,-\sigma_1,\sigma_2,-\lambda)$ meets the twisted cubic $[z^3:z^2:z:1]$ at the roots of the supporting cubic.

A general plane in this pencil has three distinct finite nonzero intersection points with the twisted cubic. Indeed, the general line through the two middle points misses the curve. The pencil therefore restricts to a base-point-free degree-three map on the curve, which is separable in characteristic zero. For three distinct nonzero roots, the first three moments recover the weights in each factor by an invertible Vandermonde system. The recurrence and the two end relations then recover all the original coordinates.

General pairs on the two planes satisfy the resultant equation with $J\ne0$, and the preceding reconstruction shows that the incidence image contains a dense open subset of $F=0$. The incidence variety over distinct triples is irreducible, with fiber $\PP^2\times\PP^2$. Its image closure is consequently the whole hypersurface $F=0$.

We finish by proving the exact vanishing order. Work at a smooth parameter $\theta\ne0,\infty$ in the charts $d=u=1$. Both middle vectors are $(\theta^3,\theta^2,\theta,1)$, and $h=\theta^4+\kappa_1/\theta$, $v=\theta^4+\kappa_2/\theta$. The matrices defining $A,B,A^\vee,B^\vee$ have rank one there, so their determinants vanish to order at least two. The forms $U,T$ also have order at least two: they vanish at the point, and the middle-coordinate terms $U-Jh$, $T+Jv$ have differentials $-h\,dJ$, $v\,dJ$, respectively. Since $J=0$, it follows that $dU=dT=0$. The formulas for $C,D,D^*$ now give order at least four for each.

To determine the exact orders needed for $F$, vary only $b=\theta^2+\beta$ and $t=\theta^2+\tau$. On this slice, $J=\theta(\tau-\beta)$, $A=\beta\tau-\tau^2$, and $B=-\theta A$. Together with the preceding lower bounds, these restrictions show that $J,A,B$ have exact orders one, two, and two in the full local ring. The identity $JF=DD^*-C^2$ then gives order at least seven for $F$. If its order were at least eight, its second derivative with respect to $h$ would have order at least six. However, $\partial_h^2F=-2JAB/\kappa_2$ has exact order five. Thus $F$ has exact order seven.
\end{proof}

\begin{lemma}\label{L:II-E8-C-prime}
For $k\ne0,1$, the form $C$ is absolutely irreducible.
\end{lemma}
\begin{proof}
Let $X=(a,b,c,d)$ and $Y'=(r,t,s,u)$ be the middle vectors. Translating $X$ by a multiple of $Y'$ preserves $A,B$ and gives
\[ C(X+\lambda Y',Y')=C(X,Y')+(k-1)\lambda AB. \]
After inverting $t$, take coordinates $a-br/t,c-bs/t,d-bu/t,b/t$. The first three are translation-invariant,
and $C$ is linear in $b/t$ with coefficient $(k-1)AB$. After also inverting $A,B$, its coefficient is a unit,
so $C$ is prime. In the original ring any further prime factor must divide $ABt$.

Modulo $A$, one has $C=BA^\vee$, and $A$ does not divide $A^\vee$. Modulo $B$, one has $C=kAB^\vee$, and $B$
does not divide $B^\vee$. For example, with $(r,t,s,u)=(2,3,5,7)$, the first vector $(1,2,3,5)$ has $A=0$,
$BA^\vee\ne0$, while $(5/4,2,3,6)$ has $B=0$, $AB^\vee\ne0$. At $t=0$, the specialization
$(a,b,c,d;r,s,u)=(0,1,0,0;0,1,1)$ gives $C\ne0$. Hence none of the inverted primes divides $C$, and the
original form is prime. The localization and the nonvanishing tests work over the algebraic closure as well.
\end{proof}

\paragraph{Polynomiality of the two cubics.}
The expressions for $\cP,\cQ$ in~\eqref{II-E8-eq:pq} are polynomials of bidegree $(3,3)$. To see the
divisibility by $J$, work on $J=0$ with $t\ne0$, where
\[ H(z)=-nz((s/t)z-1),\qquad G(z)=\nu z((s/t)z-1). \]
The restriction formulas in the proof of Lemma~\ref{L:II-E8-incidence} give, with one common nonzero rational
factor $Z_0$,
\[ C=-n\nu Z_0,\qquad D=-n^2Z_0,\qquad D^*=-\nu^2Z_0. \]
Both numerators in \eqref{II-E8-eq:pq} vanish on this dense open subset of $J=0$. Since $J$ is prime, $J$
divides both in the polynomial ring.

The leading and constant coefficients satisfy
\[ [z^3]\cP(z)=\cQ(0)=C,\qquad \cP(0)=D,\qquad [z^3]\cQ(z)=D^*. \]
On the open subset of $F=0$ used in Lemma~\ref{L:II-E8-incidence}, write $\lambda=-D/C=-C/D^*$. Then
$\cP/C=\cQ/D^*=(H-\lambda G)/J$. Its coefficients are those of the cubic
$z^3-\sigma_1z^2+\sigma_2z-\lambda$ from the recurrences. Thus evaluation at a marked parameter tests whether
it belongs to the common supporting divisor. Formula~\eqref{II-E8-eq:pq} extends the evaluations
polynomially away from $F=0$.

\paragraph{Identities for the two kernels.}
The expression $L(x,y)$ in~\eqref{II-E8-eq:L} is symmetric in its evaluation arguments and has bidegree $(1,1)$ in the two tuples of middle coordinates. Expansion gives
\[ L(x,y)=\frac{H(x)G(y)-H(y)G(x)}{J(x-y)}. \]
The symmetry of $K(x,y)$ follows from
\begin{equation}\label{II-E8-eq:bezout}
\cP(x)\cQ(y)-\cP(y)\cQ(x)=(y-x)FL(x,y).
\end{equation}
To obtain this identity, take the determinant of the two linear combinations in \eqref{II-E8-eq:pq} and use
\eqref{II-E8-eq:basic}.

\paragraph{The geometry of the smaller kernel.}
Projection from the two points with parameters $x,y$ gives a degree-three series on each curve. Two of its sections pull back to $z(z-x)(z-y)$ and $z^2(z-x)(z-y)$ in the original degree-five series. They give the linear forms
\[ b-(x+y)c+xy d,\qquad a-(x+y)b+xy c \]
in the first factor and the corresponding forms in the second. On both curves the ratio of the second form to the first is $z$. Equating the two ratios and clearing denominators gives \eqref{II-E8-eq:L}.

This equation vanishes along the paired curve. At either specified parameter all four entries of the determinant vanish, so its order there is at least two.

\paragraph{The three-by-three coefficient matrix.}
In the basis $(1,z,z^2)$, the kernel $L$ has coefficient matrix
\begin{equation}\label{II-E8-eq:M}
M=\begin{pmatrix}
n&-\ell_0&J\\
-\ell_0&J+q&-\nu\\
J&-\nu&w
\end{pmatrix},\qquad \det M=C_0.
\end{equation}
The \emph{Chow hypersurface} of the projected twisted cubic
consists of the lines that meet it, and its equation has Pl\"ucker degree three \cite[Chapter~4]{GKZ}. If the
line contains the point with parameter $z$, choose that point as one of the two spanning vectors. This changes
the determinant for $L$ by a nonzero scalar. The two entries from that vector in $L(x,z)$ vanish for every
$x$, so $(1,z,z^2)^{\mathsf T}$ lies in the kernel of $M$. Thus $C_0$ vanishes on the inverse image of the
Chow hypersurface under the map from independent ordered middle vectors to the Grassmannian of lines. This map
is a locally trivial $\mathrm{GL}_2$-bundle. The reduced irreducible equation pulls back to a reduced
irreducible equation there. Dependent pairs have codimension three, so its polynomial pullback has no other
factor. The pullback and $C_0$ both have bidegree $(3,3)$, so they agree up to a scalar. For example, $C_0=1$ at
the pair of middle vectors $(1,2,3,4)$ and $(2,3,5,7)$, so the scalar is nonzero.

The B\'ezout determinant also gives
\begin{equation}\label{II-E8-eq:resultantpq}
\Res_z(\cP,\cQ)=F^3C_0.
\end{equation}
We take the resultant of the two homogeneous binary cubics. The determinant of their B\'ezout matrix in
\eqref{II-E8-eq:bezout} is $F^3\det M$, with the chosen sign of the resultant \cite[Chapter~12]{GKZ}.

\subsection{Termination of the interpolation sequence}\label{A:E8-identities}\label{II-E8-sec:termination}
Proposition~\ref{P:evaluation-identities} proves all exchanges before the last interpolation step. To understand the last step, use the fact that $L$ has degree at most two in each evaluation argument. For six parameters partitioned into two triples, the evaluation matrix factors as $V_1MV_2^{\mathsf T}$, where the rows of each $V_i$ are $(1,z,z^2)$ at the corresponding triple. The two evaluation determinants cancel the Vandermonde factors in the definition of $\cE_I$, so $\cE_I=\det M=C_0$.

Next fix a four-element set $I$ and vary a fifth parameter $z$. Each five-point determinant in \eqref{eq:alternating-evaluation} has degree at most five in $z$, because only its last row depends on $z$. It vanishes when $z$ equals any argument in $I$, since two rows then coincide. Division by $\Delta(Iz)/\Delta(I)$ therefore leaves a polynomial of degree at most one. Thus both $\cP_{Iz}$ and $\cQ_{Iz}$ are affine-linear in the additional parameter.

Write $p_I=\cP_{I0}$ and $q_I=[z]\cQ_{Iz}$. The other two coefficients follow directly from the evaluation matrices. In $D_{3,2}^0(Iz)$, only the entry $z^2\cP(z)$ contributes to the coefficient of $z^5$ in the last row; its minor is $D_{2,2}^0(I)$, with positive cofactor sign. In $D_{2,3}^1(I0)$, the only nonzero entry in the last row is $\cQ(0)=C$. After factoring the four arguments in $I$ out of the remaining rows, the minor is again $D_{2,2}^0(I)$. Their product cancels the additional Vandermonde factor. Hence
\[ \cP_{Iz}=p_I+zC\cE_I,\qquad \cQ_{Iz}=C\cE_I+zq_I. \]
Subtracting the two orders of $x,y$ in
\eqref{eq:odd-product} for $|I|=4$ gives
\[
 \cP_{Ix}\cQ_{Iy}-\cP_{Iy}\cQ_{Ix}
    =(y-x)\cG_I\cE_{Ixy}.
\]
Substituting the two affine-linear expressions and
$\cE_{Ixy}=C_0$ yields $p_Iq_I=C^2\cE_I^2+C_0\cG_I$.

Consequently, with $I=1234$,
\begin{equation}\label{II-E8-eq:fiveexchanges}
\cP_{12345}q_I=C\cE_I\cQ_{12345}+C_0\cG_I,\qquad
\cQ_{12345}p_I=C\cE_I\cP_{12345}+\zeta_5C_0\cG_I.
\end{equation}
Moreover,
\[ \cP_{12345}+\zeta_6\cQ_{12345} =p_I+(\zeta_5+\zeta_6)C\cE_I+\zeta_5\zeta_6q_I. \]
This expression is symmetric in $\zeta_5,\zeta_6$. It is the numerator of the exchange partner of $e_6$.

\paragraph{Divisibility at \texorpdfstring{$C$ and $C_0$}{C and C0}.}
For a set $I$ of five marked parameters, write $\rho_I=\prod_{z\in I}z$. We prove that both quotients
\begin{equation}\label{II-E8-eq:headpartners}
N_I=\frac{\rho_I A\cP_I+\kappa_2B\cQ_I}{C},\qquad
N_I^0=\frac{B\cQ_I-A\cP_I}{C_0}
\end{equation}
are polynomial by reducing the numerators modulo the corresponding prime divisors.

Partition $I=A_3\sqcup B_2$. Let $a_1,a_2,a_3$ and $b_1,b_2$ be the elementary symmetric functions of the two sets, respectively, and write $v_B=(b_2,-b_1,1)^{\mathsf T}$. The coordinates of $v_B$ are the coefficients of the monic quadratic with roots in $B_2$. We will express the two bordered determinants in the form
\[ \cP_I=\frac{C H_I+C_0D}{J},\qquad \cQ_I=\frac{C G_I+\rho_I C_0D^*}{J}, \]
where
\[
\begin{aligned}
H_I&=v_B^{\mathsf T}\adj(M)
 (Ja_3,n-Ja_2,Ja_1-\ell_0)^{\mathsf T},\\
G_I&=v_B^{\mathsf T}\adj(M)
 (Ja_2-\nu a_3,wa_3-Ja_1,J)^{\mathsf T}.
\end{aligned}
\]
To derive the coefficient vectors, reduce the last column modulo $g(z)=z^3-a_1z^2+a_2z-a_3$. This leaves its three evaluations on $A_3$ unchanged. For $\cP_I$, the coefficient vector of $H\bmod g$, in the basis $(1,z,z^2)$, is exactly the column in the definition of $H_I$. The coefficient vector of $G$ is the last column of $M$.

For $\cQ_I$, first factor the parameter out of each evaluation row. The product of these factors is $a_3$. At the roots of $g$, the identity $a_3/z=z^2-a_1z+a_2$ shows that the column in $G_I$ is the coefficient vector of $a_3G/z\bmod g$. The coefficient vector of $H/z$ is the first column of $M$.

For either determinant, change from evaluation at the three points of $A_3$ to coefficients in $(1,z,z^2)$. After division by the two Vandermonde factors, expansion along the last column pairs its coefficient vector with $v_B^{\mathsf T}\adj(M)$. The terms involving a column of $M$ simplify by $\adj(M)M=C_0\,\mathrm{Id}$. They contribute $C_0D$ and $\rho_I C_0D^*$, respectively, since $\rho_I=a_3b_2$. This proves the two bordered formulas.

These formulas first give divisibility by $C$. Modulo $C$, the first numerator in \eqref{II-E8-eq:headpartners}, multiplied by $J$, reduces to
$\rho_I C_0(AD+\kappa_2BD^*)$, which vanishes by \eqref{II-E8-eq:basic}. Since $C$ is prime and does not divide $J$, it divides the numerator itself.

For divisibility by $C_0$, consider a general point of $C_0=0$. The line through the two middle points meets the twisted cubic at $[z^3:z^2:z:1]$, and $Me(z)=0$, where $e(z)=(1,z,z^2)^{\mathsf T}$. The matrix $M$ has rank two generically on this hypersurface. For example, for the line spanned by $(1,1,1,1)$ and $(2,3,5,7)$, its first and last diagonal entries are $-1,-2$, and their $2\times2$ principal minor is $-2$. Since $M$ is symmetric, every row of $\adj(M)$ is therefore proportional to $e(z)^{\mathsf T}$.

Pair the column in $H_I$, plus $z$ times the column in $G_I$, with $e(z)$. The result is
\[ a_3(J-\nu z+wz^2)+z(n-\ell_0z+Jz^2)=0 \]
by the last and first equations of $Me(z)=0$. It follows that $H_I=-zG_I$.

There is a corresponding relation between the mixed forms. Viewed as a linear form in the first middle vector, $B+zA$ vanishes both at $(z^3,z^2,z,1)$ and at the second middle vector. It therefore vanishes on their span, which contains the first middle vector. Thus $B=-zA$. Substitution of these two relations into the bordered formulas gives $J(B\cQ_I-A\cP_I)=0$ on a dense open subset of $C_0=0$. Since $C_0$ is prime and does not divide $J$, it divides $B\cQ_I-A\cP_I$.

\subsection{Vanishing orders, primality, and coprimality}\label{A:E8-regularity}
\paragraph{Vanishing orders at the marked points.}\label{II-E8-sec:prime}
Consider a smooth point of the paired curve with finite nonzero parameter $z$. The kernel $L(x,y)$
vanishes there and has order at least two if $z=x$ or $z=y$, by
\eqref{II-E8-eq:L}. All middle minors vanish there. In particular $H(x)$ and $G(x)$ have order at
least one. The identities $H(x)=xL(x,0)$ and $G(x)=[y^2]L(x,y)$ raise both bounds to two at
$z=x$. On the general locus $C,D,D^*$ have order at least four and $J$ has order one.
Thus \eqref{II-E8-eq:pq} gives order at least four for $\cP(x),\cQ(x)$, increasing to five at $z=x$.

In an evaluation determinant, a marked parameter in the row set raises the order of its whole row by
one. The same holds for a parameter in the column set. For $\cG_I$, each entry
$K(x,y)=\cP(x)\cQ(y)-yFL(x,y)$ has order at least eight, increasing to nine when $z=x$ or $z=y$.
Since $F$ has exact order seven by Lemma~\ref{L:II-E8-incidence}, dividing the determinant by
$F^{r-1}$ subtracts $7(r-1)$. Multilinearity now gives the bounds
\[
\begin{array}{c|c}
\text{family}&\text{order at }z\\ \hline
\cE_I,\quad |I|=2r&r+\mathbf1_{z\in I}\\
\cG_I,\quad |I|=2r&r+7+\mathbf1_{z\in I}\\
\cP_I,\cQ_I,\quad |I|=2r+1&r+4+\mathbf1_{z\in I}.
\end{array}
\]
Here $z\in I$ means that $z$ is one of the marked parameters indexed by $I$.

For $I=12345$ and $z=\zeta_6$, these bounds give order at least six for each odd form. The exchange at $e_6$ requires order at least seven for their particular linear combination. We prove the extra cancellation using the coefficient matrix $M$.

Write $M_1$ for the linear part of $M$ at the paired point and $b_z=(1,z,z^2)^{\mathsf T}$. Since $L(x,z)$
has order at least two for every $x$, its linear part gives $M_1b_z=0$. The cubic part of $\det M$ is therefore $\det M_1=0$, so $C_0$ has order at least four. By symmetry, every row of
$\adj(M_1)$ is proportional to $b_z^{\mathsf T}$; this remains true when the adjugate is zero.

The contractions defining $H_I,G_I$ in Appendix~\ref{A:E8-identities} have order at least three. Their cubic terms use $\adj(M_1)$ and the linear parts of the two coefficient vectors. For the combination $H_I+zG_I$, the pairing of those linear parts with $b_z$ vanishes by the last and first equations of $M_1b_z=0$. Hence $H_I+zG_I$ has order at least four. The bordered determinant identities give
\[ J(\cP_I+z\cQ_I)=C(H_I+zG_I)+C_0(D+z\rho_I D^*). \]
Both terms on the right have order at least eight. Since $J$ has exact order one, division by $J$ proves the required order at least seven for $\cP_I+z\cQ_I$.

To check exactness it suffices to find one specialization where the coefficient at each lower bound is
nonzero. Take $\zeta_i=i$ and $(\kappa_1,\kappa_2)=(2,3)$. In the affine charts with $d,u$ fixed
and nonzero, take the lines
\[
\begin{aligned}
 X_z(\epsilon)&=(z^4+2\epsilon,z^3+3\epsilon,z^2+5\epsilon,z,z^5+2+7\epsilon),\\
 Y_z(\epsilon)&=(z^4+11\epsilon,z^3+13\epsilon,z^2+17\epsilon,z,z^5+3+19\epsilon).
\end{aligned}
\]
For each of the fifteen initial forms, take the coefficient at its predicted power of $\epsilon$ on each of the eight lines $z=1,\ldots,7,11$. The product of these $120$ coefficients is $17$ modulo $101$, so every form attains its lower bound along all eight lines. At $z=6$, the coefficient of $\epsilon^7$ in $\cP_{12345}+6\cQ_{12345}$ is $97$ modulo $101$. Thus the extra vanishing order required at the sixth point is also exact.

All these nonvanishing conditions hold on a common nonempty open set. The verification package records the exact values for this calculation and the irreducibility tests below in \path{verification/appendix_A5/}.

The replacement interpolation forms satisfy the same lower bounds with their own index sets.
For $p_I,q_I$, use the affine-linear identities in the additional parameter from
Appendix~\ref{A:E8-identities}. Each coefficient is a linear combination of the values at two distinct parameters away from the marks, so it satisfies the same lower bound. For the polynomial quotients $N_I,N_I^0$, multiplication by $A$ or $B$ adds two to the bound for the odd forms. Division by $C$ or $C_0$ then subtracts four on the locus where their orders are exact.

\paragraph{Primality and four-point forms.}
Lemma~\ref{L:II-E8-incidence} and its proof give primality of $A,B,F$. The forms $C,C_0$ both
have bidegree $(3,3)$. The first is prime by Lemma~\ref{L:II-E8-C-prime}, and the second is
the irreducible Chow equation identified after
\eqref{II-E8-eq:M}. The rank-two bilinear form $\cE_{12}=L(\zeta_1,\zeta_2)$ is irreducible as well.

For the remaining primality tests, we continue with the specialization $\zeta_i=i$, $(\kappa_1,\kappa_2)=(2,3)$. Proving absolute irreducibility at this specialization proves it for general parameters, because the reducible locus in a fixed bidegree is closed. Indeed, each nontrivial splitting of the bidegree defines a projective multiplication map. The reducible forms are the union of the images of these maps, and there are only finitely many such splittings.

We need a four-point calculation both for $\cE_{1234}$ and for three possible factors below. Choose identical projective frames in the two copies of $\PP^3$ that send the four points of the projected twisted cubic to the coordinate points.

The order bound at a marked point continues to hold when a parameter is $0$ or $\infty$. To see this, homogenize the marked parameters in both the evaluation determinant and the parametrization of the twisted cubic. Vanishing to order at least three is a closed condition, expressed by the vanishing of all jets through order two. It therefore extends to these parameters.

A monomial of bidegree $(2,2)$ has order at least three at all four paired coordinate points only if each index occurs at most once. Hence the four-point form is a linear combination of $X_iX_jY_kY_l$ with $\{i,j,k,l\}=\{1,2,3,4\}$. After inverting the $Y_i$, set $Z_i=X_i/Y_i$ and divide by $\prod_iY_i$. This gives a quadric $\sum_{i<j}c_{ij}Z_iZ_j$. Evaluating
at $X=\mathbf e_i+\mathbf e_j$ and $Y=\mathbf e_k+\mathbf e_l$ in
the four-point frame gives, up to a common scalar,
\[
 (c_{12},c_{13},c_{14},c_{23},c_{24},c_{34})=(1,-a,a-1,a-1,-a,1).
\]
Here $a=4$ for $(1,2,3,4)$ and $(0,1,2,3)$, while $a=2$ for
$(1,2,3,\infty)$ and $(0,1,2,\infty)$, using the normalized leading
coefficient at infinity.
Both symmetric coefficient matrices have zero row sums. With $c_{ij}$ as the off-diagonal entries, the principal minor on indices $1,2,3$ is $2c_{12}c_{13}c_{23}\ne0$.
The quadrics have rank three and are therefore absolutely irreducible. Since all six coefficients are
nonzero, no $Y_i$ divides the original form. Thus irreducibility after inverting the $Y_i$
implies irreducibility before localization. In particular $\cE_{1234}$ is prime.

\paragraph{The six odd interpolation forms.}
Write $R=\overline{\QQ}[a,b,c,d,r,t,s,u]$ for the ring of middle coordinates, with fraction field
$K_R$. We view the forms as polynomials in the two remaining coordinates $h,v$. By Gauss's lemma
we must prove irreducibility over $K_R$ and exclude any irreducible factor in $R$ dividing every
coefficient (a \emph{content factor}). For the odd forms, irreducibility over $K_R$ follows
once we show they are nonconstant and affine-linear in $h,v$. We use their derivatives to
identify the only possible content factors.

For $I=1,123,12345$, partition $I=I'\sqcup I''$ with $|I'|=|I''|+1$ and define
\[
\begin{aligned}
 \mathsf h_I^\epsilon&=
 \frac{\det\bigl((x^\epsilon L(x,y))_{y\in I''}\mid H(x)\bigr)_{x\in I'}}
 {\Delta(I')\Delta(I'')},\\
 \mathsf g_I^\epsilon&=
 \frac{\det\bigl((x^\epsilon L(x,y))_{y\in I''}\mid G(x)\bigr)_{x\in I'}}
 {\Delta(I')\Delta(I'')}.
\end{aligned}
\]
Linearity in the last column gives
\[ J\cP_I=C\mathsf h_I^0+D\mathsf g_I^0, \qquad J\cQ_I=D^*\mathsf h_I^1+C\mathsf g_I^1. \]
Since $\partial_hD=JB$, $\partial_vD=-kJB^\vee$,
$\partial_hD^*=-JA/\kappa_2$, and $\partial_vD^*=-JA^\vee/\kappa_2$, we have
\[
\begin{aligned}
 \partial_h\cP_I&=B\mathsf g_I^0,&
 \partial_v\cP_I&=-kB^\vee\mathsf g_I^0,\\
 \partial_h\cQ_I&=-A\mathsf h_I^1/\kappa_2,&
 \partial_v\cQ_I&=-A^\vee\mathsf h_I^1/\kappa_2.
\end{aligned}
\]
The mixed forms $B,B^\vee$ are coprime because they are primes of different bidegrees. The same holds for $A,A^\vee$.
Any content factor divides both derivatives. Hence it divides $\mathsf g_I^0$ for $\cP_I$, or
$\mathsf h_I^1$ for $\cQ_I$.

Each of these candidates is prime. For $|I|=1$ they are the rank-two bilinear forms $G(1),H(1)$.
For $|I|=3$, substituting $G(x)=[y^2]L(x,y)$ and $H(x)=xL(x,0)$ identifies them, up to scalar,
with the four-point forms for $(1,2,3,\infty)$ and $(0,1,2,3)$. For $|I|=5$ the bordered
identities of Appendix~\ref{A:E8-identities} give $C_0$ and $120C_0$, respectively.

To exclude the candidate $\mathsf g_I^0$, reduce $J\cP_I=C\mathsf h_I^0+D\mathsf g_I^0$
modulo it. It suffices to show it divides neither $C$ nor $\mathsf h_I^0$. The corresponding
test for $\mathsf h_I^1$ uses $J\cQ_I=D^*\mathsf h_I^1+C\mathsf g_I^1$.
The two bordered forms at each fixed $\epsilon$ have the same bidegree, so divisibility by the
candidate prime would force proportionality. We test this at two pairs of middle coordinates,
\[ v_0=(1,2,3,4;2,3,5,7),\qquad v_1=(2,3,5,7;3,5,7,11). \]
For functions $f,g$ of the middle coordinates, write
$[f,g]=f(v_0)g(v_1)-f(v_1)g(v_0)$. For $I=1,123,12345$, form the two minors $[\mathsf g_I^0,\mathsf h_I^0]$ and $[\mathsf h_I^1,\mathsf g_I^1]$. The product of all six is $42$ modulo $101$, so none of the six pairs is proportional. Each candidate of smaller bidegree than
$C$ is nonassociated to the prime $C$, and $[C_0,C]=-4/3$ distinguishes the remaining candidate
from $C$. Thus all six odd forms are primitive over $R$. Their derivative formulas show that they are
nonconstant affine-linear polynomials over $K_R$, so all six are absolutely irreducible.

\paragraph{The two even interpolation forms.}
We check primitivity of $\cG_{12},\cG_{1234}$ in the variables $h,v$ and irreducibility over $K_R$
in the variables $D,D^*$. The affine change of coordinates has determinant $-J^2 C/\kappa_2$, so it is invertible
over $R[(JC)^{-1}]$. The rank-one determinant expansion in Proposition~\ref{P:evaluation-identities}
expresses each form as a sum of terms involving $\cP(x)\cQ(y)$ or $F$, with coefficients depending
only on the middle coordinates. Hence its degree in each of $D,D^*$ is at most one.

First define
\[ \tau_{x,y}=(\ell_0J-n\nu)+(nw-J^2)(x+y) +(J\nu-\ell_0w)xy. \]
The coefficients of $h^2,v^2$ in $\cG_{12}$ are
\[ -\frac{2AB}{\kappa_2}\tau_{1,2},\qquad \frac{2\kappa_1A^\vee B^\vee}{\kappa_2^2}\tau_{1,2}. \]
The products $AB$ and $A^\vee B^\vee$ are coprime. The minor relation
$\ell_0\nu-nw=Jq$ gives $\tau_{1,2}=L(0,2)G(1)-G(0)L(1,2)$, the four-point form for
$(0,1,2,\infty)$ up to scalar.
Thus $\tau_{1,2}$ is prime and is the only possible content factor of $\cG_{12}$.
It divides neither $J$ nor $C$, since both are prime of different bidegree. After inverting $JC$,
the change to $D,D^*$ is still invertible modulo $\tau_{1,2}$. In these coordinates the coefficient
of $D$ alone is $C G(1)G(2)/J^2$. Neither bilinear form $G(1),G(2)$ is divisible by the
$(2,2)$-form $\tau_{1,2}$, so this coefficient is nonzero modulo $\tau_{1,2}$. Hence $\cG_{12}$ has no content factor.

For $\cG_{1234}$, the coefficients of $h^2,v^2$ are
\[ [h^2]\cG_{1234}=-\frac{24AB}{\kappa_2}C_0, \qquad [v^2]\cG_{1234}= \frac{24\kappa_1A^\vee B^\vee}{\kappa_2^2}C_0. \]
The only possible content factor is now $C_0$. Since it is coprime to $JC$, the change to $D,D^*$ remains invertible after reduction modulo $C_0$. The coefficient of $D$ alone is $C\mathsf b/J^2$, where
\[
\begin{split}
\mathsf b={}&-3L(1,3)G(2)G(4)-4L(2,4)G(1)G(3)\\
 &+4L(1,4)G(2)G(3)+3L(2,3)G(1)G(4).
\end{split}
\]
Both $\mathsf b$ and $C_0$ have bidegree $(3,3)$. At the two pairs used above,
\[ (C_0(v_0),\mathsf b(v_0))=(1,-6),\qquad (C_0(v_1),\mathsf b(v_1))=(-4,256). \]
Their determinant is $232$, so $C_0$ does not divide this coefficient. Thus $\cG_{1234}$ is primitive over $R$ as well.

It remains to check the two forms over $K_R$. Write each as
$\alpha DD^*+\beta D+\gamma D^*+\delta$. If it factors nontrivially, the bidegrees of its factors in
$D,D^*$ must be $(1,0)$ and $(0,1)$, so $\alpha\delta-\beta\gamma=0$. At
$(a,b,c,d;r,t,s,u)=(2,3,5,7;13,17,19,23)$, the determinants for $\cG_{12}$ and $\cG_{1234}$ are respectively $90$ and $77$ modulo $101$, so both are nonzero. The two forms are therefore absolutely irreducible over $K_R$, and primitivity
gives irreducibility in $R[h,v]$. This completes the specialization proof of generic primality.
The exact vanishing orders remove all exceptional factors from the corresponding Cox sections. Each therefore defines the prime strict transform of its ambient hypersurface.

\paragraph{Coprimality of the exchanges.}
For the initial forms, bidegrees and point orders distinguish all pairs except $A,B$, $C,C_0$,
and the pairs $\cP_I,\cQ_I$ with the same index set. The mixed forms $A,B$ were distinguished
in the proof of Lemma~\ref{L:II-E8-incidence}, and $[C_0,C]\ne0$ distinguishes $C,C_0$.
The $(h,v)$-gradients of $\cP_I,\cQ_I$ have directions $(B,-kB^\vee)$, $(A,A^\vee)$, up to
nonzero scalars in $K_R$. Their determinant is $C\ne0$, so the two forms are nonproportional.
These distinctions persist on the general parameter locus.

We now compare each initial prime with its first exchange partner. The partners $A^\vee,B^\vee$
have different bidegree from $B,A$, respectively, and are prime. Replacing a mark in an interpolation
form preserves generic primality by relabeling. The partners of types $\cE,\cG$ have different
bidegrees from the entries they replace. For the partners that interchange the two odd families,
the change of mark changes the point orders. Thus none of these partners is divisible by the replaced prime.

For $I=12345$ the remaining quotients at $C,C_0$ satisfy
\[ \partial_vN_I=-\rho_I C_0,\qquad \partial_hN_I^0=-(1+\rho_I/\kappa_2)AB. \]
Since $C,C_0$ are independent of $h,v$, divisibility of a quotient by the corresponding prime
would force divisibility of its derivative. The first derivative is nonzero modulo $C$, and the
second is nonzero modulo $C_0$ on the general parameter locus.

Finally take $I=1234$, with $\rho_I=\prod_{z\in I}z$. The exchange partner $q_I$ has the bidegree
of $\cP_{I\zeta_5}$, and $p_I$ has that of $\cQ_{I\zeta_5}$. Divisibility would therefore force
proportionality in each pair. By coefficient extraction, the gradients of $p_I,q_I$ have the directions
$(B,-kB^\vee)$, $(A,A^\vee)$, respectively. Neither vanishes, since
$\partial_h p_I=BC_0$ and $\partial_h q_I=-\rho_I AC_0/\kappa_2$. Thus the gradient of each partner is independent of that of the prime it replaces. At $e_6$, the distinguished numerator has
exact order seven at the sixth point. Removing the prescribed exceptional power leaves no $e_6$ factor.

\subsection{A rational inverse for the product construction}\label{II-E8-sec:field}
We recover a general pair in $\PP^4\times\PP^4$ from the following eight degree-zero ratios,
written in ambient coordinates.
\begin{equation}\label{II-E8-eq:invariants}
\frac AB,\quad\frac C{C_0},\quad
\frac{\cP_1}{\cQ_1},\quad\frac{\cP_{123}}{\cQ_{123}},\quad
\frac{\cP_{12345}}{\cQ_{12345}},\quad
\frac{\cG_{12}}{F\cE_{12}},\quad
\frac{\cG_{1234}}{F\cE_{1234}},\quad\frac F{\cQ_{12345}}.
\end{equation}
In the Cox ring the last ratio is $e_6f/\cQ_{12345}^{\mathrm{st}}$. In the other seven ratios the
exceptional factors cancel.

\paragraph{Interpolation at five marked parameters.}
Write $R_i=\cP(\zeta_i)/\cQ(\zeta_i)$. We recover these values successively in the order of the marks. The first is the given ratio $\cP_1/\cQ_1$. For $j=2,3,4,5$, let $I_j=(\zeta_1,\ldots,\zeta_j)$, and let
$s_j$ be the given ratio $\cG_{I_j}/(F\cE_{I_j})$ for even $j$ and $\cP_{I_j}/\cQ_{I_j}$ for odd $j$. The first step already illustrates the reconstruction: the definitions of $K,L$ give $R_2=R_1(s_2+\zeta_1)/(s_2+\zeta_2)$.

The evaluation determinants give the same linear reconstruction at every subsequent step. In
$D_{p,q}^\epsilon(I_j)$ of \eqref{eq:alternating-evaluation}, divide row $i$ by $\cQ(\zeta_i)$ and
denote the resulting determinant by $d_{p,q}^\epsilon$. Its first $p$ entries in row $i$ are powers
of $\zeta_i$ times $R_i$, and its last $q$ entries are powers of $\zeta_i$. The normalizing factors in
\eqref{eq:alternating-evaluation} give
\[ s_{2r}=(-1)^r\frac{d_{r,r}^1}{d_{r,r}^0},\qquad s_{2r+1}=(-1)^r\frac{d_{r+1,r}^0}{d_{r,r+1}^1}. \]
At step $j$, the previously recovered values determine every row except the last. Expanding in that row and clearing the denominator gives a linear equation for $R_j$. The coefficient of $R_j$ is nonzero at the specialization given below, so this equation recovers $R_j$ rationally on a nonempty open set.

\paragraph{Selecting the pair of cubics.}
The five recovered values determine a pencil of pairs of cubics. For polynomials $p,q$ of degree at most three, impose $p(\zeta_i)=R_iq(\zeta_i)$ for $1\le i\le5$, together with $[z^3]p=q(0)$. On the open set considered below, these are six independent linear equations in eight coefficients. Their solution space $V$ therefore has dimension two. We use the two given ratios $C/C_0$ and $F/\cQ_{12345}$ to select $[\cP,\cQ]$ from the projective line $\PP(V)$.

For each $i$, the equation $q(\zeta_i)=0$ defines a line in $V$ consisting of pairs with a common root at $\zeta_i$. Hence its defining linear form divides the restriction to $V$ of the resultant of the two homogeneous binary cubics. The five lines are distinct on our open set. Their product therefore divides this homogeneous polynomial of degree six, leaving a linear form $\Lambda(p,q)=\Res(p,q)/\prod_iq(\zeta_i)$ on $V$. Let $\gamma(p,q)=[z^3]p$. We will determine the desired point of $\PP(V)$ by the ratio $\Lambda/\gamma$.

Take $j=5$ in the preceding row division and write $K_5=-d_{2,3}^1/\Delta(I_5)$. Then $K_5$ is determined by the five values $R_i$, and
$F^2\cQ_{12345}=K_5\prod_i\cQ(\zeta_i)$. Combining this identity with $\Res(\cP,\cQ)=F^3C_0$ from \eqref{II-E8-eq:resultantpq} and with $\gamma(\cP,\cQ)=C$, we obtain
\[ \frac{\Lambda(\cP,\cQ)}{\gamma(\cP,\cQ)} =K_5\,\frac{F}{\cQ_{12345}}\frac{C_0}{C}. \]
Every factor on the right is known. The forms $\Lambda,\gamma$ are independent on $V$, as verified below, so their ratio determines a unique point of $\PP(V)$. Choosing the representative with $\gamma=1$ recovers $p=\cP/C$ and $q=\cQ/C$.

\paragraph{Recovering the projective coordinates.}
The coefficients $\eta=p(0)$ and $\xi=[z^3]q$ give $D/C$ and $D^*/C$, respectively. Solving
\eqref{II-E8-eq:pq} for the two polynomials in the middle minors gives
\[ \frac HJ=\frac{p-\eta q}{1-\eta\xi},\qquad \frac GJ=\frac{q-\xi p}{1-\eta\xi}. \]
The denominator is $1-\eta\xi=-JF/C^2$ by \eqref{II-E8-eq:basic}. To recover actual coordinate vectors, choose representatives of the two projective points with $J=B=1$. This normalization is rational and unique on $JB\ne0$: since $J,B$ have bidegrees $(1,1)$, $(1,2)$, respectively, multiply the first vector by $B/J^2$ and the second by $J/B$.

After this normalization, $A$ equals the known ratio $A/B$, and the preceding polynomial identities determine $H,G$ themselves. Their coefficients in $H=z^3-\ell_0z^2+nz$ and $G=wz^2-\nu z+1$ recover $n,\ell_0,\nu,w$.

To recover $(r,t,s,u)$, use the definitions of the minors and $J=1$ to write
$r=\ell_0t-ns$ and $u=\nu s-wt$. Substituting in $A=rw-t\nu+s$ and $B=un-s\ell_0+t$ gives
\[
 \begin{pmatrix}\ell_0w-\nu&1-nw\\1-nw&n\nu-\ell_0\end{pmatrix}
 \binom{t}{s}=\binom{A}{1}.
\]
Its determinant equals $C_0=\det M$ by \eqref{II-E8-eq:M}, using $dr-au=\ell_0\nu-nw$ in this
normalization. Thus the system determines $t,s$ and hence $r,u$.

The first middle vector is now determined up to translation by the second. Indeed, $X_0=(-n/t,0,1/t,\nu/t)$ has the recovered middle minors, and any other such vector differs from $X_0$ by a multiple of $Y_0=(r,t,s,u)$: all two-by-two minors of their difference with $Y_0$ vanish. Write the desired vector as $X_0+\lambda Y_0$. We know $C_0=\det M$, and therefore $C=(C/C_0)C_0$. The translation identity in Lemma~\ref{L:II-E8-C-prime} determines the remaining scalar:
\[ \lambda=\frac{C-C(X_0,Y_0)}{(k-1)AB}. \]
Finally, $D=\eta C$ and $D^*=\xi C$ are known. Their defining equations are affine-linear in the two remaining coordinates $h,v$, with determinant $-J^2C/\kappa_2$ by the proof of Lemma~\ref{L:II-E8-incidence}. Solving this final system recovers both projective points.

All divisions and rank conditions used above hold on a common nonempty open set. To verify nonemptiness,
take
\[ X=(2,3,5,7,11),\quad Y'=(13,17,19,23,29),\quad \kappa_1=2,\quad\kappa_2=3,\quad\zeta_i=i. \]
Order the coefficients of $p$ and then $q$ by ascending powers of $z$. The first six columns of the
interpolation system have determinant $215$ modulo $1009$. Use the last two coordinates as coordinates
on $V$. The product of the ten pairwise determinants of the forms $q(\zeta_i)$ is $208$ modulo $1009$,
and the determinant of $\Lambda,\gamma$ is $128$ modulo $1009$. The remaining denominators are nonzero
at the same point. The supplement performs the successive rational operations and recovers the two
projective points over $\QQ$.

The eight ratios in \eqref{II-E8-eq:invariants} therefore generate the degree-zero field. The degrees of
the first eight entries of \eqref{eq:II-E8-tuple} have determinant one in $(H_1,H_2,E_1,\ldots,E_6)$
and form a Picard basis. Proposition~\ref{P:Cox-field-generation} now gives generation of $\Frac R$.
This field has transcendence degree $8+8=16$, so the sixteen entries of the tuple are algebraically
independent.

\section{Coordinates for the seed calculations}\label{A:computation-coordinates}
We specify the orders of the variables and Picard bases used for the Weyl transformations, principal
coefficients, and regular theta cones. We number the variables from one and read mutation words from left to
right. Relabeling a seed transports both the Picard degrees and the scalar coefficient pairs. Negating its
extended exchange matrix interchanges the two terms of each exchange relation.

We index the rows of $\widetilde B$ by the mutable variables and the columns by the full tuple. Each row of
the degree matrix $\mathsf D$ gives the Picard coordinates of the corresponding variable. For the cone calculations
we use the signed label $\widehat g=-g$ as a row vector. Its Picard degree is $-\widehat g\mathsf D$ and the cone
inequalities are $H_X\widehat g^{\mathsf T}\leq0$ (Appendix~\ref{A:cone-calculations}).

\subsection{Coordinate orders}\label{A:numerical-charts}
The six seeds used for the cone calculations have variable orders
\[
\begin{array}{c|l}
 S_8&(y,x,l_1,l_2,l_3,e_4,e_5,e_6,e_7,e_8;f)\\
 X_3^7&(U_2,U_1,e_3,e_4,e_5,e_6,e_7,z_2,z_1;F_2,F_1)\\
 X_4^8&(A,B_+,B_-,Q_+,Q_-,C,D_1,D_2,D_3,e_6,e_7,e_8;f)\\
 X_n^\times&(x_1,\ldots,x_d,y_1,\ldots,y_d;\mathbf f).
\end{array}
\]
In the three products, $d=4,6,8$ is the number of mutable variables in each of the two layers, and
$\mathbf f$ is the frozen tuple. The hyperplane classes precede the exceptional classes in each Picard
basis. Place the exceptional copies consecutively at the distinguished
position in the order of Part~II. For $S_8$ swap the first two entries.
For $X_3^7$ interchange the pairs $(1,2),(8,9),(10,11)$, and for
$X_4^8$ retain the order. For the products mutate at $2,4,2$, respectively,
and move the second exceptional copy to its paired position in the
second layer. Section~V2 gives the complete permutations.
The surface keeps its Picard marking. On $X_3^7$, $z_2,z_1$ occupy positions $8,9$, and the marking
interchanges point labels $1,2$. The same identification transports the entire extended exchange matrix,
Picard degree matrix, and mutation word to the construction order in Appendix~\ref{A:green-words}. On $X_4^8$
we interchange point labels $3,5$. For $X_3^\times$ the permutation takes the increasing construction labels
to $(1,4,5,6,2,3)$.

For $X_2^\times$, a point permutation alone does not identify the degree tables. The required geometric change
is the reflection in $H_2-E_2-E_3-E_4$ followed by the interchange of
point labels $3,4$ (Section~V2).
The product $E_8$ keeps its Picard marking. Write $\Sigma_X^{\mathrm c}$ for the seed in the computation
coordinates. It lies in the mutation class of the construction seed after the indicated geometric transport,
with scalar coefficients carried through each operation.

The cones and strictness labels use the orders in this subsection. The longest-element calculations for $S_8$
and $X_3^7$ use the construction orders specified in Appendix~\ref{A:green-words}.

\subsection{The product coordinates}\label{A:product-coordinates}
For the three products the extended exchange matrix has the form
\[ \begin{pmatrix}A&-A&C\\-A&A&-C\end{pmatrix}. \]
Here $A$ is the skew-symmetric exchange matrix of an orientation of $D_4$, $E_6$, or $E_8$, and $C$ gives the
entries in the frozen columns for the first group of mutable variables. In each case we obtain this form by one exceptional mutation.

For $X_2^\times$, let $\bar e$ denote the second exceptional copy. Mutate $e$, with partner $e'$, and order
the resulting tuple as $(x,e',a,b;c,\bar e,d,h;F_1,F_2,F_3)$.
Its extended matrix is $\left(\begin{smallmatrix}A&-A&C_4\\-A&A&-C_4\end{smallmatrix}\right)$, where $A$ has arrows $1\to2,2\to3,2\to4$, and
\[
C_4=\begin{pmatrix}0&-1&0\\0&0&0\\1&0&0\\0&0&1\end{pmatrix}.
\]
The exceptional exchange supplies the section $e'$ and its scalar coefficients.

For $X_3^\times$, order the duplicated tuple as
$(c,a,e_2,e_5,P,z,d,b,T,e_6,R_*,w;f_A,f_B)$.
One mutation at position four gives
\[
\begin{pmatrix}A&-A&C_6\\-A&A&-C_6\end{pmatrix},
\]
where $A$ has arrows $1\to3,\ 2\to4,\ 3\to5,\ 4\to5,\ 5\to6$, and $C_6$ has rows $(0,1),(-1,0),0,0,0,0$. The
exchange at position four is given in~\eqref{eq:II-E6-exchanges}, with its scalar coefficients.

For $X_4^\times$, the exchange matrix $A_{E_8}$ has entry $1$ at
\[ (1,3),(2,4),(3,4),(4,5),(5,6),(6,7),(7,8). \]
Write $\varepsilon_8$ for the last coordinate column of $\ZZ^8$.
In the doubled order set
\[
 B_{\mathrm{dbl}}=
 \begin{pmatrix}A_{E_8}&-A_{E_8}&\varepsilon_8\\
                  -A_{E_8}&A_{E_8}&-\varepsilon_8\end{pmatrix}.
\]
For the pointed tuple \eqref{eq:II-E8-tuple}, mutate at $x_2$ and
delete the row and column of $y_2$. Thus
\begin{equation}\label{eq:II-E8-matrix}
 \widetilde B_{\mathrm{pt}}
   =\left.\mu_{x_2}(B_{\mathrm{dbl}})\right|_{\text{omit }y_2}.
\end{equation}
Conversely, exceptional duplication restores the missing position.
Mutation at the chosen copy gives $B_{\mathrm{dbl}}$ and transports
the degrees and coefficients by the same operation.
The following coefficient pairs follow the mutable order. Within each pair we list the scalar of the positive part of the matrix row first. Its monomial comes second in \eqref{II-E8-eq:exchanges} for $e,x_8,y_5,y_7$.
\[
\begin{gathered}
(\kappa_2,-\kappa_1),\ (\zeta_6,1),\ (\rho,\kappa_2),\ (1,1),\
(1,-\zeta_4),\ (-\zeta_4,-1),\ (1,-\zeta_2),\ (\zeta_2,1),\\
(1,-1),\ (1,-1),\ (-1,-\zeta_5),\ (-\zeta_5,1),\
(-1,-\zeta_3),\ (-\zeta_3,1),\ (1,\zeta_1).
\end{gathered}
\]
Every row of the extended exchange matrix is primitive. The degree matrix $\mathsf D$ satisfies $\widetilde B\mathsf D=0$, and
the frozen degree is $-K_Y$.

\section{Mutations and Picard actions}\label{A:exact-data}
\subsection{Reflections from mutation and relabeling}\label{A:Weyl-calculations}
With the construction orders given below, the following sequences restore the extended exchange matrices and
act by reflections in the indicated roots.
\[
\begin{array}{c|c|l}
 X&\text{sequence, read from left to right}&\text{root}\\\hline
 S_6&\mu_1,\mu_3,\mu_4,(3\ 4),\mu_1&H-E_2-E_3-E_4\\
 S_7&\mu_3,\mu_5,(3\ 5)&H-E_1-E_2-E_4.
\end{array}
\]
For the other families the indices are those of Appendix~\ref{A:computation-coordinates}. In $X_3^7$, the
opposite exceptional pair $(e_3,e_5)$ gives the root $H-E_1-E_2-E_3-E_5$. Its conjugate by the geometric point
permutation $(4\ 5)$ gives the standard Cremona root. To obtain the exceptional sections we also use
$\mu_1,\mu_2,\mu_5,\mu_8,(5\ 8),\mu_2,\mu_1$, which acts by reflection in $E_1-E_5$.

For $X_4^8$, mutate both variables of each of the following pairs and then interchange them:
\[ (A,e_6),\quad(B_+,B_-),\quad(Q_+,Q_-),\quad(C,D_1). \]
We also interchange the following pairs of variables with equal exchange rows.
\[ (D_1\ D_2),\quad(D_2\ D_3),\quad(e_6\ e_7),\quad(e_7\ e_8). \]
The signs of these roots can be chosen to form an $E_8$ simple system. In the doubled product seeds, the
opposite pairs give simple systems of types $D_4,E_6,E_8$. Point and factor permutations supply the remaining
Mukai roots when needed. The supplement verifies the reflection identities on the full extended exchange matrices.

\subsection{Maximal green words}\label{A:green-words}
All words in this subsection use the $[B^\circ\mid I]$ framing. Vertices are numbered from one, and mutations
are applied from left to right. Write $\epsilon_i$ for a coordinate row in the principal coefficient lattice.

For $S_6$, we use the order $(u,l,e_2,e_4,e_5,e_6;e_1,g,h)$.
A maximal green word is
\[ 6,2,3,4,1,5,6,3,5,2,4,6. \]
Its final coefficient rows are
\[ (-\epsilon_6,-\epsilon_1,-\epsilon_2,-\epsilon_5,-\epsilon_4,-\epsilon_3). \]
For $S_7$, we use the order $(u,v,e_2,e_3,e_4,e_5,e_6,e_7;g,h)$.
Its word ends with coefficient matrix $-I_8$. For $S_8,X_3^7,X_4^8$
use the orders of Part~II with the exceptional copies consecutive.
Section~V3 lists the five words. The file
\path{shared/verification/finite_longest_green.json} also gives
the extended matrices and final permutations.

For a doubled Dynkin quiver, use Lemma~\ref{L:III-paired-green}. Starting with the identity in the Weyl group,
multiply on the right by the simple reflection of least index whose simple root has positive image. Each step
increases length by one, and the process stops at the longest element. Replace each letter by the two
mutations and pair interchange of the lemma. Moving the interchanges to the end expresses the sequence in the
original variable order.

For the product seeds of Part~II, begin the reduced word at vertex $2,4,2$ in types $D_4,E_6,E_8$,
respectively, and then use the rule above. Expand each letter into its pair of mutations. Delete the first
mutation and append vertex $2,9,2$ in the respective doubled orders. For $D_4$ and $E_6$, translate to the
construction order via the permutations of Section~V2. The restored pair order of $E_8$
already agrees with the doubled order, and the supplement also gives the word with consecutive exceptional
copies. The coefficients along these words verify greenness for the three seeds of Part~II.

\subsection{Final relabelings and Picard actions}\label{A:longest-endpoints}
For $S_6,S_7,S_8,X_3^7,X_4^8$ use the construction words in Section~V3. For the three products use
the paired longest words in the doubled orders of Appendix~\ref{A:product-coordinates}, with first vertices
$2,4,2$ in the respective Dynkin layers. Here the entire paired word acts on the doubled seed. The cyclic
shift described above applies to the seeds of Part~II.

The rule after Theorem~\ref{T:III-longest-green} determines the
terminal permutations, listed in Section~V3 in initial order. In a
doubled product, $\pi^{-1}$ with the specified frozen order negates
the frozen columns. Interchanging the two layers restores their signs
and gives the stated Picard action.

For each word, before every mutation the selected principal coefficient row is nonzero and nonnegative. The
last principal coefficient matrix is the negative of a permutation matrix. We transport the Picard degrees by
\[ D_k'=-D_k+\sum_j[b_{kj}]_+D_j. \]
The terminal orders give $\mathsf D_{\mathbf m}^{\sigma}=\mathsf D T$. Here $T$ is the transformed Picard matrix. For the
simple system with root rows $R$ and Picard Gram matrix $G$, the Cartan matrix is $-RGR^{\mathsf T}$. The
product of the Picard reflections for the corresponding reduced longest word equals $T$. This comparison
identifies the action with the longest element of the full Mukai Weyl group. The supplement gives the
extended matrices, mutation words, final permutations, and Picard actions for all eight cases.

\subsection{The compatible simple systems}\label{A:longest-chambers}
For the seven exceptional cases other than $S_6$, use the standard Mukai simple roots in the coordinate
marking of the preceding calculation. For $S_6$, take
\[
\begin{gathered}
 -H+E_3+E_4+E_5,\quad E_1-E_3,\quad E_3-E_4,\\
 H-E_1-E_2-E_3,\quad E_2-E_6,\quad E_4-E_5.
\end{gathered}
\]
To verify that this is an $E_6$ chamber, order the standard roots as $E_i-E_{i+1}$, $1\leq i\leq5$, followed
by $H-E_1-E_2-E_3$. If $Q$ is the product of their reflections with indices $(2,3,6,4,3,2,1)$,
the listed roots are the standard root rows multiplied by $Q^{-1}$. The standard longest element sends the frozen degree $E_1$ to $2H-E_1-E_2-E_3-E_4-E_5$, which is not a frozen degree of
this construction. An extended permutation of the frozen variables preserves their set of degrees, so the
standard chamber cannot give this identification. The conjugate chamber gives the required action with the
same frozen sections.

For the half-spin family use the weights $\omega_i$ from the proof of Lemma~\ref{L:II-projective-orders}. For even $N=n+3$ use the
order $o=(1,\ldots,N)$, and for odd $N$ use $o=(2,3,\ldots,N,1)$. The simple roots are
\[ \omega_{o_1}-\omega_{o_2},\ldots,\omega_{o_{N-1}}-\omega_{o_N}, \qquad \omega_{o_{N-1}}+\omega_{o_N}. \]
They are integral roots despite the half-integral coordinates of the $\omega_i$. Lemma~\ref{L:III-halfspin-longest}
identifies the induced Picard action with their longest element. If primes denote the reversed-order
presentation after the accumulated pair interchanges, the terminal ordering is
\[
\begin{array}{c|cc|c}
 &X_i&Y_i&\text{frozen order}\\\hline
 n\text{ even}&X'_{n+1-i}&Y'_{n+1-i}&(X'_{n+1},Y'_{n+1},X'_0,Y'_0)\\
 n\text{ odd}&Y'_{n+1-i}&X'_{n+1-i}&(Y'_{n+1},X'_{n+1},Y'_0,X'_0).
\end{array}
\]
The extension of this order to the frozen variables gives the full exchange matrix $-\widetilde B$.

\section{Boundary functions, regular cones and divisor graphs}\label{A:cone-calculations}
We first bound the supports of the dual frozen theta functions. We then recover
their coefficients by Laurent divisibility and enumerate the primitive rays
and Hilbert bases of the resulting cones. The supplement uses the names
\texttt{S8}, \texttt{X37}, \texttt{X48}, \texttt{P22}, \texttt{P33}, and
\texttt{P44} in the order of Proposition~\ref{P:III-cone-data}. In
\path{shared/verification/data/}, the files with suffixes
\texttt{\_B}, \texttt{\_W}, and \texttt{\_H} give the exchange, degree, and
inequality matrices. The files with suffixes \texttt{\_rays} and
\texttt{\_Hilbert} use $\widehat g=-g$. The last product requires the
permutation described below.

\subsection{The frozen valuations}
In the coordinates of Appendix~\ref{A:computation-coordinates}, let $\vartheta_j^\vee$ be the dual theta
function labeled by the coordinate valuation of the frozen variable $f_j$. We use the positive-chart
\emph{chiral dual} of Cheung, Magee, Mandel, and Muller \cite[Claim~4.16 and Theorem~5.19]{CMMM}. At unit coefficients, the exponent map is $P=-\widetilde B^{\mathsf T}$ and the normal map $Q$ is the inclusion of the mutable coordinates. The skew-symmetric seed datum has identity symmetrizer, so chiral duality interchanges $P,Q$. Consequently, the dual incoming wall exponents are the mutable coordinate vectors, and the oriented normals are the columns of $-\widetilde B^{\mathsf T}$. We use $D=\widetilde B$ in the dual mutation formulas below.

The normals of the dual diagram need not lie in a common open
half-space. In that case use \cite[Section~4.4]{CMMM} with the
inclusion $a\mapsto(a,0)$ of the dual exponent lattice. In the
larger lattice the exponent and normal maps are
$v\mapsto(Qv,0)$ and $v\mapsto(Pv,v)$. The latter is injective,
so the positive chamber exists. The broken lines for $(e_f,0)$
retain zero in the added exponent coordinates, hence pair with
these normals exactly as in the original lattice. This also justifies
the last-bend test below. Both theta functions are Laurent polynomials,
so the two tropical values in the reciprocity theorem are finite.
At unit coefficients we obtain
\[ \op{ord}_{V(f_j)}(\theta_g) =(\vartheta_j^\vee)^{\mathrm{trop}}(g). \]
The tropical value on the right is the minimum of the pairings of $g$ with the exponents in the support of $\vartheta_j^\vee$. These pairings take place in the full lattice, including the frozen coordinates.

\paragraph{Bounding the support.}
As in Section~\ref{S:III-cones}, the dual frozen theta functions are Laurent
polynomials. Write $e_f$ for the unit vector at the frozen position $f$, extended
by zero in the mutable coordinates. Its coordinate valuation is fixed by tropical
mutation, since at least one monomial in each exchange has order zero at $f$.

Write $Y=(Y_{\rm mut},Y_{\rm fr})$ for the coordinates of the dual torus, ordered as the mutable and frozen variables. A bend adds a nonzero nonnegative combination of mutable exponents and leaves the frozen exponent unchanged. Thus
\[ \vartheta_f^\vee=Y_f\sum_{\alpha\in\NN^m}c_\alpha Y_{\rm mut}^\alpha,\qquad c_0=1,\quad c_\alpha\in\NN . \]
The same form of expansion applies in each seed chart, since the frozen valuation keeps its label under mutation. In particular, the dual function has nonnegative order at every mutable coordinate divisor in every chart.

Pull these coordinate valuations back to the initial chart by tropical $\mathcal X$-mutation. Positivity identifies the order at a pulled-back valuation $v$ with the minimum of $\langle v,(\alpha,e_f)\rangle$ over the support. Since the minimum is nonnegative, every exponent in the support satisfies the resulting linear inequality. In each of the six cases below, these inequalities bound every mutable coordinate of the support.

\paragraph{Laurent divisibility.}
Let $D$ be the dual exchange matrix before mutation at $k$, let $Y'$ be the new coordinates, and write $t=Y'_k$. The coordinate change is $Y_k=t^{-1}$ and $Y_j=Y'_jt^{[D_{kj}]_+}(1+t)^{-D_{kj}}$ for $j\ne k$. Group the exponents that agree away from $k$. Different groups give different monomials in the other variables, so the whole expression is Laurent precisely when the coefficient of each of those monomials is Laurent in $t$. Its coefficient as a function of $t$ is
\[ \frac{t^p\sum_r c_r t^{-r}}{(1+t)^q},\qquad p=\sum_{j\ne k}[D_{kj}]_+ a_j,\qquad q=\sum_{j\ne k}D_{kj}a_j. \]
The exponents $a_j$ for $j\ne k$ are fixed within a group, and $r$ runs over
the $k$th coordinates in that group. For $q>0$, the expression is Laurent if
and only if $\sum_r c_rt^{-r}$ vanishes to order at least $q$ at $t=-1$.
Putting $t=-1+s$ and using $t^{-r}=(-1)^r(1-s)^{-r}$ gives the linear equations
\[
 \sum_r(-1)^r\binom{r+i-1}{i}c_r=0\qquad(0\le i<q),
\]
where the factor for $i=0$ is $1$, also when $r=0$.

The column indexed by $r$ in this system consists of $(-1)^r$ times the values of polynomials in $r$ of degrees $0,\ldots,q-1$, all with positive leading coefficients. After dividing each column by $(-1)^r$, every maximal minor with increasing column indices is a positive multiple of a Vandermonde determinant. The same argument using the first rows shows that any set of fewer than $q$ columns is independent.

At an extreme ray of the cone of nonnegative solutions, the columns indexed by its support have a one-dimensional space of relations. Otherwise, another independent relation would give a two-sided perturbation within the same support, contradicting extremality. The independence just proved therefore forces the support to have size $q+1$. The cofactor signs for the rescaled columns alternate, so restoring the factors $(-1)^r$ gives a positive relation exactly when the successive $r$-indices alternate in parity. Since the cone is generated by its extreme rays, every exponent outside all such supports has coefficient zero.

\paragraph{The last bend and the coefficients.}
Return to the initial chart, with dual exchange matrix $D$. For a dual cluster wall of mutable direction $n\in\NN^m\setminus\{0\}$, the oriented normal is a positive multiple of $-D^{\mathsf T}n$. A bend adds a positive multiple of $(n,0)$ to the exponent. Skew-symmetry of the mutable part of $D$ implies that this addition leaves its pairing with the normal unchanged. At the last bend the pairing is nonzero, and there are no subsequent changes to the exponent. Thus the final exponent $a$ has $\langle a,-D^{\mathsf T}n\rangle\ne0$, which implies $Da\ne0$.

Only the unbent term can therefore contribute at an exponent satisfying $Da=0$. After excluding the other such exponents, we solve the Laurent divisibility equations over $\QQ$, with normalization $c_0=1$. The theta function satisfies this system. Full column rank, verified by a nonzero minor over $\QQ$ or modulo a prime, proves uniqueness and hence identifies the computed solution with the theta function.

For the product of type $E_8$, we enumerate the cone using the exchange matrix with opposite sign. Let $L$ be the permutation matrix interchanging $x_i$ with $y_i$ for $i=1,4,6,8$ and fixing the
other coordinates, including the frozen one. Write $L_{\mathrm{mut}}$ for its restriction to the mutable
positions. Then
\[ L_{\mathrm{mut}}\widetilde B L^{\mathsf T}=-\widetilde B,\qquad L\mathsf D=\mathsf D. \]
In the opposite convention, let $H_{\mathrm{opp}}$ be the inequality matrix and let $\mathcal
R_{\mathrm{opp}}$ and $\mathcal H_{\mathrm{opp}}$ list the signed primitive ray generators and Hilbert basis,
respectively. The corresponding arrays in the convention of Section~\ref{S:III-theta} are
\[ H_X=H_{\mathrm{opp}}L^{\mathsf T},\qquad \mathcal R_X=\mathcal R_{\mathrm{opp}}L,\qquad \mathcal H_X=\mathcal H_{\mathrm{opp}}L. \]
The replay writes the support normals and both lists of signed labels
in manuscript coordinates to \texttt{product\_E8/results/}. The
coordinate change preserves Picard degrees.

\subsection{The cones and their Hilbert bases}
In the order $S_8,X_3^7,X_4^8,X_2^\times,X_3^\times,X_4^\times$, the numbers of nonzero monomials in the
individual dual frozen functions are
\[ 337,\qquad (16,30),\qquad 161,\qquad (8,8,8),\qquad (27,27),\qquad 244 . \]
For $X_4^8$ the valuation bounds on mutable exponents are $(8,6,6,4,4,4,2,2,2,2,2,2)$. Of the
$40186125$ lattice points in the box, $171$ satisfy the restrictions on the support above. The system of $235$
equations, including the normalization, has rank $171$ modulo $1009$. The integral solution has $120$
coefficients equal to one, $40$ equal to two, and one equal to four. The exponents with coefficient greater
than one are midpoints of exponents with coefficient one, so only the latter contribute to the inequalities.
For $S_8$ the system of $545$ equations has rank $343$ and gives $337$ nonzero terms, of which $55$ yield
redundant inequalities. The supplement verifies the resulting tropicalizations.

For the first five cases, we use Normaliz \cite{Normaliz} to enumerate the primitive rays and Hilbert bases in the full lattice. For $S_8$, we also compute the Hilbert bases of representatives of the $54$ facet orbits. The facet calculations determine the full lattice monoid as follows. Every facet normal satisfies $H_i e_f^{\mathsf T}=1$. Given an integral label $g$ with $H_Xg^{\mathsf T}\geq0$, let $j=\min_iH_i g^{\mathsf T}$. Then $j$ is a nonnegative integer, and $g-je_f$ belongs to the cone and lies on a facet. Consequently, $e_f$, together with the Hilbert bases of all facets, generates the lattice monoid of the cone.

Transporting the representatives under the symmetry group gives every facet basis. The resulting $242$ distinct generators have level one. Every nonzero monoid element has positive level, since it is a sum of these generators, and a level-one element is therefore indecomposable. In all five cases, the Hilbert basis consists exactly of the level-one lattice points. Grouping them by Picard degree gives the corresponding section dimensions.

For $X_4^\times$ apply the permutation $L$ above to the columns
of \path{shared/verification/data/P44_H.txt}. Denote the resulting
rows by $H_1,\ldots,H_{245}$ in file order. The five redundancies are
\[
\begin{aligned}
5H_{100}&=H_7+H_{58}+H_{79}+H_{224}+H_{239},&
2H_{107}&=H_{78}+H_{168},\\
2H_{117}&=H_{112}+H_{138},&
2H_{125}&=H_{122}+H_{132},\\
2H_{128}&=H_{127}+H_{130}.&&
\end{aligned}
\]
The remaining $240$ inequalities define facets. The supplement verifies that the rays on each of these
hyperplanes span a subspace of codimension one, and that the listed ray generators are primitive and extremal.

\subsection{The \texorpdfstring{$E_8$}{E8} product}
We use the doubled coordinates of Appendix~\ref{A:computation-coordinates} and normalize the dual frozen theta
function by
\[ \vartheta_f^\vee(Y)=Y_{17}\sum_\alpha c_\alpha Y_1^{\alpha_1}\cdots Y_{16}^{\alpha_{16}},\qquad c_0=1. \]
We first work in the opposite principal convention, in which the dual exchange matrix is $D=-\widetilde B$.
For a mutation at $k$, the valuation update in the current chart is $v'_k=-v_k$ and
\[ v'_j=v_j+[-D_{kj}]_+v_k+D_{kj}\min(v_k,0)\quad(j\ne k). \]
We pull back each of the sixteen mutable coordinate valuations through every prefix of the $240$-step word. At
each reverse step we use the exchange matrix of that chart. Among the $256$ distinct valuation inequalities,
for every $i$ there is one with mutable part $-e_i$. Its frozen coordinate gives the upper bound for
$\alpha_i$. Together with nonnegativity this gives
\[ 0\leq\alpha\leq(2,3,4,6,5,4,3,2,\;2,3,4,6,5,4,3,2). \]
The valuation inequalities, Laurent divisibility, and last-bend condition leave $244$ exponents in this box.
The $456$ homogeneous equations together with $c_0=1$ have rank $244$. The solution has $240$ coefficients equal to one and four equal to two. In each chart along the mutation
sequence the required divisions by exchange binomials are exact. The final relabeling recovers the initial
polynomial.

The $244$ support exponents give all rows except $H_{100}$, which
is their indicated five-term average and leaves the tropical minimum
unchanged. The coefficients equal to two occur at $107,117,125,128$.

In the cone with coordinates $g$ and inequalities $H_Xg^{\mathsf T}\geq0$, we start with seventeen independent
normals whose matrix has determinant $\pm1$. The columns of its inverse give the primitive generators of this
initial cone and form an integral basis. We add the remaining inequalities by the double description method
and successive completion of the Hilbert basis \cite[Sections~4 and 7]{Normaliz}. The result has $240$ facets,
$17280$ primitive rays, and $76856$ Hilbert-basis elements in $\ZZ^{17}$. The supplement gives the
completion and termination argument. Each Hilbert-basis element has Picard level one. Grouping them by Picard degree gives the level-one section dimensions in Section~\ref{S:III-cones}.

\subsection{Divisor graphs in the first five families}\label{A:divisor-search}

We give the finite connectivity checks used in
Theorem~\ref{T:quadrics}. Set $\alpha(v)=H_Xv^{\mathsf T}$.
By Proposition~\ref{P:III-cone-data} we have
\[
       h\preceq v \quad\Longleftrightarrow\quad
       \alpha(h)\le\alpha(v)
\]
coordinatewise. We call the entries of $\alpha(v)$ the heights of
$v$. For each $v$ a \emph{word} for $v$ is a multiset of letters in
$\mathcal H$ with sum $v$. We write words in nondecreasing order when
comparing them lexicographically.

Fix a total order $<$ on $\mathcal H$, distinct from $\preceq$.
Suppose $\Gamma_v$ is disconnected. Let $h$ be its least vertex.
In a component omitting $h$, choose the lexicographically least
nondecreasing word
\[
 b_1\leq\cdots\leq b_r,\qquad \sum_i b_i=v.
\]
Here the letters are generators and repetitions are allowed.
Every vertex occurs in some such factorization of $v$, and all letters
of a factorization lie in a single component. Thus $a=b_1$ is the
least vertex of the chosen component and $h<a$.

Every proper subword is the least word for its sum. Otherwise a
replacement followed by sorting would decrease the word while keeping
at least one unchanged letter, hence staying in the same component.
In particular all pairs of letters are least for their sums. A sorted
pair $(b,c)$ has this property precisely when no $k<b$ satisfies
$k\preceq b+c$, since the sum and first letter determine the second.

We enumerate prefixes of candidate words, retaining possible values
of $h$. Start with each $a$ other than the first generator and all
$h<a$. Append letters in nondecreasing order, allowing only pairs
that are least for their sums. For a prefix with sum $s$ put
$S=\alpha(s)$, $H=\alpha(h)$ and $W=\max(S,H)$ coordinatewise.
The following tests are necessary.
\begin{enumerate}
\item For every letter $b$ of the prefix there must be a coordinate
$j$ such that
\begin{equation}\label{eq:divisor-witness}
 \alpha_j(b)>0,\qquad S_j<\alpha_j(b)+H_j .
\end{equation}
Indeed, $b$ is not adjacent to $h$ and both divide $v$. Thus some
coordinate of $\alpha(b)+H$ exceeds that of $\alpha(v)$, and both
summands are positive there.
\item If $h\preceq s$, the prefix cannot be proper, since a
factorization starting with $h$ would be smaller. At this step we
test for a path from $a$ to $h$ in $\Gamma_s$. Finding one rules out
the whole prefix. More generally, a proper prefix cannot admit any
divisor $k<a$.
\item Otherwise, if $h$ is the least vertex of $\Gamma_v$, the prefix
is proper. Every coordinate with $S_j<H_j$ must be positive on some
possible next letter, since every later letter is also an admissible
next letter. No $k<h$ can satisfy $\alpha(k)\leq W$, since
$W\leq\alpha(v)$. Finally, no generator $k$ can satisfy
$\alpha(k)\leq W-H$. Indeed, $W-H\leq S$ would make $k$ a divisor
of $s$, and the unchanged suffix would place $k$ in the component
of $a$. But $k+h\preceq v$ would place it in the component of $h$.
\end{enumerate}
All comparisons involving $W$ take place in the space of inequalities.
There is no need for $W$ itself to come from a label.

Order the generators by increasing maximum height, then increasing
sum of squared heights, then input row number. The labels are the
negatives of the signed Hilbert rows. The file
\path{verification/relations/divisor_graphs.cpp} implements the recursion.
At each prefix of length at least two it tests the surviving $h$ in
order, applying \eqref{eq:divisor-witness} first. The last test with
$W-H$ is used from length three on. A path in step~2 ends the branch.
In the absence of such a path test, continue precisely when some
$h$ survives and no $k<a$ divides $s$. The search stops at lengths
$15,5,14,3,6$, respectively, for the first five families of
Proposition~\ref{P:III-cone-data}. These lengths are outputs of the
enumeration. Every requested path exists and no final prefix survives,
which proves connectivity in all levels. Section~V6 summarizes the
counts in \path{verification/relations/divisors.csv}.

\subsection{Divisor graphs over the dominant chamber of \texorpdfstring{$X_4^\times$}{X4x}}\label{A:dominant-search}

For $X_4^\times$, suppose that
$\Gamma_v$ is disconnected with $3\le\ell(\deg v)\le17$ and
$\lambda(v)\ge0$ as in \eqref{eq:pair-chamber}. We explain how
dominance restricts the letters that must occur in a counterexample.
The search uses two graphs. Edges of $\Gamma_v$ indicate which
letters can occur together in a word for $v$. A second graph,
independent of $v$, records which pairs can occur in a chosen
representative of a component.

\paragraph{One word per component.}
Let $C$ be the positive Cartan matrix in the order of the roots
$\beta_i$ in \eqref{eq:pair-chamber}. Give a letter $b$ the cost
\[
 e(b)=10^7\|\lambda(b)\|^2+
 10^5\lambda(b)^{\mathsf T}C^{-1}\lambda(b)+\|\alpha(b)\|^2 .
\]
Here $\alpha$ uses all $245$ comparison rows. Order the letters by
the three unweighted terms in order of appearance, breaking ties by
input row. In each component of $\Gamma_v$ take a word for $v$ of
least total cost, then the lexicographically least sorted word in
case of a tie. Each pair in such a word must be the least pair for
its sum under the same rule. Indeed, replacing a pair leaves at
least one letter unchanged, so the new word is in the same component.
Sorting after a lexicographically decreasing replacement still
decreases the word.

Form an undirected graph on $\mathcal H$ with an edge for each least
pair. All loops are present, since the cost is a strictly convex
quadratic form on the label space. For this it suffices that the
height map is injective, which follows from pointedness.
Enumeration of $\binom{76\,857}{2}=2\,953\,460\,796$ unordered pairs
with repetition gives $101\,596\,681$ distinct sums and hence that
many edges, in agreement with Theorem~\ref{T:level-series}. Each of
our chosen words is a clique, with repetitions allowed.

\paragraph{Dominance.}
Let $N(a)$ be the current neighborhood of $a$, including $a$ when
the loop is present. For any $p\ge0$ write $p(b)=p^{\mathsf T}\lambda(b)$.
If a letter $a$ in a word of dominant sum has $p(a)<0$, some
letter $b$ in the word has $p(b)>0$. We use this fact twice.
\begin{enumerate}
\item For $p(a)<0$ replace $N(a)$ by its intersection with
\[
                  \bigcup_{b\in N(a),\,p(b)>0} N(b).
\]
Delete an edge in both directions if it is lost in either.
\item For an edge $ac$ start with $U=N(a)\cap N(c)$. If $p(a)<0$
or $p(c)<0$, restrict $U$ to its intersection with the union of
the $N(b)$ for $b\in U$ with $p(b)>0$. If there is no such $b$,
delete the edge.
\end{enumerate}
A clique of dominant sum containing the indicated vertex or edge
stays entirely in the set being restricted, including all its loops.
This proves by induction that neither operation loses a chosen word.
One may apply any subset of the tests, in any number of rounds.
The directions and order of the tests are specified in
\path{verification/chamber/pairs.hpp} and its accompanying notes.
Nine rounds of the first test leave $10\,947$ vertices incident to
$4\,762\,154$ edges. After at most eight rounds of the second test
there are $10\,836$ such vertices and $3\,514\,083$ edges. Write
$\mathcal H'$ for the surviving vertices.

\paragraph{Separating two components.}
For comparisons discard the five redundant rows of $H_X$. Each is
an average of retained rows, as checked in
\path{verification/chamber/check_chamber.py}. Use the resulting
$240$ heights in $\alpha$ from now on. Order $\mathcal H'$ by maximum
height, then by sum of squared heights, then by the letter order
above. Every component contains a chosen word, hence meets
$\mathcal H'$. Let $h$ be the first member of $\mathcal H'$ dividing
$v$, and take the chosen word of a different component.
Then $h$ precedes every letter in the word.

As in Appendix~\ref{A:divisor-search}, for a prefix of sum $s$ put
$S=\alpha(s)$, $H=\alpha(h)$ and $W=\max(S,H)$. Keep the possible
$h$ in order. Each letter must satisfy \eqref{eq:divisor-witness}.
If $h\preceq s$, the prefix must be the whole word. Indeed, if a
suffix remained, it would put a factorization of $s$ containing $h$
in the component of the word. Thus in this case we need only test
a path in $\Gamma_s$ from $h$ to a letter of the word, and only if
$s$ has dominant degree and length at least three. No later candidate
can be first, since $h$ already divides $s$. Earlier candidates
that do not divide $s$ can still allow an extension.

If $h\npreceq s$, the prefix is proper. An earlier $k\in\mathcal H'$
with $\alpha(k)\le W$ excludes $h$, as does any $k$ with
$\alpha(k)\le W-H$, by the suffix argument of
Appendix~\ref{A:divisor-search}. For these two exclusions a search
among the first $64$ members of $\mathcal H'$ suffices as a shortcut.
Failure to find such a $k$ discards nothing. All path tests, on the
other hand, use $\Gamma_s$ on the full set of divisors in $\mathcal H$.

\paragraph{Enumeration of cliques.}
Order the surviving vertices by increasing size of neighborhood,
breaking ties by letter order. Start with the first letter in this
order of a possible word. Maintain the list of possible further
letters, initially its neighbors no earlier than this first letter.
If a tested $p\ge0$ has $p(s)<0$ on a prefix of sum $s$, some letter of the suffix must be positive on $p$.
Choose one such direction and call its positive letters eligible.
If there is no such direction, all letters are eligible. Branch on
the first eligible letter $b$ of the suffix in the list order.
Intersect the list with $N(b)$ and delete only those earlier letters
that were eligible. This keeps possible repetitions of $b$ and
retains every letter of a completion on at least one branch.

The file \path{verification/chamber/chamber.cpp} carries out this
recursion. A path test first looks for a common neighbor, then if
needed searches the full divisor graph. All $5\,531\,933$ path tests
succeed. Only eight require full traversal, all at length three.
Section~V6 summarizes the counts in \path{verification/chamber/prefixes.csv}.
A disconnected graph in the specified
range would have supplied a word and a surviving $h$ for which the
test on the final prefix failed. This proves connectivity in the
required chamber and range.
\section*{Declaration of generative AI and AI-assisted technologies}
In the July 2026 draft we left the cluster structure of $\Cox(X_4^\times)$
as a conjecture. We subsequently found an explicit cluster structure with the
help of ChatGPT pro 5.6. In September we used ChatGPT pro 6.0 to simplify
several proofs, edit the manuscript, and prepare the companion verification
program. This revision used AI assistance in editing the text,
developing arguments and writing verification code, including the
calculations of Hilbert series and quadratic relations.
We take full responsibility for the mathematical content.

\end{document}